\documentclass{amsart}
\usepackage{amsmath}
\usepackage{color}
\usepackage{mathtools}
\usepackage{amssymb,booktabs}
\usepackage[bookmarksnumbered,hidelinks]{hyperref}
\hypersetup{pdftitle={Ricci Pinching on Riemannian Manifolds},pdfauthor={Hanzhang Yin}}

\ifdefined\pdfgentounicode
  \input glyphtounicode
  \begingroup
  \def\delimitermap#1#2{
    \pdfglyphtounicode{#1big}{#2}\pdfglyphtounicode{#1Big}{#2}
    \pdfglyphtounicode{#1bigg}{#2}\pdfglyphtounicode{#1Bigg}{#2}}
  \delimitermap{parenleft}{0028}\delimitermap{parenright}{0029}
  \delimitermap{bracketleft}{005B}\delimitermap{bracketright}{005D}
  \delimitermap{braceleft}{007B}\delimitermap{braceright}{007D}
  \delimitermap{angbracketleft}{27E8}\delimitermap{angbracketright}{27E9}
  \delimitermap{radical}{221A}
  \def\operatormap#1#2{
    \pdfglyphtounicode{#1text}{#2}\pdfglyphtounicode{#1display}{#2}}
  \operatormap{integral}{222B}\operatormap{summation}{2211}
  \operatormap{product}{220F}\operatormap{union}{22C3}
  \operatormap{intersection}{22C2}
  \pdfglyphtounicode{vextendsingle}{007C}
  \pdfglyphtounicode{vextenddouble}{2016}
  \pdfglyphtounicode{square}{25FB}
  \pdfglyphtounicode{dotlessj}{0237}
  \pdfglyphtounicode{parenlefttp}{239B}
  \pdfglyphtounicode{parenleftex}{239C}
  \pdfglyphtounicode{parenleftbt}{239D}
  \pdfglyphtounicode{parenrighttp}{239E}
  \pdfglyphtounicode{parenrightex}{239F}
  \pdfglyphtounicode{parenrightbt}{23A0}
  \endgroup
\fi

\newtheorem{result}{Theorem}

\newtheorem{theorem}{Theorem}[section]
\newtheorem{lemma}[theorem]{Lemma}
\newtheorem{proposition}[theorem]{Proposition}

\numberwithin{equation}{section}
\allowdisplaybreaks[1]

\newcommand{\Ric}{\operatorname{Ric}}
\newcommand{\Hess}{\operatorname{Hess}}
\newcommand{\Vol}{\operatorname{Vol}}
\newcommand{\tr}{\operatorname{tr}}
\newcommand{\diver}{\operatorname{div}}
\newcommand{\supp}{\operatorname{supp}}
\newcommand{\Int}{\operatorname{Int}}
\newcommand{\B}{\mathcal B}
\newcommand{\E}{\mathcal E}
\newcommand{\dd}{\,dV_g}
\newcommand{\dif}{\mathrm d}
\newcommand{\R}{\mathbb R}
\newcommand{\Z}{\mathbb Z}
\newcommand{\T}{\mathbb T}
\newcommand{\RP}{\mathbb{RP}}
\newcommand{\Rc}{\mathcal R}
\newcommand{\eps}{\varepsilon}
\newcommand{\Id}{I_4}
\newcommand{\cut}{\zeta}
\newcommand{\norm}[1]{\left\lVert#1\right\rVert}
\DeclareMathOperator{\diag}{diag}
\DeclareMathOperator{\AVR}{AVR}
\DeclareMathOperator{\SO}{SO}

\newcommand{\step}[1]{\par\medskip\noindent\textit{#1}\quad\ignorespaces}

\newcommand{\setsectionmark}[2]{\markboth{}{\S#1\quad #2}}
\newcommand{\runninghead}[1]{\expandafter\setsectionmark\expandafter{\number\value{section}}{#1}}
\makeatletter
\def\ps@ricci{
  \def\@oddhead{\hbox to\textwidth{\small\scshape Ricci pinching\hfil
    \normalfont\small\rightmark\llap{\raisebox{-3pt}[0pt][0pt]{\rule{\textwidth}{.3pt}}}}}
  \let\@evenhead\@oddhead
  \def\@oddfoot{\hfil\thepage\hfil}
  \let\@evenfoot\@oddfoot
  \let\@mkboth\markboth
}
\makeatother

\begin{document}

\title[Ricci pinching]{Ricci Pinching on Riemannian Manifolds}

\author{Hanzhang Yin}
\address{School of Mathematics, Harbin Institute of Technology,
         Harbin, Heilongjiang 150001, China}
\email{3199877769@qq.com}
\email{YinHZ@hit.edu.cn}

\begin{abstract}
We construct complete noncompact counterexamples without boundary
to the Hamilton--Ni Ricci pinching conjecture for every $n\ge4$,
with pinching constants approaching $C_n=1/[2(n-1)]$ from below.
In this class the sharp condition for Ricci flatness is $\Ric\ge C_n Rg\ge0$
when $4\le n\le10$. In dimension three any positive constant suffices.
For incomplete manifolds of infinite diameter whose missing set has
a compact neighborhood in the completion, the sharp condition for
$3\le n\le10$ is $\Ric\ge\varepsilon Rg\ge0$ with $\varepsilon>C_n$.
At equality there are counterexamples. In both classes, K\"ahler manifolds
of complex dimension at least two are Ricci-flat for every
$\varepsilon>0$. We also prove rigidity under upper Ricci pinching
with Euclidean volume growth or a bound on $|\Ric|^2$, and classify
ends in dimensions three and four.

\end{abstract}

\maketitle
\pagestyle{ricci}

\section{Introduction}\label{intro}\runninghead{Introduction}

Hamilton's three-dimensional conjecture asserts that a complete
manifold with nonnegative, uniformly pinched Ricci curvature is
compact or flat \cite[Conjecture~3.39]{ChowLuNi}. Ni
\cite[Remark~3.1, p.~650]{NiAncient} proposed the higher-dimensional
version for positive scalar curvature, attributing the
three-dimensional case to Hamilton. Ni \cite[Problem~1.3]{NiProblem} later formulated
the problem for $n\ge3$ as follows.

Let $(M^n,g)$ be a complete, connected, noncompact Riemannian manifold
without boundary. Suppose that for some constant $\varepsilon>0$,
\begin{equation}\label{pin}
                       \Ric\ge\varepsilon Rg\ge0
\end{equation}
on $M$, where $R$ denotes the scalar curvature.
The question is whether $\Ric\equiv0$ on $M$.

Lee and Topping \cite[Theorem~1.1]{LeeTopping} proved that $M$ is flat
in dimension three. For complete noncompact K\"ahler manifolds of
complex dimension at least two satisfying \eqref{pin}, Liu and Ni
\cite[Theorems~1.1 and~1.2]{LiuNi} proved, under Euclidean volume
growth, flatness for nonnegative holomorphic bisectional curvature
and Ricci flatness for quadratic curvature decay.
Yin \cite[Theorem~1.1]{YinKahler} proved flatness under \eqref{pin}
and nonnegative holomorphic bisectional curvature without assuming
Euclidean volume growth. Deng and Ji \cite[Theorem~1.1]{DengJi}
used a comparison of mixed forms to prove Ricci flatness under
\eqref{pin} alone for complete noncompact K\"ahler manifolds of
complex dimension at least two.

For Riemannian manifolds the answer is negative in every dimension $n\ge4$.
Denote the eigenvalues of $g^{-1}\Ric$, counted with multiplicity,
by $\lambda_1\le\cdots\le\lambda_n$. Write
$\lambda_{\min}=\lambda_1$, $\lambda_{\max}=\lambda_n$ and
$C_n=1/[2(n-1)]$.
For $o\in M$, let $V_o(r)=\Vol B(o,r)$ and let $\omega_n$ be the
volume of the Euclidean unit ball in dimension $n$. On a complete
manifold with $\Ric\ge0$, the asymptotic volume ratio
\[
              \AVR(g)=\lim_{r\to\infty}\frac{V_o(r)}{\omega_n r^n}
\]
exists by volume comparison and is independent of $o$.
We write $A\asymp B$ if $cB\le A\le CB$ for positive constants $c$
and $C$ independent of the parameter in question.
Throughout the paper manifolds are smooth and connected and have no
boundary unless otherwise specified.

\begin{result}\label{examples}
There exist complete noncompact Riemannian manifolds with $\Ric>0$
having the following properties.
\begin{enumerate}
\item In dimension four, for some constants $\varepsilon,\delta>0$,
\[
 \varepsilon Rg\le\Ric\le(\tfrac12-\delta)Rg,\qquad
              V_o(r)\asymp r^{30/17}\quad(r\to\infty).
\]
\item For every $n\ge4$ and $p>n/2$, set
\begin{equation}\label{threshold}
       e_{n,p}=C_n\left(1-\frac{n-2}{2(p-1)}\right).
\end{equation}
There is an $n$-manifold on which $\Ric>e_{n,p}Rg$ and
\[
 \inf_M\frac{\lambda_{\min}}{R}
       =\lim_{x\to\infty}\frac{\lambda_{\min}(x)}{R(x)}=e_{n,p}.
\]
As $p$ varies, $e_{n,p}$ ranges over $(0,C_n)$. In dimension four
one may prescribe $\AVR(g)=1/[2(N+4)]$ with $N=24j^2$ for any
sufficiently large integer $j$. When $p=3$, the ordered eigenvalues
of $g^{-1}\Ric/R$ tend to $(1,1,1,9)/12$ at infinity.
\end{enumerate}
\end{result}

The construction of Theorem~\ref{examples}(1) begins on
page~\pageref{sec:zero}, and that of Theorem~\ref{examples}(2) on
page~\pageref{sec:third}. In the second construction we describe the compact
core starting on page~\pageref{sec:filling} and glue it to the
end on pages~\pageref{sec:gluing}--\pageref{eq:core-junction}.

\subsection{Sharp pinching constants}
Let $X$ be the metric completion of $M$ for its intrinsic distance
and call $D=X\setminus M$ the missing set. We assume that $X$ has
infinite diameter. For complete manifolds this is equivalent to
noncompactness. A round sphere with one point removed satisfies
\eqref{pin} with $\varepsilon=1/n$ and has finite diameter.
For incomplete manifolds we first assume that $D$ has a compact
neighborhood in $X$. Equivalently, $D$ is bounded and $X$ is locally
compact, as we show in Section~\ref{missing}.

By an end we mean an end at infinite distance. For a representative
$E$ with smooth compact inner boundary $\Sigma$, let $V_E(r)$ be
the volume of $\{x\in E:d_E(x,\Sigma)<r\}$, where $d_E$ is the
intrinsic distance on $E$. If $\Ric\ge0$ near infinity, the limit
$\AVR(E)=\lim_{r\to\infty}V_E(r)/(\omega_n r^n)$ exists and is
independent of the choice of $\Sigma$
(Sections~\ref{sec:cut} and~\ref{sec:annular}). Put
\[
              s_n=\frac1{n+2+2\sqrt{n-1}}.
\]

\begin{result}\label{main}
Suppose that $M$ satisfies \eqref{pin}, $\operatorname{diam} X=\infty$
and $D$ is empty or has a compact neighborhood in $X$.
Then $\Ric\equiv0$ under any of the following conditions.
\begin{center}\normalfont
\begin{tabular}{@{}lcc@{}}
\toprule
Dimension and growth & Complete & Incomplete\\
\midrule
$n=3$ & $\varepsilon>0$ & $\varepsilon>C_3$\\
$4\le n\le10$ & $\varepsilon\ge C_n$ & $\varepsilon>C_n$\\
$n\ge11$ & $\varepsilon\ge s_n$ & $\varepsilon\ge s_n$\\
$n\ge4$, $\AVR(E)>0$ for some end $E$ & $\varepsilon\ge C_n$ & $\varepsilon>C_n$\\
\bottomrule
\end{tabular}
\end{center}
The first two rows are sharp. For every $n\ge3$ there is an
incomplete example at $\varepsilon=C_n$ with $\Ric\not\equiv0$
and one Euclidean end. Its missing set is an embedded topological
$(n-2)$-sphere of zero relative $2$-capacity
\textup{(}see Section~\ref{ex} for the definition\textup{)}.

If one assumes only that $D$ is nonempty and bounded, retaining
$\operatorname{diam}X=\infty$, the sharp condition is
$\varepsilon\ge1/n$. This remains sharp even for compact $D$.
\end{result}

For a class of manifolds, we call the supremum of the coefficients
$\varepsilon>0$ in \eqref{pin} for which some metric in the class has
$\Ric\not\equiv0$ its critical constant. We take the supremum to be
zero if there is no such metric. For $4\le n\le10$ the two columns
of Theorem~\ref{main} have the same critical constant, but only
the incomplete examples attain it. In dimension three the critical
constants are $0$ and $1/4$, respectively. For $n\ge11$, without a
growth assumption the cases $C_n<\varepsilon<s_n$ remain open, as
does $\varepsilon=C_n$ for complete manifolds.

\subsection{Two criteria for complete manifolds}
The two examples in dimension four show that neither positive
asymptotic volume ratio nor a uniform upper bound
$\lambda_{\max}\le(1/2-\delta)R$ alone implies Ricci flatness under
\eqref{pin}. The following theorem also gives a criterion in terms
of $|\Ric|^2=\sum_{i=1}^n\lambda_i^2$.

\begin{result}\label{extra}
Let $M$ be complete and noncompact of dimension $n\ge4$ and suppose
that \eqref{pin} holds. Then $\Ric\equiv0$ if either of the following
conditions holds.
\begin{enumerate}
\item $\AVR(g)>0$ and $\lambda_{\max}\le(1/2-\delta)R$ for some
constant $\delta>0$.
\item $|\Ric|^2\le\Phi_{n-1}(\varepsilon)R^2$, where $m=n-1$ and
\begin{equation}\label{phi-quad}
 \Phi_m(e)=\min\left\{\frac{m+1}{4m},
           \frac{1+(4m-6)e-(7m-9)e^2}{m}\right\},\quad 0<e\le1/n.
\end{equation}
In particular, $|\Ric|^2\le R^2/(n-1)$ suffices. In dimension
four the condition in \textup{(2)} reduces to $3|\Ric|^2\le R^2$.
\end{enumerate}
\end{result}

For $\varepsilon>1/n$, the trace of \eqref{pin} gives $\Ric=0$.
When $\limsup_{r\to\infty}\log V_o(r)/\log r=n$, the conclusion
of Theorem~\ref{extra}(2) holds under the weaker bound
$|\Ric|^2\le nR^2/[4(n-1)]$. We prove this in Section~\ref{growth}.
In particular, this bound suffices when $\AVR(g)>0$.

\subsection{Geometric assumptions and the topology of ends}
In Theorems~\ref{geo} and~\ref{ends} we assume that $X$ has infinite
diameter and that $D$ is empty or has a compact neighborhood in $X$.

\begin{result}\label{geo}
Suppose that \eqref{pin} holds.
\begin{enumerate}
\item If $g$ is K\"ahler of complex dimension at least two, then
$\Ric\equiv0$ for every $\varepsilon>0$.
\item If, outside a compact subset of one end, $g$ is locally
conformal to an Einstein metric, then $\varepsilon>C_n$ implies
$\Ric\equiv0$. The Einstein metric may depend on the neighborhood.
\item If $M$ is complete of dimension four and $g$ is locally
conformally Einstein everywhere, then $\Ric\equiv0$ for every
$\varepsilon>0$.
\end{enumerate}
\end{result}

An end has a product neighborhood if some neighborhood of infinity
in that end is diffeomorphic to $Y\times(1,\infty)$ for a closed
connected manifold $Y$. We call $Y$ the cross-section.

\begin{result}\label{ends}
The following assertions hold in dimensions three and four.
\begin{enumerate}
\item\label{thm:three-end-topology}
If $n=3$ and $\Ric\ge0$ outside a compact subset of $X$, then $M$
has finitely many ends at infinite distance. Each has a product
neighborhood with cross-section $S^2$, $\RP^2$, $T^2$ or the Klein bottle.
\item\label{thm:three-exterior-flat}
If $M^3$ is complete, $\Ric\ge0$ on $M$ and \eqref{pin} holds on
$M\setminus K$ for some compact set $K$, then $M\setminus K$ is flat.
\item\label{thm:spherical-ends-four}
If $n=4$ and $\AVR(E)>0$ for an end $E$ satisfying \eqref{pin}
near infinity, then $E$ has a product neighborhood with cross-section
$S^3/\Gamma$, where $\Gamma$ is a finite group of isometries acting
freely on the round sphere. Moreover, $\AVR(E)=1/|\Gamma|$.
\end{enumerate}
\end{result}

To distinguish ends at finite distance from ends at infinity, fix
a connected noncompact smooth three-manifold $W$ with smooth compact
boundary, possibly empty, and put $M=\Int W$. Consider metrics on $M$
that extend to smooth Riemannian metrics on $W$ for which the intrinsic
distance on $W$ is complete. Each component of $\partial W$ then
determines an end of $M$ at finite distance. Denote the critical
constant for this class by $\Theta(W)$.

\begin{result}\label{thm:three-dichotomy}
We have $\Theta(W)=1/4$ if and only if $\partial W\ne\varnothing$
and the complement of a compact subset of $W$ consists of finitely
many product ends of the four types in Theorem~\ref{ends}(1).
Every $0<\varepsilon<1/4$ occurs on each such $W$.
In all other cases $\Theta(W)=0$.
\end{result}

\begin{result}\label{thm:euclidean-hypersurface}
If a complete noncompact Riemannian manifold of dimension $n\ge4$
satisfies \eqref{pin} and admits a smooth isometric immersion in
$\R^{n+1}$, then it is flat.
\end{result}

\subsection{Organization of the proofs}
The two constructions in Theorem~\ref{examples} use the curvature
formulas of Section~\ref{centers}. Section~\ref{sec:zero} proves
part~(1), and Sections~\ref{sec:third} and~\ref{sec:filling} prove
part~(2).

For Theorem~\ref{main}, Lemma~\ref{cut} reduces the incomplete case
to a problem on an exterior region with smooth compact boundary.
Sections~\ref{ex} and~\ref{chain} give the two incomplete examples.
Starting with the contracted Bianchi identity in
Section~\ref{common-ends}, we use Theorem~\ref{thm:auxiliary-collar}
and Proposition~\ref{inverse} to solve a Neumann problem.
Sections~\ref{sec:potential} and~\ref{sec:truncation} give the lower
bound \eqref{loglower}. The integral identity \eqref{pressure} in
Section~\ref{sign} then proves rigidity for $\varepsilon>C_n$ when
$3\le n\le10$ and for $\varepsilon\ge s_n$ when $n\ge11$.
Lee and Topping \cite[Theorem~1.1]{LeeTopping} proved the
complete case in dimension three. Sections~\ref{quad} and~\ref{variational}
prove Theorem~\ref{extra}(2), which gives the remaining equality case
of Theorem~\ref{main} for $4\le n\le10$.
For ends of positive asymptotic volume ratio, Sections~\ref{growth}
and~\ref{upper} prove the complete and incomplete cases, respectively.

We prove Theorem~\ref{ends}(1) in Section~\ref{sec:fixed-type-three}
and use it in Section~\ref{sec:realize} to prove
Theorem~\ref{thm:three-dichotomy}.
Section~\ref{sec:exterior-flat-three} proves Theorem~\ref{ends}(2).
The estimates in Section~\ref{annuli} yield Theorem~\ref{ends}(3)
in Section~\ref{sec:spherical-ends-four} and enter the proof of
Theorem~\ref{extra}(1) in Section~\ref{upper}.

Sections~\ref{ka-estimates} and~\ref{kahler} prove Theorem~\ref{geo}(1).
Sections~\ref{sec:conformal} and~\ref{four-ce} prove
parts~(2) and~(3) of Theorem~\ref{geo}, respectively.
Section~\ref{sec:euclidean-hypersurface} proves
Theorem~\ref{thm:euclidean-hypersurface}.

\clearpage
\markboth{}{Contents}
\tableofcontents

\clearpage
\part{Complete counterexamples}

\section{Circle bundles and the local geometry of a center}\label{centers}\runninghead{Circle bundles and centers}
Both examples in Theorem~\ref{examples} are constructed on circle
bundles over three-dimensional domains. We call a point of the base
at which the circle collapses a center. In Section~\ref{sec:zero}
there are infinitely many pairs of centers. In Section~\ref{sec:third}
there are finitely many, and in dimensions greater than four we
also take a product with a flat torus. We first derive the Ricci
curvature formulas and describe the smooth extension at each center.

\subsection{The curvature formula}\label{sec:formula}

Consider a circle bundle over an oriented flat three-dimensional domain. The fiber
coordinate \(\psi\) has period \(4\pi\nu\), where \(\nu>0\). A connection \(\eta\)
has local expression \(\dif\psi+\mathcal A\) and curvature \(F=\dif\eta=*B\) where
\(\mathcal A\) and \(B\) are one-forms on the base and \(*\) denotes its Hodge star.

For smooth functions \(H>0,u\) on the base, set
\begin{equation}\label{metric}
 k=H|\dif x|^2+H^{-1}\eta^2,\qquad g=e^{-2u}k.
\end{equation}
The special case \(u=0,\ B=\dif H\) and \(\Delta H=0\) gives the Gibbons--Hawking
metric. We will vary the connection, the function \(H\) and the conformal factor separately.
Unless indicated otherwise, the differential operators and the Hodge star refer to
the flat metric on the base, with \(\Delta=\sum_i\partial_i^2\). Write \(I_j\) for
the identity matrix of order \(j\) and \({\mathrm{hor}}\) for horizontal lift. In the
orthonormal frame \(E_i=H^{-1/2}(\partial_i)^{\mathrm{hor}}\),
\(E_4=H^{1/2}\partial_\psi\) for \(k\), put
\begin{equation}\label{scaled-matrices}
 \Rc_{ab}=H\Ric_g(E_a,E_b),\qquad
 \mathcal S(A)=\tfrac12(\tr A)\Id-A.
\end{equation}
In the \(g\)-orthonormal frame \(e^u E_a\), the matrices of \(\Ric_g\) and \(\tfrac12
R_g g-\Ric_g\) are \(H^{-1}e^{2u}\Rc\) and \(H^{-1}e^{2u}\mathcal S(\Rc)\),
respectively. For a positive function \(w\) and constants \(0<c\le C\), if
\(c\,w\Id\le \Rc\le Cw\Id\), taking the trace gives \(\Ric_g\ge(c/4C)R_gg\). If also
\(\mathcal S(\Rc)\ge c\,w\Id\), the same argument gives the strict upper pinching
inequality with \(\delta=c/(4C)\).

Set
\[
 K=\frac{\Delta H}{2H}+\frac{|B|^2-|\dif H|^2}{2H^2},
 \qquad L=\Delta u-2|\dif u|^2.
\]
Indices \(i,j\) run over \(1,2,3\) and refer to flat coordinates. With the sign convention
\(\operatorname{Rm}(X,Y)=[\nabla_X,\nabla_Y]-\nabla_{[X,Y]}\), we obtain
\begin{equation}\label{ric}
\begin{aligned}
 \Rc_{ij}={}&\left(-K+L+\frac{\langle\dif H,\dif u\rangle}{H}\right)\delta_{ij}
       +\frac{B_iB_j-H_iH_j}{2H^2}\\
       &+2u_{ij}+2u_i u_j-\frac{H_i u_j+u_i H_j}{H},\\
 \Rc_{44}={}&K+L-\frac{\langle\dif H,\dif u\rangle}{H},\\
 \Rc_{i4}={}&\frac{(*\dif B)_i}{2H}
       -\frac{\bigl(*(\dif H\wedge B)\bigr)_i}{H^2}
       -\frac{\bigl(*(\dif u\wedge B)\bigr)_i}{H}.
\end{aligned}
\end{equation}

To prove \eqref{ric}, write \(h=H|\dif x|^2,\ f=H^{-1/2},\ E=f^{-1}\partial_\psi\).
Use \(X,Y\) for vector fields on the base and for their invariant horizontal lifts.
Writing \({\mathrm{vert}}\) for vertical projection, the identities
\([X,Y]^{\mathrm{vert}}=-fF(X,Y)E\) and \([X,E]=-X(\log f)E\) give, by the Koszul formula,
\begin{equation}\label{connection-k}
\begin{aligned}
 \nabla^k_XY&=(\nabla^h_XY)^{\mathrm{hor}}-\tfrac f2 F(X,Y)E,
 &\nabla^k_XE&=\tfrac f2(\iota_X F)^{\sharp_h},\\
 \nabla^k_EX&=\nabla^k_XE+X(\log f)E,
 &\nabla^k_EE&=-\nabla^h\log f.
\end{aligned}
\end{equation}
Choose a normal orthonormal frame \(e_a\) for \(h\) at a point of the base. For
distinct members \(X,Y\) of this frame \eqref{connection-k} gives
\[
\begin{aligned}
 k(\operatorname{Rm}_k(X,Y)Y,X)
   &=h(\operatorname{Rm}_h(X,Y)Y,X)-\tfrac34 f^2 F(X,Y)^2,\\
 k(\operatorname{Rm}_k(X,E)E,X)
   &=-f^{-1}\nabla_h^2 f(X,X)+\tfrac14 f^2\sum_a F(X,e_a)^2.
\end{aligned}
\]
In the first line the terms \(-\nabla_Y\nabla_XY\) and \(-\nabla_{[X,Y]}Y\)
contribute the coefficients \(-1/4\) and \(-1/2\), respectively. The derivatives of
\(f\) in the second line combine to give
\(-\nabla_h^2\log f-\dif\log f\otimes\dif\log f\).
The mixed contraction is
\[
 \sum_a k(\operatorname{Rm}_k(e_a,X)E,e_a)
 =\frac f2\sum_a(\nabla^h_{e_a}F)(X,e_a)
    +\frac32\sum_a e_a(f)F(X,e_a).
\]
Summing the sectional curvatures and polarizing yields
\[
\begin{aligned}
 \Ric_k(X,Y)&=\Ric_h(X,Y)-f^{-1}\nabla_h^2 f(X,Y)
        -\tfrac{f^2}2 \sum_a F(X,e_a)F(Y,e_a),\\
 \Ric_k(E,E)&=-f^{-1}\Delta_h f+\tfrac{f^2}4\sum_{a,b}F(e_a,e_b)^2,\\
 \Ric_k(X,E)&=\tfrac1{2f^2}\bigl(\delta_h(f^3 F)\bigr)(X).
\end{aligned}
\]
Here \(\delta_h\) denotes the codifferential. For \(w=\tfrac12\log H\) we have
\[
 \Ric_h-f^{-1}\nabla_h^2 f=-2\,\dif w\otimes\dif w-(\Delta w)|\dif x|^2,
 \qquad *_h(f^3F)=H^{-2}B.
\]
The flat-coordinate identity \(\sum_a F_{ia}F_{ja}=|B|^2\delta_{ij}-B_iB_j\) now
gives \eqref{ric} for \(u=0\). In dimension four the conformal change satisfies
\begin{equation}\label{conformal}
 \Ric_{e^{-2u}k}=\Ric_k+2\nabla_k^2u+(\Delta_k u)k
            +2\dif u\otimes\dif u-2|\dif u|_k^2 k.
\end{equation}
For a function \(u\) pulled back from the base, \eqref{connection-k} yields
\begin{equation}\label{hessian-k}
\begin{aligned}
 H\nabla_k^2u(E_i,E_j)
   &=u_{ij}-\frac{H_i u_j+u_i H_j-\delta_{ij}\langle\dif H,\dif u\rangle}{2H},\\
 H\nabla_k^2u(E_4,E_4)&=-\frac{\langle\dif H,\dif u\rangle}{2H},\qquad
 H\nabla_k^2u(E_i,E_4)=-\frac{\bigl(*(\dif u\wedge B)\bigr)_i}{2H}.
\end{aligned}
\end{equation}
Taking the trace gives \(\Delta_k u=H^{-1}\Delta u\). Substitution into \eqref{conformal} proves \eqref{ric}.

To normalize the coordinates at a point \(P\), write \(H_0=H(P)\), \(u_0=u(P)\) and
\(A_0=\mathcal A(P)\), viewed as a constant one-form. The local substitution
\[
 \psi=H_0\widehat\psi-A_0(x-P)
\]
puts \(e^{2u_0}g/H_0\) in the form \eqref{metric} with data
\(H/H_0,\ u-u_0,\ (\mathcal A-A_0)/H_0\). Its coordinate frame at \(P\) is
orthonormal. In the original coordinates this frame is \(\sqrt{H_0}E_a\), so its
Ricci matrix there is precisely \(\Rc(P)\), since constant rescaling preserves the
Ricci tensor.

Near \(P\) set \(x=P+l y\). Replace \(H\) and the components \(B_i\) by \(H/M\) and
\(lB_i/M\), respectively, and keep \(u\) unchanged. Formula \eqref{ric} in the \(y\)
coordinates then gives \(l^2\Rc\). The rescaled connection is \(\eta/(Ml)\) and the
rescaled metric is \eqref{metric} divided by \(Ml^2\). We use this change of scale at
several radii below.

\subsection{Adding flat torus directions}\label{sec:blocks}

Let \(n=4+m,\ d=n-2=m+2\) and \(\alpha_m=md/2\). Write \(g_4=e^{-2u}k\) for the
metric in \eqref{metric}. On its product with a flat torus \((Z^m,g_Z)\) set
\begin{equation}\label{warping}
 v=\frac{2(W-u)}d,\qquad
 g=e^{-mv}g_4+e^{2v}g_Z
   =e^{-4u/d}\bigl(e^{-2mW/d}k+e^{4W/d}g_Z\bigr).
\end{equation}
Here \(W\) is a second function on the base. For \(m=0\) take \(Z^0\) to be a point.
Then \eqref{warping} reduces to \eqref{metric}, independently of \(W\).

For a symmetric endomorphism \(T\) of an \(n\)-dimensional inner product space define
\begin{equation}\label{pinching-map}
 \mathcal P_e(T)=T-e\,\tr(T)I_n,\qquad
 \vartheta=1-2(n-1)e.
\end{equation}
Throughout the construction \(0\le e<C_n\). Positivity of \(\mathcal P_e(T)\) implies
\(\tr T>0\), since \(1-ne>0\). A perturbation of operator norm \(b\) changes
\(\mathcal P_e(T)\) by at most \((1+ne)b\).

With the notation of \eqref{ric} define
\[
 \Sigma=He^{-2u}\Delta_{g_4}v=\Delta v-2\langle\dif u,\dif v\rangle.
\]
The last identity follows from the inverse horizontal metric and the volume density
\(e^{-4u}H\). In a \(g\)-orthonormal frame the Ricci matrix multiplied by \(He^{-2u-mv}\) is
\begin{equation}\label{warpedRic}
 \mathcal N=
 \left(\Rc+\tfrac m2\Sigma I_4-\alpha_m\,\dif v\otimes\dif v\right)
       \oplus(-\Sigma I_m),
\end{equation}
where \(\dif v\) in the first block denotes the three flat coordinate components followed by zero.

To verify this, put \(\bar g=e^{-mv}g_4\) and use indices \(i,j\) on the
four-manifold and \(a,b\) on the torus. In flat torus coordinates the new Christoffel
symbols, apart from symmetry of the lower indices, are
\[
 \Gamma^a_{ib}=v_i\delta^a_b,\qquad
 \Gamma^i_{ab}=-e^{2v}\bar g^{ij}v_j\delta_{ab}.
\]
Their Ricci contractions give
\(\Ric_{\bar g}-m(\nabla^2_{\bar g}v+\dif v\otimes\dif v)\)
on the four-manifold, zero on mixed pairs and
\(-\Delta_{\bar g}v-m|\dif v|_{\bar g}^2\)
on each unit torus vector. Using \(g_4\) for all unmarked operators in the next display,
\[
\begin{aligned}
 \Ric_{\bar g}
 &=\Ric_{g_4}+m\nabla^2v+\tfrac{m^2}2\dif v\otimes\dif v
          +\bigl(\tfrac m2\Delta v-\tfrac{m^2}2|\dif v|^2\bigr)g_4,\\
 \nabla^2_{\bar g}v
 &=\nabla^2v+m\,\dif v\otimes\dif v-\tfrac m2|\dif v|^2g_4.
\end{aligned}
\]
The Hessians cancel. The tensor on the first factor is
\(\Ric_{g_4}+\tfrac m2(\Delta v)g_4-\alpha_m\dif v\otimes\dif v\),
and the unit torus eigenvalue is \(-e^{mv}\Delta v\). This proves \eqref{warpedRic}.

\step{Cancellation of the terms containing only the harmonic function.}

Write \(H=V+M,\ B=\dif V,\ \Delta V=0\). Then
\[
 \Delta H=\Delta M,\qquad
 B\otimes B-\dif H\otimes\dif H
 =-\dif V\otimes\dif M-\dif M\otimes\dif V-\dif M\otimes\dif M.
\]
Also \(\dif H\wedge B=\dif M\wedge\dif V\). Apart from terms involving only
derivatives of \(u\), the entries in \eqref{ric} are obtained by transposition,
contraction and antisymmetrization from linear combinations of
\begin{equation}\label{cancelB}
 \frac{\Delta M}{H},\qquad
 \frac{\dif V\otimes\dif M}{H^2},\qquad
 \frac{\dif M\otimes\dif M}{H^2},\qquad
 \frac{\dif V\otimes\dif u}{H},\qquad
 \frac{\dif M\otimes\dif u}{H}.
\end{equation}
In particular neither \(|\dif V|^2\) nor a second derivative of \(V\) occurs. The
extra terms in \eqref{warpedRic} only involve derivatives of \(u,v\). On any region
with \(H\) bounded away from zero and \(V,\dif V\) bounded, if \(M,u,W\) and their
derivatives through order two are \(O(\nu)\), changing the harmonic background in
value and gradient by \(o(1)\) changes \(\mathcal N\) by \(o(\nu)\).

\subsection{A radial perturbation near a center}\label{sec:radial-model}

Let \(s=|y|\), \(q=1+s^{-1}\) and take the fiber period to be \(4\pi\). Fix \(0<\beta<1\) and put
\[
 k_1=1-\beta,\qquad
 F_\beta(s)=\frac{(1+s)^\beta-1}{\beta},\qquad
 D(s)=\frac{F_\beta'(s)}s=\frac{(1+s)^{\beta-1}}s.
\]
For \(\lambda>0\) consider the data
\begin{equation}\label{center-model}
 B=\dif q,\qquad H=q-2k_1\lambda F_\beta(s),\qquad u=\lambda F_\beta(s).
\end{equation}
There are constants \(c_\beta,C_\beta,\gamma_\beta>0\) depending only on \(\beta\)
such that whenever \(\lambda(1+s)^\beta\le\gamma_\beta\), we have \(H>0\) and
\begin{equation}\label{radialbound}
 c_\beta\lambda D(s)\Id\le \Rc,\ \mathcal S(\Rc)
                    \le C_\beta\lambda D(s)\Id.
\end{equation}
Here and below the two bounds apply to each matrix separately.

To prove the estimate, put \(t=s/(1+s),\ j=1-t,\ z=k_1t\). Using \(q^{-1}=t\) and \(sq'/q=-j\) gives
\[
 F_\beta''=-zD,\qquad \Delta F_\beta=(2-z)D,\qquad
 \left.\partial_\lambda K\right|_{\lambda=0}
       =-z(2-z)D-2zjD.
\]
The mixed entries vanish. In the radial, vertical and two tangential directions the
diagonal entries of \(\Rc/(\lambda D)\) are
\begin{equation}\label{radialcoeff}
\begin{aligned}
 A_r&=(1+z)(2-z)-2z+j,\\
 A_4&=(1-z)(2-z)+j(1-2z),\\
 A_T&=(1+z)(2-z)+2-j+2zj\qquad\text{(multiplicity two)}
\end{aligned}
\end{equation}
up to an error \(O_\beta(\lambda(1+s)^\beta)\) in each entry. Indeed, after
cancellation of the pure squares of \(\dif q\) in \eqref{ric}, replacing \(q\) by
\(H\) in the denominators of the linear terms changes the reciprocal factors by a
relative error \(O_\beta(\lambda(1+s)^\beta)\). The remaining quadratic terms are bounded using
\[
 |F_\beta|\le C_\beta s(1+s)^{\beta-1},\qquad
 (F_\beta')^2/D\le (1+s)^\beta,\qquad |q'|/q\le 1/s.
\]
We have \(A_r=2-z-z^2+j\ge 3\beta-\beta^2\). For fixed \(t\) the derivative of
\(A_4\) with respect to \(z\) is at most \(-1\), and \(A_4\) equals \(3(1-t)^2\) at
\(z=t\). Consequently,
\[
 A_4\ge 3(1-t)^2+\beta t.
\]
Subtraction gives \(A_T\ge\max\{A_r,A_4\}\), so half the trace minus the largest
eigenvalue is \((A_r+A_4)/2\). Both minimum eigenvalues therefore have positive lower
bounds on \(0\le t\le1\). Taking \(\gamma_\beta\) sufficiently small proves
\eqref{radialbound}. Reversing the fiber orientation gives the same estimate for \(B=-\dif q\).

\subsection{Completion at a center}\label{sec:hopf}
Let \(\eta_0\) be the Hopf connection satisfying \(\dif\eta_0=*\dif(1/s)\). In terms
of \(z_1,z_2\in\mathbb C\) put
\[
 y_1+iy_2=\tfrac12 z_1\overline z_2,\qquad
 y_3=\tfrac14(|z_1|^2-|z_2|^2),\qquad
 s=\tfrac14(|z_1|^2+|z_2|^2).
\]
Writing \(z_1=2\sqrt s\cos(\theta/2)e^{i(\psi+\phi)/2}\) and
\(z_2=2\sqrt s\sin(\theta/2)e^{i(\psi-\phi)/2}\) gives
\[
 \eta_0=\dif\psi+\cos\theta\,\dif\phi,\qquad
 s^{-1}|\dif y|^2+s\eta_0^2=|\dif z_1|^2+|\dif z_2|^2,
 \qquad s\eta_0=\tfrac12\operatorname{Im}\sum_j\bar z_j\,\dif z_j.
\]
More generally, suppose that \(H=s^{-1}+h(y,s)\) and \(u=u(y,s)\) with \(h,u\) smooth
in the displayed variables, and that \(\eta=\eta_0+A\) for a smooth one-form \(A\) on
the entire base ball. Then the difference between \(k\) and the flat metric is
\[
 h|\dif y|^2-\frac{h}{1+sh}(s\eta_0)^2
       +\frac{2(s\eta_0)A+s A^2}{1+sh}.
\]
Products of one-forms here are symmetric products. The pullback to four dimensions is
smooth and vanishes at the origin, so \(g\) extends smoothly across a single point.
The period \(4\pi\) excludes a finite quotient singularity. Since \(D(s)/H\to1\), the
strict inequalities in \eqref{radialbound} persist at that point.

If the coefficient of the pole is \(\nu\) and the constant background is \(M>0\),
take \(\ell=\nu/M\), \(s=|x-P|/\ell\) and divide the connection by \(\nu\) to recover
the period above. Write \(\sigma=|x-P|\). For \(\sigma\ge\ell\) we have
\begin{equation}\label{scalepos}
 \frac{\sigma^2}{\ell^2}\lambda D(\sigma/\ell)
 =\lambda (1+\sigma/\ell)^\beta\frac{\sigma}{\sigma+\ell}
 \asymp\lambda(1+\sigma/\ell)^\beta.
\end{equation}
We henceforth fix \(\beta=1/10\). Let \(\cut\) be a smooth nondecreasing function
equal to zero on \((-\infty,1]\) and to one on \([2,\infty)\), with \(0\le\cut\le1\).

\step{The local gauge.}
If the curvature left after removing the monopole is a smooth closed two-form
\(\Omega\) on the whole ball, use coordinates \(z\) centered at the pole and put
\begin{equation}\label{homotopy}
 (A_s)_i(z)=\int_0^1 t z^j\Omega_{ji}(tz)\,\dif t.
\end{equation}
Indices repeated in a product are summed. By closedness, the integrand of
\(\partial_k(A_s)_i-\partial_i(A_s)_k\) is
\(2t\Omega_{ki}(tz)+t^2z^j\partial_j\Omega_{ki}(tz)=\partial_t(t^2\Omega_{ki}(tz))\).
Hence \(\dif A_s=\Omega\).

In oriented coordinates \((X,Y,Z)\) centered at a pole, let
\(r=(X^2+Y^2+Z^2)^{1/2}\). Write the fiber variable as \(w=e^{i\psi/(2\nu)}\). Use
the northern and southern patches \(r+Z>0\) and \(r-Z>0\), with the one-forms
\begin{equation}\label{gauge-patches}
 \mathfrak a_+=-\frac{X\,\dif Y-Y\,\dif X}{r(r+Z)},\qquad
 \mathfrak a_-=\frac{X\,\dif Y-Y\,\dif X}{r(r-Z)}.
\end{equation}
For \(p=(X+iY)/|X+iY|\) one has \(\mathfrak a_--\mathfrak a_+=2\,\dif\arg p\) on the
overlap. In spherical coordinates these forms are \((\cos\theta\mp1)\,\dif\varphi\),
so their common derivative is \(-\sin\theta\,\dif\theta\wedge\dif\varphi=*\dif(1/r)\). For any integer charge \(q\), identify \(w_-=p^{-q}w_+\). This makes \(\dif\psi+q\nu \mathfrak a_\pm\) a connection with flux \(-4\pi q\nu\). For several poles take the products of the transition factors and sum the horizontal forms. The transition factors satisfy the cocycle identity separately at each pole.

In a ball about one pole disjoint from the others, choose one patch of every other
pole whose excluded ray is disjoint from the ball. This is possible because at least
one of the two rays points away from the center of the ball. Thus the smooth part
\(A\) of the connection is defined throughout that ball. When \(\dif A=\Omega\), the
difference \(a=A-A_s\) is closed. Replacing \(\psi\) by \(\psi+\int_0^1
a_{tz}(z)\,\dif t\) replaces \(A\) by \(A_s\). Indeed, the derivative of the integral
in direction \(v\) is the integral of \(\partial_t(t a_{tz}(v))\). For \(|q|=1\) this
gives precisely the Hopf gauge of Section~\ref{sec:hopf}, with orientation determined by \(q\).

\subsection{The bundle for a finite set of centers}\label{sec:finite}

For Theorem~\ref{examples}(2) put \(r=|x|\) and choose a finite set
\(\{P_1,\ldots,P_N\}\) invariant under \(x\mapsto-x\) in \(\R^3\setminus\{0\}\). With
\(a=4\) write
\begin{equation}\label{VB}
 \nu=\frac1N,\qquad P_N(x)=\nu\sum_{i=1}^N\frac1{|x-P_i|},
 \qquad V^{\mathrm{raw}}=P_N+\frac{a\nu}{r}.
\end{equation}
The charge \(a\) matches the compact core in \eqref{identify} in
Section~\ref{sec:antipodal}. On \(\mathcal B=\R^3\setminus\{0,P_1,\ldots,P_N\}\)
apply the transition functions of Section~\ref{sec:hopf} to the origin with charge
\(a\) and to each \(P_i\) with charge one. This gives the period \(4\pi\nu\) and the
connection \(\eta^{\mathrm{raw}}\) with curvature \(*\dif V^{\mathrm{raw}}\).

\section{Two-sided pinching with zero volume ratio}\label{sec:zero}\runninghead{Two-sided pinching}
We prove Theorem~\ref{examples}(1). A conformal change of a periodic
Weyl metric gives a compact manifold with torus boundary. Near this
boundary the metric will have the form \eqref{collarA}. We extend
it over a circle bundle by placing pairs of centers of opposite
charge at the heights prescribed by \eqref{layers}.
\subsection{A periodic Weyl metric}\label{sec:weyl}

We use the periodic Schwarzschild potential of Korotkin and Nicolai
\cite[(13)--(14)]{KorotkinNicolai}, with period one and rods of length \(1/2\). On
\(\rho>0,\ z\in\R\) let \(I\) be the characteristic function of
\(\bigcup_{j\in\Z}[j-\tfrac14,j+\tfrac14]\). Put
\begin{equation}\label{weylpotential}
 U(\rho,z)=-\frac12\int_\R I(s)
 \left(\frac1{\sqrt{\rho^2+(z-s)^2}}-\frac1{\sqrt{1+s^2}}\right)\dif s.
\end{equation}
The integrand is \(O(|s|^{-2})\) at infinity. Translating a symmetrically truncated
integral by one period produces two end integrals that tend to zero. Thus \(U\) is
one-periodic in \(z\). It is also even. Differentiation under the integral gives
\begin{equation}\label{weyl-bounds}
 U_{\rho\rho}+U_{zz}+\rho^{-1}U_\rho=0,\qquad
 0\le a\le1,\qquad |b|\le\tfrac12.
\end{equation}
Here \(a=\rho U_\rho,\ b=\rho U_z\). For the first bound, replace \(I\) by one and
integrate. For the second, the contributions from \(s<z\) and \(s>z\) have opposite
signs and each has absolute value at most \(1/2\).

Choose \(K\) to satisfy
\begin{equation}\label{weylk}
 K_\rho=\rho(U_\rho^2-U_z^2),\qquad K_z=2\rho U_\rho U_z.
\end{equation}
The harmonic equation gives the compatibility condition. Since \(K_z\) is odd and
one-periodic, \(K\) is also one-periodic. Fix a positive integer \(m\) and give \(z\)
period \(m\). With two independent angular coordinates \(\tau,\phi\), set
\begin{equation}\label{weylk0}
 k=A(\dif\rho^2+\dif z^2)+e^{2U}\dif\tau^2+\rho^2e^{-2U}\dif\phi^2,
 \qquad A=e^{2(K-U)}.
\end{equation}

We first verify that \(\Ric_k=0\). Write \(h=A(\dif\rho^2+\dif z^2)\) and
\(w_1=U,\ w_2=\log\rho-U\). The unit vector fields
\(E_i=e^{-w_i}\partial_{\theta_i}\) tangent to the two circles satisfy
\(\nabla_X E_i=0,\ \nabla_{E_i}X=X(w_i)E_i,\ \nabla_{E_i}E_i=-\nabla^h w_i\) and
\(\nabla_{E_i}E_j=0\) for \(i\ne j\), where \(X\) is a vector field on the base.
Taking traces gives the Ricci eigenvalues in the circle directions,
\[
 -\Delta_h w_i-\langle\dif w_i,\dif\log\rho\rangle_h=0.
\]
The mixed base--circle entries vanish, and the base block is
\(\Ric_h-\nabla_h^2\log\rho-\sum_i\dif w_i\otimes\dif w_i\).
Write \(D,\Delta_0\) for the gradient and Laplacian in the \((\rho,z)\)-plane.
Equation \eqref{weylk} gives \(\Delta_0 K=-|DU|^2\). The sum and difference of the
diagonal entries of the base block in the coordinate basis, followed by its
off-diagonal entry, are
\[
\begin{aligned}
 &-2\Delta_0(K-U)-2|DU|^2+2U_\rho/\rho=0,\\
 &2K_\rho/\rho-2(U_\rho^2-U_z^2)=0,\qquad K_z/\rho-2U_\rho U_z=0.
\end{aligned}
\]
This proves Ricci flatness.

\subsection{Smoothness along the axis and at the corners}

On an open segment with \(I=0\), equation \eqref{weylpotential} shows that \(U\)
depends smoothly on \(\rho^2,z\). By \eqref{weylk}, the same holds for \(K\), which
takes a constant value \(C_\phi\) on this segment. Give \(\phi\) period \(2\pi
e^{C_\phi}\). After normalizing the angle to period \(2\pi\), the coefficient of
\(\dif\phi^2\) divided by \(\rho^2\) equals \(A\) on the axis. The circle therefore
collapses smoothly.

On an open segment with \(I=1\), subtracting the contribution of the complement from
the integral over the whole line gives \(U=\log\rho+w(\rho^2,z)\), with \(w\) smooth.
Substitution in \eqref{weylk} yields
\[
 (K-\log\rho-2w)_\rho=\rho(w_\rho^2-w_z^2),\qquad
 (K-\log\rho-2w)_z=2\rho w_\rho w_z.
\]
Hence \(K=\log\rho+2w+C_\tau+\rho^2w_1(\rho^2,z)\) with \(w_1\) smooth. Give \(\tau\)
period \(2\pi e^{C_\tau}\). Here the \(\tau\)-circle collapses. Periodicity gives the
same constant on all segments of a given type, so both periods are independent of \(m\).

At each corner translate \(z\), reflecting it if necessary, so that \(I=1\) lies on
the negative side of the origin. Set
\[
 \rho=r_1r_2,\qquad z=(r_1^2-r_2^2)/2,\qquad
 r_1^2=\sqrt{\rho^2+z^2}+z.
\]
Replacing the characteristic function in \eqref{weylpotential} by that of the
negative half-line gives the singular term \(\tfrac12\log(\sqrt{\rho^2+z^2}+z)=\log
r_1\). The difference of the two integrals is smooth in \(\rho^2,z\) near the corner.
Thus we can write
\[
 U=\log r_1+w(\rho^2,z),\qquad
 K=\log r_1-\tfrac12\log(r_1^2+r_2^2)+k_0.
\]
Here \(k_0\) is smooth in \(r_1^2,r_2^2\). Indeed, the solution corresponding to
\(\log r_1\) is precisely the sum of the first two terms of \(K\), and
\[
 \dif k_0=2r_2 w_\rho\,\dif r_1-2r_2 w_z\,\dif r_2
   +\rho(w_\rho^2-w_z^2)\dif\rho+2\rho w_\rho w_z\,\dif z.
\]
Since \(w_\rho=2\rho\,\partial_{\rho^2}w\), the right-hand side is a smooth closed
one-form in the squared variables. Its primitive therefore extends to the corner. In
these coordinates,
\[
 k=e^{2(k_0-w)}(\dif r_1^2+\dif r_2^2)
           +r_1^2 e^{2w}\dif\tau^2+r_2^2 e^{-2w}\dif\phi^2.
\]
Normalize both angles to have the standard period. For \(i=1,2\), the difference
between the angular coefficient divided by \(r_i^2\) and the radial coefficient
vanishes on \(r_i=0\). It is thus \(r_i^2\) times a smooth function. Passing to
Cartesian coordinates in each plane gives a smooth positive definite metric. The two
independent periods give a smooth four-ball at the corner. After filling in the axis,
any truncation at finite \(\rho\) is a compact manifold with a single three-torus as
boundary, and \(\rho^2\) is smooth everywhere.

\subsection{A conformal deformation of the compact core}

Set \(v=\lambda_0\rho^2\) and \(g=e^{-2v}k\), with \(\lambda_0>0\) to be chosen. Put
\[
 D_0=2\lambda_0/A,\qquad d=a^2-a-b^2,\qquad j=(2a-1)b.
\]
By \(\rho(K-U)_\rho=d,\ \rho(K-U)_z=j\) the matrix of \(\nabla_k^2v/D_0\) in an
orthonormal frame on the base and its two angular eigenvalues are, respectively,
\[
 \begin{pmatrix} 1-d&-j\\-j&d\end{pmatrix},\qquad a,\quad 1-a.
\]
In particular, \(\Delta_k v=2D_0\). By \eqref{weyl-bounds}, \(-1/2\le d\le0\) and
\(|j|\le1/2\). Thus every eigenvalue \(h\) of \(\nabla_k^2 v/D_0\) lies in
\[
 \left[\tfrac12-\tfrac{\sqrt5}2,\ \tfrac12+\tfrac{\sqrt5}2\right]\subset(-1,2).
\]
Let \(T\) denote the linear part of \eqref{conformal} with \(u=v\), written in a
\(k\)-orthonormal frame. By \eqref{scaled-matrices}, the eigenvalues of \(T\) and
\(\mathcal S(T)\) are \((2h+2)D_0\) and \((4-2h)D_0\), respectively. The nonlinear
term has norm at most \(C|\dif v|_k^2\le C\lambda_0\rho^2D_0\). Thus for
\(\lambda_0\rho^2\) sufficiently small, both \(\Ric_g\) and \(\tfrac12 R_gg-\Ric_g\)
are bounded below by a fixed positive multiple of \(D_0\). On the open axis segments
\(A\) has a finite positive limit, so the inequalities extend by continuity.

At a corner \(A^{-1}\to0\), and a local modification is necessary. Take disjoint
small normal balls for \(k\) around the corners. Write \(d_k\) for distance to the
center. Add to \(v\) the function \(\alpha\chi d_k^2\), where \(\chi\) is smooth,
supported in the ball and equal to one on the concentric ball of half the radius. Write
\(\mathcal L_k f=2\nabla_k^2 f+(\Delta_k f)k\).
At the center \(\mathcal L_k d_k^2=12k\) and \(\mathcal S(\mathcal L_k d_k^2)\) also
equals \(12k\). After shrinking the balls, both linear increments are at least
\(6\alpha k\) on the inner balls. The change in the nonlinear term has norm at most
\[
 C\alpha|\dif v|_k d_k+C\alpha^2d_k^2.
\]
First shrink the balls, then take \(\alpha>0\) small enough to absorb this error on
the inner balls. On the closed annuli where the cutoff varies, both original tensors
are positive definite. Decreasing \(\alpha\) further preserves positivity there. For
the chosen finite \(m\) there are only finitely many corners.

\subsection{An exact torus collar}\label{sec:torus-collar}

As \(\rho\to\infty\) we have
\begin{equation}\label{weylasy}
 U=\tfrac12\log\rho+U_\infty+O(e^{-c\rho}),\qquad
 K=\tfrac14\log\rho+K_\infty+O(e^{-c\rho}),
\end{equation}
with remainders that can be differentiated to every order. Indeed, averaging \(z\)
over a period in \eqref{weylpotential} gives \(\overline{U_\rho}=1/(2\rho)\). Since
\(|U_z|\le1/(2\rho)\), we have \(U-\bar U\to0\) uniformly. The Fourier coefficient of
index \(n\ne0\) satisfies
\[
 f_n''+\rho^{-1}f_n'-(2\pi n)^2 f_n=0.
\]
Compare its real and imaginary parts and their negatives with \(C
e^{-\pi|n|(\rho-1)}\). The left-hand side applied to this barrier is negative. Choose
\(C\) to dominate the data at \(\rho=1\) and apply the maximum principle. The same
argument applies to the coefficient of \(U_\rho\), since differentiation adds the
term \(-\rho^{-2}f_n'\) to the left-hand side of the equation for \(f_n'\). The bound
on \(\rho U_\rho\) supplies the data at both ends. After any fixed number of
\(z\)-derivatives the extra powers of \(|n|\) are absorbed by the exponential for
\(\rho\ge 2\). Summing gives exponential bounds for all axial derivatives of \(U-\bar
U\) and \(P=U_\rho-1/(2\rho)\). Put \(Q=U_z\). The identities
\[
 P_\rho=-Q_z-P/\rho,\qquad Q_\rho=P_z,\qquad
 K_\rho-\frac1{4\rho}=P+\rho(P^2-Q^2),\qquad K_z=Q+2\rho PQ
\]
give the remaining derivative estimates by induction. Integrating the third identity
along \(z=0\) gives \(K_\infty\), and integrating the last over at most one period
gives the uniform error. All constants are independent of \(m\) since the period used
here is one.

Absorb \(\exp(U_\infty)\) and \(\exp(-U_\infty)\) into the angular periods and denote
the new coordinates by \(y_1,y_2\). Write \(\T^2\) for the resulting fixed flat
two-torus and \(A_T\) for its area. Set \(C_0=e^{K_\infty-U_\infty}\). Keeping only
the leading terms gives the metric
\[
 k_\infty=C_0^2\rho^{-1/2}(\dif\rho^2+\dif z^2)+\rho|\dif y|^2.
\]
On \(\rho_*\le\rho\le2\rho_*\) multiply both remainders in \eqref{weylasy} by
\(1-\cut(\rho/\rho_*)\), leaving the conformal factor unchanged. If
\(\lambda_0\rho_*^2\) is fixed and small, the original positive lower bound on the
annulus is comparable to \(\rho_*^{-3/2}\). In these coordinates the metric, its
inverse and their derivatives through order two grow at most as a fixed power of
\(\rho_*\). Thus the curvature error from the cutoff is at most \(C\rho_*^b
e^{-c\rho_*}\) for some fixed \(b\) and the strict inequalities persist.

Put
\[
 x=4C_0\rho^{1/4},\qquad z=\frac{m}{4\pi}\psi,\qquad
 H_0=\frac{4\pi\rho^{3/4}}{C_0m},\qquad f=\frac{\rho}{H_0}e^{-2\lambda_0\rho^2}.
\]
Since \(\dif x=C_0\rho^{-3/4}\dif\rho\), the metric on the outer collar is exactly
\begin{equation}\label{collarA}
 f\left\{H_0(\dif x^2+|\dif y|^2)+H_0^{-1}\dif\psi^2\right\},
 \qquad \psi\in\R/(4\pi\Z).
\end{equation}
Choose a large parameter \(L\). Let \(m\) be the nearest integer to \(L^{3/2}\) and take
\[
 \rho_L=(L/(4C_0))^4,\qquad \rho_*=\rho_L/4,\qquad
 16\lambda_0\rho_L^2=d_0 ,
\]
where \(d_0>0\) is fixed and sufficiently small. Then \(H_0(L)\asymp L^{3/2}\) and
\(f(L)\asymp L^{5/2}\). On an open neighborhood of \(x=L\),
\[
 \frac{\dif\log H_0}{\dif\log x}=3,\qquad
 \frac{\dif\log f}{\dif\log x}=1-d_0(x/L)^8.
\]
These are the initial data for the end. After the change of variables the
\(z\)-circle is the fiber of the circle bundle constructed below.

\subsection{Choice of the functions on the end}\label{sec:parameters}

For \(x\ge L\) put
\[
 t=\log(x/L),\qquad p=\frac{\dif\log H_0}{\dif t},\qquad
 q=\frac{\dif\log f}{\dif t},\qquad u_0=-\tfrac12\log f.
\]
A dot denotes differentiation in \(t\) and a prime differentiation in \(x\). We first
evaluate \eqref{ric} with the following data. Set \(H=H_0,\ \dif H=\dif H_0,\ B=\dif
B=0,\ u=u_0\) and replace \(\Delta H\) in its single occurrence by
\begin{equation}\label{axial-source}
 H_0''+\mu H_0/x^2,\qquad \mu=\mu(t)\ge0.
\end{equation}
In Section~\ref{sec:pairs} we realize the extra term in
\eqref{axial-source} by introducing point sources. The identities
\[
 \frac{x^2H_0''}{H_0}=\dot p+p^2-p,\qquad
 xu_0'=-q/2,\qquad x^2u_0''=(q-\dot q)/2
\]
give the following diagonal matrix \(\mathcal D\) for \(2x^2\Rc\). Order the
directions as axial, vertical and the two torus directions. With \(h=\dot p+\mu\) the
diagonal entries are
\begin{equation}\label{targetA}
\begin{aligned}
 D_x&=3q+pq-p(p-1)-h-3\dot q,\\
 D_4&=-p+h+q+pq-q^2-\dot q,\\
 D_2=D_3&=p-h+q-pq-q^2-\dot q.
\end{aligned}
\end{equation}
We choose \(p,q,\mu\) so that \(\mathcal D\) and \(\mathcal S(\mathcal D)\) are both
uniformly positive definite.

On \(0\le t\le1\) let \(q=1-d,\ d=d_0e^{8t}\), choosing \(d_0\) in advance so that
\(d_0e^8<1/8\). Let \(\chi_0,\chi_1\) be smooth steps increasing from zero to one on
\([1/4,1/2]\) and \([1/2,3/4]\), respectively, and constant outside those intervals.
On \(0\le t\le1/2\) set \(p=3,\ \mu=3d\chi_0\). Substitution gives
\[
 (D_x,D_4,D_2)=(18d-\mu,\ 6d-d^2+\mu,\ 12d-d^2-\mu).
\]
For \(0\le\mu\le3d\) all three entries are positive, \(D_x\) is the largest, and \(D_4+2D_2-D_x=12d-3d^2>0\).

Starting at \(t=1/2\) set
\[
 \mu=p(1-q)-\dot p,\qquad
 p=\begin{cases}
  3-\tfrac52\chi_1 d,& 1/2\le t\le3/4,\\
  (5q+1)/2,&t\ge3/4.
 \end{cases}
\]
Extend \(q\) smoothly and monotonically down to the constant \(1/2\). More
explicitly, convolve a nonnegative even smooth kernel of integral one supported in
\((-1/8,1/8)\) with \(v\mapsto\min(v,1/2)\). Denote the result by \(\vartheta\) and
put \(q=1-\vartheta(d_0 e^{8t})\). This preserves the original values for \(t\le1\).
Since \(p\) is nonincreasing, \(\mu\ge0\). Now \eqref{targetA} becomes
\[
 D_4=D_2=D_3=q(1-q)-\dot q,\quad
 D_x=3q+2pq-p^2-3\dot q,\quad
 3D_4-D_x=(p-3q)(p+q).
\]
Since \(p\ge(5q+1)/2>3q\), the last expression is positive. During the transition
\(D_x\) decreases with \(p\) and takes the value \(15d\) at \(p=3\). When \(p=(5q+1)/2\),
\(D_x=(1-q)(5q-1)/4-3\dot q>0\).
Thus every eigenvalue is positive and strictly smaller than half the trace. Eventually
\[
 (p,q,\mu)=(7/4,1/2,7/8),\qquad
 \mathcal D=\diag(3/16,1/4,1/4,1/4).
\]
Continuity and eventual constancy give constants \(c,C>0\) independent of \(L\) such that
\begin{equation}\label{uniformD}
 c\Id\le\mathcal D,\ \mathcal S(\mathcal D)\le C\Id \qquad(t\ge0).
\end{equation}

Integrating with the initial values \(H_0(L),f(L)\) from \eqref{collarA} gives
\begin{equation}\label{scalesA}
\begin{aligned}
 H_0(x)&\asymp L^{3/2}(x/L)^{7/4},&
 f(x)&\asymp L^{5/2}(x/L)^{1/2},\\
 \sup_{x\ge L}\frac{x}{H_0(x)}&\le C L^{-1/2},&
 \sup_{x\ge L}\frac{H_0(x)}{x^2}&\le C L^{-1/2}.
\end{aligned}
\end{equation}
In particular,
\begin{equation}\label{decayA}
 xH_0(x)^{-(1-\beta)}\le C L^{-7/20}(x/L)^{-23/40}.
\end{equation}
Since \(p,q,\mu\) and their derivatives of all orders are bounded, each
differentiation in \(x\) introduces a factor of \(x^{-1}\) in these estimates.

\subsection{Pairs of centers of opposite charge and the circle connection}\label{sec:pairs}

Put
\[
 F(x)=\mu(\log(x/L))H_0(x)/x^2,\qquad J=8\pi/A_T.
\]
Then \(0\le F\le CL^{-1/2}\). It vanishes for \(x\le e^{1/4}L\) and eventually equals
a positive constant times \(x^{-1/4}\). Use coordinates of period one on the two
factors of the fixed rectangular torus. Set \(y_+=(0,0)\) and \(y_-=(1/2,0)\). At
every height satisfying
\begin{equation}\label{layers}
 \int_L^{X_j} F(x)\,\dif x=(j-\tfrac12)J,\qquad j=1,2,\ldots
\end{equation}
place a pair of centers \(P_j^\pm=(X_j,y_\pm)\). Choose \(\chi_0\) strictly
increasing in the interior of its transition interval. Then \(X_j\) is unique and
\(X_{j+1}-X_j\ge c\sqrt L\). Define the locally absolutely continuous function
\(v_0\) by \(v_0(L)=0\) and, almost everywhere,
\[
 v_0'(x)=\int_L^x F(s)\,\dif s-J\,\#\{j:X_j<x\}.
\]
By \eqref{layers}, \(|v_0'|\le J/2,\ |v_0|\le Cx\), and in the distributional sense
\(v_0''=F-J\sum_j\delta_{X_j}\).

Write \(\Lambda^*\) for the dual lattice of the flat torus, normalized
so that \(-\Delta_{\T^2}e^{i\langle\xi,y\rangle}=|\xi|^2e^{i\langle\xi,y\rangle}\).
On \(\R\times\T^2\) consider the following function, whose mean on
each torus section is zero,
\[
 G(s,y)=\frac{4\pi}{A_T}
   \sum_{\xi\in\Lambda^*\setminus\{0\}}
   \frac{e^{-|\xi||s|}}{2|\xi|}e^{i\langle\xi,y\rangle}.
\]
For \(s\ne0\) the series is absolutely convergent. The nonzero frequencies have a
positive lower bound and their lengths dominate a positive multiple of the sum of the
absolute values of the two integer indices. Each derivative of order \(d\) introduces
a factor of at most \(|\xi|^d\). On \(|s|\ge a>0\), absorb this power into
\(e^{-a|\xi|/4}\) and sum two geometric series. This gives exponential decay for
\(|s|\ge1\) at each fixed order. Each summand is harmonic there and on both open half
cylinders.

We determine the representative at \(s=0\) by separating the pole. Let \(\Lambda\) be
the period lattice. For \(s>0\) set
\[
 P_s(y)=\sum_{\lambda\in\Lambda}
 \frac{s}{(s^2+|y+\lambda|^2)^{3/2}}.
\]
Its Fourier coefficient at \(\xi\), including \(\xi=0\), is \(2\pi e^{-s|\xi|}/A_T\).
Indeed, unfolding the integral over a period cell gives an integral over \(\R^2\).
After scaling by \(s\), rotate the first coordinate into the frequency direction.
Integration in the perpendicular coordinate gives
\[
 \int_{\R}\frac{\dif v}{(1+u^2+v^2)^{3/2}}=\frac{2}{1+u^2},
 \qquad
 \int_{\R}\frac{\cos(tu)}{1+u^2}\,\dif u=\pi e^{-|t|}.
\]
The first identity follows by differentiating \(v/((1+u^2)\sqrt{1+u^2+v^2})\). For
the second, integrating \(e^{-|t|}e^{-iut}\) on the two half lines gives
\(2/(1+u^2)\), and Fourier inversion applies since both functions are integrable. The
imaginary part vanishes by reflection. Absolute summability now gives
\[
 \partial_s G(s,y)=2\pi/A_T-P_s(y).
\]

In a neighborhood of the closed central period cell that contains no other lattice
point, deleting \(\lambda=0\) from \(P_s\) leaves a smooth odd function of \(s\),
denoted by \(P_s^*(y)\). On compact subsets all differentiated summands with
sufficiently large \(|\lambda|\) are bounded by \(C_d|\lambda|^{-3}\). To see this,
divide the denominator inside the power by \(|\lambda|^2\) and use compactness of the
possible directions \(\lambda/|\lambda|\). Thus for \(s\ne0\)
\[
 G(s,y)=\frac{2\pi}{A_T}|s|+\frac{1}{\sqrt{s^2+|y|^2}}+W(s,y),
 \quad W(s,y)=W(1,y)-\int_1^s P_t^*(y)\,\dif t ,
\]
where the first identity at \(s=1\) specifies \(W(1,y)\). Oddness gives the same
formula on the negative side. The function \(W\) is smooth, and is harmonic by
continuity of its Laplacian from \(s\ne0\). Translates of these local formulas agree
by continuity on overlaps away from the pole. The jump of the normal derivative of
\(|s|\) is \(2\), and the outward flux of the inverse distance is \(-4\pi\). In
distributions this gives
\begin{equation}\label{periodic-green}
 \Delta G=\frac{4\pi}{A_T}\delta_{\{s=0\}}-4\pi\delta_{(0,0)} ,
\end{equation}
where \(\delta_{\{s=0\}}\) is area measure on the section.

Write \(G_j^\pm=G(x-X_j,y-y_\pm)\) and define
\begin{equation}\label{sourcesA}
 v=v_0+\sum_j(G_j^++G_j^-),\qquad
 H=H_0+v,\qquad B=\dif\sum_j(G_j^+-G_j^-).
\end{equation}
The lower bound for layer separation gives smooth convergence of the distant part of
each series on compact sets. Within a layer the two absolute-value terms from \(G\)
cancel the corner of \(v_0\) in the sum, and cancel each other in the difference.
Thus \(v,B\) are smooth on the punctured base and
\[
 \Delta v=F-4\pi\sum_{j,\pm}\delta_{P_j^\pm},\qquad
 \diver B=-4\pi\sum_j(\delta_{P_j^+}-\delta_{P_j^-}).
\]
Here \(\diver B\) denotes the divergence of the metric dual. Hence \(\dif
B=0,\ \dif(*B)=0\) on the punctured region. The poles of \(H\) at the two points both
have coefficient \(+1\), whereas their contributions to the flux of the bundle
curvature have opposite signs. This produces \(\Delta H=H_0''+F\) while keeping the
flux across every full torus section disjoint from the centers equal to zero.

We construct the bundle on the cylinder directly. Join \(y_+\) to \(y_-\) by the
segment \([0,1/2]\times\{0\}\). Each translated segment lies inside a flat box about
its layer. The boxes can be taken disjoint, all of the same size, and locally finite.
In each box use the construction of Section~\ref{sec:hopf} for two poles with
\(\nu=1\), charges \(+1,-1\), and the \(Z\)-axis along the segment. On the complement
of the segment take the two northern gauges together or the two southern gauges
together. These choices cover that complement and agree on their intersection, since
the two phase factors cancel. Call the resulting horizontal one-form \(A^{\mathrm{pair}}\).

Choose a smooth function supported inside the box and equal to one on a smaller open
box containing the segment. In the exterior gauge replace \(A^{\mathrm{pair}}\) by
its product with this function. Keep the original gauges on the smaller box. They
agree by the original transitions where they overlap. Extend by the trivial
connection outside the boxes. Let \(\eta^0\) be this connection and \(F^0\) its
curvature. By the pole decomposition, \(\Xi=*B-F^0\) extends across both centers in
every box as a smooth closed form. In particular \(F^0\) carries exactly the fluxes
\(\mp4\pi\). Put
\[
 A^0(x,y)=\int_{-\infty}^{x}\iota_{\partial_s}\Xi(s,y)\,\dif s,\qquad
 \eta=\eta^0+A^0.
\]
The left tail and all its derivatives are integrable by the exponential estimates. In
the components containing \(\dif x\), the equality \(\dif A^0=\Xi\) follows by
differentiating the upper limit. In the other component, closedness replaces the
tangential derivatives of the integrand by \(\partial_s\Xi_{12}\), and the term at
minus infinity vanishes. This gives the required connection on the whole punctured cylinder.

\step{Exact matching with the compact core.}
On \(L\le x\le e^{1/8}L\) we have \(v_0=0\), and \(v,B\) and their derivatives of any
fixed order are \(O(e^{-cL})\). Using the original series, extend the curvature
\(\Omega=*B\) to the left of the first layer all the way to \(x=-\infty\). Set
\[
 \mathcal A(x,y)=\int_{-\infty}^x\iota_{\partial_s}\Omega(s,y)\,\dif s.
\]
This is precisely \(A^0\) there, since the boxes lie to the right. Thus the
connection on this collar is already \(\dif\psi+\mathcal A\), and \(\mathcal A\) has
the same exponential estimates.

Take a smooth cutoff in \(x/L\) equal to zero near \(1\) and one near \(e^{1/8}\).
Multiply \(v,\mathcal A\) by this cutoff. Since the cutoff acts on the connection
one-form, the new curvature remains closed. Denote the modified data by
\(B=*\dif\eta\). Use \eqref{metric} with \(u=u_0\). The left end now agrees exactly
with \eqref{collarA} on an open collar. By \eqref{scalesA} the change in \(2x^2\Rc\)
on this interval is at most \(CL^b e^{-cL}\), including the term involving \(\dif B\).

\subsection{Curvature estimates on the punctured base}

Fix \(r_0>0\) so small that the balls of radius \(3r_0\) about the centers are
disjoint and have Euclidean coordinates. At distance at least \(r_0\) from all the
centers, \eqref{sourcesA} and the local expansion of \(G\) give
\[
 v=O(x),\qquad |\dif v|+|B|=O(1).
\]
Outside the left cutoff region we have
\[
 \frac{H}{H_0}=1+O(x/H_0),\quad
 \frac{x\dif H}{H}=p\,\dif x+O(x/H_0),\quad
 \frac{x^2\Delta H}{H}=\dot p+p^2-p+\mu+O(x/H_0).
\]
Also \(x|B|/H=O(x/H_0)\) and \(\dif B=0\). Substitution into \eqref{ric}, including
the exponentially small error at the left end, gives
\begin{equation}\label{outerA}
 \sup\,\norm{2x^2\Rc-\mathcal D}=o_{L\to\infty}(1).
\end{equation}
The supremum is over the region just specified. We use the operator norm for matrices.

Near a center \(P=(X,y_\pm)\) write \(\sigma\) for the Euclidean distance in the base
to \(P\), and choose \(\tau=+1\) or \(-1\) according to its charge. Write
\[
 H=H_s+\sigma^{-1},\qquad B=B_s+\tau\,\dif(\sigma^{-1}).
\]
The cancellation of the jumps in the first derivatives in \eqref{sourcesA} and the
expansion of the fundamental solution show that \(H_s,B_s\) are smooth on the entire
ball of radius \(3r_0\), with
\begin{equation}\label{smoothA}
\begin{aligned}
 |H_s-H_0|&\le C X,\qquad
 |\dif(H_s-H_0)|+|D^2(H_s-H_0)|+\norm{B_s}_{C^2}\le C,\\
 \Delta H_s&=H_0''+F,\qquad \dif B_s=\dif(*B_s)=0.
\end{aligned}
\end{equation}
Indeed, after removing the singularity the layer containing the center contributes
only a fixed smooth function and a function of one variable whose second derivative
is \(F\). The derivatives of the other layers are controlled by an exponentially
decaying series. All constants are uniform in the index of the center. Let \(\Rc_s\)
be the matrix computed from \(H_s,B_s,u_0\). The same substitution proves
\eqref{outerA} for \(\Rc_s\) throughout the ball. By \eqref{uniformD}, both \(\Rc_s\)
and \(\mathcal S(\Rc_s)\) have positive upper and lower bounds comparable to \(X^{-2}\).

\subsection{A uniform perturbation near the centers}\label{sec:local-changes}

At each center put
\[
 M=H_s(P),\qquad \ell=M^{-1},\qquad
 \lambda_*=K_*\ell/X,\qquad
 P_\lambda(\sigma)=\lambda_* F_\beta(\sigma/\ell)
                        \bigl(1-\cut(\sigma/r_0)\bigr).
\]
We will choose \(K_*>1\) before \(L\). By \eqref{scalesA}, \eqref{decayA} and \eqref{smoothA},
\begin{equation}\label{Mbound}
 M\asymp H_0(X),\quad
 X/M+M/X^2\le C L^{-1/2},\qquad X\ell^{1-\beta}\le C L^{-7/20}.
\end{equation}

Apply \eqref{homotopy} to \(\Omega=*B_s\), and denote the Hopf connection of the
corresponding orientation by \(\eta_\tau\). Write
\[
 [w]=w(P)+\cut(\sigma/\ell)\bigl(w-w(P)\bigr).
\]
Replace the data inside the ball by
\begin{equation}\label{repairA}
 \begin{aligned}
 H&=\sigma^{-1}+[H_s]-2k_1M P_\lambda,\qquad
 u=[u_0]+P_\lambda,\\
 \eta&=\eta_\tau+\cut(\sigma/\ell) A_s.
 \end{aligned}
\end{equation}
These modifications vanish outside \(2r_0\). By \eqref{Mbound}, for every fixed \(K_*\),
\[
 \sup_{P,\,\sigma\le 2r_0}
    \lambda_*(1+\sigma/\ell)^\beta
 \le C K_* \sup_P X^{-1}\ell^{1-\beta}=o_{L\to\infty}(1).
\]
In particular, the new \(H\) remains positive. We estimate \(\Rc\) and \(\mathcal
S(\Rc)\) separately in the following regions.

\step{The inner ball and first transition annulus.}
For \(0<\sigma\le\ell\), using \(\ell\) as the unit of length reduces \eqref{repairA}
exactly to \eqref{center-model} up to a constant conformal factor, so we can fill in
the center smoothly. For \(\ell\le\sigma\le2\ell\) use the same unit. By \eqref{smoothA},
\[
 \frac{\ell|\dif H_s|}{M}\le C\ell/X,\qquad
 \frac{\ell^2|D^2H_s|}{M}\le C(\ell^2/X^2+\ell^2/M)\le C\ell/X.
\]
On this fixed annulus both \(([H_s]-M)/M\) and \([u_0]-u_0(P)\) have \(C^2\) norm
\(O(\ell/X)\). By \eqref{homotopy} the pulled-back \(\cut A_s\) has \(C^2\) norm
\(O(\ell^2)=O(\ell/X)\). The difference between \(\ell^2\Rc\) and the purely radial
matrix is therefore at most \(C\ell/X\), including the mixed terms from cutting off
the connection. By \eqref{radialbound} the radial matrix and its image under
\(\mathcal S\) have lower bound \(c_\beta K_*\ell/X\). As long as \(\gamma_\beta\)
controls the radial perturbation, the error constant is independent of \(K_*\). We
can thus absorb the error by choosing \(K_*\) large.

\step{The intermediate annulus.}
Suppose \(2\ell\le\sigma\le r_0\) and set
\[
 a_1=\sigma/X,\qquad b_1=\ell/\sigma,\qquad
 d_1=\lambda_*(1+\sigma/\ell)^\beta.
\]
Use the value of \(\sigma\) at the point in question as the unit of length and divide
\(H\) by \(M\). Let \(\Rc_{\mathrm{rad}}\) denote the matrix in the original units
obtained by replacing \(H_s,u_0,B_s\) by \(M,u_0(P),0\), respectively, and retaining
the pole and the radial perturbation. Use the same base directions and vertical
identification for all matrices. We claim that
\begin{equation}\label{crossA}
 \sigma^2\norm{\Rc-\Rc_s-\Rc_{\mathrm{rad}}}
       \le C_\beta a_1(b_1+d_1).
\end{equation}

To see this, in the chosen units the smooth part has \(H_s/M\) of size \(1+O(a_1)\),
first derivatives of size \(O(a_1)\) and Laplacian term of size \(O(a_1^2)\). The
last estimate uses \(\Delta H_s=H_0''+F\). The normalized \(B_s\) is closed and of
size \(O(a_1)\). The first and second derivatives of \(u_0\) have sizes
\(O(a_1),O(a_1^2)\), respectively. The normalized radial potential is
\(1+b_1+O_\beta(d_1)\), its first derivatives are \(O_\beta(b_1+d_1)\), and its
Laplacian is \(O_\beta(d_1)\) since the pole is harmonic off the center. The radial
\(B\) is closed and of size \(O(b_1)\). The first and second derivatives of the
radial conformal factor are both \(O_\beta(d_1)\).

In \eqref{ric} the two contributions to \(\Delta H\) add, with an error coming only
from the change of denominator and bounded by
\(C_\beta(a_1d_1+a_1^2(b_1+d_1))\). The Euclidean second derivatives of the conformal
factor add exactly. Every remaining term is a product of two first-order quantities
divided by a denominator bounded away from zero. Cross products are
\(O_\beta(a_1(b_1+d_1))\). For the pure products the error due to the change of
denominator is at most
\[
 C_\beta\bigl(a_1(b_1+d_1)^2+a_1^2(b_1+d_1)\bigr).
\]
The same bound applies to both exterior products in the mixed entries. This proves \eqref{crossA}.

By \eqref{scalepos} both \(\sigma^2\Rc_{\mathrm{rad}}\) and \(\sigma^2\mathcal
S(\Rc_{\mathrm{rad}})\) have lower bound \(c_\beta d_1\), while the corresponding
lower bound for the smooth part is \(c a_1^2\). Using
\[
 a_1b_1=\ell/X\le d_1/K_*,\qquad a_1\le r_0/L,
 \qquad \norm{\mathcal S(E)}\le3\norm E ,
\]
we can first increase \(K_*\) and then \(L\) so that the error in \eqref{crossA} and
its image under \(\mathcal S\) are both smaller than \(c_\beta d_1/2\). In these
units the eigenvalues of both matrices are therefore comparable to \(a_1^2+d_1\).

\step{The outer cutoff annulus.}
For \(r_0\le\sigma\le2r_0\) the original matrix before \eqref{repairA} already
satisfies \eqref{outerA}. The terms added to \(u\) and \(H/M\) have \(C^2\) norm at most
\[
 C_{\beta,K_*}X^{-1}\ell^{1-\beta}=o(X^{-2}),
\]
where the smallness is uniform over the centers by \eqref{Mbound}. After
normalization \(H/M\) has a fixed positive lower bound and the coefficients are
bounded. By \eqref{ric} the modification preserves the strict positivity in \eqref{uniformD}.

Choose \(K_*\) large enough for \eqref{radialbound} and \eqref{crossA} to give the
preceding lower bounds. Then choose \(L\) large enough for \eqref{outerA} and
\eqref{Mbound} to hold with the required errors, uniformly in the center. Reversing
the orientation of the fiber changes only the sign of the mixed entries, so the
estimates apply to both charges. The family of center balls is locally finite, hence
the metric is smooth after filling. Gluing the end to the compact core along the open
collar \eqref{collarA} gives a connected manifold without boundary. On the compact
core the ratios of the least eigenvalues of the two positive tensors to the scalar
curvature have positive lower bounds. Together with the bounds in all regions of the
end this gives global constants \(\eps,\delta>0\).

\subsection{Completeness and volume growth}\label{sec:volume-zero}

Fix \(L\) as above. For large \(x\) we have \(H_0\asymp x^{7/4}\) and \(f\asymp
x^{1/2}\). The construction gives
\[
 e^{-2u}\asymp f,\qquad H\ge c H_0,\qquad
 H\le C H_0+C/\sigma ,
\]
where the last bound applies in the center balls and \(C/\sigma\) can be omitted
outside them. Fix a base point \(o\) in the compact core. The \(\dif x^2\) component
of the metric shows that every curve from the core to coordinate height \(X\) has
length at least
\[
 c\int_L^X \sqrt{fH_0}\,\dif x\asymp X^{17/8}.
\]
At the added points the base coordinates are smooth quadratic polynomials plus
constants, so the lower bound also holds for curves through these points.

For the upper bound write the target torus coordinates as
\((u_1,u_2)\in[-1/2,1/2]^2\). Put \(a=1/4\) for \(u_1\ge0\) and \(a=-1/4\) otherwise.
Start above \((a,0)\) on a fixed initial section. Lift the axial segment horizontally
to height \(X\), then move along the second circle to \((a,u_2)\). Both segments stay
a fixed distance from the centers. In a local gauge the horizontal lift of a path
\(\gamma\) is obtained by integrating \(\dot\psi=-\mathcal A(\dot\gamma)\). A finite
subdivision into gauge charts suffices on each compact segment.

Parametrize the remaining segment backwards from the target by \(((1-s)u_1+sa,u_2)\),
\(0\le s\le1\). The absolute value of its first coordinate lies between \(s/4\) and
\(1/2-s/4\). Its flat distance from either column of centers is therefore at least
\(s/4\) times the first period length. The axial lift has length at most \(C
X^{17/8}\). Both transverse segments have uniformly bounded flat speed, and
\(\int_0^1 s^{-1/2}\,\dif s=2\). Hence their combined horizontal length is at most
\[
 C\sqrt{f(X)H_0(X)}+C\sqrt{f(X)}.
\]
The final arc in the fiber has length at most \(C\sqrt{f(X)/H_0(X)}\). At a filled
center take a limit along the last segment in the Hopf chart, where the circle
collapses to the origin. Thus the distances to all points of this section are
comparable to \(X^{17/8}\). Every finite closed band is compact after filling. Closed
metric balls are therefore compact, so the metric is complete. The manifold is noncompact.

In a local trivialization the volume form is \(e^{-4u}H\,\dif x\,\dif y_1\,\dif
y_2\,\dif\psi\). The integral of each \(\sigma^{-1}\) over a section is uniformly
bounded because
\[
 \int_0^{2r_0}\frac{t\,\dif t}{\sqrt{(x-X_j)^2+t^2}}\le 2r_0.
\]
Each section meets at most two center balls. Thus the volume up to height \(X\) is comparable to
\(\int_L^X f^2H_0\,\dif x\asymp X^{15/4}\).
Applying the volume estimate to the two truncations given by the distance bounds, we obtain
\[
 V_o(s)\asymp s^{(15/4)/(17/8)}=s^{30/17},\qquad \AVR(g)=0.
\]
This proves Theorem~\ref{examples}(1).\qed

\section{Prescribing the pinching constant in higher dimensions}\label{sec:third}\runninghead{Prescribed pinching}

We now prove Theorem~\ref{examples}(2). Fix \(n\ge4\) and \(p>n/2\). Let \(N\) be the
number of points in \eqref{VB} and use \eqref{warping} and \eqref{pinching-map} with
\[
 e=e_{n,p},\quad \vartheta=\frac d{2(p-1)},\quad a=4,\quad
 \nu=N^{-1},\quad A=1+a\nu,\quad b=\frac{a\nu}{3},\quad C=\frac{2b}{d}.
\]
All constants may depend on \(n,p\). We perturb a Ricci-flat metric on the end and
join it to the inner metric across a neighborhood of the unit sphere.
Section~\ref{sec:filling} completes the construction. Throughout this section
\(r=|x|\) on the Euclidean base.

\subsection{An exact Ricci-flat exterior}\label{sec:exact}

On \(r\ge1/2\) put \(V_+=A/r,\ B=\dif V_+\) and introduce
\[
 \ell=\frac{r}{r^2+b},\qquad S=\int_r^\infty\frac{\dif t}{t^2+b},\qquad
 \omega^2=16b+2\alpha_m C^2,\qquad F(S)=\frac{\sin(\omega S)}{\omega}.
\]
Take the positive square root for \(\omega\). We claim that the data
\begin{equation}\label{exactE}
 H_E=\frac{A F(S)}{r\ell},\quad
 u_E=-\tfrac12\log(1+b/r^2),\quad
 v_E=C S,\quad W_E=u_E+\tfrac d2v_E
\end{equation}
give \(\mathcal N=0\). Here \(0<S\le 1/r\), so \(0<\omega S<\pi/2\) for all
sufficiently small \(\nu\), and \(H_E>0\).

Write a dot for \(r\partial_r\), and set
\[
\begin{gathered}
 z=\dot u_E=\frac b{r^2+b},\qquad w=\dot v_E=-C\ell,\qquad
 q=\frac{\dot H_E}{H_E},\\
 x_0=1+q,\qquad y=\frac{A}{rH_E},\qquad A_1=1-2z.
\end{gathered}
\]
Then \(\dot z=2z(z-1)\), \(\dot\ell=-A_1\ell\), \(\dot S=-\ell\), and
\(r^2\Sigma=\dot w+(1-2z)w=0\).
Since \(\dot A_1+A_1^2=1\), \(F''=-\omega^2 F\) and \((F')^2+\omega^2 F^2=1\), where
\(F'\) denotes differentiation in \(S\), we get
\begin{equation}\label{exactODE}
\begin{aligned}
 x_0&=A_1-\ell F'/F,& y&=\ell/F,\\
 \dot x_0&=1-A_1x_0-y^2,&
 y^2-(x_0-A_1)^2&=\omega^2\ell^2.
\end{aligned}
\end{equation}
In particular, differentiating \(F'/F\) with respect to \(S\) gives \(-1/F^2\).

The mixed entries in \eqref{ric} vanish by radiality. In the order radial, circle and
either spherical direction, the entries of \(r^2\Rc\) are
\begin{equation}\label{radialE}
\begin{aligned}
 R_r&=-\tfrac12(\dot q+q^2+q)+3\dot z-(1+q)z,\\
 R_v&=\tfrac12(\dot q+q+y^2)+\dot z+(1-q)z-2z^2,\\
 R_t&=-\tfrac12(\dot q+q+y^2)+\dot z+(3+q)z-2z^2.
\end{aligned}
\end{equation}
Indeed \(r^2\Delta H_E/H_E=\dot q+q^2+q\), \(r^2|B|^2/H_E^2=y^2\), and the radial and
tangential Hessian entries of \(u_E\), multiplied by \(r^2\), are \(\dot z-z,z\).
Substituting \eqref{exactODE} gives \(R_v=R_t=0\) and
\[
 R_r=\tfrac12\{y^2-(x_0-A_1)^2-16z(1-z)\}
      =\alpha_m C^2\ell^2=\alpha_m w^2 ,
\]
since \(z(1-z)=b\ell^2\). This value of \(R_r\) cancels the radial gradient square in
\eqref{warpedRic}. When \(m=0\), the identity
\(S=b^{-1/2}\arctan(\sqrt b/r)\) gives \(F/\ell=(r^2-b)/(r^2+b)\).

For use at the interface write \(M_+=H_E-V_+\). Uniformly on compact intervals in
\(r\ge1/2\), with any fixed number of derivatives,
\begin{equation}\label{expandE}
 S=\frac1r-\frac{b}{3r^3}+O(\nu^2),\quad
 \frac F\ell=1-\frac{2b}{r^2}+O(\nu^2),\quad
 M_+=-\frac{2a\nu}{3r^3}+O(\nu^2).
\end{equation}
To see the uniformity, let \(t=1/r\). Then
\[
 \frac F\ell=(1+bt^2)\frac{\arctan(\sqrt b\,t)}{\sqrt b\,t}
                   \frac{\sin(\omega S)}{\omega S}.
\]
Both quotients extend analytically as functions of the squared arguments at zero.
Their first corrections are \(-bt^2/3\) and \(-16bt^2/6\), respectively. Thus
\(q+1,z=O(\nu/r^2)\), \(w=O(\nu/r)\) for \(r\ge1\), with \(H_E=(A/r)(1+O(\nu/r^2))\).
Our choice of \(C\) gives the exact identity
\begin{equation}\label{wmatch}
 W_E'(r)=\frac{b(1/r-1)}{r^2+b},\qquad W_E'(1)=0.
\end{equation}

\subsection{The prescribed ratio on the end}\label{sec:ratio}

Keep \(H_E,W_E\) fixed and put
\begin{equation}\label{tailperturb}
 f=\frac{a\nu}{12}\left(\frac{r^{-p}}p+\frac{r^{-p-1}}{p+1}\right),
 \qquad u_+=u_E+f,\qquad v_+=v_E-\frac{2f}d,\qquad W_+=W_E.
\end{equation}
For \(s>n/2\) set \(l_s=2(s-1)/d\). The diagonal matrix
\[
 L_s=\diag\left(3s-\tfrac m2l_s,\ l_s-1,\ (l_s-1)I_2,\ l_s I_m\right)
\]
uses the radial, circle, spherical and torus directions in that order. We claim that on \(r\ge1\)
\begin{equation}\label{twoPowers}
 \mathcal N_+=\frac{a\nu}{12}
     \left(r^{-p-2}L_p+r^{-p-3}L_{p+1}\right)
                   +O_{n,p}(\nu^2 r^{-p-3}).
\end{equation}
By \eqref{radialE}, the change in the four entries of \(\Rc\) is
\[
 f''(3,1,1,1)+\frac{f'}r(2-q,\,2-q-4z,\,4+q-4z,\,4+q-4z)
               -2(f')^2(0,1,1,1).
\]
On replacing \(q,z\) by \(-1,0\), the linear contribution of \(r^{-s}/s\), after
division by \(r^{-s-2}\), is \((3s,s-2,s-2,s-2)\). By \eqref{warpedRic} the new torus entry is
\[
 -\Sigma=\frac2d\Delta f-\frac4d\langle\dif u_E,\dif f\rangle
           +2\langle\dif v_E,\dif f\rangle-\frac4d|\dif f|^2.
\]
Its leading coefficient is \(l_s\), and the original four entries acquire the
correction \(-ml_s/2\). The equality \(s-2-ml_s/2=l_s-1\) gives \(L_s\). The bounds
\[
 |f'|\le C_{n,p}\nu r^{-p-1},\quad
 |v_E'|\le C_{n,p}\nu r^{-2},\quad |u_E'|\le C_{n,p}\nu r^{-3}
\]
control the displayed products and the change in \(-\alpha_m\dif v\otimes\dif v\).
The error from \(q+1,z\) is \(O(\nu^2r^{-p-4})\). This proves \eqref{twoPowers} with
the indicated uniform remainder.

The radial entry exceeds \(l_s-1\) by \(2s+2\). Consequently
\[
 \tr L_s=\frac{4(n-1)}d(s-1),\quad
 \lambda_{\min}(L_s)=l_s-1,\quad
 \lambda_{\min}\bigl(\mathcal P_e(L_s)\bigr)=\frac{s-p}{p-1}.
\]
The \(p\)-term is nonnegative after applying \(\mathcal P_e\). The \(p+1\) term
absorbs the entire remainder for sufficiently small \(\nu\), giving
\begin{equation}\label{Pext}
 \mathcal P_e(\mathcal N_+)\ \ge\
       \frac{a\nu}{24(p-1)}r^{-p-3}I_n\qquad(r\ge1).
\end{equation}
At infinity the ratio of the smallest eigenvalue to the trace tends to
\((l_p-1)/\tr L_p=e\). Indeed, division of \eqref{twoPowers} by \(a\nu r^{-p-2}/12\)
gives convergence in operator norm to \(L_p\), which controls every unit Rayleigh quotient.

\subsection{The inner data}

Set \(\kappa=a/6\) and
\begin{equation}\label{innerhigh}
 V_-=1+\frac{a\nu}r,\quad M_-=c_M-\frac{2a\nu}r,\quad
 u_-=c_u+\frac{\nu\kappa r^2}4,\quad W_-=c_W.
\end{equation}
Section~\ref{sec:joining} determines \(c_M,c_u,c_W\) by matching first derivatives.
These constants are \(O_{n,p}(\nu)\).
For \(H=V_-+M_-\) and \(B=\dif V_-\) we have \(\dif H=-B\), \(\Delta H=0\).
On \(1/8\le r\le1\), \(\nabla^2u_-=(\nu\kappa/2)I_3\) and all remaining products of
first derivatives are \(O(\nu^2)\) there. Since
\(-\Sigma=(\nu\kappa/2)(6/d)+O(\nu^2)\), we obtain
\begin{equation}\label{innerblock}
 \mathcal N_-=\frac{\nu\kappa}{2}
   \diag\bigl(2+6/d,\,6/d,\,(2+6/d)I_2,\,(6/d)I_m\bigr)+O_{n,p}(\nu^2).
\end{equation}
The diagonal matrix in \eqref{innerblock} has trace \(12(n-1)/d\) and least
eigenvalue \(6/d\). Their ratio \(C_n\) is strictly larger than \(e\).

\subsection{An antipodal configuration on the sphere}\label{sec:sphere}

For integers \(j\to\infty\) take
\begin{equation}\label{sphericalscales}
 \begin{gathered}
 N=24j^2,\qquad h=j^{-1},\qquad k_p=1/p,\\
 \ell_0=c_0\sqrt\nu,\qquad D_*=\nu^{1/2-k_p/4},\qquad
 \Lambda=1+|\log\nu|.
 \end{gathered}
\end{equation}
We will use balls of radius \(2\ell_0\) inside the layer \(|r-1|\le D_*\).
Here \(0<k_p<1/2\), \(\ell_0/D_*\to0\) and \(D_*\Lambda\to0\).

Project the six faces of a cube centered at the origin radially onto the unit sphere.
Parametrize each face first by \((s,t)\in[0,1]^2\), with spherical area density
\(J_0(s,t)\) normalized to integrate to one on that face. Set
\[
 J_1(s)=\int_0^1 J_0(s,v)\,\dif v,\qquad
 \xi=\int_0^s J_1(u)\,\dif u,\qquad
 \eta'=\frac{\int_0^t J_0(s,v)\,\dif v}{J_1(s)}.
\]
This triangular coordinate change has Jacobian \(J_0\). Both diagonal derivatives are
positive and bounded away from zero on the closed square. The map and its inverse are
smooth up to the edges and bi-Lipschitz. Use antipodal parametrizations on opposite faces.

Subdivide each new square into \(j^2\) squares of side \(h\). In each small square
take the four points whose offsets from its center in the two coordinates are
independently \(\pm h/(2\sqrt3)\). Their images \(P_i\) are separated by at least
\(ch\). Indeed, the distance from a node to its cell boundary is at least a fixed
multiple of \(h\). Within a face use the inverse Lipschitz estimate, and between
faces use the fact that a shortest spherical path crosses a face boundary. Chordal
and spherical distances on the unit sphere are comparable. Fix \(c_0>0\) small enough
that the balls \(B(P_i,4\ell_0)\) are disjoint.

For a single coordinate centered in the cell, the two-node average has moments
\(1,0,h^2/12,0\) through degree three, equal to those of the uniform interval. The
product quadrature rule therefore integrates every cubic Taylor polynomial exactly.
Bounding the fourth-order remainder on each cell and summing with the cell areas gives
\begin{equation}\label{cubature}
 \left|\nu\sum_i f(P_i)-\int_{S^2} f\,\frac{\dif A}{4\pi}\right|
      \le C h^4\norm{f}_{C^4(S^2)}.
\end{equation}
To estimate the potential \(P_N\) in \eqref{VB}, put \(P_\infty(x)=\min(1,1/r)\).
The latter is the spherical average of the kernel, since
\[
 \frac12\int_{-1}^1(1+r^2-2rt)^{-1/2}\,\dif t
   =\frac{1+r-|1-r|}{2r}.
\] We need three estimates.

\step{Away from the sphere.}
On compact sets separated from the sphere, \(P_N-P_\infty=O(\nu^2)\) in every fixed
\(C^q\) norm. Apply \eqref{cubature} to the \(x\)-derivatives of the kernel and use
\(h^4=24^2\nu^2\).

\step{Near the sphere, outside the transition region.}
Suppose \(1/8\le r\le3\) and \(s=|r-1|\ge D_*/2\). Distances to \(x\) within one cell
are comparable, since \(h/s\to0\). For the kernel and its first \(x\)-derivatives,
the mean value estimate on each cell bounds the total error by
\[
 Ch\int_{S^2}\bigl(|x-y|^{-2}+|x-y|^{-3}\bigr)\,\dif A_y
     \le C'h(1+|\log s|+s^{-1})=o(1).
\]
Indeed, using \(t=|x-y|\), spherical integration is \((2\pi/r)\int_s^{r+1}t\,\dif t\)
with the integrand expressed in \(t\). The bound is uniform.

\step{In the transition region.}
When \(|r-1|\le D_*\) and every distance to a node is at least \(\ell_0\),
\begin{equation}\label{spherebound}
 c\le P_N\le C,\qquad |\dif P_N|\le C\Lambda.
\end{equation}
The same estimates hold in \(B(P_i,2\ell_0)\) after deleting the \(i\)-th source. To
see this, disjoint spherical caps of radius comparable to \(h\) about the nodes give
a count \(C(t/h)^2\) in any ball of radius \(t\ge\ell_0\). In a dyadic annulus of
radii \(t,2t\), the contributions to the potential and gradient are at most \(Ct\)
and \(C\), respectively. Sum up to radius four. The remaining mass is at least
\(1-\nu\), and all its distances are bounded above, giving the lower bound.

\subsection{Connection and radial truncation}

Start with \(V^{\mathrm{raw}}=P_N+a\nu/r\) and the period \(4\pi\nu\) connection
\(\eta^{\mathrm{raw}}\) constructed in Section~\ref{sec:finite}. Let
\[
 E_-=P_N-1\quad(r<3/4),\qquad E_+=P_N-1/r\quad(r>3/2).
\]
The forms \(*\dif E_\pm\) are closed and have zero flux. For the inner form use the
radial primitive \eqref{homotopy}. On the exterior write
\(*\dif E_+=\dif r\wedge\omega_1+\omega_2\)
with angular forms \(\omega_i\), and take
\[
 A_+(r)=-\int_r^\infty \omega_1(t)\,\dif t.
\]
For convergence put \(t=1/r\), \(\xi=x/r\). The difference \(rE_+\) is the quadrature error for
\((1-2t\,\xi\cdot y+t^2)^{-1/2}\).
Its value at \(t=0\) vanishes, and all fixed derivatives in \((t,\xi)\) are
\(O(\nu^2)\) for \(0\le t\le 2/3\), by \eqref{cubature}. Hence \(E_+=O(\nu^2
r^{-2})\) with angular derivatives, and \(\partial_r E_+=O(\nu^2 r^{-3})\). The
angular coefficients of \(\omega_1\) are \(O(\nu^2r^{-2})\) and those of \(\omega_2\)
are \(O(\nu^2/r)\). Now \(\dif_{S^2}\omega_1=\partial_r\omega_2\) implies \(\dif
A_+=*\dif E_+\). Both primitives \(A_\pm\) are \(O(\nu^2)\) in \(C^2\) on their fixed
cutoff annuli. Replacing each by \((A_\pm-\iota^*A_\pm)/2\), with \(\iota(x)=-x\),
preserves its differential.

Take smooth radial cutoffs \(\xi_-=1\) for \(r\le1/2\), \(\xi_-=0\) for \(r\ge2/3\),
and \(\xi_+=0\) for \(r\le2\), \(\xi_+=1\) for \(r\ge3\). Put
\begin{equation}\label{outercut}
 V=V^{\mathrm{raw}}-\xi_- E_--\xi_+E_+,\qquad
 \eta=\eta^{\mathrm{raw}}-\xi_-A_--\xi_+A_+,\qquad *B=\dif\eta.
\end{equation}
Then \(V=V_-, B=\dif V_-\) on \(r\le1/2\) and \(V=V_+, B=\dif V_+\) on \(r\ge3\). On
the cutoff annuli the differences from the respective radial data are \(O(\nu^2)\) in
\(C^2\) for \(V\) and \(C^1\) for \(B\). There we use the full formula \eqref{ric},
including \(*\dif B\).

\subsection{Joining the three radial functions}\label{sec:joining}

For the two sets of data above, \eqref{expandE}, \eqref{wmatch} and \eqref{tailperturb} give, at \(r=1\),
\begin{equation}\label{radial-derivatives}
\begin{array}{c|ccc}
  & M' & u' & W'\\ \hline
 - & 2a\nu & a\nu/12 & 0\\
 + & 2a\nu+O(\nu^2)& a\nu/6+O(\nu^2)&0.
\end{array}
\end{equation}
In particular \(u_E'(1)=b/(1+b)\) and \(f'(1)=-a\nu/6\). Choose a smooth
nondecreasing \(\chi\) equal to zero on \((-\infty,-1]\) and one on \([1,\infty)\),
with \(\chi(-s)=1-\chi(s)\) and \(\chi'>0\) on \((-1,1)\). Set \(s=(r-1)/D_*\). Keep
the exterior functions on \(r\ge1+D_*\). For each of \(Y=M,u_0,W\) integrate inward
from \(1+D_*\) with
\[
 Y'=(1-\chi(s))Y_-'+\chi(s)Y_+'.
\]
For \(Y=u_0\) use the derivatives of \(u_\pm\). Below \(1-D_*\) this determines
exactly the constants in \eqref{innerhigh}. To make the constants explicit,
temporarily let \(Y_-^0\) denote the inner function with its additive constant set to
zero. Write \(r_\pm=1\pm D_*\). The required additive constant is
\[
 c_Y=Y_+(r_+)-Y_-^0(r_-)
       -\int_{r_-}^{r_+}\bigl((1-\chi) (Y_-^0)' +\chi Y_+'\bigr)\,\dif r.
\]
The two endpoint terms are \(O(\nu)\), and the integral is \(O(\nu D_*)\). Since
\(\chi\) is constant outside \((-1,1)\), the functions agree to all orders at the two
endpoints. Take \(H=V+M\). This is positive for \(r\ge1/8\). On a bounded annulus the
positive potential has a uniform lower bound and \(M=O(\nu)\), while the far exterior
has \(H=H_E\).

Equation \eqref{radial-derivatives} and the bounded second derivatives after division
by \(\nu\) give, for \(|s|\le1\),
\[
 M_+'-M_-'=O(\nu D_*+\nu^2),\quad
 W_+'-W_-'=O(\nu D_*),\quad u_+'-u_-'\ge a\nu/24.
\]
Thus \(M'',W''=O(\nu)\), whereas
\[
 u_0''=(1-\chi)u_-''+\chi u_+''+J,\qquad
 J=\frac{\chi'(s)}{D_*}(u_+'-u_-')\ge0.
\]
For \(\xi=x/r\) extended by zero in the other directions, \(J\) contributes
\(J(I_4+2\xi\otimes\xi)\) to \(\Rc\) and \(2J/d\) to \(-\Sigma\). Together these give
\begin{equation}\label{jump}
 JP(\xi),\qquad P(\xi)=\frac2d I_n+2\xi\otimes\xi,\qquad
 \mathcal P_e(P(\xi))\ge\frac{2\vartheta}d I_n.
\end{equation}
Indeed, \(\tr P=4(n-1)/d\). Write \(\mathcal N_0\) for the matrix before the local changes at the nodes.

On \(|s|\ge1,\ 1/8\le r\le3\), the matrix differs by \(o(\nu)\) from its
corresponding radial model. On the two fixed cutoff annuli this follows directly from
\eqref{outercut}. Elsewhere the background is harmonic, so \eqref{cancelB} multiplies
the \(o(1)\) errors in its value and first derivatives by factors \(O(\nu)\). The
second derivatives of the background do not occur. By \eqref{Pext} and
\eqref{innerblock}, \(\mathcal P_e(\mathcal N_0)\ge c\nu I_n\) throughout this region
for some \(c>0\).

Suppose \(|s|\le1/2\) and the distance to every center is at least \(\ell_0\). Here
\(\chi'\) has a positive minimum, so \(J\ge c_{n,p}\nu/D_*\). By \eqref{spherebound}
the background gradient is \(O(\Lambda)\), and after extracting \(J\) the second
derivatives of the perturbations are \(O(\nu)\). The same cancellation gives
\begin{equation}\label{middlelayer}
 \norm{\mathcal N_0-JP(\xi)}\le C_{n,p}\nu\Lambda,\qquad
 \mathcal P_e(\mathcal N_0)\ge c'_{n,p}\frac{\nu}{D_*} I_n ,
\end{equation}
since \(D_*\Lambda\to0\).

On \(1/2\le |s|\le1\) compare with the radial model on the side of \(\operatorname{sgn}s\). Put
\[
 q(s)=\min\{\chi(s),1-\chi(s)\}+\chi'(s).
\]
The background and its first derivatives differ from that model's background by
\(o(1)\) uniformly here. The perturbations differ in value by \(O(\nu D_*)\) and in
first derivative by \(O(\nu q(s))\). In the second derivatives subtract \(J\) from
\(u_0''\). The remaining errors are \(O(\nu q(s))\), since the differentiated cutoffs
in \(M''\) and \(W''\) cost at most \(C(\nu+\nu^2/D_*)\chi'(s)\). By \eqref{cancelB},
the radial margins and \eqref{jump}, for every unit vector \(z\) there are uniform
positive constants \(c,C,a_1\) such that
\[
 \frac{\langle\mathcal P_e(\mathcal N_0)z,z\rangle}{\nu}
 \ge c-Cq(s)+a_1\frac{\chi'(s)}{D_*}.
\]
We have decreased \(c\) to account for the uniform \(o(1)\) error. If \(q(s)\le
c/(2C)\), the right side is at least \(c/2\). On the remaining set, \(\chi'\) has a
positive lower bound because \(q(\pm1)=0\) and \(\chi'>0\) in the interior. As
\(D_*\to0\), the same lower bound \(c/2\) follows throughout the layer.

\subsection{Perturbation of the metric near each center}\label{sec:local-perturb}

Inside the disjoint balls \(B(P_i,2\ell_0)\) we change \(u\) alone, leaving
\(W,H,\eta\) fixed. In particular \(v\) changes according to \eqref{warping}. Write
\(\sigma=|x-P_i|\), \(\xi_i=(x-P_i)/\sigma\). Since \(2\ell_0/D_*\to0\), these balls
lie in \(|s|\le1/2\). In each punctured ball
\[
 V=\frac\nu\sigma+V_s,\qquad H=\frac\nu\sigma+H_s,\qquad
 H_s=V_s+M,\qquad B=\dif V.
\]
Here \(c\le H_s\le C\) and \( |\dif V_s|+|\dif H_s|\le C_{n,p}\Lambda\) by \eqref{spherebound}. Set
\begin{equation}\label{Grepair}
 G(\sigma)=K_*\nu^2\frac{(1+\sigma/\nu)^{1-k_p}-1}{1-k_p},\qquad
 u=u_0+\sum_i (1-\cut(|x-P_i|/\ell_0))G(|x-P_i|),
\end{equation}
where \(K_*>0\) will be chosen independently of \(N\).

\step{The leading matrix in \(0<\sigma\le\ell_0\).}
Put
\[
 D=\frac{G'}{\sigma}=\frac{K_*\nu}{\sigma}(1+\sigma/\nu)^{-k_p},\qquad
 t=\frac{\sigma}{\sigma+\nu},\quad j_0=\frac{\nu}{\sigma H}\in(0,1).
\]
Thus \(G''=-k_ptD\). Retain the second derivatives of \(G\) and the products of
\(\dif G\) with the common pole gradient \(-\nu\xi_i/\sigma^2\) in \(\dif H,\dif V\),
using the actual denominator \(H\). The Hessian entries are \(-k_ptD,D,D\) on the
base, with sum \((2-k_pt)D\). The pole gradient is parallel to \(\dif G\), so its
mixed term vanishes. Its contributions to \(\Rc/D\) in the local radial, circle and
two tangential directions are \(j_0,j_0,-j_0,-j_0\). Hence the four coefficients are
\[
 2-3k_pt+j_0,\quad 2-k_pt+j_0,\quad 4-k_pt-j_0,\quad 4-k_pt-j_0.
\]
The corresponding increase in \(-\Sigma\) to leading order is \(lD\), where
\(l=2(2-k_pt)/d\). Thus the leading addition to \(\mathcal N\) is \(DQ_i\), whose
eigenvalues in this local frame are
\begin{equation}\label{Qroots}
 l-2k_pt+j_0,\qquad l+j_0,\qquad (l+2-j_0)I_2,\qquad lI_m.
\end{equation}
The trace of \(Q_i\) is \(4(n-1)(2-k_pt)/d\). For the comparison with the radial
coefficient, the differences of the circle, spherical and torus coefficients from
\(l-2k_pt\) are \(j_0+2k_pt, 2-j_0+2k_pt\) and \(2k_pt\), respectively. All are
nonnegative. Dividing by the trace and using that \(t/(2-k_pt)\) increases on \([0,1]\) gives
\begin{equation}\label{Qmargin}
 \frac{\lambda_{\min}(Q_i)}{\tr Q_i}
 \ \ge\ C_n\left(1-\frac{dk_p}{2-k_p}\right)
 =e+\frac{d}{4(n-1)(p-1)(2p-1)}>e.
\end{equation}
Although \(\xi_i\) and \(\xi\) need not agree, \eqref{jump} and \eqref{Qmargin} are
quadratic form inequalities on the same tangent space. They can be added without
simultaneous diagonalization.

\step{Errors in the inner balls.}
In the same region we have
\begin{equation}\label{Qerror}
\begin{aligned}
 \mathcal N&=JP(\xi)+DQ_i+\mathcal E,\\
 \norm{\mathcal E}&\le C_{n,p}\left(\nu\Lambda+
       \frac{\nu^2}{\sigma^2 H}+\Lambda |G'|+\nu|G'|+|G'|^2\right).
\end{aligned}
\end{equation}
For terms independent of \(G\), the second derivatives left after extracting \(J\)
are \(O(\nu)\). By \eqref{cancelB}, each remaining background gradient is multiplied
by \(\dif M\) or \(\dif u_0\), both \(O(\nu)\). The contribution of its smooth part
is \(O(\nu\Lambda)\). The contribution of the pole is \(O(\nu^2/(\sigma^2H))\) since
\(H^{-2}\le C H^{-1}\). All pairings of \(\dif G\) with the singular gradient have
already been retained. The terms involving the smooth gradient are
\(O(\Lambda|G'|)\). The changes in the gradient products of \(\Sigma\) and \(\dif
v\otimes\dif v\) are \(O(\nu |G'|+|G'|^2)\). These bounds apply also to the mixed entries.

Since \(j_0=(1+H_s\sigma/\nu)^{-1}\) and \(0<k_p<1\),
\[
 \frac{\nu^2}{\sigma^2 HD}
  =\frac{j_0}{K_*}(1+\sigma/\nu)^{k_p}
  \le \frac{\max(1,c^{-1})}{K_*}.
\]
The remaining ratios satisfy
\[
 \frac{\nu\Lambda}{J}\le C D_*\Lambda,\qquad
 \frac{\Lambda |G'|}{D}=\sigma\Lambda,\qquad
 \frac{|G'|^2}{D}\le K_*\ell_0\nu.
\]
Choose \(K_*\) large enough for the pole error to use less than half the margin from
\eqref{Qmargin}, allowing the factor \(1+ne\) for \(\mathcal P_e\). Now let \(\nu\)
be sufficiently small for the other errors. The resulting bound is
\begin{equation}\label{repairStrong}
 \mathcal P_e(\mathcal N)\ge c_{n,p}(J+D)I_n.
\end{equation}

\step{The cutoff annulus and completion.}
When \(\ell_0\le\sigma\le2\ell_0\), put \(\widetilde G=(1-\cut(\sigma/\ell_0))G\).
From \eqref{Grepair} and the product rule,
\[
 \norm{\nabla^2\widetilde G}+\ell_0^{-1}|\dif\widetilde G|
 \le C_{n,p,K_*}\frac{\nu^2(\ell_0/\nu)^{1-k_p}}{\ell_0^2}
 \le C'_{n,p,K_*}\nu^{1/2+k_p/2}.
\]
Indeed \(G=O(\nu^2(\ell_0/\nu)^{1-k_p})\) there, and differentiation once or twice
introduces the respective factors \(\ell_0^{-1},\ell_0^{-2}\). Since the background
gradient is \(O(\Lambda)\) and \(\ell_0\Lambda=o(1)\), the matrix error has the same
bound. Its ratio to the lower bound in \eqref{middlelayer} is
\(O(\nu^{k_p/4})=o(1)\). Here \(p\) is fixed, so \(k_p>0\).

The argument of Section~\ref{sec:hopf} applies with \(H/\nu=\sigma^{-1}+H_s/\nu\) and
connection \(\eta/\nu\). The functions \(u,W,v\) lift smoothly because \(G\) is
smooth in \(\sigma\) at zero and \(\sigma\) is a smooth quadratic function in the
Hopf coordinates. We insert a copy of \(Z^m\) of codimension four at each center. As
\(\sigma\to0\), \(D/H\to K_*\). Dividing \eqref{repairStrong} by \(He^{-2u-mv}\) and
using continuity gives strict pinching also on this copy of the torus. All choices
are uniform in \(i\) and invariant under pairing the antipodal centers.

\section{The Atiyah--Hitchin filling and the geometry at infinity}\label{sec:filling}\runninghead{The Atiyah--Hitchin filling}

The family in Theorem~\ref{examples}(2) has an inner collar of the form
\begin{equation}\label{sharedcollar}
 H=C_N-\frac{4\nu}{r},\qquad \dif\eta_{\mathrm{in}}=*\dif(4\nu/r),\qquad
 u=c_u+\nu\kappa r^2/4,\qquad W=c_W.
\end{equation}

Write the collar as \(b_N/2\le r\le b_N\), where \(b_N=1/4\),
\(C_N=1+c_M\) and the other constants are as in \eqref{innerhigh}.
The connection \(\eta_{\mathrm{in}}\) is given by \eqref{outercut}
there, and \(b_N/\nu\to\infty\).
\subsection{Normalization of the Atiyah--Hitchin metric}\label{sec:normalization}

Consider the smooth Atiyah--Hitchin space \((M_2^0,k_A)\) of type \(D_0\).
We use the orbit description and the exponentially accurate model at
infinity of Schroers and Singer~\cite[Section~1.4 and Appendix~A]{SS}. The metric
\(k_A\) is smooth and Ricci-flat. The orbit space of the \(\SO(3)\) action is a
half-line, with a single singular orbit \(\RP^2\) of codimension two. On the
principal part the distance \(t\) to this orbit is a smooth radial coordinate. We
write \(s\) for their radial coordinate \(\tau\), which increases strictly from
\(\pi\) to infinity.

To identify the circle bundle for gluing, write \(R_i\) for rotation through \(\pi\)
about the \(i\)-th axis and put \(\Gamma=\{1,R_1,R_2,R_3\}\). For \(G\in\SO(3)\) let
\(\sigma_i\) denote the components of \(G^{-1}\dif G\) in the basis of standard
infinitesimal rotations. Thus \(\dif\sigma_3=-\sigma_1\wedge\sigma_2\). The principal
orbit is \(\SO(3)/\Gamma\). On its double cover \(\SO(3)/\langle R_3\rangle\) put
\[
 X=sG e_3,\qquad \alpha=-2\sigma_3,\qquad
 F_-(s)=1-2/s ,
\]
where \(e_3\) is the third standard basis vector. The area form of the unit sphere in
the base pulls back to \(\sigma_1\wedge\sigma_2\), so
\[
 \dif\alpha=2\sigma_1\wedge\sigma_2=*_{X}\dif F_-,\qquad
 \left|\int_{\text{fiber}}\alpha\right|=2\pi,\qquad
 \int_{|X|=s}\dif\alpha=8\pi.
\]
The sign of \(\alpha\) fixes the curvature convention \(\dif\alpha=*_{X}\dif F_-\)
and leaves the metric unchanged. The fiber integral uses the fact that rotation about
the third axis has period \(\pi\) on this cover. The remaining deck involution
\(\jmath\) is right multiplication by \(R_1\) and satisfies
\(X\mapsto-X,\ \jmath^*\alpha=-\alpha\).

On the end of this double cover the asymptotics give
\begin{equation}\label{AH}
 \begin{aligned}
 k_-&=F_-|\dif X|^2+F_-^{-1}\alpha^2,\\
 \sum_{j=0}^2\left|(\nabla^{k_-})^j(k_A-k_-)\right|_{k_-}
      &\le C e^{-cs}\qquad(s\gg1).
 \end{aligned}
\end{equation}
More explicitly, the metric in \cite[(1.17)--(1.19)]{SS} is written as
\(f_A^2\dif s^2+a_A^2\sigma_1^2+b_A^2\sigma_2^2+c_A^2\sigma_3^2\),
where \(f_A=-b_A/s\). The leading terms of \(a_A,b_A\) are both \(s\sqrt{F_-}\), and
the leading term of \(c_A\) is \(-2/\sqrt{F_-}\). The identity
\(|\dif X|^2=\dif s^2+s^2(\sigma_1^2+\sigma_2^2)\)
gives the stated model \(k_-\). We use the double cover only to describe the end. The
compact core is a truncation of \(M_2^0\) including its smooth singular orbit.

Along a curve in the principal region the length element is at least
\(|f_A(s)|\,|\dif s|\), with equality on curves of constant angular coordinates. Consequently
\[
 t(s)=\int_\pi^s |f_A(u)|\,\dif u.
\]
This proves the assertion about the distance coordinate. In particular, \(\dif t/\dif
s>0\) off the singular orbit and \(t/s\to1\) at infinity. Compactness of the orbits
and the smooth filling at \(s=\pi\) give compact sublevel sets.

To deduce the derivative estimates in \eqref{AH}, we apply
\cite[Proposition~2.10]{SS} to the hyperk\"ahler triple. In the notation of the model
potential there, fix the parameter and put \(\gamma=1+\mu\varepsilon\). The potential
\(\gamma-2/|x'|\) becomes \(\gamma F_-(s)\) under \(X=\gamma x'\). The model metric
becomes \(\gamma^{-1}k_-\). Reversing this constant scaling of both metrics preserves
exponential decay after adjusting the constants. Their estimate bounds a primitive of
the difference of the triples with all derivatives. Taking its exterior derivative
and retaining two further derivatives gives the required bounds for the forms. Write
\(G\) for the metric matrix, \(H=G^{-1}\), and \(A,B,C\) for the form matrices in the
convention \(A(u,v)=G(Iu,v)\), with cyclic analogues for \(J,K\). Thus \(A=-GI\), and
the quaternionic identities give
\[
 AHA=CHC=-G,\qquad BHC=-A,\qquad
 C^{-1}=-HCH,\qquad G=-BC^{-1}A.
\]
Use the connection of \(k_-\). For any two unit directions \(X,Y\) replace each tensor \(T\) by
\[
 \mathcal J(T)=
 \begin{pmatrix}
 T&T_X&T_Y&T_{XY}\\
 0&T&0&T_Y\\
 0&0&T&T_X\\
 0&0&0&T
 \end{pmatrix},
 \qquad T_{XY}=(\nabla^2T)(X,Y).
\]
Here \(T_X=\nabla_XT\) and \(T_Y=\nabla_YT\). The product rule gives
\(\mathcal J(TS)=\mathcal J(T)\mathcal J(S)\) for the indicated contractions, without
interchanging the two derivatives. Thus the same identities hold for these block matrices.

In a quaternionic orthonormal frame of the model, its parallel forms and their
inverses are signed permutation matrices, with vanishing derivative entries. Use the
maximum row sum norm on the individual matrices and again on the block matrices. If
every component error of the three forms through order two is at most
\(\varepsilon\), the three block errors are at most \(\delta=16\varepsilon\). Denote
the perturbed and model inverse blocks of the third form by \(W,V\). For
\(\delta\le1/2\) the identity
\(W-V=-W\bigl(\mathcal J(C)-\mathcal J(C_-)\bigr)V\)
gives \(\norm{W}\le2\), \(\norm{W-V}\le2\delta\).
In the product \(-\mathcal J(B)W\mathcal J(A)\), replace the factors from left to
right by their model values. The three errors are at most \(4\delta,4\delta,\delta\),
respectively. Each component of the metric error through order two is therefore
bounded by \(144\varepsilon\). For any fixed integer \(k\ge0\), \(s^k e^{-cs}\le
e^{-cs/2}\) for sufficiently large \(s\), as required.

\subsection{Identifying the circle bundles and taking the antipodal quotient}\label{sec:antipodal}

Set \(D=2\nu,\ x=(D/C_N)X\) and denote this dilation by \(\Psi\). Since \(a\nu=2D\),
\[
 \Psi^*(C_N-a\nu/r)=C_N F_-(s),\qquad
 \Psi^*(\dif\eta_{\mathrm{in}})=D*_{X}\dif(2/s)=-D\dif\alpha.
\]
The second identity uses the fact that multiplying the three-dimensional base metric
by \((D/C_N)^2\) multiplies the Hodge star on one-forms by \(D/C_N\). Also \(2\pi
D=4\pi\nu\), so we can identify the bundles over the annular cover by reversing the
fiber orientation, with
\begin{equation}\label{identify}
 \eta_{\mathrm{in}}=-D\alpha,\qquad
 (C_N-a\nu/r)|\dif x|^2+(C_N-a\nu/r)^{-1}\eta_{\mathrm{in}}^2
                  =\frac{D^2}{C_N}k_-.
\end{equation}
We now verify the identification, suppressing pullback notation. On the ball about
zero choose opposite patches at the two members of each antipodal pair, with excluded
rays pointing outwards. The only transition left is \(w_-=p^{-4}w_+\) from the
central charge. Remove the smooth closed difference of the horizontal forms by the
change of gauge following \eqref{gauge-patches}. The resulting local expressions are
\(\dif\psi+4\nu \mathfrak a_\pm\).

We construct the corresponding sections on the double cover. For a direction \(\xi\)
put \((u,v)=(\xi_1,\xi_2)/(1+\xi_3)\) and use the northern section
\[
 N(u,v)=\frac{1}{1+u^2+v^2}
 \begin{pmatrix}
 1-u^2+v^2&-2uv&2u\\
 -2uv&1+u^2-v^2&2v\\
 -2u&-2v&1-u^2-v^2
 \end{pmatrix}.
\]
Its columns are an oriented orthonormal frame with last vector \(\xi\). For southern
coordinates \((u',v')=(\xi_1,\xi_2)/(1-\xi_3)\) take \(N(-u',-v')R_1\). On the
overlap \((u',v')=(u,v)/(u^2+v^2)\). Matrix multiplication gives the southern section
from the northern one by right rotation through \(\pi+2\arg p\) around the third
axis. Thus for a further right rotation by \(t\) the fiber coordinate \(e^{2it}\),
well defined modulo the half turn, transforms by \(p^{-4}\). Moreover the \((2,1)\)
entry of \(N^t\dif N\) is
\[
 -2(u\,\dif v-v\,\dif u)/(1+u^2+v^2)=\mathfrak a_+.
\]
The further rotation adds \(\dif t\). With \(\psi=4\nu t\), this proves
\(-D\alpha=\dif\psi+4\nu \mathfrak a_+\), hence \eqref{identify} on both patches.

For the lift of \(\iota(x)=-x\), exchange the two poles of every pair, interchange
north and south at all poles, and in the new gauges use
\[
 J(w)=(-1)^{\sum_{\text{southern patches}}q}\,\overline w.
\]
This is compatible with the transition factors since \(p(-x)=-p(x)\) in the relative
coordinates. The exponent for \(J^2\) is the total charge \(4+N\), which is even. The
base has no fixed points. The formulas for \(\mathfrak a_\pm\) show that
\(\iota^*\mathfrak a_\mp=-\mathfrak a_\pm\) at opposite poles, and the cutoff
primitives are odd. Thus \(J^*\eta=-\eta\) and \(J(wz)=J(w)\overline z\). The radial
gauge integral on the central ball is odd as well, by changing the signs of both its
argument and its tangent vector. In the two central charts the remaining sign is
\((-1)^{N/2}\). A common constant rotation of the two fiber coordinates by a square
root of this sign removes it. In the displayed sections right multiplication by
\(R_1\) exchanges the sections over opposite directions and sends \(t\) to \(-t\).
This identifies \(J\) with \(\jmath\) on the entire collar.

All local changes at opposite poles have the same parameters. The metric is
invariant, with \(J\) acting trivially on \(Z^m\). Each pair of disjoint balls
projects to one ball in the quotient, so only one Hopf filling, crossed with \(Z^m\),
is needed for the pair. The inner collar now has precisely the cross-section of the
Atiyah--Hitchin end.

\subsection{A radial function on the compact core}\label{sec:core-function}

We need a smooth radial \(\Phi\) on \(M_2^0\) equal to \(s^2\) near infinity and satisfying
\begin{equation}\label{phi}
\begin{aligned}
 d\nabla^2\Phi+\vartheta(\Delta\Phi)k_A&\ge c_1 k_A,& \Delta\Phi&\ge c_1,\\
 |\dif\Phi|&\le C_1(1+t),&|\nabla^2\Phi|&\le C_1.
\end{aligned}
\end{equation}
All operations here use \(k_A\). The Laplacian bound follows by taking a
four-dimensional trace and decreasing \(c_1\).

Near the singular orbit start with \(t^2\). Its Hessian there is twice the projection
onto the normal plane, so the two normal and two tangential entries of the first
tensor in \eqref{phi} are \(2d+4\vartheta\) and \(4\vartheta\), respectively. They
stay positive on a tubular neighborhood. At infinity use \(s^2\). In the horizontal
and vertical unit frame for \(k_-\), apply \eqref{hessian-k} to \(H=F_-\) and the
function \(s^2\). If \(\xi=X/s\), the entries are
\[
 \begin{aligned}
 (\nabla^2_{k_-} s^2)_{ij}
 &=\frac{2}{F_-}\delta_{ij}
     +\frac{2}{s F_-^2}(\delta_{ij}-2\xi_i\xi_j),\\
 (\nabla^2_{k_-} s^2)_{44}&=-\frac{2}{s F_-^2},\qquad
 (\nabla^2_{k_-} s^2)_{i4}=0.
 \end{aligned}
\]
Here \(\dif F_-=2\,\dif s/s^2\), so the exterior product in the mixed term vanishes.
Passing to \(k_A\) changes the Hessian by \(O((1+s)e^{-cs})\) by \eqref{AH}. Its four
eigenvalues thus tend to \(2,2,2,0\). The limiting smallest eigenvalue of the first
tensor in \eqref{phi} is \(6\vartheta>0\). Also \(t\asymp s\) and \(|\dif(s^2)|=O(s)\) there.

On the principal region write \(H_t,\mu_t\) for the trace and least eigenvalue of the
tangential restriction of \(\nabla^2t\). If \(P=\Phi'(t)>0\), then
\[
 \nabla^2\Phi=P'\dif t^2+P\nabla^2t,\qquad \Delta\Phi=P'+H_tP.
\]
The radial and least tangential entries in \eqref{phi} are
\((d+\vartheta)P'+\vartheta H_tP\) and \(\vartheta P'+(\vartheta H_t+d\mu_t)P\).
Both are positive precisely when
\begin{equation}\label{logphi}
 (\log P)'>\max\left\{-\frac{\vartheta H_t}{d+\vartheta},
                 -H_t-\frac{d\mu_t}{\vartheta}\right\}.
\end{equation}
The right side is continuous on compact subintervals. Near zero \(1/t\) satisfies
\eqref{logphi}, and near infinity so does \((\log((s^2)'))'\), with derivatives taken
in \(t\). Choose a constant larger than the maximum over an intervening compact
interval overlapping both regions. Smooth convex combinations on the two overlaps
give a function \(b(t)\) satisfying the inequality everywhere and agreeing with the
indicated functions at the ends. Fix \(t_0\) in the outer region beyond both overlaps and put
\[
 P(t)=(s^2)'(t_0)\exp\left(\int_{t_0}^t b(u)\,\dif u\right),\qquad
 \Phi(t)=s(t_0)^2+\int_{t_0}^t P(u)\,\dif u.
\]
Then \(\Phi=s^2\) on the outer region beyond the overlaps and \(\Phi=c_2t^2+c_3\),
\(c_2>0\), near the singular orbit. It is smooth across that orbit. Compactness on
the remaining interval proves \eqref{phi}.

\subsection{Conformal deformation and gluing}\label{sec:gluing}

On \(M_2^0\times Z^m\) define the Ricci-flat product
\[
 K_A=e^{-2mc_W/d}\frac{D^2}{C_N}k_A+e^{4c_W/d}g_Z,\qquad D=2\nu.
\]
Set
\begin{equation}\label{coremetric}
 \lambda_A=\frac{\nu\kappa D^2}{4 C_N^2}\asymp\nu^3,\quad
 u_A=c_u+\lambda_A\Phi,\quad z_A=\frac{2u_A}{d},\quad g_A=e^{-2z_A}K_A.
\end{equation}
On the gluing annulus \(s=C_Nr/D\asymp b_N/\nu\), so \(u_A=c_u+\nu\kappa r^2/4\)
exactly. The conformal formula in dimension \(n\), with derivatives taken in \(K_A\), gives
\begin{equation}\label{corepinch}
\begin{aligned}
 \Ric_{g_A}-eR_{g_A}g_A
    ={}&d\nabla^2z_A+\vartheta(\Delta z_A)K_A\\
       &+d\,\dif z_A\otimes\dif z_A-d(1-(n-1)e)|\dif z_A|^2K_A.
\end{aligned}
\end{equation}
Indeed the trace of the linear part of \(\Ric_{g_A}\) in \(K_A\) is \(2(n-1)\Delta
z_A\), and the quadratic trace is \(-d(n-1)|\dif z_A|^2\).

Divide \(K_A\) by the constant \(e^{-2mc_W/d}D^2/C_N\) throughout the calculation.
This leaves the covariant tensor in \eqref{corepinch} unchanged and makes the first
factor \(k_A\). The linear part is bounded below by a positive multiple of
\(\lambda_A\) in the normalized product metric. On the first factor this is
\eqref{phi}, and on the torus it follows from \(\vartheta\Delta_{k_A}\Phi>0\). Since
\(1+t\le C(1+b_N/\nu)\) on the retained core, the quadratic terms have norm at most
\[
 C\lambda_A^2(1+b_N/\nu)^2=o(\lambda_A).
\]

Put \(\chi_A(q)=\cut(4q-3/2)\). This is zero for \(q\le5/8\), one for \(q\ge7/8\),
and takes values in \([0,1]\). On the annulus where the metrics are joined, replace
\(k_A\) in \(K_A\) by
\[
 k_{\mathrm{gl}}=k_A+\chi_A(r/b_N)(k_--k_A).
\]
Both tensors descend under the deck involution. The interpolation is positive
definite as a convex combination of positive definite forms. Since $\chi_A=0$ for
$q\le5/8$, the metric agrees with \(k_A\) before the annulus, where the model \(k_-\)
need not be defined. Since \(r/b_N=Ds/(C_N b_N)\), the product rule and \eqref{AH} give
\begin{equation}\label{eq:core-junction}
 \sum_{j=0}^2\left|(\nabla^{k_A})^j(k_{\mathrm{gl}}-k_A)\right|_{k_A}
 \le C\nu^{-B}e^{-c'b_N/\nu}.
\end{equation}
Here \(B\) is fixed. For \(h=k_{\mathrm{gl}}-k_A\) the connection difference is a
contraction of \(k_{\mathrm{gl}}^{-1}\) with \(\nabla h\). Its derivative and square
control the curvature change by \(C(|\nabla^2h|+|\nabla h|^2+|h|)\), using bounded
background curvature. The torus metric is constant in the product and the derivatives
of \(z_A\) are in the first factor. By \eqref{phi} the Hessian, Laplacian and squared
gradient terms in the conformal formula change by at most another fixed polynomial
times the same exponential. Here \(b_N/\nu=1/(4\nu)\). Thus \eqref{eq:core-junction}
bounds the change in \eqref{corepinch} by \(o(\lambda_A)\), and the strict inequality
persists. Equations \eqref{warping}, \eqref{sharedcollar} and \eqref{identify} give
exact equality on the outer open collar. Cut both pieces at \(r=15b_N/16\) and
identify their common section by \eqref{identify}, keeping the smaller radii on the
core and the larger ones on the exterior. The interval \(7b_N/8<r<b_N\) supplies a
common smooth product chart across that section, with the same metric on both sides.

The exterior base and the circle fibers are connected. Filling the ordinary centers,
taking the free quotient and attaching the connected core preserve connectedness. All
identifications are smooth on open overlaps and leave no boundary.

\subsection{Completeness, asymptotic volume ratio and global pinching}\label{sec:volume-positive}

Take \(N=24j^2\) sufficiently large for the preceding estimates.
Write \(A_N=1+4\nu\) and keep this metric fixed.
By \eqref{exactE} and \eqref{tailperturb}, uniformly at infinity,
\[
 H=\frac{A_N}r\bigl(1+O(r^{-2})\bigr),\qquad
 e^{-2u}=1+O(r^{-2}),\qquad e^{-mv}=1+O(r^{-1}).
\]
Fix a base point \(o\) in the compact core. For every point \(p\) at coordinate radius \(r\),
\begin{equation}\label{distanceB}
 d_g(o,p)=2\sqrt{A_Nr}+O(1).
\end{equation}
Fix \(r_*>4\) large. After its last crossing of that section, any curve from \(o\) to
\(p\) has length element bounded below by \(e^{-u-mv/2}\sqrt H\,|\dif r|\).
Integrating the uniform lower bound \(\sqrt{A_N/r}(1-C/r)\,|\dif r|\) gives the lower
estimate. For the reverse bound, horizontally lift a radial segment backwards from
\(p\) at constant torus coordinate to the section \(r_*\). Its endpoint on that
section is at uniformly bounded distance from \(o\) by compactness. The length of the
horizontal segment is
\[
 \int_{r_*}^r \sqrt{A_N/t}\bigl(1+O(t^{-1})\bigr)\,\dif t
     =2\sqrt{A_Nr}+O(1).
\]
This computation on the double cover projects to the quotient, with an error uniform
in direction. Every finite closed band is compact after the ordinary poles are filled
and the core attached. Hence \eqref{distanceB} gives completeness, and the manifold
is noncompact.

\step{Volume in dimension four.}
Suppose \(m=0\). Let \(\mathcal V(r)\) be the volume inside the coordinate section,
including the compact core. Before taking the quotient the volume form is
\(e^{-4u}H\,\dif^3x\,\dif\psi\) and the fiber period is \(4\pi\nu\). The free
involution halves the volume on the end, so
\[
\begin{aligned}
 \mathcal V(r)
 &=\tfrac12(4\pi\nu)(4\pi)\int_{r_*}^r
          A_Nt\bigl(1+O(t^{-2})\bigr)\,\dif t+O(1)\\
 &=4\pi^2\nu A_N r^2+O(\log r).
\end{aligned}
\]
By \eqref{distanceB}, a large metric ball of radius \(s\) contains the region inside
coordinate radius \((s-C)^2/(4A_N)\) and is contained in the region inside coordinate
radius \((s+C)^2/(4A_N)\). Thus
\[
 \AVR(g)=\lim_{r\to\infty}
 \frac{4\pi^2\nu A_Nr^2}{(\pi^2/2)(2\sqrt{A_Nr})^4}
 =\frac{\nu}{2A_N}=\frac1{2(N+4)}>0.
\]

\step{Choice of parameters and the infimum.}
Fix \(n,p\), then fix \(c_0\) in the node construction. The lower bounds in
\eqref{jump}, \eqref{Qmargin} and \eqref{phi} determine the required lower bound on
\(K_*\). With \(K_*\) fixed take one sufficiently large integer \(j\). The estimates
apply simultaneously to all the centers, both radial regions, the transition region
and the compact core. Since \(\mathcal P_e(\mathcal N)>0\) on the bundle and the same
strict inequality holds on the added sets, taking the trace gives \(\Ric_g>eR_gg>0\)
everywhere. By \eqref{twoPowers} the infimum of \(\lambda_{\min}/R_g\) is \(e\),
approached at infinity.

For a prescribed \(0<e<C_n\), the choice
\[
 p=1+\frac{n-2}{2(1-2(n-1)e)}
\]
gives \(p>n/2\) and \(e_{n,p}=e\). Taking \(p=1+L(n-2)/2\) for integers \(L\ge2\)
gives the sequence \((1-1/L)C_n\) increasing to \(C_n\). For \(n=4,\ p=3\), the
matrix \(L_3\) is \(\diag(9,1,1,1)\). After division by its trace and reordering, this gives
\((1,1,1,9)/12\) at infinity. In particular \(\lambda_{\max}/R\to3/4\),
which rules out a uniform upper bound below \(1/2\).
This proves Theorem~\ref{examples}(2).\qed

\clearpage
\part{Missing sets and the exterior problem}
\section{Metric completions and incomplete examples}\label{missing}\runninghead{Metric completions}
The image of $M$ is open in its metric completion $X$.
Indeed a small closed coordinate ball is compact and its center
has positive distance from the complement. In particular $D$ is
closed. A completion of a length space is a length space. If $D$
has a compact neighborhood, $X$ is locally compact everywhere.
The Hopf--Rinow theorem for length spaces \cite[Theorem 2.5.28]{BBI}
implies that $X$ is proper, that is, every closed bounded set in $X$ is compact.
Conversely, in a locally compact $X$ a
bounded $D$ lies inside a compact closed ball.

\subsection{Cutting off the missing set}\label{sec:cut}
\begin{lemma}\label{cut}
Suppose $D$ has a compact neighborhood and $X$ is unbounded.
A compact smooth hypersurface in $M$ separates $D$ from infinity.
Each unbounded exterior component, with its inner section included,
is complete in its own length distance. Moreover, given a connected
such component $E$ and $p\in M$, one can enlarge $E$ by a compact
set in $M$ to a connected complete smooth region with compact smooth
boundary containing $p$ in its interior.
\end{lemma}
\begin{proof}
For $D\ne\varnothing$ take a smooth cutoff on $M$ between two
neighborhoods of $D$ with nested compact closures in $X$. Its transition occurs in a compact subset
of $M$. A regular level gives the required hypersurface. For
$D=\varnothing$ take the boundary of a small normal ball.
There are finitely many exterior components since the section is
compact and smooth. At least one component is unbounded. An intrinsic
Cauchy sequence in a closed exterior component converges in $X$,
and its limit belongs to that component, which stays away from $D$.
Interior balls and boundary half-balls give intrinsic convergence.

Choose a relatively compact connected smooth domain $U\subset M$
containing $p$, the entire inner section of $E$ and a point of
$E^\circ$. One obtains it by covering a compact set joined by
finitely many paths and taking a regular level of a cutoff.
The boundary of $E\cup\overline U$ consists of whole components
of $\partial U$ since $\partial E\subset U$. This union is closed
in $X$ and disjoint from $D$. The same Cauchy sequence argument applies.
\end{proof}

The pointwise Ricci inequalities restrict to this region with their
original constants. In particular we can retain an arbitrary point
where $R>0$, even for statements involving just one specified end.
In the converse direction the interior of a smooth region complete
up to its compact boundary has that region as length completion.
To verify the distance assertion, push curves slightly inwards in
a collar and let the displacement tend to zero. Their lengths
converge, and short segments return displaced interior endpoints to
the original endpoints. Thus the reduction preserves each individual
pinching constant. If a complete example has no missing points, a
small closed normal ball away from a positive scalar point can also
be deleted. The exterior is connected, since excursions through the
ball can be replaced by paths along nearby spheres.

In fact the argument with $E\cup\overline U$ only needs one
unbounded smooth exterior complete up to a compact inner section.
If such an exterior is given, completeness of the union follows
directly. A Cauchy sequence approaching $\overline U$ has a
convergent subsequence by compactness. Otherwise sufficiently short
connecting curves stay in $E$, where completeness applies. Thus
for each fixed coefficient the existence of counterexamples agrees
with the problem on complete regions with compact smooth boundary.
This observation concerns the pinching inequality and does not
identify the smooth type of the deleted ends.

For future use let $\rho$ be distance from the inner section of
a chosen end $E$. After moving the section outwards let $\rho'$ be
the new distance on the continuing component. A last crossing of
the new section gives $\rho'\le\rho$. The opposite inequality
$\rho\le\rho'+\sup_{\Sigma'}\rho$ follows from the triangle
inequality. Compact changes therefore preserve the end ratio.
A finite collection of unbounded components contributes the sum of
their ratios, since the discarded pieces have bounded volume on the
complete region. The existence of the limits under $\Ric\ge0$ on
the tail follows from the normal Jacobians in Section~\ref{sec:annular}.

\subsection{A Euclidean end at the critical constant}\label{ex}
We construct the example at $\varepsilon=C_n$ in Theorem~\ref{main}.
We first choose a metric on $S^n$ that is flat near one pole.
Let $m=n-1$. On the northern hemisphere of a sphere use the metric
\[
          \frac{dr^2}{1-r^2\tau(r)}+r^2g_{S^m},\qquad 0\le r<1 ,
\]
where $\tau$ is smooth, nondecreasing, zero on $[0,a]$ and one on
$[b,1)$, with $0<a<b<1$. It is Euclidean at the pole and agrees with
the round metric near the equator, where we add the round southern
hemisphere. In radial arclength $s$ we have $(dr/ds)^2=1-r^2\tau$.
The radial and tangential sectional curvatures are
\[
 A=-r''/r=\tau+r\tau'/2,\qquad B=(1-(r')^2)/r^2=\tau.
\]
They satisfy $A\ge B\ge0$. The Ricci eigenvalues are $mA$ and
$A+(m-1)B$, the latter with multiplicity $m$. Subtracting
$R/(2m)$ leaves $(m-1)(A-B/2)$ and $(m-1)B/2$, respectively.

In the flat polar ball and in $\R^n$ cut along identical small
closed Euclidean $(n-1)$-disks. Glue the two sides of the first
cut to the opposite sides of the second by the flat identifications.
Omit the common rim. Each seam is smooth on its interior, and the
resulting connected manifold has no boundary. The two
sheets are joined around the rim, with total normal angle $4\pi$.
The completion adds precisely this rim $S^{n-2}$. It is locally
compact there by the finite construction, and there is just one
Euclidean end. The spherical part has positive scalar curvature somewhere, and
$\AVR(E)=1$. The infimum of $\lambda_{\min}/R$ on the positive
set is precisely $C_n$. Indeed $\tau'/\tau$ is unbounded as one
approaches the first positive part of the transition, since
$\log \tau$ tends to $-\infty$ there. Thus $B/A$ tends to zero along
a sequence and the tangential ratio tends to $1/(2m)$.

For a neighborhood $U$ of $D$, define
\[
       \operatorname{Cap}_2(D,U)=\inf_f\int_{U\cap M}|\nabla f|^2\dd,
\]
where $f$ ranges over Lipschitz functions compactly supported in
$U$ and equal to one near $D$. This is the relative $2$-capacity
of $D$ in $U$.
In a fixed tube the volume element at distance $t$ from the rim
is bounded by $C t\,dt\,d\varphi\,dA_D$. A function equal to one
for $t\le h$, zero for $t\ge t_0$, and equal to
$\log(t_0/t)/\log(t_0/h)$ in between has Dirichlet energy at most
$C/\log(t_0/h)$. This proves zero relative $2$-capacity. The tube
may also shrink by taking $t_0\downarrow0$ and $h=t_0^2$.

\subsection{Bounded missing set without local compactness}\label{chain}
At $\varepsilon=1/n$, tracing \eqref{pin} forces $\Ric=Rg/n$.
The contracted Bianchi identity makes $R$ constant. In the nonzero
case write $\Ric=(n-1)kg$ with $k>0$. Then $d(x,D)\le\pi/\sqrt k$
for every $x$ if $D\ne\varnothing$. Indeed, otherwise take
$\pi/\sqrt k<L<L'<d(x,D)$. Multiply the length element by
$\max(1,(d(x,D)-L')/d(\cdot,D))$. This complete locally compact
length metric agrees with the original one on $B(x,L')$.
Indeed, since $d(\cdot,D)$ is $1$-Lipschitz, the length of a
curve approaching $D$ is bounded below by a positive multiple of
$\int_0^\delta dt/t$ for some $\delta>0$. A point at original distance $L$ exists by
continuity along a path. Short approximating curves stay inside
the unchanged ball, so a minimizing segment of length $L$ exists
there. The index form on parallel normal fields multiplied by
$\sin(\pi t/L)$ gives $L\le\pi/\sqrt k$, a contradiction.
Bounded $D$ would now imply bounded $X$. For $D=\varnothing$
the usual Myers argument applies.

Conversely, fix $0<e<1/n$. Let $\kappa_j=(1-\eta)^{j-1}$ for
a small fixed $\eta>0$, and $a_j=2^{-j-10}$. Use round $n$-spheres
of sectional curvatures $\kappa_j$. Near the north pole of sheet
$j$ place an outgoing disk of coordinate radius $a_j$ and on sheet
$j+1$ a matching incoming disk. On an intermediate sheet the two
centers are $8a_{j-1}$ apart on a great hypersphere, with disjoint
disk neighborhoods. In normalized stereographic coordinates at the
outgoing center the metric is $u_j^{-2}g_{\mathrm{eucl}}$ with
$u_j=1+\kappa_j|x|^2/4$. Replace $u_j$ there by
\[
 u=u_j+\tfrac14(\kappa_{j+1}-\kappa_j)|x|^2\chi(x/a_j)
\]
with $\chi=1$ on $B_2$ and zero outside $B_4$. The outgoing and
incoming disks now have isometric neighborhoods. Cross-glue the cuts
and omit their rims as above. Every remaining point has a smooth
neighborhood meeting at most two adjacent sheets. The countable
union is connected and second countable.

For $i=0,1,2$, the change in the $i$th derivative is at most
$C\eta\kappa_j a_j^{2-i}$. For Euclidean orthonormal $v_1,v_2$,
the conformal metric has sectional curvature
\[
 u\big(D^2u(v_1,v_1)+D^2u(v_2,v_2)\big)-|Du|^2.
\]
Consequently every sectional curvature on the modified sheet
differs from $\kappa_j$ by at most $C_0\eta\kappa_j$, uniformly
in $j$. Choose $\eta$ with $(1-C_0\eta)/(n(1+C_0\eta))>e$.
This proves \eqref{pin} with $R>0$ and coefficient $e$ everywhere.

Write $K_j$ for the $j$th rim. The seams and rims with index at
least $J$ have joint diameter at most $C\sum_{j\ge J-1}a_j$,
by joining consecutive disks and detouring around a rim if necessary.
They converge to one point $q$. On a finite set of cut sheets the
completed pieces are compact. A Cauchy sequence escaping every
finite set of sheets must approach the seams since changing sheets
requires crossing one. Thus
$D=\{q\}\cup\bigcup_j K_j$ is compact.
The south poles have distances at least
$\pi/\sqrt{\kappa_j}-O(a_{j-1})$ from the nearest seams, so the
diameter is infinite. For any small fixed $s$, points at distance
$s$ from the northern region on successively later sheets are within
$2s$ of $q$ but pairwise at least $s$ apart. This proves failure of
local compactness at $q$ and completes the bounded-set assertion
of Theorem~\ref{main}.

If one requires only that $X$ be noncompact, the same construction
with $\kappa_j=1$ needs no metric change. The diameter is then
bounded and the south poles form an infinite uniformly separated
set. Thus $X$ is noncompact, $D$ is compact and the pinching
coefficient $1/n$ is attained by a nonflat metric.

\section{The contracted Bianchi identity and a local comparison}\label{common-ends}\runninghead{Local comparison}
Assume that $D$ is empty or has a compact neighborhood in $X$.
By Lemma~\ref{cut} we can restrict the metric to a region complete
up to a smooth compact inner boundary contained in $M$. In the
exterior estimates we also denote this region by $M$.
Use $\Delta=\diver\nabla$, and write $dV_g$ for the volume element.
If a metric satisfying \eqref{pin} has $R>0$ somewhere, then
$\varepsilon\le1/n$. In the exterior proof assume $\varepsilon>C_n$ and put $d=n-1$.
The contracted Bianchi identity
gives a divergence-free symmetric tensor
\begin{equation}\label{bianchi-tensor}
 P=\tfrac12Rg-\Ric,\quad q=\tr_gP=\tfrac{n-2}{2}R,\qquad
 \diver_g P=0.
\end{equation}
Tracing on the orthogonal complement of a unit vector $V$ shows that
$\varepsilon R\le\Ric(V,V)\le(1-d\varepsilon)R$. Thus
\begin{equation}\label{origcone}
 \alpha qg\le P\le\beta qg,\qquad
 \alpha=\frac{2d\varepsilon-1}{n-2}=1-d\beta>0,\qquad
 \beta=\frac{1-2\varepsilon}{n-2}<\frac1d.
\end{equation}
In particular, $P\le C_\varepsilon\Ric$. We identify tensors with
endomorphisms or raise their indices using $g$ whenever contracting them.

\begin{lemma}[Radial comparison]\label{radial}
Let $P$ be a smooth divergence-free symmetric tensor, with
$b\mu g\le P\le C\mu g$ and $\tr P=a\mu$ for a smooth $\mu\ge0$
and constants $a,b,C>0$. On a sufficiently small normal ball put
$M_x(s)=\int_{B_s(x)}\mu\,dV_g$. Then
\begin{equation}\label{ballmass}
 \frac{a}{2C} M_x(s)\le s M'_x(s)\le \frac{2a}{b}M_x(s).
\end{equation}
If $P$ is nonzero on a connected manifold, every interior ball has
positive mass and $\mu$ has finite order at each of its zeros.
\end{lemma}
\begin{proof}
For $F=d_x^2/2$ the Hessian lies between $g/2$ and $2g$ on small
normal balls. Integrate $\diver(P\nabla F)=P:\Hess F$.
The flux is between $bs M'_x(s)$ and $Cs M'_x(s)$.
The upper differential bound propagates zero mass to larger normal
balls and then along a chain of such balls. The same inequality,
integrated inwards from a positive radius, gives a polynomial lower
bound, excluding an infinite-order zero. The radii are locally uniform.
\end{proof}
For $P=Rg/2-\Ric$ and $\mu=R$, we may take
$b=(n-1)\varepsilon-1/2$. If the largest Ricci eigenvalue has multiplicity at least
two, then $2\lambda_{\max}+(n-2)\varepsilon R\le R$ gives instead
$b=(n-2)\varepsilon/2$ for every $\varepsilon>0$.
We use $S=P$ except in a collar of the inner boundary. To prove
Theorem~\ref{main} we need a tensor whose trace is strictly positive
there. Theorem~\ref{thm:auxiliary-collar} gives such a modification
and preserves the divergence equation. We then solve the boundary
value problem in Proposition~\ref{inverse}. If $P\not\equiv0$, the
resulting potential gives a lower bound \eqref{loglower} that
contradicts the upper bound obtained from \eqref{pressure}.

\section{A divergence-free tensor with positive trace near the boundary}\runninghead{A modification near the boundary}
\label{sec:auxiliary-stress-collar}

We modify the tensor in \eqref{bianchi-tensor} in a compact collar of an interior
separating hypersurface. In the coordinate calculations below symmetric tensors are
written with
both indices raised.

\begin{theorem}
\label{thm:auxiliary-collar}
Let $P$ be a nonzero smooth symmetric contravariant tensor on a connected
smooth $n$-manifold ($n\ge3$), and suppose
\begin{equation}\label{eq:aux-original-cone}
 \operatorname{div}_gP=0,\qquad \rho=\operatorname{tr}_gP\ge0,
 \qquad \alpha\rho g^{-1}\le P\le\beta\rho g^{-1},
 \qquad \alpha>0,\quad\beta<\frac1{n-1}.
\end{equation}
Let $\Sigma$ be a smooth compact separating hypersurface in the interior.
Thus the original $P$ and $g$ are defined on both sides of $\Sigma$.
On either chosen exterior side, and for any
$0<\alpha_*<\alpha$ and $\beta<\beta_*<1/(n-1)$, there exists a symmetric
tensor $\widehat P$ satisfying all of the following conditions.
\begin{enumerate}
 \item $\widehat P$ is continuous and locally bounded everywhere, and
 smooth on an open collar of $\Sigma$.
 \item $\operatorname{div}_g\widehat P=0$ distributionally.
 \item $\widehat P=P$ outside a compact collar of $\Sigma$.
 \item with $\widehat\rho=\operatorname{tr}_g\widehat P$,
 \[
  \widehat\rho\ge0,\qquad
  \alpha_*\widehat\rho g^{-1}\le\widehat P
       \le\beta_*\widehat\rho g^{-1}.
 \]
 \item $\widehat\rho>0$ everywhere on $\Sigma$.
\end{enumerate}
\end{theorem}

Taking the trace of \eqref{eq:aux-original-cone} where $\rho>0$
gives $\alpha_*<\alpha\le1/n\le\beta<\beta_*$. We first estimate
tangential averages of $\rho$ near its zeros. We then correct the
divergence of the averaged tensor by solving two ordinary
differential equations along the normal geodesics.

\subsection{Tangential averages of the trace}

By Lemma~\ref{radial} with $\mu=\rho$, some derivative of finite
order of $\rho$ is nonzero at each zero. Thus at every point
at least one of $P,\nabla P,\ldots$ is nonzero. In local coordinates
the same holds for the tensor density $A^{ij}=JP^{ij}$, where
$J=\sqrt{\det g}$.
Fix a compact reference collar inside a slightly larger compact interior
neighborhood. Compactness gives an integer $N\ge3$ and $c_0>0$ such that
\begin{equation}\label{eq:aux-uniform-jet}
 \sum_{k=0}^N|\nabla^kP(p)|\ge c_0,\qquad
 J_N(p,r):=\sum_{k=0}^N r^k|\nabla^kP(p)|\ge c_0r^N
 \quad(0<r\le1).
\end{equation}
The analogous sums of coordinate derivatives are uniformly equivalent to $J_N$ in the
fixed finite atlas. The factors $r^k$ absorb lower-order connection terms.

\begin{lemma}
\label{lem:aux-polynomial-plane}
A nonzero symmetric matrix-valued polynomial $Q$ on $\mathbb R^n$ satisfying
\[
 \operatorname{div}Q=0,\qquad q:=\operatorname{tr}Q\ge0,
 \qquad \alpha qI\le Q\le CqI,\qquad\alpha>0,
\]
cannot have $q=0$ on an open subset of a hyperplane.
\end{lemma}
\begin{proof}
Take the hyperplane to be $\{z_n=0\}$. Polynomial uniqueness gives
$q(z',0)=0$ everywhere. The largest power of $z_n$ dividing $q$ is even,
say $q=z_n^{2k}q_0$, $k\ge1$, since nonnegativity on both sides excludes an odd
power, and $q_0(z',0)$ is not identically zero. The bound $|Q|\le Cq$
forces every component to be divisible by $z_n^{2k}$. Write
$Q=z_n^{2k}T$. The cone inequality extends to $T$ on the hyperplane.
Conservation gives
\[
 2kT^{in}+z_n\partial_jT^{ij}=0.
\]
Thus $T^{nn}(z',0)=0$, whereas
$T^{nn}(z',0)\ge\alpha q_0(z',0)$. This contradicts the choice of the
maximal power.
\end{proof}

Choose Gaussian collar charts $(x,t)$, with tangential coordinates
$x\in\mathbb R^{n-1}$ transported along normal lines. Choose a smooth radial,
radially nonincreasing kernel $w\ge0$, supported in the unit ball, positive
inside it, and with integral one. For example, normalize
$\exp[-1/(1-|y|^2)]$ inside the ball and extend by zero. In each
chart $i$ restrict $x$ to a relatively compact open subset, choosing
these subsets to cover the collar. For $p=(x,t)$ in this subset put
\[
 A_{i,r}(p)=\int_{\mathbb R^{n-1}}\rho(x+ry,t)w(y)\,dy.
\]

\begin{lemma}
\label{lem:aux-tangent-jets}
There exist constants $c,C>0$ independent of the chart and of $p$
such that, for all sufficiently small $r>0$,
\begin{equation}\label{eq:aux-average-jet}
 cJ_N(p,r)\le A_{i,r}(p)\le CJ_N(p,r).
\end{equation}
Let $\chi_i$ be a fixed nonnegative tangential partition of unity, and set
$W_r=\sum_i\chi_iA_{i,r}$. For $r\le\ell\le \ell_0$ and $0\le j\le3$,
\begin{equation}\label{eq:aux-derivative-growth}
 \sum_{k=0}^j\sup_{B(p,C_0\ell)}|\nabla^kP|
       \le C W_r(p)r^{-N}\ell^{N-j}.
\end{equation}
The fixed constant $C_0$ may be prescribed in advance by shrinking $\ell_0$.
\end{lemma}
\begin{proof}
Taylor's formula and \eqref{eq:aux-uniform-jet} give the upper bound.
If the lower bound failed, we could choose a single chart $i$,
points $p_j$ and radii $r_j\downarrow0$ with
$A_{i,r_j}(p_j)/J_N(p_j,r_j)\to0$. Pass to a subsequence on which
the centers converge. Write $z=(y-p_j)/r_j$ in local coordinates
$y$ and divide the Taylor polynomial of $A$ of degree $N$ at $p_j$
by $J_N(p_j,r_j)$. The coefficients are bounded and, after passing
to a further subsequence, converge. At least one limit is nonzero
by the equivalence of the two derivative sums in \eqref{eq:aux-uniform-jet}.
On each fixed ball in the $z$ coordinates the normalized remainder is
\[
 O\!\left(\frac{r_j^{N+1}}{J_N(p_j,r_j)}\right)=O(r_j).
\]
Polarization of the symmetric derivatives shows that the limiting
matrix polynomial $Q$ is nonzero. The rescaled metric converges to a
constant metric, which can be normalized to the Euclidean metric. The
connection term in the scaled conservation law is $O(r_j)$, so
$\operatorname{div}Q=0$. The strict cone passes to the limit globally.
The averaged slices tend to a hyperplane, and the vanishing normalized
average makes $\operatorname{tr}Q$ vanish on its open unit disk. This
contradicts Lemma~\ref{lem:aux-polynomial-plane}.

Summation with $\chi_i$ gives $cJ_N\le W_r\le CJ_N$, even for averages
from charts that enter through derivatives of the partition. In
particular $W_r>0$. For \eqref{eq:aux-derivative-growth}, Taylor-expand
each derivative at $p$ through order $N$. For $k\ge j$,
\[
 \ell^{k-j}|\nabla^kP(p)|
 \le \ell^{N-j}r^{-N}\bigl(r^k|\nabla^kP(p)|\bigr),
 \qquad r\le\ell.
\]
The remainder $O(\ell^{N+1-j})$ is absorbed using $J_N\ge c_0r^N$.
Lower derivatives obey the same bound since $\ell\le1$. Coordinate and
density derivatives add only derivatives of lower order with fixed bounded coefficients.
\end{proof}

The assumption that $\Sigma$ lies in the interior allows the balls
used in Taylor's formula to meet both sides of $\Sigma$.

\subsection{Tangential smoothing and the divergence equation}\label{sec:smoothing}

Fix Gaussian coordinates on a collar with
\[
 g=dt^2+g_t,\qquad 0\le t\le h_0,
\]
and a finite tangential atlas and partition $\chi_i$, independent of $t$.
Each $\operatorname{supp}\chi_i$ is compactly contained in its chart.
Choose all smoothing radii less than half the minimum coordinate distance of these
supports to the edges of their charts.
The final width $h\le h_0$ will be selected later.

In one chart put $X^{ab}=\sqrt{\det g}\,P^{ab}$, so $\operatorname{div}_g P=0$ reads
\begin{equation}\label{eq:aux-density-div}
 \partial_bX^{ab}=-\Gamma^a_{bc}X^{bc}.
\end{equation}
For a smoothing radius $\delta=\delta(t)>0$ write, locally,
\[
 p=\delta',\quad q=\delta'',\quad
 F_y(x,t)=(x+\delta(t)y,t),\quad
 L_y=\begin{pmatrix}I_{n-1}&-py\\0&1\end{pmatrix}.
\]
Identifying a radial function with its radial profile and putting $\nu=0$ outside the
unit ball, we have, for $0\le r\le1$,
\[
 \nu(r)=\int_r^1s w(s)\,ds,\qquad
 \nabla_y\nu=-yw,\qquad 0\le\nu\le\frac12w.
\]
The last inequality follows from radial monotonicity. Set
\begin{align}
 \mathcal T_\delta X
 &=\int L_yX(F_y)L_y^{\mathsf T}w(y)\,dy
   +\delta q\left[\int X^{tt}(F_y)\nu(y)\,dy\right]
       \begin{pmatrix}I_{n-1}&0\\0&0\end{pmatrix},
       \label{eq:aux-density-operator}\\
 \mathcal V_\delta f&=\int L_yf(F_y)w(y)\,dy.
       \nonumber
\end{align}
Write $(\operatorname{Div}X)^a=\partial_b X^{ab}$ for Euclidean
divergence. For every smooth symmetric matrix field $X$ we have
\begin{equation}\label{eq:aux-exact-div-identity}
 \operatorname{Div}(\mathcal T_\delta X)
        =\mathcal V_\delta(\operatorname{Div}X).
\end{equation}
Indeed, write $X=\left(\begin{smallmatrix}A&b\\ b^{\mathsf T}&c\end{smallmatrix}\right)$ and
$f=(f_T,f_t)=\operatorname{Div}X$, with tangential part $f_T$ and normal part $f_t$. Differentiating the first
integral in \eqref{eq:aux-density-operator} gives tangential divergence
\[
 \int\bigl[f_T-pyf_t-qyc\bigr](F_y)w(y)\,dy
\]
and normal divergence $\int f_t(F_y)w(y)\,dy$. Integration by parts gives
$\int yc(F_y)w=\delta\nabla_x\int c(F_y)\nu$, so the
tangential correction cancels the remaining $q$ term. No derivative
$q'$ occurs, since the correction has no normal column.

Divide $\mathcal T_\delta X$ by $\sqrt{\det g}$ at the evaluation point,
obtaining a local tensor $P_i^0$, and set
\begin{equation}\label{eq:aux-patch}
 P^0=\sum_i\chi_iP_i^0,\qquad F=\operatorname{div}_gP^0.
\end{equation}
Since $\chi_i$ has compact support in its chart, $\chi_iP_i^0$
extends smoothly by zero in the tangential directions.

Write $\Gamma X$ for contraction as in \eqref{eq:aux-density-div}.
In one chart the divergence density of $P_i^0$ is exactly
\begin{equation}\label{eq:aux-connection-commutator}
 \Gamma(x)\mathcal T_\delta X
       -\mathcal V_\delta(\Gamma X).
\end{equation}

\subsection{Estimates for the divergence and the eigenvalues}

Let $U_j$ be the supremum of $\sum_{k=0}^j|\nabla^k P|$ over
the points $F_y(x,t)$ in the integrals and the segments joining them
to $(x,t)$ in each chart. We may enlarge this set when taking the
supremum. All derivatives of the metric and the partition functions
are bounded on the fixed collar. From \eqref{eq:aux-connection-commutator}
we obtain
\begin{align}
 |F|&\le C\sum_{j=0}^2a_jU_j,
 &|\nabla_\Sigma F|&\le C\sum_{j=0}^2a_jU_{j+1},
       \label{eq:aux-forcing-bounds}\\
 a_0&=\delta'^2+|\delta\delta''|,
 &a_1&=\delta|\delta'|,\qquad a_2=\delta^2.
       \nonumber
\end{align}
To verify \eqref{eq:aux-forcing-bounds}, put $M_y=L_y-I$ and
group the terms of \eqref{eq:aux-connection-commutator} as follows.
\begin{enumerate}
\item The term $\int[\Gamma(x)-\Gamma(F_y)]X(F_y)w\,dy$ is
 $O(\delta^2 U_2)$ since the linear term of the Taylor expansion
 is odd in $y$.
 \item In the terms linear in $M_y$ the constant coefficients
 multiply odd functions. Their integrals are $O(\delta|\delta'|U_1)$.
 \item The quadratic term in $M_y$ is $O(\delta'^2U_0)$.
 \item The additional tangential block is
 $O(|\delta\delta''|U_0)$.
\end{enumerate}
The same expansion gives $|P_i^0-P|\le C\sum_{j=0}^2a_jU_j$.
Since $\sum_i d\chi_i=0$, the partition error is
\[
 \sum_i d\chi_i\mathbin{\lrcorner}(P_i^0-P),
\]
with the same orders. A tangential derivative raises $U_j$ to $U_{j+1}$.

To estimate the eigenvalues of $P^0$ we compare its trace with the tangential average. Let
$W=W_\delta(p)=\sum_i\chi_iA_{i,\delta}(p)$. There is a tensor $V(p)$
with trace $W$ in the original cone, such that
\begin{equation}\label{eq:aux-precone}
 \begin{split}
 |P^0-V|&\le
 C\bigl(\delta+|\delta'|+\delta'^2+|\delta\delta''|\bigr)W,\\
 &\alpha WI\le V\le\beta WI.
 \end{split}
\end{equation}
To see this, identify sampled tangent spaces with $T_pM$ by isometries
which differ from chart identifications by $O(\delta)$. Average their
transported tensors with the positive density ratios. This preserves
the convex spectral cone, and its trace differs from $W$ by $O(\delta W)$.
Rescaling to trace $W$ changes the average by $O(\delta W)$.
Conjugation by $L_y$ contributes $O((|\delta'|+\delta'^2)W)$,
and $\nu\le w/2$ bounds the additional tangential block by
$O(|\delta\delta''|W)$. Summing with the weights $\chi_i$ proves
\eqref{eq:aux-precone}.

\subsection{Choice of the smoothing radius}

Choose $\sigma=1/(4N)$ and set $f(\tau)=\tau^{1+\sigma}$ for $\tau>0$. Then
\[
 |f'|\le C\tau^\sigma,\qquad |ff''|\le C\tau^{2\sigma}.
\]
For an amplitude $\vartheta>0$ and width $h\le h_0$, set
\begin{equation}\label{eq:aux-taper}
 \tau=\frac{h-t}{h},\qquad
 \delta(t)=\vartheta h f(\tau)\quad(0\le t<h),
 \qquad \delta(t)=0\quad(t\ge h).
\end{equation}
The radius is smooth and positive near $\Sigma$, but only $C^{1,\sigma}$ at
the outer edge. Its relevant bounds are
\begin{equation}\label{eq:aux-taper-bounds}
 \delta\asymp\vartheta h\tau^{1+\sigma},\qquad
 |\delta'|\le C\vartheta\tau^\sigma,\qquad
 |\delta\delta''|\le C\vartheta^2\tau^{2\sigma}.
\end{equation}
Choose $\vartheta$ sufficiently small that $\delta(t)\le h-t$.

Fix a point $p=(x,t)$ and write
\[
 \ell=h-t=h\tau,\qquad r=\delta(t),\qquad W=W_r(p).
\]
Every point used to compute $U_j$ along the normal geodesic at height
$s\in[t,h]$ lies in $B(p,C\ell)$ because both $s-t$ and $\delta(s)$ are bounded
by fixed multiples of $\ell$. Lemma~\ref{lem:aux-tangent-jets} therefore gives, uniformly for $t\le s\le h$,
\begin{equation}\label{eq:aux-whole-column}
 U_j(s)\le CW r^{-N}\ell^{N-j}
       \le CW\vartheta^{-N}h^{-j}\tau^{-j-\sigma N},
       \qquad 0\le j\le3.
\end{equation}

For $\tau_s=(h-s)/h$ the coefficients in \eqref{eq:aux-forcing-bounds} satisfy
\[
 a_j(s)\le C\vartheta^2h^j\tau_s^{j+2\sigma},
 \qquad j=0,1,2.
\]
Integrating this against \eqref{eq:aux-whole-column} gives
\begin{align}
 \int_t^h a_j(s)U_j(s)\,ds
   &\le CW\vartheta^{2-N}h\tau^\gamma,
       \label{eq:aux-one-volterra}\\
 \ell\int_t^h a_j(s)U_{j+1}(s)\,ds
   &\le CW\vartheta^{2-N}h\tau^\gamma,
       \label{eq:aux-two-volterra}\\
 \gamma&=1-\sigma(N-2)>0.\nonumber
\end{align}
For example, the first integral has the factor
\[
 \tau^{-j-\sigma N}\int_0^\tau s^{j+2\sigma}\,ds
       =\frac{\tau^{1-\sigma(N-2)}}{j+2\sigma+1}.
\]
In \eqref{eq:aux-two-volterra} the extra derivative contributes
a factor $\ell^{-1}$ in \eqref{eq:aux-whole-column}, which cancels
the factor $\ell$ on the left.

\subsection{Solving the divergence equation along normal geodesics}\label{sec:normal-correction}

Use capital indices for tangential coordinates. Set $Q^{AB}=0$ and write
$v^A=Q^{tA}$ and $z=Q^{tt}$. If $S^A_B=\tfrac12g_t^{AC}\partial_t(g_t)_{CB}$
is the shape operator and
$H=\operatorname{tr}S$, the equation
$\operatorname{div}_gQ=-F$ is the triangular system
\begin{align}
 \partial_tv^A+Hv^A+2S^A_Bv^B&=-F^A,
       \label{eq:aux-tangent-ode}\\
 \partial_tz+Hz&=-F^t-\operatorname{div}_{g_t}v,
       \label{eq:aux-normal-ode}
\end{align}
with terminal conditions $v(h)=z(h)=0$.
The first equation contains no $z$ because
$\Gamma^A_{tt}=\Gamma^t_{tA}=\Gamma^t_{tt}=0$.
Write $F=\sum_k\chi_k F$. In chart $k$ solve
\eqref{eq:aux-tangent-ode} and \eqref{eq:aux-normal-ode} with
source $\chi_k F$. Off the tangential support of $\chi_k F$,
the first equation and its terminal condition give $v=0$.
Thus $\operatorname{div}_{g_t}v=0$ there, and the second equation
gives $z=0$. The resulting tensor $Q_k$ extends by zero in the
tangential directions. Since $\operatorname{div}_gQ_k=-\chi_k F$,
the sum $Q=\sum_kQ_k$ satisfies $\operatorname{div}_gQ=-F$.
The derivatives of $\chi_k$ in the estimates below multiply only
derivatives of $P$ already included in $U_j$.

Fundamental-matrix estimates, together with their tangential derivatives
on the fixed reference collar, give
\begin{align*}
 |v(t)|&\le C\int_t^h|F(s)|\,ds,\\
 |\nabla_\Sigma v(t)|
   &\le C\int_t^h\bigl(|\nabla_\Sigma F(s)|+|F(s)|\bigr)\,ds,\\
 |z(t)|&\le C\int_t^h|F(s)|\,ds
   +C\int_t^h(s-t)\bigl(|\nabla_\Sigma F(s)|+|F(s)|\bigr)\,ds.
\end{align*}
The factor $s-t$ in the last line follows from the identity
$\int_t^h\int_s^h G(v)\,dv\,ds=\int_t^h(v-t)G(v)\,dv$.
Since \eqref{eq:aux-tangent-ode} is independent of $z$, one
tangential differentiation suffices. Combining these inequalities
with \eqref{eq:aux-forcing-bounds}, \eqref{eq:aux-one-volterra}
and \eqref{eq:aux-two-volterra} yields
\begin{equation}\label{eq:aux-relative-repair}
 |Q(p)|\le C\vartheta^{2-N}h\tau^\gamma W_{\delta(t)}(p),
 \qquad\gamma>0.
\end{equation}
The bound holds also where $P$ vanishes.

\subsection{Proof of Theorem~\ref{thm:auxiliary-collar}}

Set $\widehat P=P^0+Q$ for $t<h$ and $\widehat P=P$ for $t\ge h$.
First choose $\vartheta$ small enough to absorb the
$O(\vartheta+\vartheta^2)$ cone error in \eqref{eq:aux-precone}. Then
choose $h$ small enough to absorb both the $O(\vartheta h)$ metric error
and the $C\vartheta^{2-N}h$ error in \eqref{eq:aux-relative-repair}.

Indeed, if
$\alpha WI\le V\le\beta WI$, $\operatorname{tr}V=W$, and $|E|\le eW$, then
in dimension $n$
\[
 (\alpha-e)WI\le V+E\le(\beta+e)WI,\qquad
 (1-\sqrt n\,e)W\le\operatorname{tr}(V+E)\le(1+\sqrt n\,e)W.
\]
For $e>0$ sufficiently small we have
\[
 \frac{\alpha-e}{1+\sqrt n\,e}\ge\alpha_*,
 \qquad \frac{\beta+e}{1-\sqrt n\,e}\le\beta_*.
\]
Apply this estimate with $E=\widehat P-V$ and use \eqref{eq:aux-precone} and
\eqref{eq:aux-relative-repair}. Since $W_\delta>0$ whenever
$\delta>0$, its trace is positive throughout the open modified collar,
in particular at every boundary point.

As $t\uparrow h$, the quantities $\delta$, $\delta'$, and
$\delta\delta''$ tend to zero. The explicit local formulas imply
$P^0\to P$ uniformly, and the ODE estimates imply $Q\to0$ uniformly.
Thus $\widehat P$ is continuous at $t=h$. Its divergence is zero on
each side and its normal contraction matches continuously, so no
hypersurface measure occurs in the distributional divergence. Indeed, integration on
$t<h-\eta$ and $t>h+\eta$ gives opposite
interface terms. Both flux densities tend to $P(\nu,\cdot)$
as $\eta\downarrow0$.

To check smoothness up to $t=0$, write $m=4N$ and
$u=\tau^{1/m}$, so $t=h(1-u^m)$. The coefficients of
\eqref{eq:aux-density-operator} depend on
\[
 \delta=\vartheta h u^{m+1},\qquad
 \delta'=-\vartheta(1+1/m)u,\qquad
 \delta\delta''=\vartheta^2(1+1/m)u^2/m.
\]
They extend smoothly to signed $u$. After multiplication by
$dt/du=-hm u^{m-1}$, equation \eqref{eq:aux-tangent-ode}
is a smooth linear equation through $u=0$. Its solution depends
smoothly on the tangential variables, so its divergence gives a
smooth term in \eqref{eq:aux-normal-ode}. Uniqueness identifies
both solutions with the original ones for $u\ge0$. The inverse
change of variables is smooth for $t<h$. At $t=h$, the normal
derivative of $\delta\delta''=O(\tau^{2\sigma})$ may be unbounded.
Continuity there suffices for the distributional divergence identity
and for Green's formula \eqref{aux-index-green}.\qed

\section{Two boundary value problems on an exterior region}\label{solver}\runninghead{Boundary value problems}

If $\Ric\not\equiv0$, choose a complete exterior $E$ as in
Lemma~\ref{cut}, with a nonempty compact smooth inner section
$\Sigma$ admitting a two-sided collar inside the original manifold.
Lemma~\ref{radial} shows that $\{q>0\}$ meets every
interior ball. Thus $\Ric\ge c g$ on some smaller ball. Use
Theorem~\ref{thm:auxiliary-collar} on $E$, and denote its corrected
tensor by $S$ and its trace by $\rho$. They agree with $P,q$ off a compact
set. The zero set of $\rho$ has measure zero. Indeed, at every interior
zero of $q$, Lemma~\ref{radial} gives a first nonzero derivative
of finite order. A derivative of one order less then vanishes there
and has nonzero gradient. Countably many coordinate charts and
multi-indices cover the zero set by regular hypersurface patches.
In the open modified collar $\rho>0$ and the outer hypersurface has
measure zero.
Let $C_c^\infty(\overline E)$ denote smooth functions up to the
boundary with compact support, and let $\E$ be their completion
in the norm
\begin{equation}\label{exterior-energy}
 \|u\|_{\E}^2=\int_E|\Hess_g u|^2\dd+
             \int_E\Ric_g(\nabla u,\nabla u)\dd.
\end{equation}
Let $\nu$ be the outward unit normal and put $a=S/\rho$ on
$\{\rho>0\}$ and $a=g^{-1}/n$ elsewhere. Denote by $\E_0$ and
$\E_1$ the closures in $\E$ of the functions satisfying
$\partial_\nu u=0$ and $a(\nu,du)=0$, respectively. We use $g$
to identify vectors and covectors. A colon denotes full contraction,
so $a:\Hess u=a^{ij}\nabla_i\nabla_j u$.
\begin{proposition}\label{inverse}
The operators $-\Delta:\E_0\to L^2(E)$ and
$-a:\Hess:\E_1\to L^2(E)$ are bounded isomorphisms.
For every $z\in C_c^\infty(\overline E)$ we have
\begin{equation}\label{energybound}
 \int_E\rho^2 z^2\dd\le C\B(z,z),\qquad
 \B(z,z):=\int_E S(dz,dz)\dd\le C\|z\|_{\E}^2.
\end{equation}
Each element of $\E$ has a canonical $H^2_{\mathrm{loc}}$ representative
and defines an element of the completion of $C_c^\infty(\overline E)$
in the norm $\B(z,z)^{1/2}$.
\end{proposition}
\begin{proof}

All integrals are over $E$ unless otherwise indicated. We identify
symmetric tensors with endomorphisms via $g$. For $0\le s\le1$ set
\[
                  a_s=(1-s)I/n+sa .
\]
These coefficients have trace one. Necessarily $\beta_*\ge1/n$,
and the eigenvalue upper bound gives the uniform lower bound
$1-(n-1)\beta_*>0$. Also
\[
 \left|a-\frac1n I\right|^2=|a|^2-\frac1n
       \le\beta_*-\frac1n=:\widehat\kappa^2,
 \qquad d_*:=\frac1n-\sqrt{\frac{n-1}{n}}\widehat\kappa>0.
\]
The same estimates hold for $a_s$. Near $\Sigma$ the trace $\rho$
has a positive lower bound by Theorem~\ref{thm:auxiliary-collar}
and compactness, so $a$ is smooth there.

\step{Local estimates in the energy norm.}
Fix a closed interior ball $B$ on which $\Ric\ge c g$ for some
$c>0$. For any compact $K$, take a connected
compact smooth domain $D$ containing $B\cup K\cup\Sigma$ in its
relative interior. One may take the component of a regular superlevel
of a smooth cutoff which equals one on a connected compact
neighborhood of those sets \cite[Theorem~6.10 and Proposition~5.47]{LeeSmooth}.
Write $|D|=\Vol_g(D)$ and $\bar F=|D|^{-1}\int_D F$.
For a smooth test with $\|u\|_{\E}\le1$ set $F=(1+|du|^2)^{1/2}$.
The Kato inequality applied to $(du,1)$ gives
$|dF|^2\le |\Hess u|^2$ in the interior, hence up to the boundary
by continuity. The mean Poincar\'e inequality on $D$
\cite[Section~5.8]{EvansPDE} gives
$\int_D|F-\bar F|^2\le P_D$. The inequalities
\[
 \int_B F^2\le |B|+c^{-1},\qquad
 |B|\,\bar F^2\le 2(|B|+c^{-1}+P_D)
\]
bound $\int_D F^2$ uniformly on the energy unit ball. Rescaling yields
$\int_K|du|^2\le C_K\|u\|_{\E}^2$, also when the seminorm vanishes
by applying the unit-ball bound to every multiple of $u$.
The covariant derivative of $du$ is already controlled by the
Hessian term in $\E$. Thus $du$ is locally controlled in $H^1$.
Fixing the mean of $u$ on $B$ gives local $H^2$ control modulo constants.

The same energy controls the auxiliary gradient form through
\begin{equation}\label{aux-index-gradient-bound}
 \int_E S(\nabla u,\nabla u)\,dV_g
       \le C_S\|u\|_{\mathcal E}^2.
\end{equation}
Outside the compact region where $S$ was modified, this follows
from \eqref{origcone} and $P\le C_\varepsilon\Ric$. On that region
use the local bound for $\|du\|_2$ and the continuity of $S$.
The estimate extends by density to $\E$.

\step{The conormal boundary condition.}
The tangential-gradient trace $Tu=\nabla_\Sigma(u|_\Sigma)$, obtained by restricting
$du$ and taking its tangential part, maps
$\mathcal E$ boundedly into $H^{1/2}(\Sigma)$ and compactly into
$L^2(\Sigma)$ \cite[\S2.2, (20), and Facts~5.4(i),(ii),(v)]{BaerBallmann}.
Let the superscript $T$ denote tangential projection and set
\[
 b_s=\frac{(a_s(\nu,\cdot))^T}{a_s(\nu,\nu)}.
\]
These fields are smooth on the boundary and continuous in $s$ in every
fixed $C^k$ norm. Choose a right inverse $N:H^{1/2}(\Sigma)\to H^2(E)$
of the normal derivative trace, supported in a compact collar, with
zero boundary values and preserving smooth data \cite[Theorem~3.1, pp.~145--146,
and the localization in \S2.2 and \S3.2]{LambertiProvenzano}. Then
\begin{equation}\label{conormal-domains}
 J_s=I-N(b_s\cdot T),\qquad
 J_s^{-1}=I+N(b_s\cdot T),\qquad
 \mathcal E_s=J_s\mathcal E_0
\end{equation}
define isomorphisms $J_s:\E_0\to\E_s$ depending continuously on
$s$ in operator norm. Indeed $TN=0$, which gives the inverse
in \eqref{conormal-domains} and $TJ_s=T$. The images of the smooth
Neumann functions satisfy $u_\nu+b_s\cdot Tu=0$, or equivalently
$a_s(\nu,du)=0$. Conversely, $J_s^{-1}$ takes smooth functions with
this boundary condition to Neumann functions. This also identifies
$\E_s$ at $s=1$ with the space in the proposition.

\step{Reilly's formula and a uniform estimate.}
Let $\mathrm{II}$ be the second fundamental form for $\nu$ and $H=\tr\mathrm{II}$. If
$r$ is a local defining function increasing inward, then $\mathrm{II}=-|dr|^{-1}\Hess
r$ on tangent vectors by differentiating $\nu=-\nabla r/|dr|$. Set
\[
 C_s=H b_s\otimes b_s+\mathrm{II}
       +2\operatorname{sym}\nabla^\Sigma b_s
       -(\diver_\Sigma b_s)g_\Sigma.
\]
The Reilly formula \cite[Theorem~1]{Reilly} and tangential integration by parts give
\begin{equation}\label{boundary-reilly}\begin{aligned}
 \|u\|_{\mathcal E}^2&=\|\Delta_g u\|_2^2+B_s(u),\\
 B_s(u)&=-\int_\Sigma C_s(Tu,Tu).
\end{aligned}\end{equation}
The uniformly bounded $C_s$ make $B_s$ compact through the $L^2$
trace. These identities pass to $\mathcal E_s$. For
$L_s=-a_s:\Hess_g$ and $Y=\|\Delta_g u\|_2$, the traceless Hessian
identity and the nonnegative original Ricci term imply
\[
 \frac Yn\le\|L_su\|_2+\widehat\kappa\|\Hess^0u\|_2
 \le\|L_su\|_2+\widehat\kappa
           \left(\sqrt{\frac{n-1}{n}}Y+|B_s(u)|^{1/2}\right).
\]
The gap $d_*>0$ yields, on the fixed domain $\mathcal E_0$,
\begin{equation}\label{aux-index-garding}
 \|v\|_{\mathcal E}^2
 \le C\|A_sv\|_2^2+C\|Tv\|_{L^2(\Sigma)}^2,\qquad A_s=L_sJ_s.
\end{equation}
Since $T$ is compact, \eqref{aux-index-garding} gives closed range
and finite-dimensional kernel for each $A_s$. The family is
continuous in operator norm.

\step{Surjectivity at $s=0$.}
We have $A_0=-\Delta_g/n$ on $\E_0$. It suffices to prove that
its range is dense.
Let $f\in L^2$ annihilate the Laplacians of all smooth compactly
supported Neumann tests. The graph-core theorem
\cite[Theorem~2.1]{BGS} identifies $f$ with an element of the kernel
of the self-adjoint Neumann Laplacian. The Neumann form identity gives
$\int|df|^2=0$. Boundary regularity gives a smooth representative, and
connectedness makes it constant. It remains to show that the volume is
infinite.

Fix $p\in E$ and $a\ge4$ with $\Sigma\subset\overline B(p,a-4)$.
The complete locally compact intrinsic length space is proper, and
any two points are joined by a shortest curve
\cite[Theorems~2.5.23 and 2.5.28]{BBI}. Since $E$ is noncompact,
we may take $d(p,x_j)=t_j=a2^{j+1}$. On a shortest segment $px_j$
choose $q_j$ with $d(p,q_j)=a$. A subsequence converges to a point $q$.
Write $R_j=t_j-a+2$. For all sufficiently large indices of this subsequence,
\[
 B(q,1/2)\subset B(x_j,R_j),\qquad
 \overline B(x_j,R_j)\cap\Sigma=\varnothing.
\]
Indeed $d(x_j,q_j)=t_j-a$ and $d(q_j,q)<1$, while every
$y\in\Sigma$ satisfies $d(x_j,y)\ge t_j-a+4$.
Interior Bishop--Gromov comparison
\cite[Theorem~2.18, (13)]{PeralesSormani}, with $R_j/(t_j/4)\le4$,
therefore yields
\begin{equation}\label{infinite-vol}
 \Vol B(x_j,t_j/4)\ge 4^{-n}\Vol B(q,1/2)>0.
\end{equation}
The balls on the left are disjoint, since
$d(x_i,x_j)\ge t_j-t_i\ge(t_i+t_j)/4$ for $i<j$.
Consequently $\Vol E=\infty$ and the $L^2$ constant $f$ vanishes.
Closed and dense range prove $A_0$ is onto, with
\begin{equation}\label{aux-index-initial-index}
 \operatorname{ind}A_0=\dim\ker A_0\ge0.
\end{equation}

\step{Constancy of the index.}
Approximate the fixed compact $T$ in \eqref{aux-index-garding} by a
finite-rank $T_N$ closely enough to absorb the error. Then
\[
 \widetilde A_sv=(A_sv,T_Nv):
 \mathcal E_0\longrightarrow L^2(E)\oplus F,\qquad F=\operatorname{ran}T_N,
\]
is uniformly bounded below. Its closed-range projection
\[
 \Pi_s=\widetilde A_s
       (\widetilde A_s^*\widetilde A_s)^{-1}\widetilde A_s^*
\]
is continuous in operator norm. At zero its complement has finite
rank, since $A_0$ is onto with finite kernel. Norm-continuous
projections keep the dimensions of their ranges locally constant
when their difference has norm less than one. Thus $I-\Pi_s$ retains
the same finite rank throughout the parameter interval.
Every $\widetilde A_s$ is therefore Fredholm with constant index.
Removing the same finite-dimensional target factor, a finite-rank
perturbation, proves
\begin{equation}\label{aux-index-constant-index}
 \operatorname{ind}A_s=\operatorname{ind}A_0\ge0
       \qquad(0\le s\le1).
\end{equation}

\step{Green's formula for the continuous interior tensor.}
For compact $H^2$ functions $u$ and compact smooth $\phi$ up to the
boundary,
\begin{equation}\label{aux-index-green}
 \int_E S(\nabla u,\nabla\phi)
 =-\int_E\phi S:\Hess_g u+\int_\Sigma\phi S(\nu,\nabla u).
\end{equation}
To justify this with continuous interior $S$, use a collar cutoff
$\vartheta=1$ near $\Sigma$. The tensor $\vartheta S$ is smooth near
the inner section. The remaining $(1-\vartheta)S$ is supported
away from it, with distributional divergence
$-S(\nabla\vartheta,\cdot)$. Its interior integration formula extends
to compact $H^1$ vector fields by approximation, since its
coefficient and stated divergence are locally bounded. Apply it to
$\phi\nabla u$. The cutoff terms cancel with the smooth collar
formula, proving \eqref{aux-index-green}.

For smooth compactly supported $u$ with $a(\nu,du)=0$, this gives
\begin{equation}\label{conormal-weak}
 \int_E S(\nabla u,\nabla\phi)=\int_E\rho(L_1u)\phi.
\end{equation}
For each fixed compactly supported $\phi$, \eqref{conormal-weak} passes
to the completion since $\rho\phi\in L^2$ locally and
\eqref{aux-index-gradient-bound} controls the left side.

\step{Injectivity at $s=1$.}
Let $u\in\E_1$ satisfy $L_1u=0$. By \eqref{conormal-domains},
choose smooth compactly supported $u_j\to u$ in $\E_1$ with
$a(\nu,du_j)=0$. Taking $\phi=u_j$ in \eqref{conormal-weak} gives
\[
 \int_E S(\nabla u,\nabla u_j)=0.
\]
The bilinear form on the left is continuous in the original energy
by \eqref{aux-index-gradient-bound}. Passing to the limit gives
$\int S(\nabla u,\nabla u)=0$. Since $S$ is positive definite
near $\Sigma$, $\nabla u=0$ almost everywhere there. The local
$H^1$ estimate for the gradients implies $Tu=0$. Applying
\eqref{aux-index-garding} to $J_1^{-1}u$ and using $TJ_1=T$ gives
\[
 \|u\|_{\mathcal E}\le C\bigl(\|L_1u\|_2+\|Tu\|_{L^2(\Sigma)}\bigr)=0.
\]
Thus $\ker L_1=0$. By \eqref{aux-index-constant-index}, $L_1$ has
nonnegative index, so it is surjective and its index is zero.
It follows from \eqref{aux-index-initial-index} that $A_0$ is
also an isomorphism.

\step{The representatives.}
For $z\in C_c^\infty(\overline E)$, take $u=L_1^{-1}(\rho z)$
and $\phi=z$ in \eqref{conormal-weak}. By
\eqref{aux-index-gradient-bound} and boundedness of the inverse,
\[
 \|\rho z\|_2^2=\B(L_1^{-1}(\rho z),z)
 \le C\|\rho z\|_2\,\B(z,z)^{1/2}.
\]
For an energy Cauchy sequence $z_i$, both $\rho z_i$ and
$S^{1/2}dz_i$ are therefore Cauchy in $L^2$. A positive lower bound for
$\rho$ on one fixed small interior ball controls the additive constants
in the local $H^2$ estimate. The approximants themselves converge in
$H^2_{\mathrm{loc}}$ and furnish the stated canonical representative. Weak covariant Hessians
are identified by transposition against compactly supported interior
tensor tests using the Riemannian formal adjoint.
\end{proof}

\section{A positive potential with prescribed least Hessian eigenvalue}\label{sec:potential}\runninghead{The least Hessian eigenvalue}
Write $A$ for the nonnegative self-adjoint Neumann Laplacian on $L^2(E)$
and $T$ for the inverse of $-\Delta$ in Proposition~\ref{inverse}.
On $\operatorname{Dom}A$, we have $T(Az)=z$ for the
representatives. To see it, approximate $z$ in the graph norm by compact
smooth Neumann tests, using \cite[Theorem~2.1]{BGS}. The inverse estimate
makes those tests Cauchy in $\E_0$ and their local representatives agree
with their $L^2$ limit. The proof of Proposition~\ref{inverse},
in particular \eqref{infinite-vol}, shows that $\ker A=0$.
Spectral calculus therefore gives
$A(A+s)^{-1}h\to h$ in $L^2$ as $s\downarrow0$. Consequently
$(A+s)^{-1}h\to Th$ in $\E_0$ and in $H^2$ locally. The resolvent
preserves nonnegativity by testing its weak equation with the negative
part. The resolvent identity gives monotonicity as $s\downarrow0$ on
nonnegative data. Thus $Th\ge(A+1)^{-1}h\ge0$ for $h\ge0$. For a fixed
nonzero nonnegative $f\in C_c^\infty(E^\circ)$, the strong maximum
principle and the boundary point lemma \cite[Lemma~3.4 and Theorem~3.5,
pp.~34--35]{GilbargTrudinger} give $(A+1)^{-1}f>0$ also on
$\Sigma$, using its zero normal derivative.

Set $\theta_0=1-\alpha/\beta=(1-n\varepsilon)/(1/2-\varepsilon)$.
For $3\le n\le10$ choose $\theta_0<\theta<1$. For $n\ge11$
and $\varepsilon\ge s_n$ choose
\[
       \theta=\frac4{1+\sqrt{n-1}}\in(0,1).
\]
Here $\theta\ge\theta_0$ since the displayed expression is
$\theta_0$ at $\varepsilon=s_n$ and $\theta_0$ decreases with
$\varepsilon$. In both cases let $K_j$ exhaust $E$ by compacts and let $P_j$
be multiplication by $1_{E\setminus K_j}$ in $L^2(E)$.
Taking $s=0$ in \eqref{boundary-reilly} gives
\[
 \|\Hess Th\|_2^2\le\|h\|_2^2+C\|\nabla_\Sigma Th\|_2^2.
\]
The trace operator $D:h\mapsto\nabla_\Sigma Th$ is compact.
Since $P_j=P_j^*$ are contractions tending strongly to zero, a finite
net for the relatively compact image of the unit ball under $D^*$ gives
$\|DP_j\|=\|P_jD^*\|\to0$. Choose $j$ with
$\theta\|\Hess TP_j\|<1$. Enlarge $K_j$ first, if necessary, to
contain the supports of the modification $S-P$ and $f$. Choose a smooth
$0\le\chi\le1$ supported off $K_j$ and equal to one off a larger compact.
On the closed subspace of $L^2(E)$ supported off $K_j$ define
\begin{equation}\label{potential-map}
  b\longmapsto\theta\chi\,[-\lambda_{\min}(\Hess T(f+b))]_+,
  \qquad [t]_+=\max(t,0).
\end{equation}
The Rayleigh variational characterization shows that $\lambda_{\min}$
is 1-Lipschitz in operator norm, hence also in Hilbert--Schmidt norm.
Thus the Lipschitz constant of \eqref{potential-map} is at most $\theta\|\Hess
TP_j\|<1$. The map has a unique fixed point, which is nonnegative. Put
$v=T(f+b)$. Its representative is bounded below on each compact set by
the positive smooth function $(A+1)^{-1}f$. In the region where
$f=0$ and $\chi=1$ its Hessian $H$ satisfies
\begin{equation}\label{extreme}
       h:=\tr H=\theta\lambda_{\min}(H)\quad\text{a.e.}
\end{equation}
In fact $h=-\theta[-\lambda_{\min}(H)]_+$, and a nonnegative least
eigenvalue here forces $H=0$. On $\{q>0\}$ write
$P/q=\beta I-D_0$, where $D_0\ge0$ and
$\tr D_0=n\beta-1=\beta\theta_0$. For any symmetric $H$,
$\tr(D_0H)\ge\tr(D_0)\lambda_{\min}(H)$. Thus \eqref{extreme} gives
\begin{equation}\label{hessian-sign}
 P:H\le q\beta(\theta-\theta_0)\lambda_{\min}(H)\le0
\end{equation}
on the exterior, also at points where $q=0$.

\section{Bounded truncation and logarithmic energy}\label{sec:truncation}\runninghead{Logarithmic energy}

To apply Reilly's formula to a bounded function of $v$ we need
a fourth power estimate for its gradient. We obtain \eqref{GN}
by applying the following inequality to the geodesic flow.
\begin{lemma}[Maximal inequality for a measure-preserving flow]\label{flowmax}
For a complete measure-preserving flow $\Phi_t$ and $F\in L^2$,
\[
 \mathcal MF(z)=\sup_{T\in\mathbb Q,\ T>0}\frac1T\int_0^T|F(\Phi_s z)|\,ds,
 \qquad \|\mathcal MF\|_2^2\le24\|F\|_2^2.
\]
\end{lemma}
\begin{proof}
The one-sided real-line maximal inequality of Hardy and Littlewood
\cite[Theorems~7 and~10, pp.~95--98]{HardyLittlewood}, with exponent
$2$, gives the squared $L^2$ bound $8$. It is enough here to take the
supremum over positive rational interval lengths. This makes every
supremum a countable measurable supremum.

Fix $H>0$ and restrict the supremum to rational lengths at most $H$.
For an initial phase point $z$ restrict $s\mapsto F(\Phi_s z)$ to
$(-H,2H]$ and extend by zero on the real line. If $s\in(-H,H]$,
every forward interval of length at most $H$ stays in this window.
Apply the real-line bound on each orbit window and integrate in $z$.
Fubini's theorem and invariance give
\[
 2H\|\mathcal M_HF\|_2^2
 \le 8(3H)\|F\|_2^2.
\]
In particular $\|\mathcal M_HF\|_2^2\le16\|F\|_2^2$.
Monotone convergence along $H=j+1$ removes the truncation and proves
the stated, weaker constant $24$. Only sigma-finiteness is required
of the invariant phase-space measure.
\end{proof}

Take a smooth complete Riemannian extension of $E$ on its double, retaining the
original metric on $E$ \cite[Theorem~A and Corollary~B]{PigolaVeronelli}. The
function $v$ is smooth near the compact boundary and has
zero normal derivative there, since $b$ vanishes on a neighborhood.
Extend its smooth positive collar representative to a neighborhood in
the double \cite[Lemma~2.26, p.~45]{LeeSmooth}. After shrinking this
neighborhood, a compact smooth cutoff blends that extension with the
constant one while preserving positivity. Let $V$ equal $v$ on $E$
and this smooth background on the added side. The definitions agree
on an open collar. Weak derivative locality and smooth Sobolev density
\cite[\S7.3 and Theorem~7.9, pp.~150--155]{GilbargTrudinger} give
$V\in H^2_{\mathrm{loc}}$. On $E$ its covariant Hessian retains its original
norm \cite[Proposition~5.13, p.~125]{LeeRiem}. On the added side it is
the Hessian of a smooth function constant off a compact set. Therefore
$\Hess V\in L^2$ on the complete double.
On a complete geodesic write $G$ for the restriction of $V$ and $L=|G''|$.
The characterization of Sobolev functions by absolute continuity on almost every
coordinate line and the coordinate-change rule \cite[\S7.3, pp.~150--151, (7.19), and
Problem~7.8, p.~173]{GilbargTrudinger}, applied twice in smooth geodesic flow boxes,
give the one-dimensional Taylor formula
for almost every initial unit vector, on every compact time interval.
Use the time direction opposite to the sign of $G'(0)$. Positivity gives
\[
 |G'(0)|\le G(0)/s+s\,\mathcal M_*L,\qquad s>0,
\]
where $\mathcal M_*$ is the maximum of the forward and backward interval
maximal averages. By density of the rationals the same scalar bound holds at every
real $s>0$. Optimizing, including the case $\mathcal M_*L=0$ by
taking $s\to\infty$, gives $|G'|^4/G^2\le16(\mathcal M_*L)^2$.
The geodesic flow preserves Riemannian volume times spherical
measure \cite[Chapter~VII, \S1, p.~318]{Chavel}. If $\mathbb E$
denotes integration against normalized spherical measure and
$\xi$ is the unit tangent vector, rotational invariance and
contraction of two pairs of indices give
\begin{equation}\label{fourth-moment}
 \mathbb E(\xi_i\xi_j\xi_k\xi_l)=
 \frac{\delta_{ij}\delta_{kl}+\delta_{ik}\delta_{jl}+\delta_{il}\delta_{jk}}
      {n(n+2)}.
\end{equation}
Integrate the estimate for $|G'|^4/G^2$ over the unit tangent bundle.
By Lemma~\ref{flowmax} the integral of $(\mathcal M_*L)^2$ is bounded
by a constant times the integral of $|\Hess V|^2$. Integrating over
each fiber by \eqref{fourth-moment} gives
\begin{equation}\label{GN}
  \int_E |dv|^4/v^2\dd <\infty.
\end{equation}

Choose $t>0$ such that $v>4t$ almost everywhere on a compact
neighborhood of the source, the modified collar, and the transition of
$\chi$. On the complement of this neighborhood $S=P$ and
\eqref{extreme} holds. Choose a smooth concave nondecreasing $L$ on
$\mathbb R$ such that $L(s)=s$ for $s\le t$ and $L$ is constant for
$s\ge2t$. Choose it strictly increasing on $(t,2t)$.
Then $w=L(v)>0$ is bounded, agrees with $v$ on $\{w<t\}$, and is
constant near the compact boundary. The chain rule and \eqref{GN} give
$dw\in L^4$ and $\Hess w\in L^2$. Write $\mathcal F$ for the completion
of compact smooth tests for $\B$. We claim that
$w\in\mathcal F$. By Proposition~\ref{inverse}, choose
$v_j\in C_c^\infty(\overline E)$ converging to $v$ in $\E_0$,
hence also in $\mathcal F$ and locally in $H^2$. After passing
to a subsequence, $v_j\to v$ and $dv_j\to dv$ almost everywhere.
The functions $L(v_j)$ have compact support since $L(0)=0$ and
are bounded in $\mathcal F$ since $|L'|\le1$. Moreover,
$\|\rho(L(v_j)-L(v))\|_2\le\|\rho(v_j-v)\|_2\to0$ by
\eqref{energybound}. Any weak limit in $\mathcal F$ therefore
represents $w$ almost everywhere.

To identify its gradient, note that $S^{1/2}dv_j$ is Cauchy in
$L^2$ and converges almost everywhere to $S^{1/2}dv$. For each
$z\in C_c^\infty(\overline E)$ write
\[
 L'(v_j)S(dv_j,dz)-L'(v)S(dv,dz)
 =L'(v_j)S(dv_j-dv,dz)
   +\bigl(L'(v_j)-L'(v)\bigr)S(dv,dz).
\]
Cauchy--Schwarz controls the first term in $L^1$ and dominated
convergence controls the second. Thus the weak limit representing
$L(v)$ has precisely the pairing $\int L'(v)S(dv,dz)$.

Let $G=-a:\Hess w$. It is in $L^2$ and is nonnegative by
\eqref{hessian-sign} and $L''\le0$ wherever $L'$ or $L''$ can be nonzero.
The density $\rho>0$ almost everywhere, which suffices for this sign.
Green's formula \eqref{aux-index-green} gives
$\B(w,z)=\int\rho Gz\dd$ for compact tests. The boundary term vanishes.
Both sides extend to $\mathcal F$ by \eqref{energybound}.
By \eqref{conormal-weak}, $L_1^{-1}G$ satisfies the same identity, so testing
the difference against itself identifies $w$ in $\mathcal F$ with an
element of $\E_1$. The identification is equality almost everywhere
because $\rho>0$ almost everywhere. The same argument applies to
$\Phi(w)$ for smooth $\Phi$ with $\Phi(0)=0$ and bounded first two
derivatives on the range of $w$. Its $\E_1$ boundary trace has zero
gradient.

We have $\B(w,w)>0$ since otherwise \eqref{energybound}
would give $\rho w=0$ in $L^2$, contrary to collar positivity. Hence
$\int\rho G w\dd>0$. There exist $a_0>0$ and a measurable compactly
contained set $D\subset\{w\ge a_0\}$ with
$0<m_0:=\int_D\rho G\dd<\infty$ by exhaustion and local integrability.
For $\eta>0$, test \eqref{conormal-weak} for $u=w$ with $\log(1+w/\eta)\in\mathcal F$.
This gives
\begin{equation}\label{loglower}
 \int_E\frac{S(dw,dw)}{w+\eta}\dd
    =\int_E\rho G\log(1+w/\eta)\dd
    \ge m_0\log(1+a_0/\eta).
\end{equation}
Since the integral on $\{w\ge t\}$ is at most $\B(w,w)/t$, the
integral on $\{w<t\}$ diverges as $\eta\downarrow0$.

\section{An integral identity and the proof of the exterior estimates}\label{sign}\runninghead{The exterior estimates}
We derive an upper bound for the integral in \eqref{loglower} by
combining \eqref{boundary-reilly} with a cubic identity along
geodesics. The following lemma justifies integration along the flow.

\begin{lemma}\label{flowzero}
Let $\Phi_t$ be a complete measure-preserving flow on a sigma-finite
measure space, with generator $X$. Suppose $F$ is locally absolutely
continuous along almost every trajectory, $F\in L^p$ for some
$1\le p<\infty$, and $XF\in L^1$. Then $\int XF=0$.
\end{lemma}
\begin{proof}
For $\eta>0$ let
$T_\eta(s)=\operatorname{sgn}(s)(|s|-\eta)_+$.
Then $T_\eta(F)\in L^1$, since
\[
 \int |F|1_{\{|F|>\eta\}}\le
                  \eta^{1-p}\int |F|^p<\infty.
\]
The chain rule along trajectories gives
$XT_\eta(F)=1_{\{|F|>\eta\}}XF\in L^1$. The value on the
threshold levels is immaterial. The fundamental theorem of calculus,
Fubini, and measure invariance give
\[
 0=\int(T_\eta(F)\circ\Phi_t-T_\eta(F))
   =t\int XT_\eta(F).
\]
Let $\eta\downarrow0$. The derivative $XF$ vanishes almost everywhere
on $\{F=0\}$, by the one-dimensional zero-set derivative property
on flow lines and Fubini. Dominated convergence therefore gives
$\int XF=0$.
\end{proof}

Apply Lemma~\ref{flowzero} to the geodesic flow on a smooth complete isometric extension of $E$
\cite[Theorem~A and Corollary~B]{PigolaVeronelli}, with $w$ extended
by its constant collar value to the added side. The metric on $E$
is retained. Locality of weak derivatives makes both the gradient
and the weak Hessian zero almost everywhere on the added side.
Absolute continuity along almost every coordinate line and the change of variables formula
\cite[\S7.3 and Problem~7.8, p.~173]{GilbargTrudinger} justify
the product and chain rules on almost every geodesic flow line.
With $X$ the unit geodesic-flow generator and $W$ the lift of $w$, take
$F=\psi(W)(XW)^3$. If $\psi,\psi'$ are bounded on the range, then
$F\in L^{4/3}$ and $XF=\psi'(W)(XW)^4+3\psi(W)(XW)^2X^2W\in L^1$.
Integrating $XF$ by Lemma~\ref{flowzero} and using \eqref{fourth-moment} gives
\begin{equation}\label{cubic}
 0=\int_E\left[\psi'(w)|dw|^4+
 \psi(w)\{(\Delta w)|dw|^2+2\Hess w(\nabla w,\nabla w)\}\right]\dd.
\end{equation}
At fixed $\eta>0$ set $\varphi=(w+\eta)^{-1}$, $H=\Hess w$,
$h=\tr H$, $z=|dw|$, and $Z=\varphi z^2$. Write $X_0=H(e,e)$
where $e=\nabla w/z$ for $z>0$ and $e$ is any unit vector elsewhere.
Polarize \eqref{boundary-reilly} at $s=1$ with $w,\Phi(w)$, where
$\Phi(0)=0$, $\Phi'(s)=(s+\eta)^{-1}$. Both functions belong to
$\E_1$ and their boundary gradients vanish. Thus the polarized identity
extends by energy continuity. Adding $\ell/2$ times \eqref{cubic} with
$\psi(s)=(s+\eta)^{-2}$ gives, for any $\ell\ge0$,
\begin{equation}\label{pressure}
 \begin{aligned}
 \int_E\varphi\Ric(dw,dw)\dd
  &=\int_E\varphi\Bigl[h^2-|H|^2-\ell Z^2\\
  &\qquad+\bigl((1+\ell)X_0+(\ell/2-1)h\bigr)Z\Bigr]\dd .
 \end{aligned}
\end{equation}
On $\{w\ge t\}$ the right-hand side has uniformly bounded integral
in absolute value as $\eta\downarrow0$. Indeed, it is bounded there
by a constant times $|H|^2+|dw|^4$, using Cauchy--Schwarz.

On $\{w<t\}$ put $u=1-\theta$, $m=-\lambda_{\min}(H)$ and
$x=\lambda_{\max}(H)$. Then $h=-(1-u)m$ and the $n-2$ eigenvalues
left after removing one minimum and one maximum have sum $um-x$. Hence
\[
 |H|^2-h^2\ge(2u-u^2)m^2+x^2+\frac{(x-um)^2}{n-2}.
\]

Since $X_0=H(e,e)$, we have $X_0\le x$. For $3\le n\le10$ replace $n-2$ in the
denominator by $8$ and choose $\ell=2-u$. Put
\[
 B=(2u-u^2)m^2+x^2+(x-um)^2/8
     -[(3-u)x+u(1-u)m/2]Z+(2-u)Z^2.
\]
The integrand in square brackets in \eqref{pressure} is at most $-B$.
For $0<u<1$ its sign follows from the identity
\begin{align*}
 288(9-4u)B={}&4(9-4u)(9x-um-4(3-u)Z)^2\\
 &+u\big(8(9-4u)m+(11u-15)Z\big)^2
     +9u(15u^2-70u+71)Z^2.
\end{align*}

All coefficients on the right are positive for $0<u<1$.

For $n\ge11$ let $a=\sqrt{n-1}$ and
$\ell=a(a+1)/(a^2+a-6)$. Keep the actual denominator $n-2$ and set
\[
 B=(1-\theta^2)m^2+x^2+\frac{(x-(1-\theta)m)^2}{n-2}
       -\big[(1+\ell)x+(1-\ell/2)\theta m\big]Z+\ell Z^2.
\]
Let $G$ be the matrix of this form in $(m,x,Z)$. Its leading
two-by-two block is positive definite since $0<\theta<1$.
Substitution of $\theta=4/(1+a)$ gives
\[
 \det G=-\frac{((a^2+a-6)\ell-a^2-a)^2}{4(a-1)(a+1)^3}=0.
\]
Thus its last Schur complement vanishes and $B\ge0$.
For both ranges the bracket in \eqref{pressure} is nonpositive
on $\{w<t\}$. Since $\Ric\ge0$,
\eqref{pressure} gives a uniform upper bound on
$\int_{\{w<t\}}\varphi\Ric(dw,dw)\dd$. Here $S=P\le C_\varepsilon\Ric$,
which contradicts \eqref{loglower}. This proves Theorem~\ref{main}
for $\varepsilon>C_n$ in dimensions three through ten and for
$\varepsilon\ge s_n$ in higher dimensions. At $\varepsilon=C_n$
we have $\alpha=0$ in \eqref{origcone}. To treat equality on a
complete manifold we use the integral estimate of
Lemma~\ref{cap-global}.

\clearpage
\part{Global estimates on complete manifolds}
\section{An integral estimate for the Ricci tensor}\label{quad}\runninghead{An integral estimate}
Throughout this part $M$ is complete and noncompact of dimension $n\ge4$ and satisfies
\eqref{pin}. Write $m=n-1$ and $e=\varepsilon$. For the tensor $S$ in
\eqref{bianchi-tensor} we use the decomposition
\begin{equation}\label{decomp}
 w=\frac{m-1}{2m}R,\quad B=\Ric-\frac{R}{2m}g,\quad
 S=wg-B,\quad J=|B|^2-w^2=|\Ric|^2-\frac{n}{4m}R^2.
\end{equation}
Thus $\tr B=w$, $\diver S=0$, $\Ric\ge\kappa wg$ with
$\kappa=2me/(m-1)>0$. If $J\le0$, each eigenvalue $t$ of $B/w$ at
$w>0$ satisfies $t^2+(1-t)^2/m\le1$. Hence
\begin{equation}\label{spectral-bounds}
 -\frac{n-2}{n}wg\le B\le wg,\qquad 0\le S\le2wg.
\end{equation}
These inequalities hold at $w=0$ as well, since \eqref{pin}
then gives $\Ric=0$. The next lemma will be used both for
Theorem~\ref{extra}(2) and for Theorem~\ref{geo}(3).

\begin{lemma}\label{cap-global}
Suppose that for every nonnegative $\eta\in C_c^\infty(M)$
\begin{equation}\label{capJ}
 \int\eta^2 J\le C\int R|d\eta|^2.
\end{equation}
If $\Ric$ is nonzero somewhere then
$\displaystyle\lim_{r\to\infty} V_o(r)/r^4=\infty$.
\end{lemma}
\begin{proof}
For compact smooth $u$, put $H=\Hess u$ and
$Q(u)=\int\Ric(du,du)$, raising one-form indices in contractions.
The integrated Bochner formula and $\diver S=0$ give
\begin{align}
 Q(u)+\int|H-\eta B|^2-\int\eta^2J
  &=\int|\Delta u-\eta w|^2-2\int S(d\eta,du).
 \label{global-square}
\end{align}
Indeed, $\int |H|^2+Q(u)=\int(\Delta u)^2$ and
$\int\eta S:H=-\int S(d\eta,du)$.
Since $|S|_{\mathrm{op}}\le R/2$ and $\Ric\ge eRg$, the last integral
in absolute value, including its factor two, is at most
$e^{-1/2}(\int R|d\eta|^2)^{1/2} Q(u)^{1/2}$.
The image of $\Delta$ on compact smooth functions is dense in
$L^2$. An element of its orthogonal complement is harmonic by
elliptic regularity and constant by testing with distance cutoffs.
The disjoint balls in \eqref{infinite-vol}, now with empty
boundary, give infinite volume. Thus the constant is zero.
Choose $u_i$ with $\Delta u_i\to\eta w$ in $L^2$. It follows that
\[
           \limsup_i Q(u_i)\le C'\int R|d\eta|^2.
\]
If $R>0$ somewhere, take a fixed nonzero smooth $\varphi\ge0$
compactly supported where $R>0$. For $\eta=1$ on its support,
\[
 0<\left(\int \varphi w\right)^2
 \le\left(\int_{\supp\varphi}\frac{|d\varphi|^2}{eR}\right)
              \limsup_i Q(u_i).
\]
This is the required positive lower bound for the cutoff energy.

If $V_o(r_i)\le A r_i^4$ along a divergent sequence, take the
Laplacian cutoffs of \cite[Corollary 2.3]{BianchiSetti}, with
$\chi_i=1$ on $B_{r_i}$, support in $B_{\gamma r_i}$ and
$|\Delta\chi_i|\le Lr_i^{-2}$. Bochner and volume comparison give
\[
     e\int R|d\chi_i|^2\le\int(\Delta\chi_i)^2\le L^2\gamma^n A.
\]
Pass to disjoint transition annuli, all beyond the chosen test.
The average of $k$ such cutoffs has energy $O(1/k)$, a contradiction.
\end{proof}

When $n=4$, condition~(2) of Theorem~\ref{extra} gives $J\le0$,
so \eqref{capJ} holds. Since $V_o(r)\le\omega_4r^4$, Lemma~\ref{cap-global}
implies $\Ric\equiv0$. In Section~\ref{four-ce} we will prove
\eqref{capJ} without a sign assumption on $J$.

\section{A variational proof of the quadratic criterion}\label{variational}\runninghead{The quadratic criterion}
To prove Theorem~\ref{extra}(2) for $n\ge5$, suppose $m\ge4$, $0<e\le1/n$ and
$|\Ric|^2\le\Phi_m(e)R^2$. Define
\begin{equation}\label{quad-constants}
 d=\frac{2me-1}{m-1},\quad A=3-\frac9m,\quad U=1+2d,\quad
 D_*=\max\{0,A(1-d)^2-2U(1-d)\}.
\end{equation}
Then $U>0$, $B\ge d w g$ and $-J\ge D_* w^2$.
Indeed
\[
 \Phi_m(e)=\frac{m+1}{4m}-\frac{(m-1)^2}{4m^2}D_*
\]
by expansion. Suppose $w\not\equiv0$. Since $J\le0$, \eqref{capJ} holds.
By Lemma~\ref{cap-global}, $V(r)=V_o(r)\ge c_g r^4$ for large $r$.

\subsection{A constrained potential}\label{sec:constrained}
Let $\mathcal D$ be the completion of $C_c^\infty(M)$ in the norm
$\|dv\|_2$. For $B_r=B(o,r)$ and all sufficiently large $r$,
\begin{equation}\label{meanv}
       \left(\frac{1}{V_o(r)}\int_{B_r}v^2\dd\right)^{1/2}\le C_g r^{-1}\|dv\|_2.
\end{equation}
For compact tests, compare the means on successive doubled balls by
the ball Poincar\'e inequality \cite{SaloffCoste}. The sum of the absolute
differences is at most
$C\sum_{j\ge0}2^j r V(2^j r)^{-1/2}\|dv\|_2$,
and the means tend to zero. The Poincar\'e inequality on the first ball gives the
oscillation estimate. Completion thus identifies elements of
$\mathcal D$ with local $W^{1,2}$ functions.

Fix $\ell$ larger than the quotient $\int |d\zeta|^2/\int w\zeta^2$
of some compact smooth nonnegative test with positive denominator.
Choose a smooth increasing cutoff $h$ with values in $[0,1]$, zero
for $t\le1$, one for all sufficiently large $t$ and
$0\le th'(t)\le\epsilon$. The positive parameter $\epsilon$ can be
arbitrarily small by taking a long transition in $\log t$.
Set $F(s)=\int_0^s th(t)\,dt$. Since $2F(s)/s^2\to1$ as
$s\to+\infty$, a fixed multiple $v_0$ of $\zeta$ satisfies
\[
           E_0=\int |dv_0|^2<2\ell\int w F(v_0).
\]
For any smooth compact cutoff $0\le\chi\le1$ equal to one on
$\supp v_0$, maximize $\int\chi^2 w F(v)$ over $v\in\mathcal D$
with $\int|dv|^2\le E_0$. Weak compactness, local Rellich compactness
and the quadratic growth of $F$ give a maximizer. Taking absolute
values and rescaling allows a nonnegative maximizer with full energy,
since the maximum is positive. The multiplier equation and
$2F(t)\le t^2h(t)$ yield
\begin{equation}\label{multiplier}
 -\Delta v=\lambda\chi^2 w h(v)v,\qquad
 0<\lambda=\frac{E_0}{\int\chi^2 w h(v)v^2}<\ell.
\end{equation}
Local elliptic regularity and the Harnack inequality give a smooth positive $v$.
The upper bound on $\lambda$ is independent of $\chi$.

\subsection{The weighted identity}\label{sec:weighted}
For $0<\xi<2/A$ put
\[
 \begin{gathered}
 \beta=\frac12+\frac{m+3}{2m}\xi,\qquad\alpha=1/\beta,\qquad
 C_\xi=\frac{2\xi-A\xi^2}{4},\\
 u=-\alpha\log v,\qquad f=e^{-u},\qquad b=(\lambda/\beta)\chi^2 h(v).
 \end{gathered}
\]
Then $\Delta u=bw+\beta X$ with $X=|du|^2$. Write $Y=du\otimes du$,
$H=\Hess u$, $T=H-bB$ and let $E_\xi$ be the traceless part of
$T+(\xi-1/2)Y$. For
$Z=(H-(\Delta u)g+2bS)\nabla u$ the contracted Bianchi identity gives
\begin{equation}\label{divergence-z}
 \diver Z=|T|^2-\beta^2X^2-b^2J+\Ric(du,du)+2S(db,du).
\end{equation}
Expanding $\diver(fZ+\xi f X\nabla u)$ and completing the trace
square gives
\begin{align}
 f^{-1}\diver(f Z+\xi f X\nabla u)
   ={}&|E_\xi|^2+C_\xi X^2-b^2J+\Ric(du,du)\notag\\
      &+(\xi-1)bwX+(2\xi+1)b B:Y+2S(db,du).
 \label{weightedid}
\end{align}
In fact the $X^2$ coefficient is
$(\beta+\xi-1/2)^2/n-(\xi-1/2)^2-(\beta-1)(\beta-\xi)$.

Combining $D_*b^2w^2$ with $C_\xi X^2$ bounds the possible negative
coefficient of $bwX$ by the positive part of
\[
 G(\xi)=1-d-U\xi-\sqrt{D_*(2\xi-A\xi^2)}.
\]
The substitution $t=A\xi-1$ gives
\[
 \inf G=1-d-\frac{U+\sqrt{U^2+A D_*}}{A}\le0.
\]
Indeed, for $A(1-d)\le2U$ take the right endpoint, while otherwise
the defining expression for $D_*$ gives equality. First take an
interior $\xi$ with $G(\xi)_+<\kappa\beta/(8\ell)$. By continuity,
a positive portion of $C_\xi X^2$ can be retained while losing at
most $\kappa wX/4$ in all, since $b\le\ell/\beta$.
The term of $db$ from $h'$ is $-\lambda\chi^2 v h'(v)\,du$ and
contributes at most $4\ell\epsilon wX$. Take $\epsilon$ sufficiently small.
For the spatial term use \eqref{spectral-bounds}, $S\le2wg$ and
$(\lambda/\beta)^2\chi^2h(v)^2\le Cb$ in Young's inequality.
Integrating \eqref{weightedid} as justified in
Section~\ref{sec:infinity}, we obtain
\begin{equation}\label{absorb}
 \int f\big(|E_\xi|^2+X^2+wX\big)
         \le C\int_{\{v>1\}} f b w|d\chi|^2.
\end{equation}
The constants do not depend on the outer radius of $\chi$.

\subsection{Integration at infinity}\label{sec:infinity}
To justify the passage from \eqref{weightedid} to \eqref{absorb}, fix $\chi$. The right side
of \eqref{multiplier} is smooth, nonnegative and compactly supported.
Its minimal Green potential equals $v$. Indeed zero-boundary solutions
on a smooth exhaustion are orthogonal projections in $\mathcal D$,
converging in energy to $v$ and monotonically to that potential.
The heat kernel bound \cite[Corollary~3.1]{LiYau} and the positive harmonic gradient
estimate \cite[Theorem~6]{ChengYau} give, for $\rho=d(o,x)$ large,
\[
 v(x)\le C_\chi\int_{\rho/2}^\infty\frac{s}{V(s)}\,ds,\qquad
                         |du|(x)\le C/\rho.
\]
For the first bound integrate the Gaussian upper estimate in time,
using doubling for the part below $\rho^2$. In particular $v\to0$
uniformly. Since $V(t)/t^3\to\infty$, take $r\to\infty$ along minima
of this quotient on successively later closed tails. Then
$V(s)\ge V(r)(s/r)^3$ for $s\ge r$, so $\sup v\le C_\chi r^2/V(r)$
on $r/2<\rho<4r$. Here $b=0$. Integrating Bochner with a cutoff on
this enlarged annulus gives
$\int_{r<\rho<2r}|H|^2\le C V(r)/r^4$.
Indeed, integrate $\langle du,d\Delta u\rangle$ by parts, absorb the
Hessian cross term and use $\Delta u=\beta X$ and $X\le C/r^2$.

Test \eqref{weightedid} after multiplication by $f$ with a ball
cutoff from $r$ to $2r$. The flux error is bounded by
\[
  \frac{C\sup f}{r}\int_{r<\rho<2r}(|H|\sqrt X+X^{3/2})
        \le C_\chi r^{2\alpha-4}V(r)^{1-\alpha}=o(1).
\]
For $\alpha\le1$ use $V(r)\le C r^n$ and
$\beta<(5m-3)/(6(m-3))<(m-1)/(m-3)$.
For $\alpha>1$ use $V(r)\ge c_g r^4$. Fatou's lemma on the
nonnegative terms proves \eqref{absorb}, including finiteness.

\subsection{Removing the spatial cutoff}\label{sec:remove}
By \eqref{meanv} the fraction of $B_r$ on which $v>1/4$ is at most
$1/2$ for all $r\ge R_0/4$, with $R_0$ independent of $\chi$ and
containing $\supp v_0$ in $B_{R_0}$. Take a cutoff equal to one
there, supported in $B_{2^N R_0}$ and satisfying
$|d\chi|\le C/(N\rho)$ on its transition. One can smooth a logarithmic
distance cutoff in local charts, keeping it constant on a dyadic annulus at each end.
On a shell $r<\rho<2r$ use a cutoff $\zeta_r$ supported in $B_{4r}$,
equal to one on $B_{2r}$ with $|d\zeta_r|\le C/r$. Test $\Delta u$
by $\zeta_r f\theta(v)$, where $\theta$ rises from zero to one on
$[1/2,1]$ and $|v\theta'|\le C$. Since $df=-f\,du$,
\begin{align*}
 r^{-2}\int_{\{r<\rho<2r,\ v>1\}}fbw
 &\le C\int_{B_{4r}\cap\{v>1/2\}} f(r^{-2}X+r^{-3}\sqrt X)\\
 &\le C\int_{B_{4r}\cap\{v>1/2\}} f(X^2+r^{-4}).
\end{align*}
Apply the fourth-power Poincar\'e inequality to
$(v^{\alpha/4}-4^{-\alpha/4})_+$. It vanishes on at least half the
ball and is bounded below by $c v^{\alpha/4}$ on $v>1/2$. Thus
\[
 r^{-4}\int_{B_{4r}\cap\{v>1/2\}}f
     \le C\int_{B_{8r}\cap\{v>1/4\}} fX^2.
\]
This Poincar\'e estimate follows by integrating the fourth power
of the difference along minimizing segments using the segment
inequality \cite[Theorem~2.11]{CheegerColding1996}. Summing over $N$ shells, the
factor $N^{-2}$ from $|d\chi|^2$ leaves at most
$C N^{-1}\int fX^2$ on the right of \eqref{absorb}. Large $N$
forces $du=0$, contradicting \eqref{multiplier} and $E_0>0$.
This proves Theorem~\ref{extra}(2) for $n\ge5$.

\subsection{Equality at the critical constant}\label{sec:critical}
For $m\ge4$ the quadratic polynomial in \eqref{phi-quad} is increasing
on $[0,1/(m+1)]$ by differentiation. Hence $\Phi_m(e)\ge1/m$.
For $m=3$ the minimum is $1/3$. In particular,
$\lambda_{\max}\le R/m$ implies the quadratic criterion because
$\sum\lambda_i^2\le\lambda_{\max}R$.

At $e=C_n$ one has $B\ge0$,
$\tr B=w$, so $J\le0$. Also $d=0$, whence $D_*=(1-9/m)_+$.
For $4\le n\le10$ we have $D_*=0$, so Theorem~\ref{extra}(2)
proves Theorem~\ref{main} at equality for complete manifolds.
For $n\ge11$ the assertion at $s_n$ follows from \eqref{pressure}
in Section~\ref{sign}. Theorem~\ref{examples}(2) proves sharpness
for complete manifolds in dimensions four through ten, while
\cite[Theorem~1.1]{LeeTopping} settles dimension three.
The example in Section~\ref{ex} proves sharpness for incomplete
manifolds in all these dimensions.

\section{The volume criterion at the critical quadratic bound}\label{growth}\runninghead{Volume growth}
Assume \eqref{pin} and $J\le0$ in \eqref{decomp}. We prove
the volume growth assertion following Theorem~\ref{extra} by showing
that $V_o(r)\le C r^{n-\delta_0}$ for large $r$ if $\Ric\not\equiv0$,
where $\delta_0>0$. On balls where $V_o(r)/r^n$ varies little,
\eqref{scalegain} gives a lower bound for the growth of the
integral of $w$. The upper bound \eqref{ballricci} then limits
the number of such scales.

\subsection{A local Poisson estimate}\label{sec:poisson}
Rescale to unit radius, put $dm=dV_g/V_x(1)$, and choose a smooth
domain $B_3(x)\Subset\Omega\Subset B_4(x)$. Solve $\Delta u=w$
with zero boundary values. Put $a=|du|$, $T=\Hess u-B$,
$Q=|T|^2-J+\Ric(du,du)$, and $W=\int_{B_4}w\,dm$.
We claim that
\begin{equation}\label{localQ}
       \int_{B_2}(a^2+Q)\,dm\le C W^2.
\end{equation}
Indeed, the computation in \eqref{divergence-z} with $b=1$ and
$\Delta u=w$ gives $\diver((T+S)\nabla u)=Q$.
Testing the equation for $u$ against $\xi^3 a$, and using
$B\ge-(n-2)wg/n$ in the gradient direction, gives
\begin{equation}\label{poisson-first}
 \frac2n\int \xi^3 w a
 \le 3\int \xi^2 |d\xi|a^2+\int\xi^3 |T|a
\end{equation}
for $0\le\xi\le1$ compactly supported. The norm can be regularized
by $(a^2+h^2)^{1/2}$ and then $h\downarrow0$. Test the divergence
identity by $\xi^4$, use $|S|_{\mathrm{op}}\le2w$, and absorb the
$T$ term to obtain
\begin{equation}\label{poisson-second}
 \int \xi^4 Q\le C\|d\xi\|_\infty^2
                        \int_{\supp\xi}a^2.
\end{equation}
Both integrals in \eqref{poisson-second} are taken with respect to $dm$, as in \eqref{poisson-first}.

For $z=-u\ge0$, testing with $z\wedge k$ yields
$\int |d(z\wedge k)|^2\,dm\le kW$.
The normalized ball Sobolev inequality \cite[Theorem~3.1]{SaloffCoste} gives
$m\{z\ge k\}\le C(W/k)^{n/(n-2)}$. The lower-order term is
absorbed by Poincar\'e after zero extension, since a ball on a ray
in $B_8\setminus B_4$ has uniformly positive normalized volume.
Cauchy--Schwarz on $z<W$ and the bands
$2^jW\le z<2^{j+1}W$ now gives $\int_\Omega a\,dm\le
CW(1+\sum_{j\ge0}2^{-j/(n-2)})$. For $W=0$ the claim is immediate.

For $2\le s<t\le 5/2$ take a cutoff from $s$ to $t$. Since
$|da|\le |T|+w$, \eqref{poisson-first} and \eqref{poisson-second} give
$\int |d(\xi^4 a^2)|\,dm\le C(t-s)^{-1}\int_{B_t}a^2\,dm$.
For fixed $1<p<n/(n-1)$ the local $W^{1,1}$ inequality thus yields
\[
 \|a\|_{L^{2p}(B_s,dm)}^2\le C(t-s)^{-1}\|a\|_{L^2(B_t,dm)}^2.
\]
For the stated $W^{1,1}$ inequality telescope ball means down from
radius one at each Lebesgue point. The segment inequality gives
a bound at radius $h$ by
$Ch\min(\mathcal M(|df|),h^{-n}\|df\|_1)$ for the difference of
means of a function $f$. Here $\mathcal M$ is the local ball maximal
operator. Splitting the geometric sum where the two bounds agree
and using the weak $(1,1)$ maximal estimate from the disjoint ball
covering argument gives weak exponent $n/(n-1)$. The initial mean
is bounded by $C\|f\|_1$, and the smaller strong exponents follow by
integration on a bounded ball.
Interpolate $L^2$ between $L^1$ and $L^{2p}$ and apply Young's
inequality. For any $\eta>0$ the result is
\[
 \|a\|_{L^2(B_s)}^2\le\eta\|a\|_{L^2(B_t)}^2+
                     C_\eta(t-s)^{-N}W^2.
\]
Take $\eta<2^{-N}$ and iterate with successive gaps halved from
$9/4$ to $5/2$. Applying \eqref{poisson-second} once more proves
\eqref{localQ}.

\subsection{Balls with nearly constant volume ratio}\label{sec:volume-comparison}
Write $\rho=d(x,\cdot)$, $\theta(t)=V_x(t)/t^n$ and fix $K\ge4$.
With the normalization of Section~\ref{sec:poisson}, suppose
$\theta(16K)\ge(1-\eta)\theta(\eta)$, $0<\eta<1/8$.
For $F=\rho^2/2$, Laplacian comparison gives the nonnegative
measure $\sigma=n\,dm-\Delta F$, with Laplacians here taken
relative to $dm$. Then $\sigma(B_{8K})\le C_K\eta$.
Indeed $a(t)=V_x'(t)/t^{n-1}$ has a nonincreasing representative,
and for almost every $8K<t<9K$,
\[
 \sigma(B_t)=\frac{t^n}{V_x(1)}(n\theta(t)-a(t)),\quad
 \theta(16K)\le (t/(16K))^n\theta(t)
                  +(1-(t/(16K))^n)a(t)/n.
\]
The combination gives the assertion, including the cut locus.

On $B_{6K}\Subset\Omega'\Subset B_{8K}$ solve $\Delta h=n$
with boundary value $F$. Then $0\le F-h\le C_K$.
For the upper bound, the zero-boundary solution of $-\Delta z=1$
is bounded by the mean exit time from the larger ball.
The heat kernel estimate \cite[Corollary~3.1]{LiYau} bounds the survival probability
at time $A(8K)^2$ by $C(n)/\sqrt A$. Indeed
$V_y(Ls)\ge c(n) L V_y(s)$ for $L\ge2$, by comparing consecutive
radii $Ls\pm s$ about a point on a ray at distance $Ls$ and using
that the intervening annulus contains $B_s(y)$. Taking $A$ large
and iterating the killed semigroup gives the exit bound. Testing
$-\Delta(F-h)=\sigma$ by $F-h$ and using Poincar\'e gives
$\|F-h\|_{W^{1,2}}\le C_K\sqrt\eta$.
The gradient bound for $h$ on $B_{5K}$ follows by applying the
interior harmonic estimate to $h(y)-nt^2/2$ on a product with a line.

Put $L=\Hess h-g$, $D=|dh|^2-\rho^2$. Then $\tr L=0$ and
\[
 \tfrac12\Delta D=(|L|^2+\Ric(dh,dh))\,dm+\sigma,\qquad
 dD=2L(\nabla h,\cdot)+2(dh-dF).
\]
Test with a radial cutoff $\psi$ from $4K$ to $5K$. Its Laplacian
is $(\psi''+(n-1)\psi'/\rho)\,dm-\psi'\sigma/\rho$ there.
Since $D$ is bounded and $\|D\|_2\le C_K\sqrt\eta$, integration
by parts gives
\begin{equation}\label{approxcone}
 \int_{B_{4K}}(|L|^2+\Ric(dh,dh))\,dm\le C_K\sqrt\eta,\qquad
 \|D\|_{W^{1,2}(B_{4K})}\le C_K\eta^{1/4}.
\end{equation}
Continuous Lipschitz tests in these measure identities follow by
uniform and $W^{1,2}$ approximation.

Put $M(t)=\int_{B_t} w\,dm$ and $A_0=M(16K)$. Apply
\eqref{localQ} to the Poisson problem of Section~\ref{sec:poisson}
at scale $4K$. Scaling and volume doubling give
$\int_{B_{3K}}(|du|^2+Q)\,dm\le C_K A_0^2$.
For a cutoff $\xi$ supported in $B_{2K}$ with
$|\xi|+|d\xi|\le C_K$, the identity $S:L=T:L-\Hess u:L$ gives
\[
 \left|\int\xi S:L\,dm\right|\le C_K\eta^{1/4}A_0.
\]
Indeed $\diver L=\Ric(\nabla h,\cdot)$, so integration by parts
in the second term leaves $L(d\xi,du)$ and $\xi\Ric(dh,du)$.
Use Cauchy--Schwarz for the nonnegative Ricci tensor and
\eqref{approxcone}. Testing $\Delta u=w$ with $|D|$ times a cutoff
from $2K$ to $3K$ also gives
$\int_{B_{2K}}w|D|\,dm\le C_K\eta^{1/4}A_0$.

Set $b_0=1+\max\{0,(1-2me)/(m-1)\}$. Then
$0\le S\le b_0wg$ and $p=m/b_0>n-2$. For nonincreasing radial
$\xi\ge0$ constant on $B_1$ and supported in $\overline B_K$,
testing $\diver S=0$ against $\xi\nabla h$ yields
\[
 m\int \xi w\,dm\le b_0\int|\xi'|\rho w\,dm+
                         C_K\eta^{1/4}M(16K).
\]
Here $||dh|-\rho|\le |D|$ on the transition.
With $\xi=(\max(1,\rho)^{-p}-K^{-p})_+$ the power terms on the
annulus cancel. Thus
\[
 M(1)\le K^{-p}M(K)+C_K\eta^{1/4}M(16K).
\]
Choose $n-2<q<p$, then $K$ large and $\eta$ small so both coefficients
are at most $(16K)^{-q}/2$. In the original length unit this implies,
with $L_0=16K$ and $\mathcal M(r)=\int_{B_r(x)}w\,dV_g$,
\begin{equation}\label{scalegain}
 \theta(L_0r)\ge(1-\eta)\theta(\eta r)
 \quad\Longrightarrow\quad \mathcal M(L_0 r)\ge L_0^q\mathcal M(r).
\end{equation}
\subsection{An integral bound for the smallest Ricci eigenvalue}\label{growthmass}
We next bound the integral in \eqref{scalegain} from above.
The following estimate holds on every complete noncompact manifold
with nonnegative Ricci curvature.
Let $q_0$ be the least Ricci eigenvalue and let $d=1/(n-1)$,
$\pi_0=1-d$. Then
\begin{equation}\label{ballricci}
      \int_{B_r(o)}q_0\,dV\le C(n)\bigl(V_o(r)/r\bigr)^{\pi_0}.
\end{equation}
It suffices by scaling to take $r=1$. For a pole $x$, put
\[
 u(y)=G(x,y)=\int_0^\infty e^{-t}p_t(x,y)\,dt,\qquad
 W(x,y)=\left(|d_yG|^{\pi_0/2}-(\tau G)^{\pi_0/2}\right)_+^2 ,
\]
where $p_t$ is the heat kernel and $0<\tau<1$ will be fixed below.
Then $(-\Delta+1)u=\delta_x$, $u>0$ and $\int u=1$.
On the complement of the pole,
\begin{equation}\label{masskernel}
       (-\Delta_y+\pi_0 q_0(y)+C_0)W(x,y)\le0,
       \qquad C_0=1+2d^2\tau^{-2}.
\end{equation}
To prove \eqref{masskernel}, write $a=|du|$, take $e_1=\nabla u/a$
where $a>0$ and put $H=\Hess u$. The tangential trace is
$u-H_{11}$, whence
\[
 |H|^2-(2-\pi_0)|da|^2
 \ge d(u^2-2u H_{11})+\pi_0\sum_{j>1}H_{1j}^2 .
\]
In Bochner's formula use $\Delta u=u$. Set $l=a/u$,
$h=u^{\pi_0}$ and $z=l^{\pi_0}$. Since
$\Delta h/h=\pi_0(1-dl^2)$, division by $h$ gives
\[
 \Delta z+2\langle d\log h,dz\rangle+2d l^{-1}\partial_1 z
 \ge \pi_0q_0z+\pi_0d z(l-l^{-1})^2 .
\]
For $c=\tau^{\pi_0/2}$ and $f(z)=(\sqrt z-c)_+^2$ one has
$zf'\ge f$ and $(f')^2/f''=2\sqrt z f/c$ on $z>c^2$.
Apply the product rule to $W=hf(z)$ and use
\[
 f''|dz|^2-2dl^{-1}f'\partial_1z\ge -2d^2l^{-2}\sqrt z f/c
                                          \ge -2d^2\tau^{-2} f .
\]
The remaining terms are bounded below by
$(\pi_0q_0+\pi_0(1-2d))f$ after division by $h$.
The first derivative of $f$ vanishes at the transition, giving
\eqref{masskernel} across it.

The right side of \eqref{masskernel} can be replaced by $C(n)\delta_x$
on the whole space. In fact $G\le C(n) s^{2-n}$ near the pole,
$s=d(x,y)$, by the Gaussian estimate \cite[Corollary~3.1]{LiYau} and the Euclidean
small-ball density. The bound holds at sufficiently small radii
locally uniformly in the pole. The local gradient estimate applied
to $u(y)\cos t$ on a product with an interval gives
$|d_yG|\le C(n) s^{1-n}$ there. Thus $W\le C(n) s^{2-n}$.
Split a nonnegative test by a cutoff at radius $s$ whose first
derivative and Laplacian are bounded by $C/s$ and $C/s^2$.
Since $\int_{B_{2s}}W\le C(n) s^2$, in the inner test the only term
which need not vanish is bounded by a dimensional constant times
the supremum of the test near the pole.

For a compact cutoff $0\le\chi\le1$ put
$F(y)=\int\chi(x)q_0(x)W(x,y)\,dV_x$. The pole estimate makes
$F$ continuous and shows
$(-\Delta+\pi_0 q_0+C_0)F\le C(n)\chi q_0$.
The heat kernel bound and the same local gradient estimate show that
$G$ and $|d_yG|$ tend to zero uniformly for $x$ in a compact set as
$y$ tends to infinity. For instance, the Gaussian factor absorbs
the polynomial volume ratios from changing centers and $e^{-t}$
controls the long times. The maximum principle gives $F\le C(n)/\pi_0$.

Finally $\int_{B_s(x)}G(x,y)\,dV_y\le C(n) s$ for $0<s<1$.
For $t\le s^2$ use heat mass one. For later times use
$V_x(s)/V_x(\sqrt t)\le C(n) s/\sqrt t$ as in the exit-time estimate.
Choose a dimensional $\alpha<1/8$ so the integral over $B_{2\alpha}$
is at most $1/2$. Integrating the Green equation on concentric balls
gives $\int_{\partial B_s}|dG|\ge1/2$ for almost every
$\alpha<s<2\alpha$. Set $\tau=\alpha/8$. The part of the annulus
where $|dG|\le2\tau G$ accounts for at most $2\tau$ of its gradient
integral. At some remaining point $|dG|\ge\alpha/(8V_x(1))$,
so $W\ge c(n) V_x(1)^{-\pi_0}$. The mean-value inequality
\cite{SaloffCoste} on the ball of radius $\alpha/4$ about this point
and \eqref{masskernel} give
$\int_{B_1(x)} W(x,y)\,dV_y\ge c(n) V_x(1)^{1-\pi_0}$.
Choose $\chi=1$ on $B_1(o)$ and integrate $F$ over $B_2(o)$.
For $x\in B_1(o)$ we have $B_1(x)\subset B_2(o)$ and
$V_x(1)\ge2^{-n}V_o(1)$. Changing the order of integration gives
\eqref{ballricci}, since $(n-1)\pi_0=n-2$.

\subsection{Counting the scales}
By \eqref{pin}, \eqref{ballricci} and volume comparison,
$\mathcal M(t)\le C_{n,e}t^{n-2}$ on all scales.
Suppose $\mathcal M(r)>0$ and set $s=L_0^N r$.
Each index $0\le j<N$ for which the volume hypothesis in
\eqref{scalegain} fails gives a decrease of at least $-\log(1-\eta)$
in $\log\theta$ on $[\eta L_0^jr,L_0^{j+1}r]$. These intervals
overlap at most $J_0=2+\lceil\log(1/\eta)/\log L_0\rceil$ times.
If $B_N$ is the number of such indices, monotonicity yields
\[
 B_N\le\frac{J_0}{-\log(1-\eta)}
       \log\frac{\theta(\eta r)}{\theta(s)},\qquad
 \mathcal M(s)\ge L_0^{q(N-B_N)}\mathcal M(r).
\]
The upper bound on $\mathcal M(s)$ forces
$B_N\ge (q-n+2)N/q-O_{g,r}(1)$. It follows by monotonicity at
intermediate radii that $V_o(s)\le C_{g,o}s^{n-\delta_0}$
for some $\delta_0=\delta_0(n,e)>0$. This proves the upper growth
assertion following Theorem~\ref{extra}. At $e=C_n$ we have $J\le0$,
so a positive volume ratio on one end suffices for the complete
volume assertion of Theorem~\ref{main}.

\clearpage
\part{Topology and volume at infinity}
\section{Three-dimensional ends and prescribed smooth completions}\runninghead{Three-dimensional ends}
\label{sec:fixed-type-three}
We first prove Theorem~\ref{ends}(1). By Lemma~\ref{cut} each
unbounded exterior component is complete up to its compact inner
boundary. Double it across that boundary and smooth the metric in a
compact collar by a partition of unity. This compact change preserves
completeness. We use the double only to study the original end.
The cohomology estimate and the connectedness of annuli hold in all
dimensions and will also be used in Section~\ref{sec:annular}.

\subsection{Compactly supported cohomology on covers}\label{sec:cohomology}

In this section $X$ denotes a complete manifold without boundary,
such as the double just constructed. Let $L$ be a flat vector bundle
of rank $m$ with a parallel inner product. For cohomology with
coefficients in $L$ write
\begin{equation}\label{cohomology-image}
 I(X;L)=\operatorname{im}\bigl(H_c^1(X;L)\longrightarrow H^1(X;L)\bigr).
\end{equation}
Suppose \(\Ric_X\ge0\) outside a compact set. There is a constant \(C_X\)
such that \(\dim I(X;L)\le C_Xm\). On a finite Riemannian cover of degree
\(d\) the corresponding bound is \(C_Xdm\).

To see this, let \(\omega\) be a square-integrable harmonic one-form
with values in \(L\). The Bochner formula and compact distance cutoffs give
\[
 \int |\nabla\omega|^2\le C_0\int_{\widetilde K}|\omega|^2
\]
on the cover, where \(K\) is a fixed compact neighborhood of the negative
Ricci locus and \(\widetilde K\) its inverse image. The cutoff errors
tend to zero by square integrability. Cover a slightly larger smooth
compact domain \(K_1\) by coordinate balls and boundary half-balls at
scale \(a\), with uniformly bounded overlap and uniformly controlled
Poincar\'e constants \cite{Bebendorf}. On each lift of each chart take the averages of
the components in a parallel frame of \(L\). If all averages vanish,
\[
 \int_{\widetilde K_1}|\omega|^2
 \le C_1 a^2\int_{\widetilde K_1}(|\nabla\omega|^2+|\omega|^2).
\]
For \(C_1a^2(C_0+1)<1\) this forces \(\omega\) to vanish on
\(\widetilde K_1\), then globally by the Bochner estimate and
connectedness of each covering component. The number of averages is
bounded by a fixed multiple of \(dm\).

The reduced \(L^2\) Hodge projection of a compactly supported closed
one-form represents its ordinary cohomology class. Indeed, the
difference is an \(L^2\) limit of exact forms. Pairing with compactly
supported closed complementary-degree forms with dual coefficients
and using Stokes gives equality of the classes. One may use the
orientation local system in the pairing. This proves the dimension
bound. For an end with compact boundary, double across a compact
collar and extend compactly supported closed forms by zero. The
coefficient system extends by the folding retraction of the double.
Restricting back to the end preserves the independent classes. We
write $E^\circ$ for the interior of $E$. Thus
\begin{equation}\label{eq:three-coefficients-bound}
 \dim\operatorname{im}\bigl(H_c^1(E^\circ;L)\longrightarrow H^1(E;L)\bigr)
 \le C_E m.
\end{equation}

For trivial real coefficients, choose finitely many closed curves
whose periods separate the elements of \(I(X;\mathbb R)\), and let
\(P\) be a compact set containing them. If \(X=U\cup V\), with \(U\)
connected and containing \(P\), and with \(U\cap V\) relatively
compact, then the Mayer--Vietoris connecting image of
\(H^0(U\cap V;\mathbb R)\) lies in \(I(X;\mathbb R)\). The connecting
classes vanish on \(U\), so their periods on \(P\) vanish and the
connecting map is zero. Provided each component of \(V\) meets
\(U\), this means there is one component of \(U\cap V\) for each
component of \(V\).

\subsection{Harmonic levels and separating spheres}\label{sec:levels}

There are finitely many ends by Cai's theorem applied to a smooth
double if necessary \cite[p.~371]{CaiEnds}. Isolate one end \(E\) and place
the base point \(o\) in the doubling collar. For fixed \(s\), take
one representative on \(\{d(o,\cdot)=s+1\}\) from each bounded
component of \(\{d(o,\cdot)>s\}\) that reaches that sphere. The
representatives have pairwise distance at least two, since
a shorter minimizing segment stays in \(\{d(o,\cdot)>s\}\).
Compactness of the sphere gives finitely many such components.
Their union lies in a compact radial sublevel. The complement
of all unbounded components is therefore closed and contained in
a compact radial sublevel. For large \(s\), let \(V_s\) be the
unbounded component belonging to \(E\). Its complement on the
chosen side is compact.
For \(t>s\), use the open cover with
\[
 V=V_s,\qquad U=X\setminus\bigl(V_s\cap\{d(o,\cdot)\ge t\}\bigr).
\]
The set \(U\) contains \(P\) for all large \(s\) and is connected by
minimizing paths to \(o\). The Mayer--Vietoris argument in Section~\ref{sec:cohomology} proves that
\begin{equation}\label{annulus-connected}
       V_s\cap\{d(o,\cdot)<t\}\ \text{is connected for all large }s
       \text{ and every }t>s.
\end{equation}

By the covering theorem \cite[Theorem~B]{CheNunez} and the local
gradient estimate of Cheng and Yau \cite[Theorem~6]{ChengYau}, positive
harmonic functions have a uniform Harnack inequality on
\(\partial V_s\). The chains lie in the connected annulus between
scales \(s/2\) and \(2s\) and their enlarged balls remain outside
the fixed compact set. An end is parabolic if its compact inner
boundary has zero capacity, that is, if there are compactly supported
cutoffs equal to one near the boundary whose Dirichlet energies tend
to zero. On a nonparabolic end take the minimal positive harmonic
function $u$ with inner boundary value one, obtained by solving
Dirichlet problems on an exhaustion with outer boundary value zero.
Then $u$
tends uniformly to zero. In fact a positive lower bound on
a sequence of boundaries $\partial V_s$ with $s\to\infty$ would, by the maximum principle,
give a global positive lower bound \(c\), and for a smaller
\(c>0\) the function \((u-c)/(1-c)\) would contradict minimality.
The Harnack inequality gives uniform convergence on $\partial V_s$. On a parabolic
end take the positive harmonic function with inner boundary zero
obtained by normalizing the inner flux of the outward Dirichlet
solutions. The function is unbounded, because testing a bounded
solution with the parabolic capacity cutoffs gives zero energy.
Harnack and the maximum principle then give uniform divergence to
infinity. The exterior minimum principle in this parabolic case
follows by the same capacity cutoffs applied to the bounded negative
part after subtracting the minimum on $\partial V_s$. These are the Li--Tam
capacity constructions \cite{LiTamEnds}.

For either choice of \(u\), every regular level sufficiently far out,
\(\Sigma_t=\{u=t\}\), is a compact separating surface. The inner
and outer sides are connected by the maximum principle and
one-endedness. The Mayer--Vietoris argument of Section~\ref{sec:cohomology} makes the
level connected. Put \(v=|\nabla u|\), \(J=\int_{\Sigma_t}v\),
and \(F(t)=\int_{\Sigma_t}v^2\), with \(J>0\) fixed by the
harmonic flux. The local gradient estimate on fixed-radius balls
gives \(F(t)\le C Jt\). On regular levels with normal
\(\nu=\nabla u/v\), let $H=\operatorname{div}_{\Sigma_t}\nu$ and let
$K_{\Sigma_t}$ denote the Gaussian curvature. The first variation
formula, the Bochner formula and the Gauss equation give
\begin{equation}\label{harmonic-level}
 F'(t)=-\int_{\Sigma_t}Hv,\qquad
 \frac{\Delta v}{v}
 =H^2+R-\Ric(\nu,\nu)
    +|\nabla_{\Sigma_t}\log v|^2-2K_{\Sigma_t}.
\end{equation}
Testing against a compactly supported function of \(u\) and
integrating twice shows that \(F''\) is the pushforward of
\(\Delta v\). The regularizations \(\sqrt{v^2+\delta^2}\) show that
\(\Delta v\) is a nonnegative measure. The critical set thus
contributes a nonnegative measure. By \eqref{harmonic-level}, Cauchy--Schwarz and
Gauss--Bonnet, with $\chi(\Sigma_t)$ the Euler characteristic,
\begin{equation}\label{eq:three-level-convexity}
 F''\ \ge\ \frac{(F')^2}{F}
     +\int_{\Sigma_t}(R-\Ric(\nu,\nu))\,dA-4\pi\chi(\Sigma_t).
\end{equation}
Use the continuous convex representative of \(F\). If all sufficiently distant
regular levels have \(\chi\le0\), then \(\log F\) is convex on
the positive interval. A finite endpoint of such an interval
cannot have \(F\) tending to zero, by the supporting line
inequality. In the nonparabolic case this contradicts \(F=O(t)\)
as \(t\downarrow0\). Thus there are arbitrarily far separating
spheres or projective planes. In the parabolic case, if all
far levels have negative Euler characteristic,
\eqref{eq:three-level-convexity} gives \(F''\ge4\pi\),
contradicting the same linear upper bound as \(t\to\infty\).
Consequently a parabolic end has a separating exhaustion by
surfaces of nonnegative Euler characteristic.

In an orientable end, if separating spheres occur arbitrarily far
out, choose an ordered cofinal sequence. Cap each intervening
compact cobordism with two balls to give a closed orientable
three-manifold \(Q_j\). A spherical cap pair in \(S^3\) gives a
product cobordism by smooth Schoenflies. If infinitely many
\(Q_j\) are different from \(S^3\), choose \(N\) of them and
nontrivial finite quotients \(G_j\) of their fundamental groups.
Such quotients exist by the Poincar\'e theorem and residual
finiteness \cite[Introduction]{AschenbrennerFriedl}. In each capped band, a regular
neighborhood of the two cap balls joined by a smooth arc is a ball.
Its complement lies inside the original band and is the punctured
closed summand. Removing that summand leaves a connected region
joining the two original boundary spheres. The selected summands
therefore have a connected common remainder with simply connected
spherical overlaps. Van Kampen gives a map to \(\prod_j G_j\)
with trivial image on the remainder. The kernel defines the
connected cover \cite[Theorem 1.38]{HatcherAlgebraicTopology}.
In the degree \(d=\prod_j |G_j|\) regular cover the incidence
graph of the compact blocks has first Betti number
\begin{equation}\label{graph-cycles}
 d\sum_{j=1}^N (1-|G_j|^{-1})-d+1\ \ge\ d(N/2-1)+1.
\end{equation}
Each graph class can be represented by a closed form supported in
the finite collection of separating collars. Periods along lifts
of graph cycles detect independence. By
\eqref{eq:three-coefficients-bound} the dimension is at most $C_Ed$,
contradicting \eqref{graph-cycles} as $N\to\infty$. Thus a
neighborhood of infinity is diffeomorphic to $S^2\times(0,\infty)$.

\subsection{Parabolic torus exhaustions}\label{sec:tori}

By Section~\ref{sec:levels}, an orientable end without a product
neighborhood must be parabolic and admit an exhaustion by nested
separating tori \(T_0,T_1,\dots\). Denote the compact region between consecutive
tori by \(W_j\). Discard finitely many blocks so that all remaining
\(W_j\) are irreducible. Indeed, a prime decomposition that
separates the two boundary tori supplies a separating sphere in
the end. By Section~\ref{sec:levels}, infinitely many such spheres would imply that
the end has a product neighborhood.
In the other case any nontrivial closed summands can be split
off along spheres. For finitely many selected summands choose
nontrivial finite quotients as in the proof of \eqref{graph-cycles}. In the associated cover the
central remainder has \(d\) lifts, each chosen summand has
\(d/|G_j|\) lifts, and there are \(d\) lifted spheres for each
summand. The comparison of \eqref{graph-cycles} with \eqref{eq:three-coefficients-bound} rules out infinitely
many such blocks. An irreducible orientable compact block with
two torus boundary components has incompressible boundary, since
compressing one boundary torus and filling the resulting sphere
would make the block a solid torus. The long torus bands are
therefore irreducible with incompressible seams.

Let $X$ be obtained by attaching a compact orientable filling along
$T_0$. We prove that the locally finite simplicial volume of $X$
is finite. More generally, let $S$ be a connected inner boundary
of a parabolic end in the
nonnegative Ricci region. If \(J_y(s)\) denotes the normal
Jacobian before the cut time, then \(\sqrt{J_y(s)}\) is concave.
It has a uniform linear upper bound, and on a normal minimizing
to infinity it is bounded below by \(1+a_y s\), where \(a_y\)
is its nonnegative limiting slope. Set the Jacobian to zero
after the cut time. Normal integration and dominated convergence
give
\[
 \lim_{r\to\infty}r^{-3}\Vol\{d(S,\cdot)<r\}
   =\tfrac13\int_{\{\mathrm{cut}=\infty\}}a_y^2\,dA.
\]
If the integral were positive, a positive-area set of normals
would have \(a_y\ge a>0\). On each such normal,
Cauchy--Schwarz with \(\int_0^\infty J_y^{-1}\,ds\le1/a\)
gives energy at least \(a\) for every capacity test. This
contradicts parabolicity. The filled manifold \(X\) consequently
has subcubic volume growth.

Write \(r=d(o,\cdot)\) and give \(X\) the length element
\(ds' = ds/(1\vee r)\). Here $1\vee r=\max\{1,r\}$. This metric is proper since
\(\log(1\vee r)\) is \(1\)-Lipschitz for \(d'\).
Collapse \(\overline B(o,A)\) to a point in this metric.
Fix a small \(\rho>0\). The three-dimensional Hausdorff content
of every quotient \(\rho\)-ball tends uniformly to zero as
\(A\to\infty\). Indeed a ball missing the collapsed point lifts
to a \(d'\)-ball at radius \(r>A\), where the radial coordinate
is between \(e^{-\rho}r\) and \(e^\rho r\). Its content is at most
\(C r^{-3}\Vol B(o,2r)\). For a ball containing the collapsed
point, the part away from that point lifts into
\(A<r<e^{2\rho}A\), giving the bound
\(C A^{-3}\Vol B(o,2A)\). Here we used the volume element
\((1\vee r)^{-3}\,dV\) and the fact that the quotient map
does not increase distances.

By \cite[Theorem~3.1]{Papasoglu}, for large \(A\) the proper
quotient maps continuously to a locally finite complex of
dimension at most two, with simplex preimages of diameter at
most \(\rho\). The map is proper, since a compact set meets
only finitely many simplices. Each fiber therefore has a
neighborhood in the target whose preimage has diameter less
than \(2\rho\). Taking a locally finite refinement of order at
most three and pulling it back gives the desired cover.
Discard the sets meeting the closed \(2\rho\)-ball about
the collapsed point. Only finitely many are discarded.
The remaining sets lift to relatively compact open sets
covering the complement of a compact set in \(X\).
For \(x\) in any such lift, that lift lies in
\(B(x,2\rho e^{2\rho}r(x))\), since a shortcut through the
collapsed point cannot realize a distance below \(2\rho\).

The local estimate for the fundamental group follows from
\cite[Corollary~11.2 and the proof of Corollary~11.17]{BGT}.
Rescale a ball with nonnegative Ricci curvature to unit radius.
On its universal cover fix a lift \(z\) of the center.
Put \(a=1/16\). The lifted balls of radius below one about \(z\)
have compact closure, since geodesics of such lengths project
inside the original ball and lift for their entire duration.
For a subgroup \(G\) of the deck group let
\(D_t(G)=\{\gamma\in G:d(\gamma z,z)<t\}\).
These sets are finite for \(t<1\). A maximal \(a\)-separated
subset of \(D_{2a}(G)z\) has cardinality at most a dimensional
constant \(K\), by disjoint \(a/2\)-balls and local Bishop--Gromov
comparison. Thus \(D_{2a}(G)\) lies in at most \(K\) left translates
of \(D_a(G)\), and \(|D_a(G)^2|\le K|D_a(G)|\).
Take \(L\ge1\) from \cite[Corollary~11.2]{BGT} and let \(G\) be generated
by all deck transformations moving \(z\) less than \(a/L\).
The \(L\)-fold product of this symmetric generating set lies
in \(D_a(G)\), so \(G\) is virtually nilpotent. Subdividing a loop
in the concentric \(a/(4L)\)-ball and joining the subdivision
points to the center by minimizing segments expresses its image
as a product of these generators. Apply this with outer radius
\(r(x)/3\) and choose \(\rho\) so small that
\(2\rho e^{2\rho}<a/(12L)\). This gives virtual nilpotence of
the image for each member of the cover inside the corresponding
outer ball. Taking neighborhoods \(X\setminus\overline B(o,r(x)/2)\)
gives amenability at infinity. The finite simplicial volume
criterion of Frigerio--Moraschini \cite[Corollary 12]{FrigerioMoraschini}
applies. Fill \(T_0\) by a solid torus. Since the later tori are
incompressible in the tail, Bargagnati--Frigerio
\cite[Proposition 3.8]{BargagnatiFrigerio} yields
\(\|W_j,\partial W_j\|=0\) for all sufficiently large \(j\).
Geometrization and simplicial volume additivity along
incompressible tori then make each such \(W_j\) a graph manifold
\cite[Section 13.2]{BessieresGeometrisation}.

\subsection{Uniform bounds and characteristic covers}\label{sec:characteristic}

Fix the starting torus. Let \(P\) be a band from \(T_0\) to a
later torus \(T\), and \(V\) the exterior of \(T\). The map
\(H_1(T;\mathbb Q)\to H_1(V;\mathbb Q)\) has rank at least one.
If both independent classes bounded, their finite bounding
chains would lie in one compact band, contradicting the
isotropy of the homology kernel on the oriented boundary.
For rank two put \(Z=P\). For rank one let \(\lambda\)
be the primitive slope spanning the rational kernel and
put \(Z=P(\lambda)\), the Dehn filling along that slope. Each finite
cover \(\widehat Z\to Z\) of degree \(d\) satisfies
\begin{equation}\label{eq:three-cover-upper}
 b_1(\widehat Z;\mathbb C)/d\le C_E+4.
\end{equation}
Here $b_1$ denotes the first Betti number.
The permutation representation defines a rank \(d\)
unitary local system on \(P\). The two unitary boundary matrices
diagonalize together. Every boundary character factors through
the image in \(H_1(V;\mathbb Z)\). In rank two the integral
map is injective, and in rank one the restriction kills
\(\lambda\). Divisibility of the circle group extends these
characters to \(H_1(V;\mathbb Z)\), giving a flat metric
coefficient system on the whole end. The first cohomology of
the cover injects into \(H^1(P;L)\) by the surjection on
fundamental groups under filling. The restriction to the boundary
has rank at most $4d$ since there are at most two boundary tori.
Classes in its kernel are represented by forms vanishing on the collars,
and extending by zero gives independent classes in
\eqref{eq:three-coefficients-bound}. This proves
\eqref{eq:three-cover-upper}.

For a lower bound, let a compact orientable irreducible graph
manifold with incompressible torus boundary be decomposed into
Seifert pieces. Let $k$ be the number of pieces whose base orbifold
has negative Euler characteristic. There is a finite cover of
degree $d$ with
\begin{equation}\label{eq:three-cover-lower}
 b_1/d\ \ge\ k/288.
\end{equation}
Keep a closed product collar at each cutting torus as a separate
block. This leaves \(k\) unchanged and makes every compact block
embedded, even at a self-identification. Distinct blocks then meet
along entire boundary tori, with disjoint collars on either side.
Set \(m=12\). For an orientable base of negative orbifold Euler characteristic \(B\)
with \(b\) boundary components, cap each by a disk with an
order-\(m\) cone point. Denote the orbifold Euler characteristic by
$\chi_{\mathrm{orb}}$. The resulting closed orbifold has
\(\chi_{\mathrm{orb}}=\chi_{\mathrm{orb}}(B)+b/m\le-1/12\), including the
disk with two cone points of orders \(2,3\), which gives the
smallest absolute value. Take a finite smooth surface cover
of this closed hyperbolic orbifold \cite[Theorems~2.3--2.5]{ScottGeometries}. Removing the disks gives a
covered base \(F_0\) with degree \(m\) on every boundary circle,
over which the oriented circle bundle is trivial. In a lifted
boundary let \(a^m=c_i h^{e_i}\), with \(h\) the fiber and \(c_i\)
the product boundary curve. First take a connected degree
\(m\) cover of the closed orientable surface before removing
the disks, so each boundary circle has \(m\) one-sheeted lifts.
On the resulting product the homomorphism to \(\mathbb Z/m\)
given by \(h\mapsto1,\ c_i\mapsto-e_i\) exists because the
prescribed boundary values sum to zero modulo \(m\). Its
kernel produces the characteristic \(m\mathbb Z^2\) subgroup
on every boundary torus. For block cover degree \(d_Q\), the
capped surface has degree \(d_Q/m\) over the orbifold. Its
handle classes give \(2g(F)\ge d_Q/144\) independent classes
supported away from the boundary. For a nonorientable base
first take the orientable double, of degree one on each boundary
circle, and use the bound \(d_Q/288\).

When the base orbifold has Euler characteristic zero, the piece
is either $T^2\times I$, with $I=[0,1]$, or the orientable twisted
interval bundle over the Klein bottle.
For the latter, with \(xyx^{-1}=y^{-1}\) and boundary group
\(\langle x^2,y\rangle\), use \(\langle x^{2m},y^m\rangle\).
These pieces also admit the same characteristic boundary covers.
Taking copies to a common total degree on every block allows
all lifted tori to be matched. The boundary subgroups are
characteristic, so the seam maps lift \cite[Lemma~2.5]{NagelCharacteristicCovers}, and the matching has
the required degree. The cohomology classes dual to the handle cycles restrict
to zero on the boundary. Lift them to relative cohomology and
extend by zero across the collars. They still pair with the
chosen cycles by the identity matrix. This
gives \eqref{eq:three-cover-lower}, also if the chosen cover
is disconnected. A graph band with exactly two boundary tori
and with every piece of zero characteristic consists of
product bands in a chain, so it is a product.

If rank two occurs at arbitrarily far tori, truncate there.
Combine the Seifert decompositions of the original bands,
keeping their level tori as interfaces. Collars inserted at cut
tori are torus products. Every nonproduct block inside the
truncation contributes at least one Seifert piece counted by $k$
in \eqref{eq:three-cover-lower}. Infinitely many nonproduct blocks
would contradict \eqref{eq:three-cover-upper}. If the rank
is eventually one, pass to a subsequence of tori so that the
inner torus of every resulting band \(A_i\) already has rank
one in that band. This is possible because the rational
bounding chain lies in a compact band. In the nonproduct case
every \(A_i\) can be chosen to contain a nonproduct block and
has incompressible boundaries. A product band cannot contain
such a block because any incompressible separating torus in
a torus product is parallel to its boundary
\cite[Corollary~3.2]{WaldhausenProduct}.

\subsubsection*{Dehn filling of the outer torus}
No Dehn filling of the outer boundary of \(A_i\) is a solid
torus. Otherwise embed the filled solid torus as an unknotted
solid torus in \(S^3\). The filling core and the complementary
core give a two-component link with exterior \(A_i\). The
complementary core is an unknot, and irreducibility of \(A_i\)
implies that the link is nonsplit. Its exterior has vanishing
relative simplicial volume since all its pieces are Seifert
fibered. The link has nonzero linking number by
Bargagnati--Frigerio \cite[Theorem 4.1]{BargagnatiFrigerio}.
Writing the two longitudes in the meridian basis then gives
rank two on both boundary tori, contrary to the choice of
\(A_i\).

Fill the far torus after \(A_N\) along its rational kernel
slope \cite{GordonFilling} and attach
the bands in reverse order. As long as the
prime factor containing the remaining boundary is a solid
torus, each new attachment adds a nontrivial closed prime
factor, by the assertion just proved for $A_i$. After the first change
to an incompressible boundary factor, subsequent attachments
are incompressible torus gluings and preserve the incoming
bands. Each partial filling is the same outer cap together
with the corresponding closed subband of the original
truncation. Its remaining boundary is the original cut torus.
Relative simplicial volume does not increase under torus
filling and is additive under connected sum
\cite[Theorem~1.3]{BucherEtAlAmenableGluing}.
Thus the irreducible boundary factor after the transition is
a graph manifold \cite[Section~13.2]{BessieresGeometrisation}.
If there are
\(s\) steps of the first kind and \(k\) retained bands after
the transition, \(s+k\ge N-1\). The finite-quotient sphere
argument gives a cover with \(b_1/d\ge s/2-1\), and the
characteristic cover of the boundary factor gives another with
\(b_1/d\ge k/288\). For the latter, extend the permutation
representation trivially over the closed free factors.
Both estimates are subject to \eqref{eq:three-cover-upper}.
Letting \(N\to\infty\) proves that the oriented end is eventually
a torus product.

\subsection{Descent from the orientation cover}\label{sec:orient}

If some neighborhood of infinity is orientable,
Sections~\ref{sec:levels}--\ref{sec:characteristic} apply to it.
Consider the orientation double cover of a nonorientable end.
If every neighborhood of infinity is nonorientable, the lift of every distant neighborhood is connected,
and the lift of its inner side is also connected once that side
contains a fixed orientation-reversing loop. The connected
overlap argument of Section~\ref{sec:cohomology} on the cover rules out an orientable separating
surface at such distances. Thus the exhausting surfaces may be
chosen to be projective planes or Klein bottles.

Distant projective planes lift to separating spheres. The lifts
of the intervening bands are \(S^2\times I\). Cap both spheres
by balls and extend the free boundary involutions by the
antipodal models, using the classification of free involutions
of \(S^2\). The resulting \(S^3\) involution has precisely two
isolated fixed points. The theorem of Dinkelbach and Leeb \cite[Theorem E]{DinkelbachLeeb}
conjugates it smoothly to the linear model. Removing invariant
small balls around the two fixed points gives a quotient
\(\mathbb{RP}^2\times I\). Within the capping balls the removed
small balls may be taken star-shaped in the original coordinates
by the invertible derivative at each center. Enlarging them to
the original cap boundaries removes only product collars.
This identifies the original bands as projective-plane products.

If the distant chosen surfaces are Klein bottles with a torus
product lift, a lifted torus has projection degree one to the
standard torus. It is incompressible and parallel to a slice of
the product. Each band upstairs is \(T^2\times I\). The deck
involution preserves both ends and the product action theorem
of Meeks--Scott \cite[Theorem 8.1]{MeeksScott} identifies the
quotient as the Klein bottle times \(I\).

It remains to descend a spherical product lift when the chosen
surfaces are Klein bottles. Take a compact band in the lift
whose interior contains a separating standard sphere. On its
\(\pi_2\), take the kernel of the ambient rational second-homology
class of a lifted sphere. The product retracts to its spherical
factor, so this is the kernel of the projection degree. A standard
slice has degree one. Naturality under the deck transformation
makes the kernel invariant under the fundamental group of the
quotient band. The deck map preserves the lifted inward collar and hence the inward end. The
sphere theorem relative to this invariant subgroup, in its
projective-plane version \cite[Theorem~I.9 and Remark~I.10]{JacoSphere}, gives
a sphere or a double cover of an embedded projective plane
with class outside the kernel. If the plane is one-sided, its
normal line bundle and its tangent bundle have the same nonzero
orientation character. Their sum has trivial orientation character
\cite[\S\S4 and 6]{MilnorStasheff},
so the ambient orientation cover splits over the plane. The lifted
sphere would then factor through a copy of \(\mathbb{RP}^2\), whose
second rational homology vanishes \cite[Example 2.42]{HatcherAlgebraicTopology}.
Its intersection number would be zero. Thus the plane is two-sided.
An embedded sphere downstairs would give two
separating spheres upstairs. They are ordered by nesting, so
the deck map preserving both sides cannot interchange them.
The resulting projective planes can therefore be used in
arbitrarily far disjoint bands. Give each intervening band its
projective-plane product coordinates with the two boundary levels
specified. Reparametrize the cross-sections on successive bands so
that their product maps agree on the shared boundary. The bands form
a locally finite closed cover of the outward tail, so these maps
paste to a homeomorphism. Uniqueness of smoothing for
three-manifolds \cite{Moise} gives the smooth product on the open
tail. This completes the proof of
Theorem~\ref{ends}(1).

\subsection{Realizing the prescribed end types}\label{sec:realize}
To prove Theorem~\ref{thm:three-dichotomy}, first suppose that
$\partial W\ne\varnothing$ and that $W$ has the stated product ends.
We construct a complete metric on $W$ and restrict it to $\Int W$.
Fix $0<\varepsilon<1/4$. On an end with cross-section $S^2$ take
\[
 \frac{dr^2}{1+Cr^{-m}}+r^2h_{S^2},\qquad C>0,\quad m>2.
\]
Its radial and tangential Ricci eigenvalues, in units
\(Cr^{-m-2}\), are \(m\) and \(m/2-1\). The least eigenvalue
divided by the scalar curvature is \((m-2)/(4(m-1))\), which exceeds
\(\varepsilon\) for sufficiently large \(m\). Pass to the
antipodal quotient for the projective plane. For a flat
torus or Klein bottle use \(dr^2+r^{2p}h_{\mathrm{flat}}\)
with \(0<p<1/2\). The radial and tangential values in units
\(r^{-2}\) are \(2p(1-p)\) and \(p(1-2p)\), and the minimum
ratio is \((1-2p)/(4-6p)\). Take \(p\) sufficiently small.
All of these exterior metrics are complete toward infinity.

Prescribe the models on closed product neighborhoods of infinity, where
the pinching is strict. Their complement in the filled manifold is
connected. Indeed one can compress the radial coordinates onto
truncated intervals while leaving the compact core fixed.
Form the double along $\partial W$ and prescribe the models
only on the tails of the first copy. Extend them by a partition of
unity to a background metric on the double, fixed in a neighborhood
of the prescribed set. Its complement is connected through the
boundary $\partial W$, and a ray in a tail of the second copy escapes every
compact subset. This is the relative open-manifold condition in the
extension below.
The differential relation on two-jets of metrics
\(\Ric>\varepsilon Rg\) is open and invariant under local
diffeomorphisms. At a fixed positive metric and first jet
the Ricci map on the second jet is affine and surjective because
varying a conformal Hessian \(B\) with zero value and first
derivative changes Ricci by
\(-B-(\tr B)g\). Its admissible fibers are convex.
For example, in the interior prescribe a positive multiple of $g$
as the formal Ricci tensor. Since $1-3\varepsilon>0$, this satisfies
the strict inequality. The affine surjection admits smooth local
choices of the second derivatives. Convexity allows us to combine
them by a partition of unity and interpolate with the prescribed
jets in the collars. The relative open-manifold \(h\)-principle
of Eliashberg--Mishachev \cite[Theorem 7.2.4]{EliashbergMishachev}
gives a genuine extension fixed near the prescribed set.
Restrict to the first copy. For the warped models above,
the radial coordinate has bounded metric gradient on each
tail with \(r\ge1\). Cut off each radial coordinate in the
interior of its product chart and sum the resulting functions.
The sum is smooth and agrees with \(r\) on each sufficiently
far tail. Its sublevels are compact because each cross-section
is compact and the omitted core is compact. Its gradient is
bounded on the tails and on the remaining compact set. A
Cauchy sequence for the filled metric therefore lies in a
compact sublevel and converges. The filled metric is complete
and has \(R>0\) on an open subset.

By Section~\ref{sec:cut} the intrinsic completion of $\Int W$
is $W$. This proves $\Theta(W)\ge1/4$ under the stated topological
assumptions. Theorem~\ref{main} gives the reverse inequality for
$\partial W\ne\varnothing$ and gives $\Theta(W)=0$ when
$\partial W=\varnothing$. If one of the required conditions on the
ends fails, Theorem~\ref{ends}(1) rules out an admissible metric
satisfying \eqref{pin}. This proves Theorem~\ref{thm:three-dichotomy}.\qed
\section{Exterior pinching with nonnegative Ricci curvature in dimension three}\runninghead{Exterior pinching in dimension three}
\label{sec:exterior-flat-three}

To apply \cite[Theorem~1.1]{LeeTopping} in the proof of
Theorem~\ref{ends}(2), we first extend the pinching inequality across
a compact set by a conformal change.

\begin{lemma}\label{lem:compact-positive-ricci-repair}
Let \((M^n,g)\) be complete and connected, without boundary,
with \(n\ge3\), \(\Ric_g\ge0\) and \(\Ric_g>0\) at one point.
Suppose \(\Ric_g\ge\varepsilon R_g g\) outside a compact set for some \(\varepsilon>0\).
There is a smooth metric \(\widehat g=e^{2u}g\), with \(u\)
compactly supported, and a constant \(b>0\) such that
\(\Ric_{\widehat g}\ge b R_{\widehat g}\widehat g\ge0\).
For any prescribed compact set the construction can arrange
\(\Ric_{\widehat g}>0\) there.
\end{lemma}

\begin{proof}
Fix \(0<\delta<\min(\varepsilon,1/[2(n-1)])\). On symmetric
two-tensors put \(C_\delta(A)=A-\delta(\tr_g A)g\).
For two conformal metrics, \((\tr_{\widehat g} A)\widehat g
=(\tr_g A)g\), so the comparison may be made in the old metric.
Choose a compact domain \(D\) with the original exceptional
set and the prescribed compact set in its interior. On
\(M\setminus\operatorname{Int}D\) we preserve the property
that the Ricci tensor is zero or is positive definite with
strict \(C_\delta>0\). At the start this follows from
\(\varepsilon>\delta\). We also preserve nonnegative Ricci
curvature everywhere.

Consider a coordinate ball with reference normal radius \(r\).
Let \(0<a<b\) be radii with the closed inner ball \(r\le a\)
already in the positive Ricci region and the closed outer
ball in the chosen chart. Put \(q=b^2-r^2\) and
\[
 u=-t\exp(-L/q)\quad(r<b),\qquad u=0\quad(r\ge b).
\]
This is smooth at the center and at $r=b$. On
\(a\le r<b\) its derivative is positive and
\[
 \frac{-u''}{u'}=\frac{2Lr}{q^2}-\frac1r-\frac{4r}{q}.
\]
For \(L\ge4b^2\) this is at least \(La/b^4-1/a\).
Set \(A=-u''\). In the conformal Ricci formula the second
radial derivative contributes
\[
 A\bigl(|dr|_g^2g+(n-2)dr\otimes dr\bigr).
\]
Its smallest eigenvalue is \(A|dr|_g^2\) and its trace is
\(2(n-1)A|dr|_g^2\). The remaining terms have operator norm
at most \(C u'+C'(u')^2\), since the reference radius has
bounded Hessian and a strictly positive lower bound for
\(|dr|_g\) on the compact annulus. The error after applying
\(C_\delta\) has norm at most \(1+n\delta\) times this bound.
Choose first \(L\) large and then \(t\) small. The error is
strictly less than the least eigenvalue
\((1-2(n-1)\delta)A|dr|_g^2\) of the main contribution
after applying \(C_\delta\). Thus the Ricci increment on
\(a\le r<b\) is positive definite and satisfies the strict
pinching inequality with coefficient $\delta$.
On \(r\le a\), compactness allows us to decrease $t$ so that we
preserve positivity and the strict $C_\delta$ inequality on the intersection with the
closed exterior of \(D\). Outside the ball the metric
is unchanged.

Starting at the given positive point, take finitely many
chains of overlapping coordinate balls reaching and
covering \(D\). Such chains exist by connectedness,
compactness, and the availability of a reference normal
ball centered at a point of the preceding positive
region. At each step the smaller radius is chosen inside
the already positive region. The construction makes the
whole open ball positive and keeps all previously positive
points positive. After finitely many steps Ricci is positive
on \(D\). The minimum of \(\lambda_{\min}(\Ric_{\widehat g})/
R_{\widehat g}\) on \(D\) is positive. The smaller of this
minimum and \(\delta\) gives a global coefficient. The
change has compact support and its conformal factor is
bounded above and below by positive constants, so
completeness is preserved.
\end{proof}

\begin{proof}[Proof of Theorem~\ref{ends}(2)]
If $\Ric_g$ were positive definite at some point,
Lemma~\ref{lem:compact-positive-ricci-repair} would give a complete
metric on $M$ satisfying \eqref{pin} globally and having positive
Ricci curvature at that point. This contradicts the theorem of
Lee and Topping \cite[Theorem~1.1]{LeeTopping}, since $M$ is noncompact.
On \(M\setminus K\), \(R_g>0\) at a point would make \(\Ric_g\)
positive definite there by the assumed exterior inequality.
Thus \(R_g=0\) throughout \(M\setminus K\). The original Ricci
tensor is nonnegative, so its zero trace means it vanishes.
In dimension three the Riemann tensor is determined by Ricci, so
the exterior is flat.
\end{proof}

\section{Noncollapsed ends and harmonic coordinates}\label{annuli}\runninghead{Noncollapsed ends}
Consider a single end in dimension $n\ge4$, with
$\Ric\ge b Rg\ge0$ on a tail, $b>0$, and
$\alpha=\AVR(E)>0$. Throughout we take a representative cut off
by a compact smooth section with no other ends on that side.
Finiteness of the ends follows as in Section~\ref{sec:levels}
from \cite[p.~371]{CaiEnds}. We prove \eqref{mass-decay} on large annuli.
In dimension four the same argument identifies the cross-section
in Theorem~\ref{ends}(3). In all dimensions $n\ge4$,
Section~\ref{upper} uses \eqref{mass-decay} to prove
Theorem~\ref{extra}(1) and the last incomplete case of Theorem~\ref{main}.
\subsection{Noncollapsed annuli of the original end}\label{sec:annular}

Move the inner boundary \(S\) outward so that the nonnegative Ricci
condition holds on its entire outer side. Let \(\rho=d(S,\cdot)\).
On a smooth double take \(r=d(o,\cdot)\) with \(o\) in the
compact collar, so \(|r-\rho|\le C\) on the end. Write \(V_s\)
for the unique unbounded outer component of \(\{r>s\}\).
By \eqref{annulus-connected}, which holds in every dimension,
\(V_s\cap\{r<t\}\) is connected for all large $s$ and all $t>s$.
The annular covering in \cite[Theorem~B]{CheNunez} gives a chain of bounded
length for each fixed ratio of radii. Local Bishop--Gromov
comparison transports relative ball volumes along these chains.

Before the normal cut time write \(J_y(t)\) for the
Jacobian and put \(q_y(t)=J_y(t)/(t+\tau)^{n-1}\), with \(\tau>0\)
chosen so \((n-1)/\tau\) dominates the initial mean curvature.
Extend \(q_y\) by zero after the cut time. Riccati comparison
makes $q_y$ nonincreasing. Thus $D(t)=\int_S q_y(t)\,dA(y)$
has a finite limit. Normal integration gives
\begin{equation}\label{normal-volume}
 V_E(s)=\int_0^s(t+\tau)^{n-1}D(t)\,dt,\qquad
 \lim_{s\to\infty}\frac{V_E(s)}{\omega_n s^n}=
              \frac{D(\infty)}{n\omega_n}.
\end{equation}
This proves existence of the limit used in Section~\ref{sec:cut},
even when it is zero. Here $D(\infty)=n\omega_n\alpha>0$.
The normal geodesics that minimize for all time contribute at
least $cs^n$ to the volume of $\{s<\rho<2s\}$.
The volume reached only by normals with finite cut time in
\(\{a s<\rho<a' s\}\) is at most
\begin{equation}\label{finite-normal}
 C(a,a')s^n\bigl(D(as)-D(\infty)\bigr)=o(s^n).
\end{equation}
This follows by integrating \(J_y(t)\le(t+\tau)^{n-1}q_y(as)\)
over the normals of finite cut time and the specified interval.

Every sufficiently distant \(x\) belongs to \(V_{\theta r(x)}\)
for any fixed \(0<\theta<1\). Otherwise let \(s_i\) be the
supremal outer level of the component containing a counterexample
\(x_i\), so \(s_i\to\infty\) and \(s_i\le\theta r(x_i)\).
Along a shortest path to \(o\) take \(y_i\) with
\(r(y_i)=(1+2\eta)s_i\), where \(1+2\eta<1/\theta\).
A fixed relative ball about \(y_i\) is in a bounded
component beyond \((1+\eta)s_i\) and inside \(V_{(1-\eta)s_i}\).
It can only be reached by finite-cut normals. Any infinite
one directed further out would escape within the same
component. Equation \eqref{finite-normal} gives \(o(s_i^n)\)
for this ball. On the other hand, the normals minimizing to
infinity contribute \(c s_i^n\) in a fixed annulus of
\(V_{(1-\eta)s_i}\). Transferring the lower bound from a
ball covering part of this annulus to the ball at \(y_i\)
along the finite chain is a contradiction.

It follows that every relative interior ball on a fixed
multiple of a distant annulus has volume bounded below by
a fixed multiple of the \(n\)-th power of the annular scale.
The end has relative annular connectedness and the
associated local Poincar\'e estimates
\cite[Proposition 7.10 and Corollary 7.13]{GrigoryanSaloffCoste}.
Any sequence \(r_i\to\infty\) has a subsequence for which
\(r_i^{-2}g\) tends on annuli to a noncollapsed metric cone
with connected compact link. Let \(A(t)\) denote the cut-normal
area density of \(\rho\). For \(0<a<b\), the volume of the
rescaled annulus \(\{a<\rho/r_i<b\}\), divided by
\(r_i^{1-n}A(ar_i)\), tends to \(\int_a^b(t/a)^{n-1}\,dt\).
We choose inner radii from the common full-measure set on which
the cut-normal density equals the level area. Laplacian
comparison along the outward minimizing segments gives
\(\Delta_{r_i^{-2}g}(\rho/r_i)\le (n-1)/a\) at the inner
level in the barrier sense. At a cut point the comparison
uses distance from a point shifted along a minimizing segment,
followed by the limit as the shift tends to zero.
Together with the relative ball volume bounds, these are the
hypotheses of the annular almost-rigidity theorem of
Cheeger--Colding \cite[Theorem 4.85]{CheegerColding1996}
with \(f(t)=t\). We use the length metrics from the slightly larger
annuli in that theorem. A diagonal subsequence identifies the links on
nested annuli by radial transport, since the radial coordinate
is preserved on overlaps. Relative annular connectedness
gives connectedness of the common link, and adjoining the
collapsed inner boundary gives the vertex.

\subsection{A local integral estimate for scalar curvature}
\label{newton}
We will use the same estimate on large annuli and on balls
contained in them. Suppose \(n\ge3\), \(b>0\), \(v_0>0\),
\(\Ric\ge bRg\ge0\) on \(B(p,40L)\), and
\(\Vol B(p,L)\ge v_0 L^n\), with all the balls used below
compactly contained in the interior. There are positive
constants \(c,C\), depending on \(n,b,v_0\), such that
\begin{equation}\label{eq:end-newton}
 \sup_{x\in B(p,cL)}\int_{B(x,cL)}
 d(x,y)^{2-n}R(y)\,dV(y)\le C.
\end{equation}
If a sequence of such balls converges in pointed measured
Gromov--Hausdorff distance to the entire Euclidean space,
with $L$ tending to infinity, then the
quantity on the left with any fixed radius in place of
\(cL\) tends to zero.

To prove \eqref{eq:end-newton}, vary the pole
within the permitted interior and use a smooth Dirichlet
domain containing its \(4L\) ball and contained in its
\(5L\) ball. Write \(G\) for the ordinary Green kernel and
\(k=(n(n-2)\omega_n)^{-1}\). Laplacian comparison gives
\(G\ge k(r^{2-n}-(4L)^{2-n})\) for \(r<4L\).
The local Sobolev inequality and the test \(\min(G,s)\)
give \(\Vol\{G>s\}\le C s^{-n/(n-2)}\). Integration of the
distribution bound and the harmonic mean-value and
gradient estimates on balls avoiding the pole give
\(G\le Cr^{2-n}\), \(|dG|\le Cr^{1-n}\) for \(r\le3L\).
Put \(k=1/((n-2)|S^{n-1}|)\), where $|S^{n-1}|$ is the area of the unit sphere, and
write \(G=k\beta^{2-n}\), \(z=|d\beta|\), and \(W=Gz^2\).
Colding's Green identity \cite[Lemma 2.40]{ColdingGreen}
gives
\begin{equation}\label{green-differential}
 \Delta W=
 \frac{G}{2\beta^2}
 \left(\left|\Hess\beta^2-\frac{\Delta\beta^2}{n}g\right|^2
       +\Ric(\nabla\beta^2,\nabla\beta^2)\right)
 \ge2bRW.
\end{equation}
Set \(t=2b\) and take the Dirichlet kernel \(G_t^\Xi\)
for \(-\Delta+tR\) in a smooth domain with
\(B(p,L)\subset\Xi\subset B(p,2L)\), with the notation
centered at the pole. Choose \(q_L=CL^{2-n}\) so that \(W\le q_L\) on
\(\partial\Xi\). For \(\tau>0\) the function
\(W-q_L-(1+\tau)G_t^\Xi\) is nonpositive on sufficiently
small spheres about the pole by equality of the leading
singularities. On the region between the sphere and
\(\partial\Xi\), its image under \(\Delta-tR\) is
nonnegative. Apply the maximum principle there, send the
inner radius to zero and then let \(\tau\downarrow0\).
This yields \(G_t^\Xi\ge W-q_L\) at every point away from the pole.
For a regular level \(s=k\ell^{2-n}\) use
\(e_s=\min(1,G/s)\), whose Laplacian measure
\(-\Delta e_s=|dG|\,dA/s\) has total mass \(1/s\) by the unit
flux of \(G\). Dirichlet
representation gives
\begin{equation}\label{flux-bound}
 t\int_\Xi G_t^\Xi(p,y)R(y)e_s(y)\,dV(y)
 \le 1-\frac{\ell^{1-n}\int_{\{\beta=\ell\}}z^3\,dA}
              {|S^{n-1}|}+\frac{q_L}{s}.
\end{equation}
Set \(A=\{\ell_0<\beta<2\ell_0\}\) and
\(I=|S^{n-1}|\int_{\ell_0}^{2\ell_0}\ell^{n-1}\,d\ell\).
The Green upper bound puts \(A\) inside a ball of radius
\(C\ell_0\), so \(\Vol(A)\le C\ell_0^n\).
The unit Green flux and coarea give \(\int_A z^2\,dV=I\).
A second application of coarea identifies the average
of the normalized cubic flux, with weight
\(|S^{n-1}|\ell^{n-1}/I\), as \(I^{-1}\int_A z^4\,dV\).
By Cauchy--Schwarz this average is at least \(I/\Vol(A)\).
Thus we can choose a regular level with normalized cubic
flux at least a fixed \(c_0>0\).
Take \(\ell_0/L\) small enough that \(q_L/s\le c_0/2\).

Choose a smaller smooth domain \(D\) so that for every
pole \(p\in D\), the entire domain \(D\) lies inside the
corresponding \(\Xi\) and inside the region where \(G\ge s\).
This follows from the uniform lower bound for \(G\) and
the fact that the chosen \(\ell\) lies in
\([\ell_0,2\ell_0]\). Domain monotonicity gives
\(G_t^D(p,\cdot)\le G_t^\Xi(p,\cdot)\) on \(D\).
Since \(e_s=1\) there, \eqref{flux-bound} gives
\[
 t\int_D G_t^D(p,y)R(y)\,dV(y)\le 1-c_0/2
 \qquad(p\in D).
\]
The solution of \((-\Delta+tR)h=0\) with boundary value one is smooth up to the boundary.
The Dirichlet representation for \(1-h\) gives
\(h(p)=1-t\int_D G_t^D(p,y)R(y)\,dV(y)\ge c_0/2\)
throughout \(D\).
The ordinary Green representation
\(1-h(p)=t\int_D G^D(p,y)R(y)h(y)\,dV(y)\)
and the lower kernel bound prove \eqref{eq:end-newton}. In the Euclidean
limit take \(L\to\infty\) sufficiently slowly. The Green
kernels converge off the pole to the Euclidean kernel,
by the two-sided bounds, harmonic compactness and unit
flux. On a fixed height band the volume tends to the
Euclidean value, which is also the exact unit-flux
value of the displayed \(z^2\) integral. Cauchy--Schwarz
therefore gives normalized cubic flux at least \(1-o(1)\).
The boundary error tends to zero. The same replacement
by the ordinary Green kernel gives \(h\ge1-o(1)\) and
convergence to zero in \eqref{eq:end-newton}. The estimates are uniform in
moving poles in a fixed ball, since a sequence of
violating poles would have the same Euclidean limit
with a shifted center.

\subsection{The capacitary potential at infinity}\label{sec:capacity-potential}

Let $u$ be the capacitary potential of $S$, the minimal positive
harmonic function on the end with boundary value one on $S$.
It tends uniformly to zero at infinity. On distant annuli
$u\asymp\rho^{2-n}$.
To see the two-sided estimate, compare its fixed flux
with the capacity of a distant cross-section, comparable to \(\rho^{n-2}\)
by volume and Poincar\'e comparison. Pairing the two
potentials by their Dirichlet energy expresses that flux
as the integral of $u$ against the equilibrium measure of the
cross-section. The total mass of the measure is the capacity.
Annular Harnack comparison now gives the asserted
bounds \cite[(7.7)--(7.9)]{GrigoryanSaloffCoste}.

Write $g_i=r_i^{-2}g$ and $u_i=r_i^{n-2}u$. By harmonic
compactness on the nested annuli \cite{CheegerColding1996,CCIII}
any limit $u_\infty$ lies between positive multiples of $s^{2-n}$
on the cone, where $s$ denotes its radius. Expand $s^{n-2}u_\infty$
in eigenfunctions on the compact link. The link has discrete
spectrum by local doubling, Poincar\'e and compact embedding.
With $z=\log s$, the coefficient for eigenvalue $\lambda$ satisfies
$a''-(n-2)a'-\lambda a=0$, by testing on the warped product.
Boundedness at both ends excludes every positive mode and the
nonconstant zero mode. Connectedness gives
$u_\infty=c\,s^{2-n}$ with $c>0$.
\subsection{Regularity of the annular cone and of its levels}\label{sec:harmonic-radius}

Fix $0<\eta<1$ small. The $C^0$ harmonic radius at $x$ is the
supremum of $r$ such that $B(x,r)$ admits harmonic coordinates
in which $g_{ij}(x)=\delta_{ij}$ and $\sup_{B(x,r)}|g-I|<\eta$.
Local harmonic coordinates exist by DeTurck and Kazdan
\cite[Lemma 1.2]{DeTurckKazdan}. If a sequence of interior balls of increasing radii has an entire
Euclidean limit but the harmonic radius at its centers does
not tend to infinity, choose a new point by approximately
minimizing the radius divided by the distance to the boundary
of a large ball. After rescaling the harmonic radius of the
new point is one and all harmonic radii in an increasing
interior are at least \(1/4\). Bishop--Gromov comparison on
the original almost Euclidean balls gives Euclidean volume density
at every fixed radius after recentering. Colding's almost rigidity
theorem \cite[Theorem 0.8]{ColdingVolume} identifies the new pointed
limit with Euclidean space.

In these charts the metric equation is
\(\Delta_g g_{ab}=-2\Ric_{ab}+Q_{ab}(\partial g)\), where
\(|Q|\le C|\partial g|^2\) in the fixed ellipticity range.
Local uniform compactness of the metrics follows from \eqref{morrey}
below. Its proof requires only this equation, the pinching and the
small-oscillation estimate for a scalar harmonic function used next.
In these coordinates each component of the harmonic splitting
map satisfies a uniformly elliptic equation in nondivergence form
whose coefficients are close to those of the Euclidean Laplacian.
Interior \(W^{2,p}\) bounds
with \(p>n\) follow by cutoff interpolation and absorption in the
constant-coefficient estimate \cite[Corollary 9.10 and \S\S9.3--9.5]{GilbargTrudinger}.
Morrey's estimate \cite[Theorem 7.17]{GilbargTrudinger} gives equicontinuity
of the first derivatives, so the
\(L^2\) Gram estimates for the splitting map make its Gram
matrix uniformly close to the identity on inner balls.
There it is a local diffeomorphism. On each fixed larger ball
the normalized splitting map approaches an isometry. Hence the
image of its boundary is disjoint from a smaller target ball.
The inverse component containing the center is proper over this ball.
The target is simply connected, so this component gives a chart of
radius greater than one, a contradiction. At a regular
point of an annular limit the same argument applies if
a vanishing chart radius is assumed, since volume density
one forces the further rescaling to have a Euclidean limit.

\subsection{Scalar concentration and regular charts}\label{charts}
We prove the estimate \eqref{morrey} used in
Section~\ref{sec:harmonic-radius}. It will also control the
Christoffel symbols in Section~\ref{sec:limit-div}.
We work in Euclidean coordinates on a harmonic coordinate ball with
$\|g-I\|_\infty\le h$. Put $a_0=(n-2)/2$, $b_0=1/2-b$,
$P=Rg/2-\Ric$, $d=\det(g_{ij})$ and
\[
  \mathcal T^{ij}=-\frac12\partial_k\partial_l
       \{d(g^{ij}g^{kl}-g^{il}g^{kj})\}.
\]
This symmetric density has zero ordinary divergence by antisymmetry
in $i,k$, and $\mathcal T^{ij}=dP^{ij}+O(|Dg|^2)$.
Indeed, after a constant linear change making $g=I$ at a point, the
second-order linear part of the double derivative before multiplication
by $-1/2$, acting on $k$, is
\[
 \delta_{ij}(\Delta\tr k-\partial_{ab}k_{ab})
 -\partial_{ij}\tr k-\Delta k_{ij}
 +\partial_j\partial_a k_{ia}+\partial_i\partial_a k_{aj}
 =2\Ric'_{ij}-R'\delta_{ij}.
\]
Both principal expressions have the same transformation under
constant linear changes. All remaining terms are quadratic in $Dg$.

Write $M(t)=\int_{B_t}R\,dx$, $E(t)=\int_{B_t}|Dg|^2\,dx$ for
coordinate balls. Test with the position vector relative to the
center. The trace and radial bounds on $P$ imply
\[
 (a_0-Ch)M(t)\le(b_0+Ch)t M'(t)+C(E(t)+t E'(t)).
\]
Choose $n-2<\sigma<\min(n,a_0/b_0)$ and
$\sigma<\lambda<a_0/b_0$. For small $h$, integration after division
by $(b_0+Ch)t^{\lambda+1}$ gives
\[
              M(\theta t)\le\theta^\lambda M(t)+CE(t).
\]
Let $H$ be the componentwise harmonic replacement of $g$ on $B_t$
with the same boundary values, for $A=\sqrt d\,g^{-1}$.
The maximum principle gives $\|g-H\|_\infty\le Ch$. Testing the
metric equation by $g-H$ and using energy orthogonality gives
$\int|D(g-H)|^2\le Ch(E(t)+M(t))$.
Since $\partial_i A^{ij}=0$, the small-oscillation $W^{2,p}$
estimate of Section~\ref{sec:harmonic-radius}, after subtracting a mean and using the local
mean-value inequality, gives
$\sup_{B_{t/2}}|DH|\le Ct^{-n/2}E(t)^{1/2}$. Thus
\[
       E(\theta t)\le C(\theta^n+h)E(t)+ChM(t)\quad(0<\theta<1/4).
\]
Choose $\theta$ small, then $K$ large and finally $h$ small to
give $(M+KE)(\theta t)\le\theta^\sigma(M+KE)(t)$.
For initialization take a cutoff $\zeta$ from $t$ to $2t$. Testing
the equations with $\zeta^2(g-I)$ and taking the coordinate trace
against $\zeta^2$ respectively give, for
$F=\int\zeta^2|Dg|^2$, $N=\int\zeta^2R$, $L=\int|D\zeta|^2$,
\[
            F\le ChN+Ch^2L,\qquad N\le C\sqrt{FL}+CF.
\]
Here the Ricci tensor is positive semidefinite. Absorption followed
by iteration proves, on every such interior ball,
\begin{equation}\label{morrey}
 M(s)+E(s)\le Ch t^{n-2}(s/t)^\sigma\quad(0<s\le t).
\end{equation}
Poincar\'e and the Campanato characterization give a uniform
$C^{0,\gamma}$ bound on smaller charts, with
$\gamma=(\sigma-n+2)/2>0$. One can decrease $\gamma$ throughout.
In particular, chart compactness at a fixed positive harmonic
radius holds also on general limiting charts.

For the cone sequence above, the same interior $W^{2,p}$ estimate
gives $C^1$ convergence of $u_i$ on regular charts. Put
$\beta_i=u_i^{-1/(n-2)}$ and $W_i=u_i |d\beta_i|^2$.
On smaller regular charts
$|d\beta_i|^2\to c^{-2/(n-2)}$ and $W_i$ has a positive lower bound.
The identity in \eqref{green-differential} is local for positive
harmonic functions. For each nonnegative compactly supported coordinate
cutoff $\xi$ it gives
\[
 2b\int\xi R_{g_i} W_i\,dV_{g_i}\le
 \int(W_i-c^{-2/(n-2)}u_i)\Delta_{g_i}\xi\,dV_{g_i}\longrightarrow0.
\]
In harmonic coordinates $\Delta_{g_i}\xi$ is uniformly bounded.
Thus any weak limit $\mu$ of $R_{g_i}dV_{g_i}$ vanishes on the regular
part. Existence on compact subannuli follows from \eqref{eq:end-newton}.
Truncating the Newton kernels at moving centers before passing to the
limit gives $\int_{B_s(x)}d(x,y)^{2-n}\,d\mu(y)<\infty$ for small
$s$ at every $x$. It follows that $\mu(B_s(x))=o(s^{n-2})$.
For a tangent cone first fix its scale, choose a sufficiently late
term in the original sequence, then decrease the scale. This diagonal
procedure gives smooth approximating balls on which the rescaled
untruncated scalar integrals tend to zero on each fixed ball.

\subsection{Convergence on the regular set}\label{sec:smooth-limit}
On regions covered by $C^0$ harmonic charts of
uniform radius, write the metric equations in divergence
form with \(A_i^{jk}=\sqrt{\det g_i}\,g_i^{jk}\).
For two metric matrices let \(e=g_i-g_j\) and test the
difference of the equations against \(\chi^2e\), where
\(\chi\) is one on the smaller chart and compactly
supported in the larger chart. The quadratic terms have
bounded \(L^1\) norm there by the uniform derivative
energy bound. Their contribution is therefore bounded
by \(C\|e\|_\infty\), as is the Ricci contribution since
the curvature sources tend to zero in \(L^1\). Writing
\(A_i\nabla g_i-A_j\nabla g_j=A_i\nabla e+
(A_i-A_j)\nabla g_j\) and using uniform ellipticity gives
\[
 \int \chi^2|\nabla e|^2
 \le C\bigl(\|e\|_\infty+\|A_i-A_j\|_\infty\bigr).
\]
The terms with \(d\chi\) are bounded using the same
derivative energies. The right side tends to zero,
giving strong local \(W^{1,2}\) convergence of the entries.
For each compactly supported test, integration by parts
identifies the limits of the first derivatives as the
weak derivatives of the limiting matrix. Strong
\(L^2\) convergence of both factors in each quadratic
term gives local \(L^1\) convergence of their product
by Cauchy--Schwarz. The uniformly converging coefficients
can therefore be passed to the limit against the same
test, and the Ricci source tends to zero there.

The limit belongs to \(C^0\cap W^{1,2}_{\mathrm{loc}}\).
The principal coefficients are
\(A^{jk}(g)=\sqrt{\det g}\,g^{jk}\), acting by the same
positive definite matrix on each metric component. The uniform
ellipticity of \(g\) thus gives the very strong ellipticity
condition in Taylor's regularity theorem
\cite[Corollary 12B.5]{TaylorPDEIII}. The coefficients depend
smoothly on the positive definite matrix entries, the lower-order
term is quadratic in the first derivatives, and the forcing is zero.
Applying that theorem on interior balls and using Sobolev embedding
gives smoothness. In the original
harmonic charts \(\partial_j A_i^{jk}=0\), so uniform
convergence gives \(\partial_j A_\infty^{jk}=0\) as a
distribution and hence pointwise. In these harmonic coordinates the limiting system is
$\Ric=0$ by \cite[Lemma~4.1]{DeTurckKazdan}. The distances
are identified by the \(C^0\) convergence and ellipticity.

\subsection{The singular set}\label{sec:singular}
We exclude singular strata of codimension two and three. The
argument also applies to noncollapsed limits of interior balls on
which the integrals of the scalar curvature tend to zero.

\step{Codimension two.}
Write $C(Y)$ for the metric cone with link $Y$. If a tangent cone
is $\R^{n-2}\times C(S^1_\ell)$, where $S^1_\ell$ is a circle
of length $\ell<2\pi$, take the diagonal sequence of
Section~\ref{charts} and a harmonic splitting map with $n-2$
components \cite[Lemma~1.21(2)]{CheegerNaber}. From the balls on which $\int_{B_s}R_i>\eta_i s^{n-2}$,
choose a disjoint subfamily whose fivefold enlargements cover
their union. The splitting map is uniformly Lipschitz, so the
measure of the image of each enlarged ball is at most $Cs^{n-2}$.
Summing over the disjoint balls shows that the exceptional parameters
have measure at most $C\eta_i^{-1}\int R_i$.
Choose \(\eta_i\downarrow0\) slowly and intersect the
complement of these parameters with the parameters
of the Cheeger--Naber slicing theorem
\cite[Theorem 1.23]{CheegerNaber}. On each selected
fiber the mass bound holds on all small balls, and
the splitting maps after linear changes still split
on all such scales. On every fixed smaller ball about the axis,
the local image estimate \cite[(1.34)]{CheegerNaber} gives a parameter set
of measure bounded below while the exceptional measures tend
to zero. By a diagonal choice we thus obtain regular fibers with
both estimates meeting balls of radii tending to zero.

Along each
such fiber minimize the ratio of the $C^0$ harmonic radius to the
distance to the boundary and rescale by the harmonic radius at the
selected point. Normalize the splitting
map on the rescaled unit ball. For each fixed \(L>1\), the
normalization on the rescaled ball of radius \(L\) also has
Gram matrix tending to the identity on the unit ball in
mean, by volume comparison. The two maps differ by a
constant matrix \(B_i\). Averaging the relation between
their Gram matrices on the unit ball gives
\(B_i B_i^{\mathsf T}\to I\). After passing to a diagonal subsequence,
the two limiting maps on each fixed rescaled ball differ by an
orthogonal transformation. Both normalizations send the selected
fiber to zero. Every point of the limiting zero fiber is a limit
of points of the corresponding fibers in the approximating manifolds.
At a regular point, use the \(n-2\) splitting functions
as the first \(n-2\) local coordinates. The inverse chart
for the approximating maps gives a point on the corresponding
zero fiber by fixing the last two coordinates and setting
the first \(n-2\) to zero. Regular points are dense in the
limit, and translation in the splitting plane sends nearby
regular points to regular points of the zero fiber.
At these points the rescaled harmonic radii have a
uniform positive lower bound. On each fixed ball the rescaled
integral of scalar curvature tends to zero by the choice of the
parameters. Applying \eqref{morrey} and the strong convergence of
the first derivatives proved in Section~\ref{sec:smooth-limit},
we see that the limit \(\mathbb R^{n-2}\times Z^2\)
is smooth and Ricci-flat near the zero fiber and, by
translations, everywhere.
Since $Z$ is two-dimensional and Ricci-flat, it is flat.
The lower volume bounds on the rescaled balls give Euclidean
volume growth in the limit. A complete
flat space with this growth is Euclidean because arbitrarily
many distinct deck translates of a fixed lift would
make the asymptotic ratio zero, and a finite group
of Euclidean isometries has a common fixed point.
The harmonic radius at the base point must therefore tend to
infinity by Section~\ref{sec:harmonic-radius}, whereas we normalized
it to one.

\step{Codimension three.}
Consider a tangent cone $\R^{n-3}\times C(Y^2)$. Away from the
axis, any further tangent cone splits off at least $n-2$ lines.
The codimension two argument excludes a cone angle less than
$2\pi$, so these points are regular. By
Section~\ref{sec:smooth-limit} the cone is Ricci-flat off its
axis. Its link $Y$ is therefore smooth with curvature one, hence
isometric to $S^2$ or $\RP^2$.
To exclude $\RP^2$, take a regular fiber of an
\((n-3)\)-component harmonic splitting map. Near the
slice at cone radius one, the full-dimensional
charts and their \(C^1\) transitions identify the
radial coordinate and the projection onto \(Y\).
Inside it extend the radius by a smooth uniform
approximation to distance. Cutting the fiber at
this regular value gives a compact
three-manifold \(D\) entirely inside the original
ball. Its full boundary projects locally
diffeomorphically to \(Y\), with one inverse in each
of the uniform chart neighborhoods of the limit
slice. Hence \(\partial D\cong Y\). The identity
\(\chi(\partial D)=2\chi(D)\) rules out
\(\mathbb{RP}^2\).

A tangent cone splitting off $n-2$ lines has a two-dimensional
cone factor. The angle estimate and the absence of a boundary of
codimension one imply that the point is regular. For a tangent cone
splitting off $n-3$ lines the link of the remaining factor must be
$S^2$, so the point is again regular. By the stratification theorem
of Cheeger and Colding \cite{CheegerColding1997}, the singular set
has Hausdorff dimension at most $n-4$.
The finite Newton potential at each point implies that $\mu$ gives
zero mass to this singular set. To see this, use balls of radii so
small that $\mu(B_s)\le s^{n-2}$ at their centers, or use the
locally uniform bound from \eqref{eq:end-newton} and a cover of
arbitrarily small $(n-2)$-content. Consequently, on every fixed annulus,
\begin{equation}\label{mass-decay}
        L^{2-n}\int_{\{aL<\rho<b'L\}}R\,dV_g\longrightarrow0
        \qquad(0<a<b'<\infty).
\end{equation}
The argument applies to every divergent sequence after extraction.
In particular the regular set is smooth and Ricci-flat there.

\subsection{Proof of Theorem~\ref{ends}(3)}\label{sec:spherical-ends-four}
When $n=4$ the singular set has Hausdorff dimension at most zero.
Any singular point off the vertex would generate a singular ray.
Thus the entire annular cone is smooth and Ricci-flat. Its
three-dimensional link is Einstein with Ricci
tensor twice its metric, so its sectional curvature
is one. It is a round \(S^3/\Gamma\).

Suppose that $u$ has critical points $x_i$ tending to infinity.
Rescale by their distances to the core as in
Section~\ref{sec:capacity-potential}. The $C^1$ convergence
to \(c\,s^{-2}\) in the regular charts excludes
such critical points. Put $v=u^{-1/2}$. The flow of
$\nabla v/|\nabla v|^2$ gives a smooth product near infinity,
since $v$ increases at unit speed along the flow and the sets
$\{a\le v\le b\}$ are compact for all sufficiently large $a<b$. To identify a level
on a fixed rescaled annulus, embed the compact limit
link in Euclidean space and use a smooth tubular
retraction \cite[Theorems 6.15 and 6.24 and Proposition 6.25]{LeeSmooth}. Patch the
maps from the finitely many
regular level charts by a partition of unity on the
original level. On each overlap the maps converge to
the limit chart map in \(C^1\). In the derivative of
their weighted sum, a derivative of a weight multiplies
the difference of that local map from the limit chart
map, since the weights sum to one. The weight gradients
are uniformly bounded in the smaller charts, so the
patched map followed by the retraction has the same
\(C^1\) limit. The local inverse neighborhoods cover
the link and give a single inverse on each neighborhood.
Thus the identification is a diffeomorphism. Volume
convergence compares the cone annulus with the
defining limit of \(\alpha\), giving
\(\alpha=\Vol(S^3/\Gamma)/\Vol(S^3)=1/|\Gamma|\).

This proves Theorem~\ref{ends}(3). In particular, for a complete
four-manifold satisfying \eqref{pin} and $\AVR(g)>0$ the assertion
applies to its unique end.
Indeed, a complete manifold of nonnegative Ricci curvature with
more than one end splits with a compact cross-section by Cheeger--Gromoll
\cite{CheegerGromoll}. Such a product has zero four-dimensional
asymptotic volume ratio. In the one-ended case a sufficiently
large compact smooth core leaves a connected exterior as in the
theorem. Replacing distance from a base point by distance from
the inner boundary changes it by a bounded quantity and preserves
the normalized limit.

\section{Positive volume ratio and the largest Ricci eigenvalue}\label{upper}\runninghead{The largest Ricci eigenvalue}
We deduce Theorem~\ref{extra}(1) and the assertion for incomplete
manifolds in the last row of Theorem~\ref{main} from a single
vanishing result. Let $E$ be an end complete toward infinity, with
$\AVR(E)>0$, $n\ge4$, and suppose that on a tail
\begin{equation}\label{two-sided-end}
          eRg\le\Ric\le(1/2-\delta)Rg,\qquad R\ge0,\quad e,\delta>0.
\end{equation}
We will show that $R$ vanishes near infinity. For complete metrics in
Theorem~\ref{extra}(1), or for the incomplete case with
$\varepsilon>C_n$ in Theorem~\ref{main}, Lemma~\ref{radial} then
propagates vanishing throughout $M$. In the latter case take
$\delta=(n-1)\varepsilon-1/2$. The reduction to a single end uses Lemma~\ref{cut} and
the splitting argument at the end of Section~\ref{sec:spherical-ends-four},
which works in every dimension.

Put $a=(n-2)/2$, $b=1/2-e$, $p=a/b>n-2$ and fix $n-2<\tau<p$.
We may decrease $e$ so that $p<n-1$. On the smooth tail
$S=Rg/2-\Ric$ satisfies
$\delta Rg\le S\le b Rg$, $\tr S=aR$ and $\diver S=0$.
On the regular set of a limit space let $\nu$ be a positive
Radon measure and $T$ a symmetric tensor defined $\nu$-almost
everywhere. We consider tensor-valued measures $T\,d\nu$ satisfying
\begin{equation}\label{weakstress}
 \delta g\le T\le b g,\qquad \tr T=a,\qquad
       \int T:\nabla Z\,d\nu=0
\end{equation}
for all smooth vector fields $Z$ compactly supported in the regular
set. To obtain a nonzero limit there we normalize both $R\,dV_g$
and $S\,dV_g$ by the integral of $R$ over the same ball. The
choice of this ball is made in Section~\ref{sec:regular-comparison}.

\subsection{Passing the divergence equation to regular charts}\label{sec:limit-div}
Consider smooth metrics $g_i$ converging in regular harmonic charts
to a smooth Ricci-flat metric. Assume the unnormalized scalar mass
tends to zero and on the chart
$m_i=\int R_i\,dV_i=O(\Lambda_i)$, with $\Lambda_i>0$.
We show that $S_i\,dV_i/\Lambda_i$ and $R_i\,dV_i/\Lambda_i$
have subsequential limits satisfying \eqref{weakstress} on inner
charts. Uniform convergence gives the order and trace statements.
The connection in the divergence test requires the following argument.

Write $A(g)=\sqrt{\det g}\,g^{-1}$. In these coordinates
$\partial(A(g)Dg)=Q(g,Dg)-2\sqrt{\det g}\Ric_g$, with $Q$ quadratic
in the first derivatives and smooth in $g$. Work on a small ball,
rescaled to unit size, so that by \eqref{morrey} the norm
\begin{equation}\label{chart-norm}
 \|g_i-I\|_{C^{0,\gamma}}+
   \sup_{x,r}r^{1-n/2-\gamma}\|Dg_i\|_{L^2(B_r(x)\cap B_1)}
\end{equation}
is at most a small $\eta$, after a constant change of frame.
One may decrease $\gamma$ before shrinking. Write $d(x)=1-|x|$.
Let $q_i$ have boundary data $g_i$ and solve the reduced system
$\partial(A(q_i)Dq_i)=Q(q_i,Dq_i)$. We use this system in the given
coordinates, without imposing a harmonic gauge on $q_i$.

Denote the norm in \eqref{chart-norm} by $X_\gamma$.
For the Dirichlet problem with zero boundary values and
equation $-\Delta_0 z=\diver F+H$ on the ball, the bounds
\[
 \|F\|_{L^2(B_r)}\le Lr^{n/2-1+\gamma},\qquad
 \|H\|_{L^1(B_r)}\le Lr^{n-2+\gamma}
\]
on intersected balls imply $\|z\|_{X_\gamma}\le C_\gamma L$.
Indeed the explicit ball Green kernel and its first and mixed second
derivatives have bounds $C|x-y|^{2-n}$, $C|x-y|^{1-n}$ and
$C|x-y|^{-n}$. For two arguments a distance $h$ apart, dyadic
summation in the near and far regions gives respectively
$CL\sum_{r\le 2h}r^\gamma$ and $CL\sum_{r\ge h}h r^{\gamma-1}$.
Testing with a cutoff times the difference from the center value
gives the derivative estimate. At a boundary ball use zero trace
and the oscillation from the boundary. These estimates apply first
to smooth iterates. Start with the harmonic extension of $g_i$,
whose difference from $I$ has norm $O(\eta)$ by the same estimate
applied to $\Delta_0 g_i$. Freeze the constant principal part at
$I$ and iterate the divergence error $(A(q)-A(I))Dq$ and the
quadratic term. Their Lipschitz constant in these data norms on
an $O(\eta)$ ball is $C\eta$. Contraction gives $q_i$.

On balls of radius $d(x)/4$ the interior Schauder estimates
\cite[Chapter 6]{GilbargTrudinger} and interpolation in the
iteration bound the next rescaled $C^{2,\sigma}$ norm of $q_i-I$
by $C\eta(1+M)$, where $M$ is the preceding supremum and $0<\sigma<1$
is fixed.
Use a finite cover of the doubled interior ball for this estimate.
After subtraction of the center value the oscillation is
$O(\eta d^\gamma)$, giving
\[
               |Dq_i|\le C\eta d^{\gamma-1},\qquad
               |D^2q_i|\le C\eta d^{\gamma-2}.
\]
Higher interior bounds follow by differentiation.

For $z_i=g_i-q_i$, the difference equation is
$-\partial(A(g_i)Dz_i)=H_i$ with
\[
 |H_i|\le C(R_i+|Dz_i|^2+
      \eta d^{\gamma-1}|Dz_i|+\eta d^{\gamma-2}|z_i|).
\]
Test with $z_i$ and use the zero-trace Hardy inequality on the ball,
obtained by integrating along normals on the outer half and using
Poincar\'e on the interior. Small oscillation absorbs the derivative
terms, so $\|Dz_i\|_2^2\le C m_i\|z_i\|_\infty$.
Zero trace and uniform H\"older control imply $\|z_i\|_\infty\to0$.
The scalar Dirichlet kernel of the principal part satisfies
$|D_xG(x,y)|\le C|x-y|^{1-n}$. For the bound, testing truncated
kernels gives $|\{G>t\}|\le C t^{-n/(n-2)}$ as in
Section~\ref{newton}. Interior and zero-boundary local boundedness
give $G\le C|x-y|^{2-n}$. Apply the rescaled divergence-form
$C^{1,\gamma}$ estimates up to the smooth boundary
\cite[Chapter 8]{GilbargTrudinger}. Since
$\int_{B_r(y)}d^{\gamma-1}\le Cr^{n-1+\gamma}$,
\[
 \int d^{\gamma-1}|Dz_i|\le C_\gamma\|H_i\|_1,\qquad
 \int d^{\gamma-2}|z_i|\le
       C_\gamma\left(\int d^{\gamma-1}|Dz_i|+\int|Dz_i|\right)
\]
by the kernel estimate and integration along normals.
To justify finiteness first fix $i$. Use the same iteration in
$X_{\gamma_1}$, $\max(1/2,\gamma,1-\gamma)<\gamma_1<1$.
At each step the bound is the norm of the smooth extension of the boundary data plus
$C_{\gamma_1}\eta$ times the preceding higher norm, taking just one
factor in the higher norm in a product. The resulting derivative
bounds with exponent $\gamma_1$ have constants depending on $i$
and make both weighted integrals finite. Approximation of $H_i$
in $L^1$ now justifies the Green representation.
Absorbing the last two terms of its bound gives
\begin{equation}\label{metric-difference}
             \|z_i\|_{W^{1,1}}\le C m_i,\qquad
             \|z_i\|_{W^{1,2}}^2=o(m_i).
\end{equation}
If $m_i=0$ the test gives $z_i=0$. The $q_i$ converge smoothly on
inner charts to the original Ricci-flat limit.

For a fixed smooth interior field $V$ write
\[
 I(k,q)=\int\sqrt{\det k}\, S(k)^a{}_b
             \big(\partial_a V^b+\Gamma(q)^b_{ac}V^c\big)\,dx.
\]
The contracted Bianchi identity says $I(k,k)=0$.
Expand $I(g_i,q_i)$ at $q_i$ in its first slot. After one integration
by parts the second-order remainder is bounded by
$C\|z_i\|_{W^{1,2}}^2$, since the remaining derivative terms are at
most quadratic. Differentiating $I(k,k)=0$ identifies the linear
part as
\[
 -\int\sqrt{\det q_i}\,S(q_i)^a{}_b
                   D\Gamma(q_i)[z_i]^b_{ac}V^c\,dx=o(m_i).
\]
Here $S(q_i)$ tends uniformly to zero on the support and the
$W^{1,1}$ bound in \eqref{metric-difference} gives the factor $m_i$. Division by $\Lambda_i$
and a finite partition of unity prove \eqref{weakstress}.

\subsection{Comparison of regular balls}\label{sec:regular-comparison}
In a smooth normal ball the radial comparison of Lemma~\ref{radial}
applies also to \eqref{weakstress}. To justify the measure version,
write $N,P$ for the pushforwards under $r$ of $\nu,T(dr,dr)\nu$.
Testing with $\phi(r)\nabla(r^2/2)$ gives
\[
                 (rP)'=A,\quad (a/2)N\le A\le 2aN,\quad
                 \delta N\le P\le b N
\]
on the punctured interval. A cutoff equal to one near the center
excludes a central atom, since the outer shell term tends to zero.
The measure $rP$ has a monotone density with zero limit at zero,
as its average over $(s,2s)$ is at most $2b\nu(B_{2s})$.
Thus $N$ is absolutely continuous there and
\eqref{ballmass} follows with $C=b$ and lower constant $\delta$.

Write $\vartheta(x,r)=\Vol B_r(x)/(\omega_n r^n)$.
There are $\eta_0>0$ and $D_0<\infty$ such that for interior balls
on the smooth tail
\begin{equation}\label{regdouble}
       \vartheta(x,8r)>1-\eta_0
       \quad\Longrightarrow\quad
       \int_{B_{2r}(x)}R\le D_0\int_{B_r(x)}R.
\end{equation}
Take $D_0>2^{2a/\delta+n+2}$. If this fails, normalize $r=1$ and
take volume deficits tending to zero. Among violating pairs $(y,t)$
with $t\le4-d(x,y)$ choose one with $t/(4-d(x,y))$ within a factor
$1.01$ of its infimum. The infimum is positive on each member by
smooth normal comparison and is at most $1/4$. For centers in
$B_{(2+1/4)t}(y)$, scales at most $t/8$ therefore obey the doubling
bound. Chains of balls of radius $t/32$ and a bounded covering give
\[
                 \int_{B_{(2+1/8)t}(y)}R\le C\int_{B_t(y)}R.
\]
The right side is positive. Rescale by $t$ and divide by this last
ball's mass. The new ball has a Euclidean interior limit by volume
convergence and Bishop comparison, also when $t\to0$ by recentering.
In its compact interior the unnormalized scalar integrals tend to
zero. Indeed use harmonic approximations to Euclidean coordinates.
Their gradients converge in the regular charts, the metric Gram
matrices converge to the identity, and testing Bochner for each
coordinate against a compact coordinate cutoff bounds the Ricci
integral by the integral of the error in squared gradient times
the bounded cutoff Laplacian. The coordinate gradients span uniformly.
Section~\ref{sec:limit-div} gives \eqref{weakstress}. The
closed unit ball retains mass at least one. All inner spheres have
zero limit measure by radial comparison. The limiting mass ratio
is at least $D_0$, contradicting \eqref{ballmass}.
For a Euclidean limit on a bounded ball, the charts just used follow
by the same point selection as in Section~\ref{sec:harmonic-radius}. A vanishing
radius gives an entire Euclidean limit on further rescaling, while
a positive radius gives compactness by \eqref{morrey}.

We detail the uniformity needed on iterated limits. Consider pointed
limits of smooth interior balls with available radii tending to
infinity, a fixed positive volume ratio lower bound on every fixed
scale, the same lower pinching, and scalar mass tending to zero on
each fixed ball. Include the limits obtained by changing base point,
rescaling and taking diagonal subsequences. This class is closed
under pointed limits by choosing the $i$th approximation on radius
$i$ with scalar mass less than $1/i$. The argument of
Sections~\ref{sec:smooth-limit} and~\ref{sec:singular} applies locally. Its regular
set $U$ is open, smooth and Ricci-flat and the singular set has
Hausdorff dimension at most $n-4$. In this class sufficiently
Euclidean volume ratio at a fixed radius implies a uniform interior
harmonic chart at a smaller fixed fraction of that radius. Otherwise
take volume deficits tending to zero and use the chart selection
above. On regular compact subsets convergence within this class
is smooth by the Ricci-flat equation. The annular cones obtained
directly from the end enjoy the same local properties off their
vertices by \eqref{mass-decay}. We use their local limits away
from the vertex when rescaling there.

Two regular points of a connected open region can be joined there by
a compact regular path. For this, use a finite chain of interior balls.
In a slightly enlarged ball cover the singular set by balls with
$\sum r_i^{n-1}$ arbitrarily small. For endpoints in small regular
balls, the segment inequality \cite[Theorem~2.11]{CheegerColding1996} bounds the
proportion of connecting segments hitting the $i$th ball by
$Cr_i^{n-1}$, since a segment then spends at least $r_i$ in its
double. One may pass to a limit of the segment measures from the
approximants. Join the perturbed endpoints inside the regular balls.
This proof also allows removal of a specified point in a ball.

In $B_t(x)$ select a reference ball $B_{\kappa t}(y)$ with
$d(x,y)<t/2$ and $\vartheta(y,16\kappa t)>1-\eta_1$.
Use $\eta_1$ smaller than the threshold of \eqref{regdouble} and
the chart criterion, so that the doubled reference ball lies in
the regular set of a limit. This last requirement can equivalently
be imposed by testing the ratio at a larger fixed multiple of
$\kappa t$, with $\kappa$ decreased correspondingly. A single
$\kappa>0$ works by compactness and volume convergence, since any
limiting half ball contains a regular point. The choices may have
strict margin and may be made with $t/4<d(x,y)<t/2$, as we do at
vertices and on distant original annuli. At a vertex of a fixed
annular cone use dilations, and in bounded regions away from it
use compactness or a further rescaling. Write
$m(x,t)=\nu(B_{\kappa t}(y))$ for any such choice.

For centers in a fixed bounded range and scales in a compact
subinterval of $(0,\infty)$, the masses of these balls are
comparable. Otherwise pass to a limit. The limiting centers are
regular and a compact regular path connects them. A finite cover
of that path by regular balls gives a uniform chain comparison,
using \eqref{regdouble} on the original metrics and smooth normal
comparison in Ricci-flat limit charts. The same argument holds
on fixed punctured annuli of a cone. In particular adjacent scales
have uniformly comparable masses. After normalization by a reference
mass, compact subsets of the regular region have uniformly bounded
mass and a compact regular neighborhood of the reference ball
retains positive mass. After taking a subsequence we obtain
a nonzero measure $T\,d\nu$ satisfying \eqref{weakstress}. The argument uses
only regular compact sets, including when the total mass near
singular points is not yet known to be finite.

\subsection{Mass on the whole regular region}\label{sec:regular-mass}
Suppose on a relatively compact open subset that
$m(x,s)\le A_0s^\tau$ at every sufficiently small scale. We claim
\begin{equation}\label{allmass}
        \nu(B_s(x)\cap U)\le C A_0 s^\tau
\end{equation}
on a smaller region. On the unit scale cover the singular set of
a slightly larger closed ball by finitely many open balls of radii
$r_l<1/10$ with $\sum_l r_l^\tau<1/2$. The remaining compact
regular set can be covered by finitely many reference balls with
a common small scale. The number of balls and a positive lower
bound for their radii may be chosen uniformly. Otherwise take a
pointed limit, choose the singular cover there with room to shrink
and the regular balls with strict volume margin, and transfer the
finite cover by volume convergence. A packing bound gives a uniform
number of regular balls at the chosen scale.

Apply this covering at scale $s$ and repeat on the exceptional
balls. The sum of the mass bounds at generation $k$ is at most
$C A_0s^\tau 2^{-k}$. Stop on any ball whose fixed enlargement
has volume ratio sufficiently close to one to allow a direct
finite reference cover. This is possible by the Euclidean
equality case and compactness. Every regular point is eventually
covered since all sufficiently small balls containing it meet
this stopping criterion. The displacement of centers is controlled
by a geometric series. This proves \eqref{allmass}.
For a field bounded together with its derivative on the regular
part of a compact region, \eqref{weakstress} now holds across the
singular set there, in the sense of extension by zero.
Indeed cover that set with $\sum_l r_l^{\tau-1}$ arbitrarily small,
since $\tau-1>n-4$. Cutting off the field on these balls introduces an error of at
most $C A_0\sum_l r_l^{\tau-1}$ by \eqref{allmass}. Distance
cutoffs may be smoothed on the regular region with the same
bounds up to a fixed factor.

\subsection{Induction over the Euclidean factors of a cone}\label{sec:induction}
First take a cone in the pointed limit class. Write it as
$\R^j\times C(Y)$ with maximal Euclidean factor, and denote the
axis by $\mathcal A=\R^j\times\{v_Y\}$, where $v_Y$ is the vertex
of $C(Y)$. A non-Euclidean cone has $j\le n-4$ by
Section~\ref{sec:singular}. For every nonzero measure $T\,d\nu$
satisfying \eqref{weakstress} on its regular part, we claim
\begin{align}
 \nu\{t\le r\le 2t\}&\le C m(o,t),\label{annularmass}\\
                (rP)'&=aN,\qquad \delta N\le P\le bN
                          \quad(0<r<\infty),\label{coneode}
\end{align}
where $r$ is distance to the vertex and $N,P$ are the radial
pushforwards of $\nu,T(dr,dr)\nu$ on the regular set.
The constant may depend on the cone, but is independent of the
scale and the choice of $T\,d\nu$. These assertions rule out
\begin{equation}\label{slowmass}
                 m(o,L)\le C_0 L^\tau\qquad(L\ge1).
\end{equation}
Indeed $rP=f(r)\,dr$ with $f$ nonnegative, nondecreasing and
nonzero. Then $df=aN\ge p f(r)\,dr/r$ implies $f(r)\ge c r^p$
from some radius on. The mass of each large dyadic annulus is
at least $c' r^p$ by $P\le bN$, contradicting
\eqref{annularmass} and \eqref{slowmass}. On a Euclidean cone,
even with the vertex omitted, regular chains give
\eqref{annularmass} and the test $\phi(r)r\nabla r$ gives
\eqref{coneode}. This starts the induction.

Assume the conclusions for cones with more Euclidean factors.
For any compact region $K$ disjoint from $\mathcal A$ we have
\begin{equation}\label{offaxis}
           m(x,s)\le C_K s^\tau m(o,1)\quad(x\in K,\ 0<s\le1).
\end{equation}
Otherwise normalize $m(o,1)=1$ and take centers $x_i\in K$ with
$m(x_i,l_i)l_i^{-\tau}\to\infty$ at dyadic $l_i\downarrow0$.
Order dyadic scales from $1$ down to $l_i$. For fixed $k$, remove
$2k$ steps at each endpoint and the indices for which
\[
 \vartheta(x_i,2^{-k}t)-\vartheta(x_i,2^k t)>1/k
\]
together with their $k$ neighbors on each side. Only a bounded number
depending on $k$ is lost by volume monotonicity. The increments of
$\log(m(x_i,t)t^{-\tau})$ are uniformly bounded by adjacent-scale
comparison. On some remaining consecutive interval the net increase
is unbounded along a subsequence. Choose its maximum. Its distance
from the initial index tends to infinity. A slow diagonal choice
$k\to\infty$ gives scales $s_i\to0$ with asymptotically constant
volume ratios on every fixed range after rescaling and
\[
       m(x_i,Ls_i)\le C L^\tau m(x_i,s_i)
             \quad\text{for each fixed }L\ge1
\]
eventually, with $C$ independent of $L$. One first uses dyadic
$L$ and then the adjacent-scale bound.

The new limit is a metric cone by volume rigidity
\cite[Theorem~4.85]{CheegerColding1996}, \cite[Theorem~1.1]{DPG}. It splits off at least $j+1$
lines. The original Euclidean factor persists, and the transverse
ray through $x_i$ gives another line since its distance from the
transverse vertex is bounded below before rescaling. Apply the
splitting theorem for Ricci limit spaces \cite[Theorem~6.64]{CheegerColding1996}.
Normalizing by $m(x_i,s_i)$ gives a nonzero limiting tensor-valued measure on the
regular part. Choose reference balls with a strict margin in the
new cone and approximate them by slightly larger regular balls
to pass the last inequality to \eqref{slowmass}. This contradicts
the inductive hypothesis and proves \eqref{offaxis}.
By \eqref{allmass} both local finiteness and the divergence equation
are now available off the axis. For $j=0$ this proves
\eqref{annularmass} by rescaling and \eqref{coneode} by radial testing.
This last step for $j=0$ uses only interior blow-ups away from the
vertex, so it also applies to an annular cone from the original end
whose nonnegative Ricci lower bound is only local off the vertex.
In that case every such blow-up splits a line from its radial ray,
and no global splitting at the original vertex is needed.

\subsection{Removal of the axis}\label{sec:axis}
For $j\ge1$ use coordinates $(z,u)$ for projection to the axis and
distance to it. Keep $m(o,1)=1$. In $|z|\le A_1$ we first have
\begin{equation}\label{tube}
          \nu\{ |z|\le A_1,\ l<u<2l\}\le C_{A_1}l^{-B_0}
                    \qquad(0<l\le1)
\end{equation}
for a finite $B_0$. Cover by $O_{A_1}(l^{-j})$ axial blocks of size
$l$, translate and rescale each to a fixed off-axis compact set.
Use \eqref{offaxis} and \eqref{allmass} there. Its reference mass
on scale $l$ grows at most polynomially in $1/l$ by repeated
adjacent-scale comparison up to scale one. This yields \eqref{tube}
without a summability assumption.

For $Z=u\nabla u$, $\nabla Z$ is transverse orthogonal projection,
so $T:\nabla Z\ge a-jb=:a_\perp$ and $a_\perp/b>2$.
Take $0\le\psi(z)\le1$ compactly supported, equal to one on
$|z|\le3$, and integer $P_0>B_0+4$. Use
$\psi^{P_0}\chi(u)\zeta_h(u) Z$ in \eqref{weakstress}, where
$\chi$ decreases from one to zero on $[1,2]$ and $\zeta_h$ rises
from zero to one on $[h,2h]$. The term with
$u\zeta_h' T(du,du)$ is nonnegative. The outer transition is
bounded by \eqref{offaxis}. The axial derivative contributes at most
\[
 C\psi^{P_0-1}u\le \tfrac12 a_\perp\psi^{P_0}+C'u^{P_0}.
\]
The last term is integrable by dyadic summation of \eqref{tube}.
Absorption and Fatou therefore bound the mass of the tube
$|z|\le3$, $0<u<1$. Enlarging this fixed tube works identically.
This proves \eqref{annularmass} after rescaling.

To estimate the derivative of an axial cutoff put
$Q(l)=\int_{0<u<l}\psi^{P_0}d\nu$. Replace $\chi$ by a decreasing
approximation to the indicator of $u<l$ and send $h$ to zero.
H\"older and the mass bound on a slightly larger fixed tube give
\[
          a_\perp Q(l)\le blQ'(l)+Cl Q(l)^{1-1/P_0}
                    \quad\text{for almost every }l.
\]
The singular part of $dQ$ is nonnegative. For
$1<\alpha<\min(P_0,a_\perp/b)$, Young's inequality gives
$l\,dQ\ge(\alpha Q-C l^{P_0})\,dl$. Integrate the derivative of
$l^{-\alpha}Q(l)$ up to one to obtain $Q(l)\le C l^\alpha$.
Cutting off $\phi(r)r\nabla r$ near the axis now produces an error of at most
$C h^{\alpha-1}\to0$. Since $\nabla(r\nabla r)=I$ on the regular
part, this proves \eqref{coneode} and completes the induction.

\subsection{Return to the original end}\label{sec:original-end}
Suppose $R$ is nonzero arbitrarily far out. On the connected tail,
Lemma~\ref{radial} gives positive mass on every ball.
At distance scale $t$ choose an annular reference ball and let
$m(o,t)$ be its scalar mass. By \eqref{mass-decay},
$t^{-\tau}m(o,t)\to0$. For each $i$, choose a dyadic $t_i\ge2^i$
maximizing $t^{-\tau}m(o,t)$ among all dyadic $t\ge2^i$. Then
\[
               m(o,2^kt_i)\le 2^{k\tau}m(o,t_i)\qquad(k\ge0).
\]
Pass to the annular limit at scales $t_i$, dividing both measures
by $m(o,t_i)$. Sections~\ref{sec:limit-div} and~\ref{sec:regular-comparison}
give a nonzero tensor-valued measure on the punctured cone satisfying
\eqref{weakstress} and \eqref{slowmass}.
For the first annular limit one applies the off-vertex argument
of \eqref{offaxis} directly on a compact annulus. Its rescalings
come from smooth interior balls with radii tending to infinity
and vanishing scalar integrals by diagonal choice in
\eqref{mass-decay}. Each such limiting cone splits a radial line,
so the completed induction applies. Thus
\eqref{annularmass} and \eqref{coneode} hold on this first cone
as well. They contradict \eqref{slowmass}. This proves the asserted
vanishing near infinity, and hence Theorem~\ref{extra}(1) and the
incomplete volume assertion of Theorem~\ref{main}.

\clearpage
\part{Additional geometric structures}
\section{Local estimates for the K\"ahler end}\label{ka-estimates}\runninghead{Interior and collar estimates}
For Theorem~\ref{geo}(1), take an exterior region $E$ as in
Lemma~\ref{cut} and let $r=d_E(\Sigma,\cdot)$, where $\Sigma$ is
its inner boundary. Write $n=2m$, $m\ge2$. We first prove two
estimates for the real metric. Lemma~\ref{normalbudget} will allow
us to integrate the local estimates for $R$ over $E$.
Lemma~\ref{medianwall} will control the boundary terms in the
integration by parts in Section~\ref{sec:ka-volume}.

\subsection{Integral identities and local estimates}\label{sec:ka-tests}
Let $A$ be a nonnegative self-adjoint operator on a real Hilbert
space. If $v=Au$ and $v+\lambda u=F$ with $\lambda>0$, then
\begin{equation}\label{resenergy}
 \|v\|,\quad \lambda\|u\|,\quad
 2\sqrt{\lambda\langle u,v\rangle}\ \le\ \|F\|.
\end{equation}
The first two bounds follow by expanding $\|v+\lambda u\|^2$,
and the third follows by subtracting $\|v-\lambda u\|^2$.
We shall also use the following consequence of Cauchy--Schwarz.
If $f=R\eta^2$ and $\int f^2\le A_0\int f$ for a compactly supported
function $\eta$, then $\int f\le A_0|\operatorname{supp}\eta|$.

Let $T_0,T_1$ be symmetric tensors on an interior domain. Let
$h>0$, $a\ge0$, write $P_0=-h^{-1}T_0:\Hess$, and use $P_1=-(ah)^{-1}T_1:\Hess$
where $a>0$. Suppose $T_1$ is divergence free and vanishes on $\{a=0\}$.
For a compactly supported smooth function $z$ put $F=az$. For either $i=0,1$, if
$(P_i+\tau)u=G$, integration by parts gives
\begin{equation}\label{conserved-reading}
 \langle F,G\rangle_h
 =\int T_1(dz,du)\,dV+\langle F,\tau u\rangle_h
 +\langle F,(P_i-P_1)u\rangle_h.
\end{equation}
Here $\langle\cdot,\cdot\rangle_h$ denotes the inner product in
$L^2(h\,dV)$. We integrate the last term over $\{a>0\}$, since
$F=0$ elsewhere. In Section~\ref{sec:ka-two} we take $T_0=g$,
$T_1=S$ from \eqref{bianchi-tensor} and $a=\tr S/n$.
In Section~\ref{sec:ka-higher} both $T_1$ and $h$ will depend on
the exponent in the integral estimate.
For clarity, let $P_0$ be the Dirichlet operator associated with
the positive definite smooth coefficient $\mathcal A$ and the
measure $h\,dV$. For $\tau>0$ consider the closure of the pairs
$(\sqrt\tau\,\phi,d\phi)$, $\phi\in C_c^\infty$, in the product of
$L^2(h\,dV)$ and the space of one-forms with squared norm
$\int\mathcal A(\xi,\xi)\,dV$. If such pairs converge to
$(\sqrt\tau\,u,\xi)$, integration by parts against compactly
supported vector fields gives $\xi=du$ in the sense of distributions.
Projecting $(G/\sqrt\tau,0)$ onto this closed subspace therefore gives
$(\sqrt\tau\,u,du)$ with
\[
  \int\mathcal A(du,d\phi)\,dV+\tau\langle u,\phi\rangle_h
       =\langle G,\phi\rangle_h .
\]
Thus $(P_0+\tau)u=G$ and \eqref{resenergy} applies with
$\langle u,P_0u\rangle_h=\int\mathcal A(du,du)\,dV$. For smooth
$G$ the solution is smooth in the interior by elliptic regularity
\cite[Chapter~6]{EvansPDE}.

For later use, suppose $J$ is nonnegative and bounded on $[s,2s]$,
and for $s\le v<u\le2s$ satisfies
\begin{equation}\label{ka-iteration}
  J(v)\le\theta J(u)+C(u-v)^{-\gamma}M_0,\qquad
  0<\theta<2^{-\gamma},\quad\gamma>0.
\end{equation}
Taking consecutive radii $v_j=2s-s2^{-j}$ and summing the geometric
series gives $J(s)\le C's^{-\gamma}M_0$.

We also need an upper bound for the relative volume of a small ball.
If $8s<d(x,\Sigma)$, connectedness gives a point at distance $3s/2$
from $x$. Its $s/4$-ball lies in $B_{2s}(x)\setminus B_s(x)$,
and its $3s$-ball contains $B_s(x)$. Interior volume comparison gives
\begin{equation}\label{relball}
 |B_s(x)|\le (1+12^{-n})^{-1}|B_{2s}(x)|.
\end{equation}
Iteration gives $|B_{2^{-j}s}(x)|/|B_s(x)|\le(1+12^{-n})^{-j}$.
\subsection{Integration along normal geodesics}\label{sec:ka-normal}
\begin{lemma}\label{normalbudget}
Suppose that \eqref{pin} holds on $E$. Assume that for some
fixed $A>2$ and every ball $B_s=B_s(x)$ with $As<r(x)$,
\begin{equation}\label{ka-interior}
 \int_{B_s}R^2\le C s^{-2}\int_{B_{2s}}R,\qquad
 \int_{B_s}R\le C s^{-2}|B_{2s}|.
\end{equation}
Then $\int_{r>1}r^{2-n}R\,dV<\infty$.
\end{lemma}
\begin{proof}
Put $d=n-1$. Along an outward minimizing normal, up to its cut time
$c(\xi)$, write the normal Jacobian as $u^d$. The normal change of variables follows
from \cite[Lemma~4.9]{Sakurai}. The traced Riccati
inequality \cite[p.~572]{CrokeKleiner} gives $-d u''\ge\Ric(\dot\gamma,\dot\gamma)u$ and $u(0)=1$.
The initial derivatives are bounded by compactness, so $u(s)/s\le C$
for $s\ge1$. Concavity gives $u'(c/2)\ge-2u(c/2)/c$ if $c<\infty$
and $u'\ge0$ for $c=\infty$. On the interval $P=\{2s<c\}$,
we have $s^{2-n}R u^d\le(d/\varepsilon)(u/s)^{d-1}(-u'')$.
The bounds for $u/s$ and $u'$ show that the integral over
$P\cap\{s>1\}$ is bounded independently of the normal.
On the remaining interval $Q=\{c/2\le s<c\}$,
$\int_{Q\cap\{r>1\}}r^{-n}\,dV\le C|\Sigma|\log 2$. The cut locus is
null. Also $|\{r<L\}|\le C L^n$ for $L\ge2$.
Write $I(L)=\int_{1<r<L}r^{2-n}R$. Cover each dyadic annulus by balls
with radii a small fixed multiple of $r$. Interior doubling gives bounded
overlap of the enlarged balls. The two bounds in \eqref{ka-interior} give
$\int_{2<r<L}r^{4-n}R^2\le C(1+I(2L))$ and $I(2L)-I(L)\le C$.
On $Q$ use $r^{2-n}R\le\delta r^{4-n}R^2+(4\delta)^{-1}r^{-n}$.
The two normal estimates give $I(L)\le C_\delta+\delta C(1+I(2L))$.
Choose $\delta C<1/2$ and use the increment bound to absorb $I(L)$.
\end{proof}

The same covering argument applies to higher powers of $R$.
If $p\ge2$ and
\begin{equation}\label{protected-moment}
 \int_{B_s}R^p\le C_p s^{-2(p-1)}\int_{B_{2s}}R
\end{equation}
whenever $As<r(x)$, then summing over the bounded-overlap
cover gives
$\int_{r>1} R^p\le C+C_p\int_{r>1} r^{-2(p-1)}R$. For $2p=n$,
Lemma~\ref{normalbudget} makes the right side finite.

\subsection{A boundary estimate for the Neumann problem}
\begin{lemma}\label{medianwall}
Let $P$ range over scalar operators in divergence form with
Neumann boundary conditions on a fixed compact collar of $\Sigma$.
Assume uniform ellipticity, uniform bounds on the coefficients and
their derivatives, and uniformly comparable smooth densities.
Suppose that $u$ satisfies the Neumann condition on $\Sigma$,
$u\ge0$, $|Pu|\le A$
and $\int_{a<u<a+h}|du|^2\le Ah$ for $a\ge0$, $h>0$. Then $du$ has
uniformly bounded $H^1$ norm on each smaller collar, and bounded
$L^2$ trace on $\Sigma$.
\end{lemma}
\begin{proof}
On a ball or half-ball $D$ choose a median $a_D$ of $u$.
Each truncated part $\min((u-a_D)_\pm,h)$ vanishes on at least half of
$D$ and has Dirichlet energy at most $Ah$. For either truncation $v$,
write $\bar v=|D|^{-1}\int_Dv$. Its zero set has measure at least
$|D|/2$, so
$|D|\bar v^2\le2\int_D(v-\bar v)^2$ and
$\int_D v^2\le3\int_D(v-\bar v)^2$. The mean Poincar\'e inequality
therefore gives $|D\cap\{|u-a_D|>h\}|\le C/h$. Integrating the
distribution function against $p h^{p-1}$, with the trivial bound $|D|$
for $h\le1$, gives $\int_D|u-a_D|^p\le |D|+pC/(1-p)$ for $0<p<1$.
Near $\Sigma$ choose the transverse coordinate along the conormal
field, so the mixed normal-tangential coefficients vanish on $\Sigma$.
Write $J(\xi,s)=(\xi,-s)$. For $s<0$ use the coefficient matrix
$JA(\xi,-s)J$ and extend $u-a_D$ and the source evenly. Orthogonality
of $J$ preserves ellipticity, and the vanishing mixed block gives
$JA(\xi,0)J=A(\xi,0)$. For points on opposite sides, split the segment
at $s=0$ to obtain the same Lipschitz bound across it. The conormal
condition implies $\partial_s u=0$ at $s=0$, so the even extension
is $C^1$. Splitting the weak equation at $s=0$ and changing variables
in its lower half gives the upper-half test $\phi+\phi\circ J$. The
upper Neumann identity therefore gives the full weak equation.

Apply the interior local boundedness estimate to both signs of the
reflected solution \cite[Theorem~8.17]{GilbargTrudinger}. On nested
patches the $L^2$ norm is bounded by the product
$\bigl(\int |u-a_D|^{1/2}\bigr)^{1/2}
\bigl(\sup |u-a_D|\bigr)^{3/4}$.
Young's inequality absorbs a fixed small fraction of the larger
supremum into the iteration \eqref{ka-iteration}, giving a uniform bound on
the smaller patch. The assumed bound on $\int_{a<u<a+h}|du|^2$ bounds the local Dirichlet
integral on that patch since its range lies in an interval of bounded
width. The interior $W^{2,2}$ estimate for the reflected equation
\cite[Theorem~8.8]{GilbargTrudinger} then bounds all first derivatives
in $W^{1,2}$ on a still smaller patch. The outer squared integrals of
the solution, gradient and source each double under reflection. On the
upper half, the weak second derivatives agree with the original
classical ones. For each first derivative $v$,
use $v(0)=v(t)-\int_0^t v'(s)\,ds$ and average over $0<t<b$ to obtain
\[
 |v(0)|^2\le \frac{2}{b}\int_0^b |v(t)|^2\,dt
             +2b\int_0^b |v'(t)|^2\,dt.
\]
Integration in the tangential variables gives the $L^2$ trace
bound. Uniform ellipticity and density comparability pass the estimates
back to the given metrics. A finite cover suffices on the fixed collar.
\end{proof}

\section{Ricci flatness in the K\"ahler case}\label{kahler}\runninghead{K\"ahler geometry}
We prove Theorem~\ref{geo}(1) in two steps. We first show that
$\int_E R^m<\infty$. We then use the infinite volume of $E$ to
deduce that the Ricci form vanishes on $E$. Equation~\eqref{ballmass}
will extend this conclusion to $M$.

Let $J$ be the complex structure, $\omega$ the K\"ahler form and
$\rho$ the Ricci form. In this section $\lambda_1,\ldots,\lambda_m$
denote the eigenvalues of $\rho$ with respect to $\omega$. Each
occurs twice in the real Ricci tensor, so $\sum_i\lambda_i=R/2$.
We use $d^cf=-df\circ J/2$, hence $dd^c=i\partial\bar\partial$.
Since the Levi-Civita connection is torsion free and $\nabla J=0$,
\begin{equation}\label{ka-hessian}
 (dd^cf)(v,Jw)=\tfrac12\bigl(\Hess f(v,w)+\Hess f(Jv,Jw)\bigr).
\end{equation}
In a unitary frame this symmetric part has complex trace $\Delta f/2$.
The covariant derivative of $\omega$ vanishes, and hence $d\omega=0$.
Closedness of the Ricci form follows from
\cite[Proposition~12.2(ii)]{Moroianu} on the interior and from
continuity of its exterior derivative up to $\Sigma$.

In a unitary frame diagonalizing $\rho$, the $i$th diagonal cofactor
of $\rho+(\delta+t)\omega$ is $\prod_{j\ne i}(t+\lambda_j+\delta)$.
The coefficients of $t^{m-1}$ and $t^{m-2}$ are $1$ and
$(m-1)\delta+R/2-\lambda_i$. Thus the corresponding real tensors
are $g$ and $(m-1)\delta g+S$, where $S=Rg/2-\Ric$ as in
\eqref{bianchi-tensor}. The remaining coefficients will be used in
Section~\ref{sec:ka-higher}.

\subsection{The quadratic estimate}\label{sec:ka-two}
We claim that, for some fixed $A_0>2$, if $A_0s<r(x)$ and
$z\in C_c^\infty(B_s(x))$, then
\begin{equation}\label{ka-quadratic}
                 \int R^2z^2\le C\int R|dz|^2 .
\end{equation}
Put
$a=(n-2)/(2n)$ and $A=\Ric-Rg/n$. The eigenvalues of $\Ric$ occur
in pairs. The nonnegative eigenvalues of $\Ric-\varepsilon Rg$
therefore have sum of squares at most $(1-n\varepsilon)^2R^2/2$.
Subtracting the trace part gives $|A|\le(1-n\varepsilon)\sqrt a\,R$.
As before, we take $\varepsilon\le 1/n$.
Write $s=\sigma b$ with $\sigma$ to be chosen. On a smooth domain
between $3B_b$ and $4B_b$, solve
$(-\Delta+\lambda)u=F=Rz$ with zero boundary values, $\lambda=L/b^2$.
Apply \eqref{resenergy} in $L^2$ with $A=-\Delta_D$. The Bochner formula gives
$\|\Hess u\|_{2,2B_b}+\|\Ric^{1/2}du\|_{2,2B_b}\le C\|F\|$.
Indeed, testing with a cutoff square $\zeta^2$ gives
\[
 \int\zeta^2(|\Hess u|^2+\Ric(\nabla u,\nabla u))
 \le4\int\zeta^2(\Delta u)^2+6\int |d\zeta|^2|du|^2.
\]
Use Green's identity with $\zeta^2\Delta u$ to remove $d\Delta u$,
then apply Young's inequality to the terms containing $d\zeta$.
Let $\chi$ be supported in $2B_b$, equal to one on $B_b$, with
$0\le\chi\le1$ and $|d\chi|\le C/b$. Let $H^+$ be the
$J$-invariant part of $\Hess u$, as in \eqref{ka-hessian}, and
let $(H^+)^\circ$ denote its real trace-free part. Then
\begin{equation}\label{ka-tracefree}
 \|\chi(H^+)^\circ\|_2^2\le (a+C/\sqrt L)\|F\|_2^2.
\end{equation}
In real tensor notation, the integration by parts for the two factors
$dd^cu$ gives
\begin{equation}\label{ka-hessians}
 \int \chi^2\bigl(|H^+|^2-\tfrac12(\Delta u)^2\bigr)
 =\int\bigl(\tfrac12\Delta u\,g-H^+\bigr)(\nabla u,\nabla(\chi^2)).
\end{equation}
Indeed, in a unitary eigenframe of $H^+$ with eigenvalues $\mu_i$,
the density of the two-Hessian term is proportional to
$(\sum_i\mu_i)^2-\sum_i\mu_i^2$. The coefficient of each line in
the integrated first-order term is $\sum_j\mu_j-\mu_i$. Equivalently,
one can take the coefficient of $t^{m-2}$ in the Green identity for
the closed positive forms $(c+t)\omega+dd^cu$, after extending $u$
smoothly near the cutoff and choosing $c$ to dominate its Hessian.
The terms containing $c$ cancel by ordinary Green's identity.
The right side of \eqref{ka-hessians} is bounded by
$Cb^{-1}\|du\|_{2,2B_b}\|\Hess u\|_{2,2B_b}\le CL^{-1/2}\|F\|_2^2$.
Subtracting $\int\chi^2(\Delta u)^2/n$ gives \eqref{ka-tracefree}.

In \eqref{conserved-reading} take $h=1$, $T_0=g$, $T_1=S$.
The weight $\tr S/n$ is now $aR$, so the test is $aF$.
Since $A$ is trace free and $J$-invariant, its contraction with
$\Hess u$ involves only $(H^+)^\circ$. The first term on the right
is bounded by $C\|F\|(\int R|dz|^2)^{1/2}$. By \eqref{ka-tracefree}
the error from $P_0-P_1$ and the term with $\lambda u$ are
bounded by $(1-n\varepsilon)\sqrt{a(a+C/\sqrt L)}\|F\|^2$ and
$a\lambda\|F\|\|u\|_{2,B_{\sigma b}}$, with $z$ supported in
$B_{\sigma b}$. For large $L$ the first coefficient is less than $a$.
The local Sobolev inequality with normalized volume
\cite[Theorem~3.1]{SaloffCoste} bounds
$\lambda\|u\|_{2,B_{\sigma b}}$ by
$C(1+\sqrt L)(|B_{\sigma b}|/|B_b|)^{1/n}\|F\|$.
After fixing $L$, choose $\sigma$ small using \eqref{relball}.
We can now absorb both errors and obtain \eqref{ka-quadratic}
with $A_0>4/\sigma$. Taking $z=\eta$ for a cutoff on $B_{2s}$
equal to one on $B_s$ gives the first inequality in
\eqref{ka-interior}. Taking $z=\eta^2$ gives
$\int R^2\eta^4\le Cs^{-2}\int R\eta^2$, so Cauchy--Schwarz gives
the second inequality. Both hold with $A=2A_0$.

\subsection{Higher powers of the scalar curvature}\label{sec:ka-higher}
We prove \eqref{protected-moment} by induction for integers
$2\le p\le m$, allowing the enlargement factor $A$ to depend on $p$.
At each step we apply \eqref{conserved-reading} to the tensors
associated with two successive mixed forms.
For tests supported in $B_s$ and $\delta s^2\ge L_p$ we claim
\begin{equation}\label{mixedtest}
 \int R^p z^2\le C_p\{\delta^{-1}\int
 (R^p+\delta^{p-1}R)|dz|^2+\delta^{p-1}\int Rz^2\}.
\end{equation}
For $p=2$ this follows from \eqref{ka-quadratic}. Young's inequality
also gives a weaker version with $\delta^p\int z^2$ for the last term
and $(R+\delta)^p$ for the gradient weight. For $p=k+2$ put
$\Theta=(\rho+\delta\omega)^k\wedge\omega^{m-k-2}$,
and for real $(1,1)$-forms $U,V$ define $Q(U,V)dV=U\wedge V\wedge\Theta$, $h=Q(\omega,\omega)$,
$a_k=Q(\rho,\omega)/h$, $C_\rho=\rho-a_k\omega$. The eigenvalue
pinching gives $h\asymp(R+\delta)^k$, $a_k\asymp R$. The mixed
Hodge--Riemann relations \cite[Proposition~2.1]{DinhNguyen} on $Q(U,\omega)=0$ give
$-Q(U,U)\asymp h|U|^2$. The constants are uniform by compactness of
the normalized positive forms $(\rho+\delta\omega)/(R+\delta)$.
In a unitary Ricci eigenframe the normalized $Q(\rho,\rho)/h$
is a weighted mean of products of two distinct eigenvalues, and $a_k$
is the corresponding mean of their arithmetic means. The weights are
positive products of $k$ remaining shifted eigenvalues. In the row
expansion of the mixed determinant, each such product multiplies the
two-by-two minor in the distinguished rows. This also identifies the
coefficient of a diagonal entry in $Q(H,\omega)$.
For each index at least one of the permutations puts that index in
the first slot. If $\eta\le\min(\varepsilon,1/2)$, every background
product lies between $(\eta(R+\delta))^k$ and $(R+\delta)^k$. Therefore
each normalized diagonal coefficient lies between
$\eta^k/(2m!)$ and~$1$. Thus
$Q(\rho,\rho)/h\ge\varepsilon^2R^2$ and $a_k\le R/2$, giving
$-Q(C_\rho,C_\rho)\le q_0^2 a_k^2h$ with $q_0=\sqrt{1-4\varepsilon^2}<1$.

We derive Green's identity for the mixed trace using the family
$\rho+(\delta+t)\omega$, $t>0$. In a unitary eigenframe, multiplying
its trace by the relative volume gives the cofactor
$\prod_{j\ne i}(\lambda_j+\delta+t)$ on the $i$th line.
The coefficient of $t^{m-1-k}$ selects the trace against
$(\rho+\delta\omega)^k\wedge\omega^{m-1-k}$, with the same
combinatorial factor in the scalar density and the Dirichlet form.
If $D(t)=\prod_i(\lambda_i+\delta+t)$, the corresponding scalar
density and Ricci numerator come from $D'(t)$ and
$mD(t)-(\delta+t)D'(t)$. The coefficients are smooth because the
values of $D$ at positive shifts are quotients of smooth metric
volume densities.
Take that coefficient in the shifted Green identity. It is a fixed
linear combination of the values at $m$ distinct positive shifts,
so the operation commutes with integration and requires no smooth
choice of unitary eigenframe.

In a smooth domain between $3B_s$ and $4B_s$ take the Dirichlet
realization of $P=-Q(dd^c\,\cdot,\omega)/h$ in $L^2(h\,dV)$. Its
Dirichlet coefficient is comparable to $h g^{-1}$. Indeed, let
$l=m-1-k$ and let $q_i$ be the coefficient of $t^l$ in
$\prod_{j\ne i}(t+\lambda_j+\delta)$. The density $h$ is a constant
multiple of $\sum_iq_i$, and the normalized coefficient on the $i$th
complex line is $q_i/\sum_jq_j$. The same coefficient gives
$a_k=\sum_iq_i\lambda_i/\sum_iq_i$. These formulas use the same
normalization for the source, energy, and two Green identities.
Put $F=a_kz$,
$\tau=\xi\delta$, $u=(P+\tau)^{-1}F$, $v=Pu$, $H=dd^cu$ and
$\beta=H+v\omega$. For this Dirichlet problem
\eqref{resenergy} gives $2\sqrt{\tau\langle u,v\rangle_h}\le\|F\|_h$.
For $\chi=1$ on $B_s$ supported in $2B_s$ with $|d\chi|\le C/s$,
\[
 B_\chi^2:=\int-\chi^2 Q(\beta,\beta)
    =\int\chi^2hv^2-\int\chi^2Q(H,H).
\]
Closedness leaves in the last integral only terms with
$d\chi^2\wedge d^cu\wedge H\wedge\Theta$. The cofactor calculation
of this identity uses the family
$\rho+(\delta+t)\omega+s(H+c\omega)$. Take the coefficient of
$s t^{m-2-k}$ and subtract the contribution with direction $c\omega$.
The two distinguished entries arise in distinct rows of the
determinant. A compact extension of $u$ near the test support lets us
choose $c$ so that the comparison forms are positive for $s,t>0$.
The absolute value of the cutoff terms is at
most $C(s\sqrt\tau)^{-1}\|F\|_h(\|F\|_h+B_\chi)$, whence
$B_\chi\le(1+C/(s\sqrt\tau))\|F\|_h$ when $s\sqrt\tau\ge1$.
Use \eqref{conserved-reading} with the second contraction
$P_1=-Q(dd^c\,\cdot,\rho)/(h a_k)$. The associated tensor is conserved
by closedness of the forms. The identity
$Q(H,\rho)=Q(\beta,C_\rho)-hva_k$ identifies its difference with $P$. Thus
\begin{equation}\label{ka-mixed-error}
 \|F\|_h^2\le q_0(1+C/(s\sqrt\tau))\|F\|_h^2+
 C\tau^{-1/2}\|F\|_h(\int R^2h|dz|^2)^{1/2}
       +\tau|\langle F,u\rangle_h|.
\end{equation}

For $k\ge2$ apply the weaker order-$k$ estimate to $\chi u$ with
parameter $t\delta$, $0<t<1$. On $\{R\ge\delta\}$ use $h\le CR^k$,
and everywhere $(R+t\delta)^k\le Ch$, $\delta^k\le Ch$.
Then $\tau\|u\|_{h,B_s\cap\{R\ge\delta\}}$ is bounded by
$C(\sqrt{\xi/t}+(t\delta s^2)^{-1/2}+t^{k/2})\|F\|_h$.
For $k=1$ use $h\le CR^2/\delta$ on this set and the quadratic
estimate \eqref{ka-quadratic} to get $C(\sqrt\xi+(\delta s^2)^{-1/2})\|F\|_h$.
On $\{R<\delta\}$ we have
$\int_{\{R<\delta\}}F^2h\le C\delta^{k+1}\int Rz^2$.
Choose $t$ small, then $\xi$ small, then $L_p$ large. In
\eqref{ka-mixed-error} absorb the first term and the contribution
of $\{R\ge\delta\}$ to the last term. Young's inequality for
the remaining terms gives \eqref{mixedtest}.
Between radii $s\le v<u\le2s$ choose a cutoff of
width $\ell=u-v$ and $\delta=A/\ell^2$. For
$J(v)=\int_{B_v}R^p$, the result is
$J(v)\le (C_p/A)J(u)+C_{p,A}\ell^{-2(p-1)}\int_{B_{2s}}R$.
Choosing $A$ so that $C_p/A<2^{-2(p-1)}$, we obtain
\eqref{protected-moment} from \eqref{ka-iteration}.
At $p=m$, summation over the annuli as in
Section~\ref{sec:ka-normal} and Lemma~\ref{normalbudget} gives
\begin{equation}\label{ka-integrable}
                        \int_E R^m\,dV<\infty.
\end{equation}

\subsection{A volume estimate for closed forms}\label{sec:ka-volume}
Let $\alpha$ be a closed semipositive $(1,1)$-form on $E$ and let
$w=\Lambda_\omega\alpha$ be its trace with respect to $\omega$.
We shall prove that if
\begin{equation}\label{ka-alpha}
 \alpha\ge c w\omega,\qquad c>0,\qquad
 \int_E w^m\,dV_\omega<\infty,\qquad dV_\omega=\omega^m/m!,
\end{equation}
then either $\alpha=0$ or $E$ has finite volume.

\step{Perturbation near the boundary.}
Suppose $\alpha\not\equiv0$. We first show that $w$ has positive
integral on every ball. Since $J$ is integrable, we may use
holomorphic coordinates in the interior \cite[Theorem~7.4 and Proposition~8.2]{Moroianu}.
The local potential theorem \cite[Theorem~16.5]{CannasDaSilva} gives
$\alpha=dd^c\phi$ with our normalization of $d^c$.

The symmetric form associated with $\alpha$ is the Hermitian part of
the Euclidean Hessian of $\phi$. This follows by evaluating $dd^c\phi$
on coordinate-constant fields, whose brackets vanish. Its complex trace
is $w_0=\tfrac12\Delta_0\phi$. The ordinary Hessian contributes
$\tfrac12 d\Delta_0\phi$ to the divergence of the symmetric form.
The contribution from the Hessian on $J$-rotated vectors vanishes because
the third derivatives are symmetric and the matrix of $J$ is skew.
Thus the real tensor $w_0 I-\alpha^{\sharp_0}$ is divergence free.
It is bounded above and below by positive multiples of $w_0 I$, using that
each eigenvalue occurs twice and at least one other pair contributes to
the trace. Applying \eqref{ballmass} in these coordinates shows
that $w_0$ is locally doubling. If $w_0$ vanishes on a ball,
\eqref{ballmass} implies that it vanishes on every larger concentric
ball in the chart. Connectedness would then give $\alpha=0$.

Cut the end at a smooth hypersurface strictly inside the K\"ahler region,
so that the new compact boundary has a two-sided collar on which both forms
are defined. A compact perturbation of $\alpha$ can make it positive there. In each
of finitely many coordinate balls covering the boundary average
$\phi(x+h y)$ against the normalized smooth radial kernel
$\kappa(y)=c_0\eta(1-|y|^2)$, where $\eta$ is smooth and nondecreasing, $\eta=0$ on
$(-\infty,0]$, $\eta>0$ on $(0,\infty)$, $\eta=1$ on $[1,\infty)$, and
$\int\kappa=1$, obtaining $F(x,h)$. For fixed $h>0$,
$dd_x^cF\asymp A_h I$, where $A_h$ is the average of $w_0$ on $B_h(x)$. The lower
bound follows from doubling on the half ball.
With $K(t)=\int_t^1s\kappa(s)\,ds$ one has
$F_h=h\int K(|y|)\Delta_0\phi(x+hy)\,dy$ by integration by parts.
The radial primitive satisfies $dK(y)[v]=-\kappa(y)\langle y,v\rangle$,
where $K$ also denotes its radial extension. For $L=\Delta_0\phi$,
the kernels for $\partial_vF_h$ and $F_{hh}$ are $-\partial_v K$
and $K-\operatorname{div}_y(Ky)$, respectively, against $L(x+hy)$.
Their boundedness gives $|F_h|\le ChA_h$ and
$|\nabla_xF_h|+|F_{hh}|\le CA_h$. Set $h=h_0\psi(x)$ with $\psi$ a nonnegative
compactly supported bump. The Hessian on the graph of $h$ is the
Hessian of $F$ evaluated on $(v,dh(v))$ and $(w,dh(w))$, plus
$F_h\Hess h(v,w)$. The extra Hessian terms are bounded by
$C(|dh|+|dh|^2+h|d^2h|) A_h$. Apply this estimate along both $v$
and $Jv$ and average to obtain the Hermitian Hessian estimate.
For $h=h_0\psi$ the factor in parentheses is bounded by
$h_0\|d\psi\|_\infty+h_0^2(\|d\psi\|_\infty^2+
\|\psi\|_\infty\|d^2\psi\|_\infty)$. The fixed-radius lower bound
has a uniform coefficient $c>0$ in front of $A_h$. Choose $h_0$ so the
error coefficient is at most $c/2$ and the averaging balls stay in
the coordinate patch. The resulting lower and upper bounds are still
positive multiples of $A_h$ with constants independent of $x$.
The correction is supported in $\operatorname{supp}\psi$, since
the normalized average at radius zero is $\phi$.
At $h=0$, $dh=F_h=0$. Adding $dd^c(F(x,h(x))-\phi)$ preserves
closedness and eigenvalue comparability and makes the form positive
where $\psi>0$. Iterate over the cover. The perturbation preserves
$\int w^m<\infty$.

\step{A family of K\"ahler metrics.}
Assume that $|E|_\omega=\infty$. We keep the notation $\alpha$
for the perturbed form. Since $\omega_t=\alpha+t\omega$ is closed
and positive for $0<t\le1$, it defines a K\"ahler metric $g_t$
for the same complex structure $J$.
In the shifted metric set $D_t=\prod_i(\lambda_i+t)$,
$x_i=\prod_{j\ne i}(\lambda_j/(\lambda_j+t))$ and $b=m^{-1}\sum x_i$,
where $\lambda_i$ are the $\omega$-eigenvalues of the perturbed form $\alpha$. In any real
frame the Gram determinant of $g_t$ equals that of $g$ times the
determinant of the relative endomorphism. Each $\lambda_i+t$ occurs
twice, so $dV_{g_t}=D_t\,dV_g$. The ordered eigenvalues are continuous even at crossings.
Then
\begin{equation}\label{ka-cofactors}
 D_t x_i^2\le(w+t)^m\Big(\frac w{w+t}\Big)^{2(m-1)}\le w^m,\quad
 e_t^2=\int D_t\sum_i(x_i-b)^2\,dV_\omega\longrightarrow0.
\end{equation}
Indeed, the integrand is bounded by $mw^m$, and the $x_i$ tend
to one wherever $w>0$ and vanish wherever $w=0$. Hence
\eqref{ka-cofactors} follows by dominated convergence. Put
$d\mu_t=D_t\,dV_\omega$ and write $\|\cdot\|_{2,t}$ and
$\langle\cdot,\cdot\rangle_t$ for the norm and inner product in
$L^2(d\mu_t)$. In particular $b\in L^2(d\mu_t)$.

\step{The Neumann problem.}
Choose $0\le f\in C_c^\infty(E^\circ)$, $f\not\equiv0$, supported
in a ball where $\alpha>0$. For the Neumann Laplacian
$P_t=-\Delta_{g_t}=-2\Lambda_{\omega_t}dd^c$, put
$u=(P_t+\lambda)^{-1}f$, $\lambda>0$. Positivity of the resolvent
and \eqref{resenergy} give $u\ge0$ and $\|P_tu\|_{2,t}\le C_f$.
As $f$ has compact support in the interior, it belongs to the domain
of every power of $P_t$. The same holds for $u$ by spectral calculus,
so $u$ is smooth up to the boundary by the regularity used in
\cite[Theorem~2.1, Step~1]{BGS}. Green's formula with arbitrary
compactly supported tests up to the boundary gives $\partial_{\nu_t}u=0$,
where $\nu_t$ denotes the unit normal for $g_t$. Testing the equation
with $(u-\|f\|_\infty/\lambda)_+$ gives $\lambda u\le\|f\|_\infty$.
Indeed, both the gradient term and the integral of
$(\lambda u-f)(u-\|f\|_\infty/\lambda)_+$ are nonnegative.

For any $a\in\mathbb R$ and $h>0$ define the smooth truncation by
\[
 T_\delta(v)=\int_0^v\eta\bigl((s-a)/\delta\bigr)
                              \eta\bigl((a+h-s)/\delta\bigr)\,ds,
\]
with the smooth step $\eta$ used in the collar construction. This
function vanishes at zero, satisfies $0\le T_\delta(u)\le\min(h,u)$,
and its derivative is between zero and one and equals one on
$[a+\delta,a+h-\delta]$. For compact smooth cutoffs $\chi_j$ equal to
one on an exhaustion, take $d_j=\sup|d\chi_j|$ with $d_j\to0$.
The test $\chi_j^2u$ and Young's inequality give
\[
 \int\chi_j^2|du|^2
 \le 2\int|fu|+4d_j^2\int u^2.
\]
Thus $du\in L^2$. In the test $\chi_j^2 T_\delta(u)$ the cutoff
error has absolute value at most
$d_j\int (u^2+|du|^2)$, because $T_\delta(u)\le u$.
Dominated convergence in the other terms gives the truncated
Dirichlet integral plus $\lambda\int uT_\delta(u)$ equal to
$\int fT_\delta(u)\le h\int f$. The shift term is nonnegative.
Letting $\delta$ decrease to zero along a sequence, the closed inner
bands exhaust $\{a<u<a+h\}$ and give the Dirichlet bound $C_f h$.
The $L^1(d\mu_t)$ norm of $f$ is uniformly bounded because its support
is fixed.

On a smaller collar where $\alpha>0$ $g_t$ is uniformly equivalent to $g$
with all coefficient derivatives uniformly bounded down to $t=0$.
In a fixed chart $(y,s)$ with $s=0$ on the boundary let
$B_t$ and $m_t$ be the tangential and mixed blocks of $g_t$ at
the boundary. The coordinate change
\[
                (y,s)\longmapsto (y-s B_t(y)^{-1}m_t(y),s)
\]
makes the transverse direction orthogonal there. The tangential
maps differ from the identity by uniformly bounded $C^2$ terms
of order $s$, so on a common smaller strip the maps and inverses
have uniform derivative bounds. Their Jacobians and the volume
densities stay between positive constants. This verifies the
uniform coefficient assumptions of Lemma~\ref{medianwall}. Since
$|P_tu|\le2\|f\|_\infty$, that lemma and the height estimate give
uniform $H^1$ control of $du$ and $L^2$ control of its trace.
The coordinate formula for the covariant Hessian therefore also
bounds $dd^cu$ in $L^2(d\mu_t)$ on this collar.

The global bound $\|dd^c u\|_{2,t}\le C_f$ follows as in \eqref{ka-hessians} by integrating
$\chi^2 dd^cu\wedge dd^cu\wedge\omega_t^{m-2}$ with $\chi=0$ near
the boundary and $\chi=1$ off this collar. The cutoff
terms are bounded by the collar estimate. At fixed $t$ the metric is
complete since $\omega_t\ge t\omega$. Multiply the fixed interior cutoff
by the compact exhaustion cutoff before applying the
identity \eqref{ka-hessians} for $g_t$. Its gradient term is bounded by the product
of the exhaustion gradient bound, the Dirichlet
norm and the sum of the cutoff Hessian and Laplacian norms, up to
a dimensional factor. Young's inequality
gives a finite global Hessian energy at that shift. The exhaustion
gradient then tends to zero in the identity, leaving only the fixed
collar term.

\step{The limit as $t$ tends to zero.}
With the real Laplacian normalization, write $F_t=2\sum_i x_i(dd^cu)_{i\bar i}$ in a $g_t$-unitary frame and
let $C_t$ multiply the $i$th complex line by $x_i$. The unshifted
cofactor Green identity with test $\chi$ gives
$\int\chi F_t\,d\mu_t=-\int\langle C_t\nabla u,\nabla\chi\rangle_t\,d\mu_t$.
For this identity first multiply $\chi$ by a compact exhaustion cutoff.
At fixed $t$, each $x_i$ is in $L^2(d\mu_t)$, so the product of
$\|C_t\|$ with either $|du|$ or $|dd^cu|$ is integrable. This gives
dominated convergence for the Hessian term and makes the gradient of the
exhaustion cutoff contribute zero in the limit. The ordinary Neumann
Green identity with compact test $1-\chi$ then gives the collar formula
\begin{equation}\label{ka-collar-flux}
 \int F_t\,d\mu_t
 =\int (1-\chi)(F_t-\Delta_{g_t}u)\,d\mu_t
  -\int\langle(C_t-I)\nabla u,\nabla\chi\rangle_t\,d\mu_t.
\end{equation}
If $\lambda_i\ge\ell>0$ on the fixed collar, telescoping the product
of $m-1$ factors in $[0,1]$ gives $0\le1-x_i\le(m-1)t/\ell$ there.
The integrals on the right of \eqref{ka-collar-flux} are therefore bounded by $C_f t$ using the
uniform collar volume, gradient and Hessian bounds. The pointwise
bound $g_t\ge\ell g$ on this collar gives a uniform bound for
$|d\chi|_{g_t}$. Finally $F_t-b\Delta_{g_t}u$ pairs the entries
$2(dd^cu)_{i\bar i}$ with $x_i-b$. By Cauchy--Schwarz the integral
of this difference is bounded in absolute value by $C_f e_t$.
Thus $|\langle b,P_tu\rangle_t|\le C_f(e_t+t)$.
For fixed $t$, the Neumann kernel is zero since the energy identity makes
its elements constant, and $\mu_t(E)=\infty$. Hence
$P_t(P_t+\lambda)^{-1}f\to f$ in $L^2(d\mu_t)$ as $\lambda\downarrow0$.
Therefore $|\langle b,f\rangle_t|\le C_f(e_t+t)$. Letting
$t\downarrow0$ and using \eqref{ka-cofactors}, we obtain
$\int_E f\alpha^m/m!=0$, contrary to the choice of $f$.
This proves the assertion following \eqref{ka-alpha}.

\subsection{Conclusion of the proof of Theorem~\ref{geo}(1)}
Apply Section~\ref{sec:ka-volume} to $\alpha=\rho$. Since $w=R/2$,
\eqref{pin} and \eqref{ka-integrable} imply \eqref{ka-alpha} with
$c=2\varepsilon$. The disjoint balls in the proof of
Proposition~\ref{inverse} show that the original end has infinite
volume. Hence $\rho=0$ there. On $M$ the tensor $S$ satisfies
$S\ge(m-1)\varepsilon Rg$ since each real Ricci eigenvalue occurs
twice. Equation~\eqref{ballmass} now gives $\Ric\equiv0$ on $M$.

At $\varepsilon=0$ the form $i\partial\bar\partial(|z|^2)^\gamma$,
$0<\gamma<1$, on $|z|>1$ has Ricci form
$m(1-\gamma)i\partial\bar\partial\log|z|^2$. Its radial eigenvalue
is zero and its transverse eigenvalues are positive. Radial distance
grows as $|z|^\gamma$, giving an incomplete example with a bounded missing set and infinite diameter.

\section{Locally conformally Einstein ends}\label{sec:conformal}\runninghead{Locally conformally Einstein ends}
We prove Theorem~\ref{geo}(2). Choose the inner boundary $\Sigma$
of the given end $E$ so that every point of $E$ has a neighborhood
on which $g$ is conformal to an Einstein metric. Put $r=d_E(\Sigma,\cdot)$
and assume $\varepsilon>C_n$.
Let $A=(\Ric-C_n Rg)/(n-2)$ be the Schouten tensor. It is semipositive
and satisfies $A\ge\tau(\tr A)g$ with
$\tau=(2(n-1)\varepsilon-1)/(n-2)>0$ unless tracing already gives
Ricci-flatness. By Theorem~\ref{main}, if $\Ric\not\equiv0$ then
every end has zero asymptotic volume ratio. We argue under this assumption.
In Sections~\ref{sec:ce-local} and~\ref{sec:ce-positive} we reduce the
problem to the following situation. On some open set there is a
Ricci-flat metric $h=\rho^2g$ and a nontrivial $h$-geodesic segment
along which $d\rho=0$. We first give the completeness and index
estimates needed for this reduction. Section~\ref{sec:ce-vanish}
then shows that such a segment forces $\Ric\equiv0$.

\subsection{A completeness criterion}\label{sec:ce-complete}
Suppose that $h=\omega^2g$ is defined on $E$, including its compact
boundary, and that, for all $x$ sufficiently far from $\Sigma$,
\begin{equation}\label{ce-harnack}
 \sup_{B_g(x,r(x)/2)}\omega\le C\inf_{B_g(x,r(x)/2)}\omega .
\end{equation}
Suppose also that $\Ric_h\ge-(n-1)k^2h$ near the part of the metric
completion of $(E,h)$ added at infinity. We claim that $(E,h)$ is
complete if $\AVR(E)=0$.

Assume otherwise and let $t$ denote the $h$-distance to the added
set. Any curve from $x$ to the complement of $B_g(x,r(x)/4)$ has
$h$-length at least $r(x)\omega(x)/(4C)$ by \eqref{ce-harnack}.
The closed $g$-ball is compact, hence closed in the completion for
$h$. Approximating a missing point by points outside this ball
gives the same lower bound for $t(x)$. Along a minimizing segment
to $\Sigma$, decrease $r$ from $s$ to
$3s/4$ at each step. The new point is at distance $s/4$ from the
previous point, so \eqref{ce-harnack} bounds the ratio of successive
values of $\omega$ by $C$. The number of steps to the band
$3r_0/4\le r\le r_0$ for a fixed large $r_0$
is at most $1+\log_{4/3}(r/r_0)$, and $\omega$ has a positive minimum
on that band. This yields $\omega\ge c(2+r)^{-D}$ after increasing $D$
if needed and hence $t\ge c'(2+r)^{-D}$. Every point has $t>0$ by
the same exit estimate on a compact $g$-ball. Choose $t_0$ less
than one third of the minimum of $t$ on the compact inner band and
small enough for the curvature bound to hold up to a slightly larger
cutoff. A closed $h$-ball
about $x$ of radius $s<t(x)$ is complete, since its closure
in the completion for $h$ avoids the added set. It is also compact.
Indeed, short curves through an inner sphere of radius $s'<s$ place
the ball within distance $s-s'+o(1)$ of the inner ball. Thus a supremum
of compact-ball radii below $t(x)$ is totally bounded and gives a
compact ball. Local compactness gives that ball a compact neighborhood,
so short curves extend the compactness to a slightly larger radius.

Choose $t_1>t_0$ so that the same inner-band and curvature bounds hold
at $t_1$. For $t(x)<t_1$, these $h$-balls lie in the interior. On each
sphere of radius $s<t(x)$, near-minimizers to the missing set have a
subsequence of first crossing points converging to a point $y$ with
$t(y)=t(x)-s$. Apply this first with $s=t(x)-\eta/2$ and then take the
point $p$ at distance $t(x)-\eta$ on a minimizing segment from $x$ to
$y$. Along the segment the distance to the missing set decreases by
arclength. The function $\eta+d_h(p,\cdot)$ supports $t$ from above at
$x$. The shortened segment lies in the interior of a compact reference
ball of radius less than $t(x)$. Interpolate to the original complete
metric outside a neighborhood of that ball. A curve of length less
than the ball radius minus the starting point's distance to its center
cannot leave the ball, since its length up to a first exit is measured
in the unchanged metric. Interior distance comparison therefore gives
the model upper Laplacian bound at radius $t(x)-\eta$. Letting
$\eta$ decrease to zero gives the weak comparison
\begin{equation}\label{ce-distance}
  \Delta_h t\le(n-1)s_k'(t)/s_k(t)\qquad(0<t<t_1),
\end{equation}
where $s_k(t)=\sinh(kt)/k$ for $k>0$ and $s_0(t)=t$.
At differentiability points in this region,
the same upper contact gives $|dt|_h=1$.
Thus $B=(\int_t^{t_0}du/s_k(u))_+$ is a nonzero weak $n$-subharmonic
function, zero at the inner boundary. Its radial
flux on $t<t_0$ is $-s_k(t)^{1-n}\nabla_h t$. Test the weak
distance inequality with $s_k(t)^{1-n}\phi$ times a smooth decreasing
cutoff of $t$ at $t_0$. Its compact support lies in $t\le t_0$.
Use a finite smooth partition on the support and mollify in interior
charts inside $t<t_1$. The approximants are nonnegative, have a common
compact support and a uniform Lipschitz bound in each chart, and their
differentials converge almost everywhere. Dominated convergence in
the weak inequality gives the stated test. The derivative of
the reciprocal density
cancels the comparison term, and the cutoff derivative has the
required sign. Passage to the cutoff limit gives the weak flux
inequality on $t<t_0$. Since $s_k(t)\ge t$, the inverse-power
distance bound makes $B\le C\log(2+r)$ on the tail. The weak
inequality is unchanged by the conformal transformation because
$n$-energy is conformally invariant.

For large $L$, choose a smooth potential with values zero on $r\le1$
and one on $r\ge L$. On the compact region $r\le 7L/4$ close its
affine class under smooth variations supported in $1/2<r<3L/2$,
using the $L^2$ norm of the potential and the $L^n$ norm of its
differential, both for $h$. The Poincar\'e inequality for the
variations controls their $L^2$ norm by the gradient norm. Convexity of
the $n$-energy gives a minimizing pair $v_L,dv_L$, with the original
constant values preserved on the two collars. First variation gives
the weak equation for every zero-trace variation in the closed class.
The function $b_L=B/(2C\log(2+2L))$ is zero on the inner collar and at
most $1/2$ on the outer collar in this compact region. Testing with
$(b_L-v_L)_+$ gives
\[
 \int_{\{b_L>v_L\}}
 \left\langle
 |db_L|_h^{n-2}db_L-|dv_L|_h^{n-2}dv_L,\,db_L-dv_L
 \right\rangle_h\,d\mu_h\le 0.
\]
Approximate the barrier and smooth the scalar positive part to
obtain zero-trace tests. The values on the two collars keep the
resulting tests supported in the annulus.
Strict monotonicity of $\xi\mapsto|\xi|_h^{n-2}\xi$ forces the differential of
the positive part to vanish almost everywhere. The Poincar\'e
inequality then gives $b_L\le v_L$ almost everywhere.

Fix one compact connected region containing a positive-volume set of
the inner collar and a positive-volume set where $B\ge b>0$. For
$a_L=b/(2C\log(2+2L))$, put $u_L=\min(v_L,a_L)$. It takes the values
$0$ and $a_L$ on these two sets. Its mean-square oscillation on the
fixed region is at least a positive constant times $a_L^2$, by
considering whether its mean lies below or above $a_L/2$. Poincar\'e
and H\"older therefore give $\int |du_L|_h^n\,d\mu_h\ge c a_L^n$ with
$c$ independent of $L$. The test $u_L-a_Lv_L$ vanishes on both
collars. For a smooth positive part $P_\delta$ vanishing on the
nonpositive half-line, the functions
$P_\delta(a_L)(1-v)-P_\delta(a_L-v)$ have the two required zero values.
Their gradients converge to the strict-sublevel test in the
closed class. The weak equation gives
\begin{equation}\label{ce-energy}
 a_L\int |dv_L|_h^n\,d\mu_h
   =\int_{\{v_L<a_L\}} |dv_L|_h^n\,d\mu_h
   =\int |du_L|_h^n\,d\mu_h.
\end{equation}
By \eqref{ce-energy}, the energy of every competitor is at least
$c a_L^{n-1}$. For $L=2^J$ average the radial cutoffs which equal one up to $2^j$
and zero after $2^{j+1}$, interpolated linearly, for
$j_0\le j<J$ with $j_0$ fixed and sufficiently large. Subtract
this average from one.
Their gradients have disjoint supports and the averaged gradient
is bounded by $C/(Jr)$. By conformal invariance its $h$-energy equals
its $g$-energy. Since $\AVR(E)=0$, the integral of
$r^{-n}$ over $2^j\le r<2^{j+1}$ is at most
$2^{-jn}V_E(2^{j+1})\to0$. Its Ces\`aro average also tends to zero.
The competitor has energy $o(J^{1-n})$, contradicting the lower bound.
This proves completeness.

\subsection{Local Ricci-flat metrics}\label{sec:ce-flat}
Suppose that local Ricci-flat metrics $h_i=\rho_i^2g$ differ by
positive constant factors on connected overlaps.
Then $\alpha=-d\log\rho_i$, $X=\alpha^\sharp$, $z=|\alpha|_g$ are
global and
\begin{equation}\label{cechange}
 \nabla^g\alpha=-A-\alpha\otimes\alpha+\tfrac12 z^2g,\quad
 \Hess_{h_i}\rho_i=\rho_i A+\frac{|d\rho_i|_{h_i}^2}{2\rho_i}h_i,
 \qquad |d\rho_i|_{h_i}=z.
\end{equation}
For the first identity apply the Schouten transformation
law $A_{e^{2u}g}=A_g-\Hess_g u+du\otimes du-|du|^2g/2$ with $u=\log\rho_i$. For the second
apply it to $g=\rho_i^{-2}h_i$ and differentiate the exponential
$\rho_i=\exp(\log\rho_i)$ in $h_i$. The square of the differential
of $\log\rho_i$ cancels in that Hessian. The conformal change of
inverse metric gives $|d\rho_i|_{h_i}=|d\log\rho_i|_g$.
If the zeros of $z$ accumulate in a chart, join two of them by
a short minimizing $h_i$-geodesic. By \eqref{cechange}, $\rho_i$
is convex along it. Since the derivatives at both endpoints are
zero, $\rho_i$ is constant on the segment, and \eqref{cechange}
gives $d\rho_i=0$ there. We can then apply Section~\ref{sec:ce-vanish}.
Otherwise choose $\Sigma$ disjoint from the locally discrete zero
set. On $\{z>0\}$ put $N=X/z$, $a=A(N,N)$,
$D=a+z^2/2$. Then $dz(W)=-A(N,W)-z^2\langle N,W\rangle/2$.
Along $-N$ the derivative of $z$ is $D\ge z^2/2$, so $z\le2/r$ by
completeness. Every positive level is regular and compact.

Choose $0<c<\min_\Sigma z$ and an unbounded component of $\{z<c\}$.
The flow $Y=X/D$ gives $z=ce^{-\lambda}$ and identifies its nonzero
set with a compact level times $(0,\infty)$. Positive closed bands are
compact, so both directions of this parametrization exist. Deleting
a closed locally discrete set from a connected manifold of dimension
at least two preserves path connectedness, hence the level is connected.
An isolated zero would put part of each sufficiently small positive
level inside a ball about that zero, and part outside the ball, although
the values on its boundary are bounded below. Thus the whole component
is a product. For a vector $W$ transported from a level curve set
$P=\operatorname{pr}_{N^\perp}$, $L=z|PW|$, $e=PW/|PW|$. Then
\begin{equation}\label{ce-periods}
 \alpha(W)=-A(N,e)L/D,\qquad
 -\partial_\lambda L=(a+A(e,e))L/D\ge2|\alpha(W)|.
\end{equation}
For a transported $W$, $dz(W)=0$ and
$(\nabla_Y\alpha)(W)=(z/D)dz(W)=0$. Write $W=PW+sN$.
The level equation gives $A(N,PW)=-Ds$. In differentiating
$z^2|W|^2-\alpha(W)^2$, the derivative of $D$ is multiplied by
$\langle X,PW\rangle=0$, and the term $sA(N,PW)$ cancels the
$s^2$ part of $|W|^2$. The derivative is
$-2z^2(A(PW,PW)+a|PW|^2)/D$. Since $d\alpha=0$, the period
of $\alpha$ around a transported loop is independent of $\lambda$.
Integrating \eqref{ce-periods} first along the loop and then over
$0\le\lambda\le T$ bounds $2T$ times the absolute period by the
initial integral of $L$. Letting $T\to\infty$ shows that every
period vanishes. Thus $\alpha=-d\log\rho$ on the whole component
for some $\rho>0$, and $h=\rho^2g$ is Ricci-flat.

Along each orbit $\log\rho$ decreases with derivative $-z^2/D$.
For a path joining two initial points, \eqref{ce-periods} gives
the same integral bound for $|d\rho(W)|$ after multiplication by
$\max_{\{z=c\}}\rho$.
Each factor decreases to a limit. The integral in $\lambda$ of
the absolute difference between factors on any two orbits is finite,
so their limits coincide. Monotone convergence to the same constant
on the compact level is uniform by Dini's theorem. Denote this
constant by $\ell$. Every level between $\ell$ and $\min_{\{z=c\}}\rho$ is compact
and regular and bounds an unbounded sublevel component. The bound
$z\le2/r$ gives \eqref{ce-harnack} for $\omega=\rho$.
By Section~\ref{sec:ce-complete}, $h$ is complete at infinity.

\subsection{The index form on a level set}\label{sec:ce-index}
Write $h=w^4g$ and denote its Schouten tensor by $A_h$. In the
Ricci-flat case of Section~\ref{sec:ce-flat}, take $w=\sqrt\rho$,
$k=0$ and $V=TE$. More generally, suppose that $h^{-1}A_h$ is
parallel with eigenvalues in $\{-k^2/2,k^2/2\}$, $k>0$.
Let $V$ be the negative eigenspace distribution and $d$ its rank.
We treat $d\ge1$ here. Its leaves are totally geodesic, and the
local product decomposition gives $\Ric_V=-(d-1)k^2h_V$ for the
induced metric $h_V$. For an $h$-unit vector $T\in V$ we have
\begin{equation}\label{ce-leaf}
 \Hess_V w(T,T)=\frac{|dw|_h^2-dw(T)^2}{w}
                  +\frac{k^2}4 w+\frac w2 A(T,T).
\end{equation}
For $k>0$ choose the orientation of the leaf geodesic for which
$w'(0)\ge0$ and put $\lambda=k/2$. By \eqref{ce-leaf}, the derivative of
put $\lambda=k/2$. The derivative of
$w'\cosh(\lambda t)-\lambda w\sinh(\lambda t)$ equals
$(w''-\lambda^2w)\cosh(\lambda t)\ge0$.
Consequently $w/\cosh(\lambda t)$ is nondecreasing. The $g$-length
of the geodesic up to time $T$ is at most
\[
  w(0)^{-2}\int_0^T\cosh(\lambda t)^{-2}\,dt
  =\frac{\tanh(\lambda T)}{\lambda w(0)^2}.
\]
If the maximal $h$-time is finite, the geodesic has a limit in
$(E,g)$ by completeness. An interior limit would allow us to
extend the geodesic. If the maximal time is infinite, the same
length bound gives a limit, whereas $w\to\infty$ precludes any
limit in $E$. Thus the geodesic reaches $\Sigma$ and
$w(0)^2\le1/(\lambda r)$. For $U=w^{-2}$ we claim
$|d\log U|_g\le C/r$. Indeed, along the negative unit gradient of $\log U$ the
derivative of $|d\log U|$ is at least
$(|d\log U|^2-k^2U^{-2})/2$. A value greater than $C/r$ blows up
before the flow could travel a $g$-distance $r/2$, since
$U\ge\lambda r/2$ on that ball. Thus $\omega=w^2$ satisfies
\eqref{ce-harnack} and $h$ is complete by
Section~\ref{sec:ce-complete}. Each level $w=b$ with
$0<b<\min_\Sigma w$ is compact.

Assume $d\ge2$. At a regular point of the level $w=b$ in a leaf,
write $G=|d_Vw|_{h_V}$. The divergence $H$ of the unit normal
pointing into $\{w<b\}$ satisfies, by \eqref{ce-leaf},
\begin{equation}\label{ce-mean}
 H/(d-1)\le -G/b-k^2b/(4G).
\end{equation}
There is a ray realizing distance to the whole boundary. For $k=0$
use the compact regular level from Section~\ref{sec:ce-flat}. For $k>0$ take
escaping points with $w<b$, minimize within their leaves to $w=b$,
and pass to a limit of the inward initial unit vectors on the compact
ambient level. The sublevel components are complete as length spaces because
a Cauchy tail with short connecting paths stays in one plaque of a
local product chart, and any sublevel boundary point is regular by
strict leafwise convexity. Leafwise distances to the level diverge
since ambient distances do. On each fixed interval the limiting
geodesic enters the open sublevel, by comparison with $be^{-ks/2}$.
If a shorter path to the whole boundary existed in its leaf, extend
slightly across the regular level. Transport the path through finitely
many local product charts to the approximating leaf. Its endpoint still
has $w>b$. This contradicts minimality of the approximating segment.
The index form for variations starting on the level set, traced on the segment of length $T$,
gives $-H/(d-1)\le\int_0^T((\chi')^2+k^2\chi^2)$ for test functions
with $\chi(0)=1$ and $\chi(T)=0$. For $k>0$ take
$\chi(s)=\sinh(k(T-s))/\sinh(kT)$. Since $\chi''=k^2\chi$, the
integral equals $[\chi\chi']_0^T=k\coth(kT)$. The affine test
$\chi(s)=1-s/T$ gives $1/T$ when $k=0$. Letting $T\to\infty$ and using \eqref{ce-mean}, we get
\[
                 G/b+k^2b/(4G)\le k,\qquad G/b=k/2.
\]
When $k=0$ this contradicts $G>0$. Thus the alternative in
Section~\ref{sec:ce-flat} with locally discrete zeros is impossible.
For $k>0$ the equality case of the splitting theorem
\cite[Theorem 1.8]{Sakurai} gives $dt^2+e^{-2kt}h_0$ in the sublevel
leaf. Every boundary normal has $G=kb/2$. Set $\lambda=k/2$.
The inequality $w''\ge\lambda^2 w$ makes
$e^{-\lambda t}(w'+\lambda w)$ nondecreasing, with initial value zero.
A positive value at any point forces $(e^{\lambda t}w)'$ to be
bounded below by a positive multiple of $e^{2\lambda t}$ on the
remaining ray, contradicting $w\le b$. Hence $w=be^{-kt/2}$.
Extend $f=e^{-kt}$ constantly across the complementary factor. Then $\Hess_h f=k^2
f\,\operatorname{pr}_V$ and $|df|^2=k^2f^2$.
Thus $f^{-2}h$ is Ricci-flat. The coordinate $s=e^{kt}/k$ makes its
metric $ds^2+h_0+(ks)^2h_H$, and $\rho=f^{-1}w^2$ is constant on an
$s$-line in the given leaf. Equation \eqref{cechange} makes that line
a segment along which $d\rho=0$.

If $d=1$, pass if necessary to the double cover orienting $V$.
The cover has compact inner boundary and zero asymptotic volume
ratio, since the volume of the lifted region $r<L$ is at most twice
its volume downstairs. The parallel unit covector of the oriented
line is locally $dt$, with primitives differing by constants.
Here $A_h=k^2h/2-k^2dt\otimes dt$ and $\Hess_h t=0$, so the
Schouten transformation law gives $A_{e^{2kt}h}=0$. These local
Ricci-flat metrics differ by constant factors on connected overlaps.
Section~\ref{sec:ce-flat} and the case $k=0$ just proved give the
required segment, which projects locally to $E$.

\subsection{Local Einstein metrics and parallel sections}\label{sec:ce-local}
We now explain how the local Einstein metrics lead to the cases
considered above. In the metric $g$ a parallel section of the
standard conformal tractor bundle is a triple $(\sigma,d\sigma,b)$
satisfying
\begin{equation}\label{ce-parallel}
 \Hess_g\sigma=b g-\sigma A,\qquad db=-A(\nabla\sigma,\cdot).
\end{equation}
We call the first component $\sigma$ the scale of the section.
The pairing of two parallel sections is
\begin{equation}\label{ce-pairing}
       \langle d\sigma,d\sigma'\rangle_g-\sigma b'-\sigma'b .
\end{equation}
Its derivative vanishes because the two Hessian terms cancel the derivatives
of the first components and the two $db$ terms cancel the Schouten terms. Locally
Einstein representatives are analytic in harmonic coordinates
\cite[Theorem~5.2]{DeTurckKazdan}. In these coordinates the
Christoffel symbols and hence the coefficients of
\eqref{ce-parallel} are analytic in the Einstein metric.
On a convex coordinate ball, extend a germ of a parallel section
by parallel transport along radial segments. If $\mathcal A$ denotes
the connection matrix, the components $z$ along $x(t)=p+t(y-p)$
satisfy $z'(t)=-\mathcal A_{x(t)}(y-p)z(t)$, with $z(0)$ given by
the section at $p$. Analytic dependence on the endpoint follows from the analytic
linear initial value theorem \cite[Theorems 4.2 and 4.7]{TeschlODE}.
Uniqueness on each short segment identifies the endpoint section with
the parallel germ near $p$. Its covariant derivative is analytic and
vanishes there, so the identity theorem makes it vanish on the whole
coordinate ball. The transformation
of the first component under $g'=e^{2u}g$ is $\sigma'=e^u\sigma$.
The two remaining components in the new metric splitting are
\begin{equation}\label{ce-transform}
  d\sigma'=e^u(d\sigma+\sigma\,du),\qquad
  b'=e^{-u}\bigl(b+\langle du,d\sigma\rangle_g
                         +\tfrac12\sigma|du|_g^2\bigr).
\end{equation}
The conformal change formulas for the connection and Schouten
tensor show that \eqref{ce-transform} takes solutions of
\eqref{ce-parallel} for $g$ to solutions for $g'$. Thus a parallel
section on one ball determines a germ on a second ball at any
point of their overlap. Analytic continuation
gives a section on the second ball, uniquely determined by the
transformed germ. The inverse change uses the factor $e^{-u}$,
so the resulting correspondence is a linear isomorphism.
Two successive changes add their logarithmic factors, so the
direct and successive transports agree on a triple overlap.
Agreement of the two germs persists near the overlap
point. Uniqueness on the target ball therefore makes the
correspondence constant on each connected component of the
overlap. Substitution shows that the pairing is unchanged.

If $\Ric_{g'}=k g'$, the constant first component $1$ in the $g'$ splitting
has third component $k/(2(n-1))$. In the $g$ splitting its first component
is the positive function $e^{-u}$. Conversely, in the metric
$\sigma^{-2}g$ of a positive scale the first component is $1$, so the
Hessian equation identifies its Schouten tensor with $b'$ times the metric.
The self-pairing is $-2b'$. In particular a positive null scale gives a
Ricci-flat metric. Two parallel sections on one coordinate ball
that agree at a single point agree along every straight segment
from that point by uniqueness of the linear equation. Thus evaluation
in one fiber is injective on the sections on the ball, and the space
of such sections has dimension at most $n+2$. This also gives
uniqueness of continuation along chains of balls. The germs form a
covering space of the end. Over a ball, each parallel section labels
one sheet, and the connected-overlap identities identify its germ
with the same section throughout a connected part of the overlap.
Equivalently, subdividing a homotopy into such balls gives equal
transport around each square. The lift to the smooth universal cover
\cite[Corollary~4.43]{LeeSmooth} is therefore determined by an
initial germ. This gives a single space
$\mathcal S$ of parallel sections there. At each point the constant
scale of an Einstein chart supplies a germ with nonzero first
component. Applying the inverse of \eqref{ce-transform} gives the
same solution of \eqref{ce-parallel} in the original metric on
overlapping charts.

At every point, evaluation of the first component is injective on the
radical of the pairing on $\mathcal S$. Indeed, a radical vector with
zero first component has $|d\sigma|^2=0$, and pairing with a scale whose
first component is nonzero then gives $b=0$. Thus in the degenerate
case the radical is an invariant line. The first component of a
nonzero generator never vanishes and has constant sign on the
connected cover. Choose the sign for which that component is positive.
Every parallel transport preserving the pairing preserves this line.
Using local inverses of the covering map, we obtain positive
scales on open subsets of $E$. Since any two such inverses differ
locally by a deck transformation, the corresponding Ricci-flat
metrics differ by constant factors on connected overlaps. This is
the case treated in Section~\ref{sec:ce-flat}.

If the pairing is nondegenerate, take an orthonormal basis of
parallel sections of $\mathcal S$, with scales $\sigma_i$ and
signs $\eta_i=\pm1$ in \eqref{ce-pairing}. The function
$Q=\sum_i\eta_i\sigma_i^2$ is independent of this basis and
invariant under deck transformations. Thus $Q$ descends to $E$,
and $h=|Q|^{-1}g$ is defined wherever $Q\ne0$.
Where $Q\ne0$, write $s_0=\operatorname{sgn}Q$ and
$f_i=\sigma_i/\sqrt{|Q|}$. Put $B_0=\sum_i\eta_i f_i b_i$ for the
third components $b_i$ in the $h$ splitting. Contracting the pairing
with $\eta_j f_j$ gives $-f_i B_0-s_0 b_i=f_i$, since
$\sum_i\eta_i f_i\,df_i=0$. The second contraction gives
$-2s_0B_0=s_0$. Thus the third components are $-s_0 f_i/2$ and
$\langle df_i,df_j\rangle_h=\eta_i\delta_{ij}-s_0 f_if_j$.
Identify $P=\sum_i\eta_i df_i\otimes df_i$ with an endomorphism
using $h$. Since $\sum_i\eta_i f_i\,df_i=0$, the term in $f_if_j$
drops out when we compute $P^2$. Thus $P$ is an orthogonal projection.
Differentiating $\sum\eta_i f_i^2=s_0$ twice gives
$A_h=s_0(P-h/2)$ and $\Hess_h f_i=-s_0 f_iP$. Along a curve with
velocity $X$, differentiate $P(v)$ for a parallel vector $v$.
The terms where the derivative falls on $df_i$ or on its pairing
with $v$ both contain the vector sum $\sum_i\eta_i f_i\nabla f_i=0$.
Thus $\nabla P=0$. If $Q$ never vanishes and $A_h$ has a
negative eigenvalue, Section~\ref{sec:ce-index} applies with $k=1$.
The case $A_h=h/2$ is treated in Section~\ref{sec:ce-positive}.

At a point $p$ where $Q(p)=0$, let $C$ be the scale representing
first-component evaluation at $p$. Its first component at $p$
is $Q(p)$ and its self-pairing is also $Q(p)$, so $dC(p)=0$.
Take a scale $V_0$ with value one at $p$. Its pairing with $C$ is
one. Subtracting $\langle V_0,V_0\rangle C/2$ gives a null scale
$V$ with the same value and pairing. Use its Ricci-flat metric
on a neighborhood on which $V$ is positive. In this metric the
normalized scale $V$ has first component one and last component zero.
The pairing makes the last component of the transformed $C$ equal
to $-1$. Thus its first component $v$ has $\Hess v=-h$ and $dv(p)=0$.
In a normal ball about $p$, the radial geodesic to a coordinate
point $z$ has constant speed $|z|$ on $[0,1]$
\cite[Proposition~5.24 and Theorem~6.9]{LeeRiem}. The critical-point
condition gives $v(z)=v(p)-|z|^2/2$. The Gauss lemma identifies the
gradient of $v$ with minus the radial coordinate vector field
$z^i\partial_i$. Its Lie derivative on the metric is $-2h$ by the
Hessian equation. Consequently $z^i\partial_i h_{jk}=0$, and
continuity at the center makes $h_{jk}$ constant on the ball.
The Weyl tensor of $g$ vanishes there by conformal covariance
\cite[Theorem~7.30]{LeeRiem}. Its vanishing descends along the covering
projection, which is a local isometry for the lifted original
metric \cite[Proposition~7.6]{LeeRiem}.

In an Einstein harmonic chart, inverse metric coefficients and
Christoffel symbols are analytic. The coordinate curvature is
formed from their derivatives and products
\cite[Corollary~5.11 and Proposition~7.4]{LeeRiem}. The Schouten
tensor is a constant multiple of the Einstein metric, so the same
coordinates show that its Weyl components are analytic. Vanishing
on an open overlap therefore extends through each connected chart.
Conformal covariance transfers vanishing across the chart changes,
and connectedness propagates it throughout the end. In dimension
at least four the Weyl--Schouten theorem gives local conformal
flatness. In dimension three an Einstein representative has
constant sectional curvature and is locally conformally flat
\cite[Corollary~7.26 and Theorem~7.37]{LeeRiem}.

For a locally conformally flat tail the strict pinching gives
$\sec(e,f)=A(e,e)+A(f,f)\ge2(\varepsilon-C_n)R/(n-2)$.
To construct the convex level here, set $S_R=\{r=R\}$ and
$B_R=R-d(\cdot,S_R)$. For each $x$, $B_R(x)$ decreases for $R\ge r(x)$.
A minimizing segment from $x$ to $S_T$ with $T\ge R$ crosses $S_R$ and
has remaining length at least $T-R$. The limit $B\le r$ is 1-Lipschitz
and equals $r$ on every ray minimizing distance from $\Sigma$. Such rays exist
by taking limits of shortest segments back to the compact boundary, and one
ray gives a finite lower bound at each point. Where $B>0$, minimizing
from $x$ to $S_R$ stays inside the end since $r\ge B_R(x)+s$ at distance
$s$ along the segment. Sectional curvature comparison with its far
endpoint gives the support Hessian bound
$\Hess B_R\ge -g/d(x,S_R)$ at $x$. Thus $B$ is locally convex there.
For any sequence $r(x_i)\to\infty$, take a subsequence of its minimizing
segments from the boundary converging to a ray minimizing distance from $\Sigma$. At fixed
parameters $a,2a>0$ the values of $B$ tend to $a,2a$. Convexity now
gives slope at least $1-o(1)$ for the remaining segment. It stays in
$B>0$, so $B(x_i)/r(x_i)\to1$ and $B$ is proper at infinity.

For $B(x)$ sufficiently large, every subgradient of $B$ has outward component at least
$(B(x)-a)/r(x)>1/2$ along this minimizing segment, starting at its last
crossing of $B=a$. A smooth bounded field transverse to all the
subgradients is obtained in neighborhoods and then by partition of unity.
Its flow gives a product beyond a compact Lipschitz level, which locally
bounds the convex sublevel set. Choose a high level through a point
with $R>0$, possible unless \eqref{ballmass} already gives rigidity.
The intrinsic metric on this level has Alexandrov curvature at least
zero and has a patch of curvature at least $\kappa>0$ by
\cite[Theorem~1]{AKP}. If its compact connected component had infinite
fundamental group, deck transformations taking the midpoints of longer
and longer minimizing segments into one compact set would give a line
upstairs. The splitting theorem \cite[Theorem~10.5.1]{BBI} would give
$\mathbb R\times Y$. Since the level has dimension $n-1\ge2$, a short
geodesic in $Y$ gives flat rectangles in the lifted positive-curvature
patch, contradicting triangle comparison there. Thus the outward
component has finite fundamental group. The flat
conformal connection has finite holonomy there. Averaging a future
unit timelike vector gives an invariant timelike vector. Its scale
is nowhere zero and gives an Einstein metric of positive scalar
curvature. This again reduces the problem to the case $d=0$.

\subsection{The case of positive Einstein constant}\label{sec:ce-positive}
Normalize $h=U^{-2}g$ so that $A_h=h/2$. Along a unit minimizing
$g$-segment $[0,L]$ let $p=A(\dot\gamma,\dot\gamma)/2$,
$K=\Ric(\dot\gamma,\dot\gamma)/(n-1)$ and
$\theta=(2n-3)/(4(n-2))<1$. Then $p\le\theta K$ and the index
form gives $\int(\phi'^2-p\phi^2)\ge(1-\theta)\int\phi'^2$ for
zero endpoint values on each closed subsegment of $(0,L)$.
These variations with fixed endpoints are supported in the
interior of $E$. With $y=\sqrt U$, conformal change gives
$4y^3(y''+py)\ge1$. Set $d\tau=ds/U$. Testing with $\phi=y\eta(\tau)$
and integrating by parts yields
\begin{equation}\label{ce-index-inequality}
 (1-\theta)\int\phi'^2+\tfrac14\int\eta^2\,d\tau
                         \le\int\eta_\tau^2\,d\tau.
\end{equation}
A sine test in \eqref{ce-index-inequality} gives total $\tau$-length at most $2\pi$. A piecewise
linear test of height one at $\tau(s)$ gives
$(1-\theta)U(s)L/[s(L-s)]\le D_-^{-1}+D_+^{-1}$, where $D_\pm$
are the two $\tau$-lengths. The piecewise linear test is obtained by
smoothing its corner with bounded slopes and correcting the endpoint
values by an affine function that tends to zero. Continuity of the
conformal length on the closed segment gives both bounds as the
trimmed endpoints tend to $0$ and $L$. Set $\alpha=1-\theta$.
Since $s(L-s)/L\le s$,
$(\log D_--\log D_+-\alpha\log s)'\ge0$.
At a fixed $s_*>0$ in the initial collar $D_-(s_*)\ge c>0$, uniformly
over starting points. Using $D_-+D_+\le2\pi$ gives
$\int_R^L ds/U=D_+(R)\le (2\pi)^2s_*^\alpha/(cR^\alpha)$. Thus the completion for $h$
is compact and contains a point outside $E$. Let $t$ be the distance to the
missing set and take a unit speed $h$-geodesic to a nearest missing
point. Along this segment put $w=U^{-1/2}$. Its $g$-speed is
$w^{-2}$, so a positive lower bound for $w$ on a terminal interval
would contradict completeness of $g$. Apply the comparison for
$w''+w/4\ge0$ starting at $h$-arclength $a>0$. For $t<\pi$ the
result is $w'(a)\le -w(a)\cot((t-a)/2)/2$. Thus the derivative of
$U=w^{-2}$ is at least $U\cot((t-a)/2)$ there. Dividing by the original
speed $U$ and letting $a\downarrow0$ gives $|dU|_g\ge\cot(t/2)$.
In particular $|dU|_g\ge1$ on a sufficiently distant tail, since the
missing-set distance tends to zero there. At a distant point $x$,
the negative unit gradient flow of $U$ exists for length $r(x)/2$
inside the compact $g$-ball of radius $r(x)/2$, where this gradient never
vanishes. Along it $U$ decreases at speed at least one. Positivity
therefore gives $U(x)\ge r(x)/2$. Throughout this half-ball $U$ is at
least $r(x)/4$. The negative unit gradients of $U$ and $\log U$ agree.
Along that flow $z=|d\log U|_g$ satisfies
$z'\ge (z^2-U^{-2})/2$. If $z(x)>8/r(x)$, this gives $z'\ge z^2/4$
throughout the flow. Integrating the derivative of $1/z$ over length
$r(x)/2$ contradicts its positivity. Consequently $|d\log U|_g\le
8/r$ in the tail.
This proves \eqref{ce-harnack} for $\omega=U^{-1}$.
Section~\ref{sec:ce-complete} now contradicts the incompleteness
of $h$.

\subsection{Vanishing along a geodesic segment}\label{sec:ce-vanish}
We have reduced the proof to a local Ricci-flat metric $h=\rho^2g$
and a nontrivial $h$-geodesic segment on which $d\rho=0$.
By \eqref{cechange},
\begin{equation}\label{ce-convexity}
   \Hess_h\rho\ge\tau_0(\Delta_h\rho)h\ge0,\qquad
   \tau_0=\min(\tau,1/n).
\end{equation}
Take $h$-normal coordinates at an interior point $p$ of the segment
and consider $\rho-\rho(p)$. A
first nonzero homogeneous Taylor term $P$, if present, has degree at
least two. For degree $d$, evaluate the Hessian at $s x$ and multiply
by $s^{2-d}$. The connection term has a first derivative of the scale
and is of order $s$ after rescaling. The metric and its inverse converge to the identity in an orthonormal
coordinate frame at the center. If $T=D^d\rho(0)$, the limit of the
rescaled ordinary Hessian is $T(x,\ldots,x,\cdot,\cdot)/(d-2)!$,
which is $D^2P(x)$ by symmetry of $T$. Passing to the limit in
\eqref{ce-convexity} gives $D^2P\ge\tau_0(\Delta P)I\ge0$.
For the unit tangent $v$ to the segment at $p$ we have $P(tv)=0$
for every $t$. Convexity implies
$P(x+tv)=P(x)$. To see this, apply convexity to $(1-s)x+s(t/s)v$ and let $s$
decrease to zero, then reverse the translation. The Hessian in direction
$v$ now vanishes everywhere, so the trace inequality forces $\Delta P=0$, whence
$\Hess P=0$. This contradicts the degree of $P$. Thus all positive-order
scale derivatives vanish at the point. Tracing \eqref{cechange} gives
\[
  0\le R\le 2(n-1)\rho\,\Delta_h\rho ,
\]
because the Schouten trace in $h$ is $\rho^{-2}R/[2(n-1)]$ and
the remaining term is nonnegative. In the same chart
$\Delta_h\rho$ is a contraction of $D^2\rho-\Gamma D\rho$ with the
smooth inverse metric. It vanishes to all orders at the center.
If $R$ had a first nonzero Taylor term, the scaled inequality along
each coordinate ray would bound that term above and below by zero.
Thus $R$ vanishes to all orders at $p$ in any smooth coordinates.
If $M_p(s)>0$ for some small $s$, integration of \eqref{ballmass}
for the tensor $S$ gives a polynomial lower bound for $M_p$ at
smaller radii. This contradicts vanishing to infinite order. Hence
$R=0$ near $p$ and then on all of $M$ by \eqref{ballmass}.
This proves Theorem~\ref{geo}(2).

\section{The complete four-dimensional conformal case}\label{four-ce}\runninghead{Conformal geometry in dimension four}
We prove Theorem~\ref{geo}(3). In the notation of \eqref{decomp}
write $C=\Ric-Rg/6$, $\ell=R/3$, $P=Rg/2-\Ric$ and
$J=|C|^2-\ell^2$. Set $C_\eta=\int R|d\eta|^2$.
For a smooth one-form $\alpha$ write
\[
 B=C+2\operatorname{sym}\nabla\alpha
         +2\alpha\otimes\alpha-|\alpha|^2g,\qquad
 I=\Ric(\alpha^\sharp,\alpha^\sharp).
\]
Then $P=\ell g-C$, $P:C=-J$, $\tr P=R$, and $\diver P=0$. Contracting
the definition of $B$ with $P$ gives
\begin{equation}\label{ce-four-div}
 J=2\diver(P(\alpha^\sharp,\cdot)^\sharp)-2I-P:B.
\end{equation}
If $\alpha=du$, the conformal change formula identifies $B$ with
$\Ric_h-R_h h/6$ for $h=e^{-2u}g$. This calculation works on each
patch of any global closed one-form.

Suppose $P:B\ge0$. Since $0\le\Ric\le Rg$ and $I\ge\varepsilon
R|\alpha|^2$, one has
$|P(\nabla\eta,\alpha^\sharp)|^2\le R|d\eta|^2 I/(4\varepsilon)$.
Test \eqref{ce-four-div} with $\eta^2$. Integration by parts and Young's
inequality give $\int\eta^2J\le D C_\eta$ with $D=1/(2\varepsilon)$.
This is \eqref{capJ}. Lemma~\ref{cap-global} and Bishop volume
comparison thus give Ricci-flatness whenever such a global
one-form exists.
Pass to the universal Riemannian cover $(\widetilde M,\tilde g)$.
It is complete by \cite[Corollary~6.24]{LeeRiem}. Compactness would
descend to $M$. If $\tilde g$ is locally conformally flat, its developing
map into the unit round $S^4$ is a conformal immersion
\cite[p.~47]{SchoenYau}. Pullback of the round metric yields a global
representative with Einstein constant $3$. Otherwise the Weyl tensor
is nonzero somewhere, and Listing's four-dimensional globalization
theorem \cite[Theorem~4]{Listing} gives a global Einstein
representative. Thus write $h=e^{-2u}\tilde g$,
$\Ric_h=\lambda h$ with $\lambda$ constant. For $\lambda\ge0$ set
$\alpha=du$. Then $B=(\lambda/3)h$ and
$P:B=(\lambda/3)e^{-2u}R_{\tilde g}\ge0$.
Lemma~\ref{cap-global} applied to \eqref{capJ} yields $\Ric_{\tilde g}=0$, which descends by
local isometry.

For $\lambda<0$ write $w=e^{-u}$ and $k=-4\lambda>0$. The scalar
change formula \cite[(1.1)]{LeeParker} gives
$\Delta_{\tilde g}w=(R_{\tilde g}w+kw^3)/6\ge kw^3/6$.
This contradicts positivity of $w$ by the Keller--Osserman theorem
\cite[Theorem~A and Corollary~A1]{MariRigoliSetti} on the complete
nonnegatively Ricci-curved cover, since the integral for $f(s)=s^3$ is
$2\int_1^\infty s^{-2}\,ds<\infty$.
\qed

\section{Complete Euclidean hypersurface immersions}\runninghead{Euclidean hypersurfaces}
\label{sec:euclidean-hypersurface}
\begin{proof}[Proof of Theorem~\ref{thm:euclidean-hypersurface}]
Let $\kappa_1\le\cdots\le\kappa_n$ be the principal curvatures
at a point, with the unit normal chosen so that
$H=\sum_i\kappa_i\ge0$. By the Gauss equation the Ricci eigenvalues
are $\kappa_i(H-\kappa_i)$. Their nonnegativity implies that
$\kappa_i\ge0$ for every $i$, so all sectional curvatures are
nonnegative. Where $R>0$, \eqref{pin} gives $\kappa_i>0$ and
\begin{equation}\label{eq:low-principal-comparison}
 \kappa_1\ge k_\varepsilon\kappa_{n-1},\qquad
 k_\varepsilon=\frac{2\varepsilon}{n-1},
\end{equation}
since \(\varepsilon R\le \kappa_1(H-\kappa_1)
\le(n-1)\kappa_1\kappa_n\) and
\(R\ge2\kappa_{n-1}\kappa_n\).

Suppose \(R>0\) at \(x_0\), and identify \(x_0\) with its
immersed image after applying Sacksteder's theorem
\cite{Sacksteder}, in the form stated in
\cite[Theorem~A.1]{Ghomi}. The immersion is then an embedding as
the boundary of a closed convex body \(C\) with nonempty
interior. Since \(M\) is noncompact, \(C\) is unbounded.
Choose \(o\) in its interior. By taking limits of segments
from \(o\) to points escaping to infinity, \(C\) contains a
ray from \(o\). All finite points of this ray lie in the
interior, by convexity and the existence of a ball about \(o\)
inside \(C\).

Take an affine four-plane \(P\) containing \(o\), \(x_0\) and
the ray. It meets \(M\) transversely since a support
hyperplane cannot contain \(o\). The component \(N\) of
\(\partial_P(C\cap P)\) through \(x_0\) is a closed smooth
embedded hypersurface in \(P\), hence complete for its
intrinsic distance. It is noncompact. Indeed, radial projection
from \(o\) to the unit sphere in \(P\) is a local
diffeomorphism on \(N\) by the strict support separation.
If \(N\) were compact its image would be the entire sphere.
The direction of the interior ray is absent from this image.

Let $\nu$ be the unit normal of $M$ pointing into $C$ and
$\pi_P$ the orthogonal projection onto the vector space parallel
to $P$. The second fundamental form of $N$ with the induced
normal is the restriction of the form of $M$ to $TN$ divided by
$|\pi_P\nu|$. The metric is the restriction of $g$. By the
minimax principle the least eigenvalue of the restricted
form is at least \(\kappa_1\) and its middle eigenvalue is
at most $\kappa_{n-1}$. The factor $1/|\pi_P\nu|$ cancels, so
\eqref{eq:low-principal-comparison} gives
$\mu_1\ge k_\varepsilon\mu_2$ wherever $R>0$, with
$\mu_1\le\mu_2\le\mu_3$ the principal curvatures of $N$.
Put \(A=\mu_1(\mu_2+\mu_3)\). For ordered nonnegative
principal curvatures, \(A\) is the least Ricci eigenvalue.
It satisfies \(A\ge k_\varepsilon\mu_2\mu_3\). Gauss gives
\[
 \Ric_N\ge \frac{k_\varepsilon}{2(1+k_\varepsilon)}R_Ng_N\ge0.
\]
At an ambient point with \(R=0\) the original form has rank
at most one, since \(R=2\sum_{i<j}\kappa_i\kappa_j\).
There the restricted form also has rank at most one and
the inequality holds by flatness. Thus \(N\) is complete,
noncompact, without boundary, and uniformly Ricci-pinched.
Its sectional curvature is strictly positive at \(x_0\).
This contradicts the flatness of $N$ by Lee and Topping
\cite[Theorem~1.1]{LeeTopping}. Hence $R=0$ on $M$. At most one
principal curvature is nonzero at each point, so $M$ is flat by
the Gauss equation.
\end{proof}

\end{document}